\documentclass[a4paper, 11pt, reqno]{amsart}

\usepackage[left=31.5mm, right=31.5mm, top=35.5mm, bottom=43.5mm,marginparwidth=1.5cm, marginparsep=0.5cm]{geometry}

\usepackage{amsmath,amssymb,amscd,amsthm,amsxtra, esint, stmaryrd}
\usepackage{mathrsfs} 
\usepackage{mathtools}
\usepackage{bbm}

\usepackage[dvipsnames]{xcolor}
\usepackage[hidelinks]{hyperref}
\hypersetup{colorlinks,linkcolor={purple},citecolor={Green},urlcolor={Orchid}}  
\usepackage{cleveref}

\usepackage{physics}
\usepackage{microtype}
\usepackage{mleftright}

\usepackage{color} 
\usepackage[normalem]{ulem}
\usepackage[makeroom]{cancel}

\usepackage{enumerate}

\allowdisplaybreaks[4]

\definecolor{gr}{rgb}   {0.,   0.69,   0.23 }
\definecolor{bl}{rgb}   {0.,   0.5,   1. }
\definecolor{mg}{rgb}   {0.85,  0.,    0.85}
\definecolor{yl}{rgb}   {0.8,  0.7,   0.}
\definecolor{or}{rgb}  {0.7,0.2,0.2}

\newtheorem{theorem}{Theorem} [section]

\newtheorem{lemma}[theorem]{Lemma}
\newtheorem{proposition}[theorem]{Proposition}
\newtheorem{corollary}[theorem]{Corollary}
\theoremstyle{definition}
\newtheorem{remark}[theorem]{Remark}

\DeclareMathOperator*{\supp}{supp}

\DeclareMathOperator{\sign}{sign}
\DeclareMathOperator*{\argmax}{arg\,max}
\DeclareMathOperator{\Ent}{Ent}
\DeclareMathOperator{\Lip}{Lip}
\DeclareMathOperator{\dist}{dist}
\DeclareMathOperator{\loc}{loc}

\DeclareMathOperator{\Id}{Id}

\newcommand{\Z}{\mathbb{Z}}
\newcommand{\R}{\mathbb{R}}

\newcommand{\T}{\mathbb{T}}

\let\Re=\undefined\DeclareMathOperator*{\Re}{Re}
\let\Im=\undefined\DeclareMathOperator*{\Im}{Im}

\newcommand{\E}[1]{\mathbb{E}\mleft[#1\mright]}

\DeclarePairedDelimiter{\normalabs}{\lvert}{\rvert}
\newcommand{\innerprod}[2]{\langle #1, #2 \rangle}
\def\smallnorm#1{\lVert#1\rVert}
\def\mediumnorm#1{\big\lVert#1\big\rVert}

\newcommand{\al}{\alpha}
\newcommand{\be}{\beta}
\newcommand{\dl}{\delta}

\newcommand*\de{\mathrm{d}}

\newcommand{\eps}{\varepsilon}

\newcommand{\ld}{\lambda}

\newcommand{\s}{\sigma}

\newcommand{\wt}{\widetilde}

\newcommand{\dx}{\partial_x}

\newcommand{\ind}{\mathbbm 1}

\newcommand{\M}{\mathcal{M}}
\def\e{\varepsilon}

\newcommand{\N}{\mathbb{N}}

\numberwithin{equation}{section}
\numberwithin{theorem}{section}

\newcommand{\Q}{\mathbb{Q}}
\newcommand{\PP}{\mathbb{P}}

\DeclareMathOperator{\Law}{Law}

\newcommand{\CC}{\mathbb{C}}

\newcommand\restr[2]{{
		\left.\kern-\nulldelimiterspace 
		#1 
		\vphantom{\big|} 
		\right|_{#2} 
}}

\begin{document}
	\baselineskip = 14pt

	\title[Soliton condensation Part II]
	{Soliton condensation for focusing NLS.\\ Part II: Small scales in the infinite-volume limit}

	\author[J.~Forlano, F.~H\"ofer, and L.~Tolomeo]
	{Justin Forlano, Fabian H\"ofer, and Leonardo Tolomeo}

	\address{
		Justin Forlano\\ School of Mathematics\\
		Monash University\\
		9 Rainforest Walk\\
		Clayton\\ 
		Victoria 3800\\
		Australia}
	
	\email{justin.forlano@monash.edu}

	\address{
		Fabian H\"ofer\\
        Mathematics Institute\\
        Zeeman Building\\
        University of Warwick\\
        Coventry\\
        CV4 7AL\\
        United Kingdom}
	
	\email{fabian.hofer@warwick.ac.uk}

	\address{
		Leonardo Tolomeo\\ 
		School of Mathematics\\
		The University of Edinburgh\\
		and The Maxwell Institute for the Mathematical Sciences\\
		James Clerk Maxwell Building\\
		The King's Buildings\\
		Peter Guthrie Tait Road\\
		Edinburgh\\ 
		EH9 3FD\\
		United Kingdom}
	
	\email{l.tolomeo@ed.ac.uk}



\begin{abstract}
We study the Gibbs measures of the one-dimensional focusing nonlinear Schr\"odinger equation with nonlinearity $|u|^{p-2}u$, $2<p<6$, on a torus of length $L$, with a cutoff on the mass, at the critical scaling of the coupling constant. More precisely, we consider the infinite-volume limit $L\to\infty$ of the measures
\[
    \rho_{L}(u)\sim\exp\Big(\frac{\sigma}{p}\, L^{1 - \frac{p}{2}}\int_{L\mathbb{T}}|u|^p - \frac12 \int_{L\mathbb{T}} |\partial_x u|^2 - \frac12 \int_{L\mathbb{T}} |u|^2 \Big)\mathbbm{1}_{\{\int_{L\mathbb{T}}|u|^2\leq KL\}}.
\]
We show that these measures undergo a phase transition at an explicit threshold $\sigma_0=\sigma_0(K,p)$. For $\sigma<\sigma_0$, they converge to the natural Ornstein-Uhlenbeck measure. For $\sigma>\sigma_0$, a positive fraction of the mass condenses into a single soliton, which escapes to spatial infinity, and $\rho_L$ converges to a different Ornstein-Uhlenbeck measure with larger mass parameter. 

This gives a statistical counterpart of the soliton resolution conjecture, and provides a small-scale description of the radiation term. The large-scale behaviour of the same measures, in the cubic case $p=4$, is studied in Part I.
\end{abstract}

	\date{\today}
	
	\maketitle

	{\hypersetup{linkcolor=black}\tableofcontents}

	\section{Introduction and main results}\label{sec:introdpart1}

    \subsection{Focusing NLS, solitons, and long-time behaviour}
    \label{intro:nls-solitons}
    In this paper and in the companion paper \cite{FOOT}, we study equilibrium states for the one-dimensional nonlinear Schr\"odinger equation
    \begin{equation}\tag{NLS}\label{intro:NLS}
    	\begin{cases} 
    		i \partial_t u + \partial_x^2 u + \sigma \abs{u}^{p-2} u = 0, \\
    		u(0)=u_0,
    	\end{cases}
    \end{equation}
    where $u \colon \R \times D \to \CC$, $2 < p \leq 6$, and $D$ denotes either $\R$ or the large torus $L\T$ for $L \geq 1$. 
    In particular, we analyse the \emph{focusing} setting, i.e.\ $\sigma > 0$.
    
    The equation has several conserved quantities. The two that will play a crucial role in this paper are mass and energy. For \eqref{intro:NLS}, the mass is
    \[
    	M(u) \coloneqq \int_D |u|^2 \, \de x,
    \]
    and the energy
    \[
    	E(u) \coloneqq \frac{1}{2} \int_D |\partial_x u|^2 \, \de x - \frac{\sigma}{p} \int_D |u|^p \, \de x.
    \]
    Here, by conserved, we mean that if $u$ is a (sufficiently regular) solution to \eqref{intro:NLS}, then
    \[
    	M(u(t)) = M(u(t')),  \qquad E(u(t)) = E(u(t')),
    \]
    for all times $t$ and $t'$ for which the solution exists. 
    In the defocusing case $\sigma < 0$, the conservation of mass and energy gives a uniform bound on $\norm{u(t)}_{H^1(D)}$. Together with the local $H^1(D)$ well-posedness,\footnote{The local theory includes the blow-up alternative, which states that if the maximal forward or backward existence time is finite, then the $H^1(D)$-norm of the solution diverges as that time is approached. For $D=\R$, see Corollary 4.3.4 in \cite{Cazenave}. For $D=\T$ or $D=L\T$, the argument of Theorem 3.5.1 and Remark 3.5.4 in \cite{Cazenave} applies with periodic boundary conditions.} this yields global existence of solutions in $H^1(D)$ to \eqref{intro:NLS}. 
    
    In the focusing case $\sigma >0$, the energy is no longer coercive and the exponent $p$ plays a crucial role. When $2 < p < 6$, \eqref{intro:NLS} is \emph{mass-subcritical}, and solutions are known to exist for infinite time. We refer to 
\cite{CW90, GV1, GV2, GV3}
for the classical theory on this subject. 
    \subsubsection{Modified scattering and solitons}
    We now follow the discussion in Chapter 3 of \cite{Tao} and \cite{TaoSoliton}. The focusing \eqref{intro:NLS} on $\R$ has global in-time solutions for $u_0 \in H^1(\R)$ in the mass-subcritical case $2 < p < 6$. However, we are not only interested in the global existence of solutions, but also in the long-time behaviour of these solutions as $t \to \infty$. There are two main asymptotic behaviours which are quite different in nature. 
    
    The first consists of radiative solutions, which disperse like solutions to the linear equation. Let $S(t) \coloneqq e^{it \Delta}$, i.e.
    \[
    	S(t) u_0 (x) = \frac{1}{\sqrt{4 \pi i t}}	\int_{\R} \exp(\frac{i(x-y)^2}{4t})u_0(y) \, \de y.
    \]
    We say that a global $H^1$ solution $u$ \emph{scatters} (forward) in $H^1(\R)$ if there exists $u_+ \in H^1(\R)$ such that
    \[
    	\lim_{t \to \infty} \norm{u(t) - S(t) u_+}_{H^1(\R)} = 0.
    \]
    In this case, the nonlinear solution behaves asymptotically like a solution to the linear Schr\"odinger equation.
    
    Depending on the exponent $p$, the asymptotic behaviour of the radiative solutions may nevertheless differ from that of linear solutions, although the leading-order term is still of size $t^{-1/2}$. This is known as \emph{modified scattering}. To see this formally, we write the radiative part in the form
    \[
    	u(t,x) \sim t^{-1/2}e^{\frac{i x^2}{4t}} w(t,x/(2t)).
    \]
    This ansatz comes from the leading-order expansion of linear solutions. 
    We will derive the expansion for the linear case rigorously below in \eqref{intro:linear}. Substituting it into \eqref{intro:NLS} for $\sigma = 1$ gives
    \[
    	i \partial_t w + \frac{1}{4t^2} \partial_{\xi}^2 w + t^{-(p-2)/2} |w|^{p-2}w = 0,
    \]
    where $w = w(t,\xi)$. Neglecting the term $\frac{1}{4t^2} \partial_\xi^2 w$, this gives, for a fixed value of $\xi = x/(2t)$, the ODE
    \[
    	i \partial_t w(t) + t^{-(p-2)/2} |w(t)|^{p-2}w(t) = 0.
    \]
    This ODE conserves $|w(t)|$. Hence its general solution is given by
    \[
    	w(t,\xi) = \psi(\xi) \exp(i |\psi(\xi)|^{p-2}\int_1^t s^{-(p-2)/2} \, \de s),
    \]
    where $\psi(\xi)$ is the time-independent integration constant determined by the initial data. Substituting this expression into the ansatz gives the leading-order term of the radiation
    \[
    	u(t,x) \sim t^{-1/2} e^{i \frac{x^2}{4t}} \psi(x/(2t)) \exp(i |\psi(x/(2t))|^{p-2}\int_1^t s^{-(p-2)/2} \, \de s),
    \]
    as $t \to \infty$. For $p>4$, this integral converges, giving ordinary scattering after absorbing a constant phase into $\psi$. For the cubic case $p=4$, it equals $\log t$, giving a logarithmic phase correction. For $2<p<4$, it grows like $t^{(4-p)/2}$, giving a power-type phase correction. In all three cases, the exponential has modulus 1, so the leading-order size of the radiation term remains $t^{-1/2}$.
    
    The second asymptotic behaviour comes from so-called \emph{solitons} (or travelling waves), that only exist in the focusing case. These are localised solutions that can move, but keep their shape over time. The ansatz $u(t,x) = e^{i\omega t}Q(x)$ for $\omega > 0$ leads to
\begin{equation} \label{EnergyEuleroLagrange}
    	\partial_x^2 Q - \omega Q  + \sigma |Q|^{p-2}Q = 0.
\end{equation}
    For $2 < p <6$, soliton solutions are critical points of the energy under a given mass constraint. In this paper, the global minimiser of the energy under the mass constraint will play a special role. More precisely, let $Q$ be the unique positive, smooth, even, and exponentially decaying solution of \eqref{EnergyEuleroLagrange}, where we fix $\omega$ so that $\| Q \|_{L^2(\R)}^2 = 1$.
    Then, the minimisation problem over $u \in H^1(\R)$,
    \[
    	\inf_{M(u) = M_0} E(u),
    \]
    is attained on the family
    \[
    	\{ e^{i \theta_0}Q_{\lambda(M_0)} (\cdot - x_0) : \theta_0,x_0 \in \R\},
    \]
    where $Q_\lambda (x) \coloneqq \lambda^{\frac{2}{p-2}}Q(\lambda x)$ and $\lambda(M_0)>0$ is the unique number such that $M(Q_{\lambda(M_0)})=M_0$. We will call this family the \emph{orbit} of $Q_{\lambda(M_0)}$. Applying a Galilean transform, we obtain moving soliton solutions
    \[
    	e^{i \mleft( \frac{v}{2}x - \frac{v^2}{4}t + \lambda^2 \omega t \mright)}Q_{\lambda}(x-vt),
    \]
    travelling with velocity $v$. Finally, we note that solitons enjoy several stability properties, one of which we will use later. Namely, if $2<p<6$ and $u \in H^1(\R)$ with mass close to $M_0$ and energy close to $E\big(Q_{\lambda(M_0)}\big)$, then $u$ is close to the orbit of the soliton $Q_{\lambda(M_0)}$ in $H^1(\R)$. For these facts, see Chapter 8 of \cite{Cazenave}.
    \subsubsection{Soliton resolution conjecture}
    One of the major open problems in the field of dispersive PDEs is the so-called \emph{soliton resolution conjecture}, which is often only vaguely formulated. Roughly, it says that the above two behaviours describe the generic long-time behaviour of global solutions to focusing nonlinear dispersive equations. More precisely, one expects that asymptotically, a global solution $u$ decomposes in the following way
    \[
    	u(t) \approx u_{\text{rad}} (t) + \sum_j Q_j(t),
    \]
    where $u_{\text{rad}}$ is the radiation component which disperses like a linear solution (up to the notion of modified scattering described above), and $Q_j$ are solitons travelling at different speeds.
    
    Except for a few special cases, this conjecture remains largely open, and has been proven only in situations where the family of soliton solutions is very well understood: for the Benjamin--Ono equation \cite{GGM26}, using its integrable structure, and, among non-integrable equations, for the energy-critical wave equation with radial data \cite{DKM13, DKMM22, JendrejLawrie23}, for the equivariant energy-critical wave maps \cite{DKMM22, JendrejLawrie25}, and for the equivariant self-dual Chern--Simons--Schr\"odinger equation \cite{KKO25}. Moreover, for the Calogero--Moser derivative NLS, soliton resolution has been proven in \cite{KimKwon24}. See \cite{Jendrej25} for a recent survey. We also refer to the results for the focusing cubic NLS \cite{BJM18}, the derivative NLS \cite{JLPS18}, and the modified Korteweg--de Vries equation \cite{ChenLiu21}, which show a weaker form of the conjecture on specific space-time regions, once again exploiting the completely integrable structure.
    
 One difficulty is that there are special solutions, such as breathers, that do not follow the decomposition into solitons and radiation, see \cite[Section~2]{TaoSoliton}, and \cite{SY74} for explicit examples in the cubic case. Although one expects these solutions to form an exceptional class, it is difficult to make this precise and to develop methods that exclude them while still describing a bona-fide notion of ``generic" solutions. 
        
    Since the soliton resolution conjecture is an extremely difficult problem, we do not try to tackle it directly. Instead, we probe it by studying the equilibrium state of \eqref{intro:NLS} and proving some analogue of soliton resolution in this setting, in the spirit of \cite{Chatterjee14}.
    
    \subsection{Focusing Gibbs measures and infinite-volume limits}
    \label{intro:gibbs-infinite-volume}
    We now switch to a statistical point of view. Instead of studying one fixed initial datum and the corresponding trajectory, we study probability measures $\rho$ on the space of fields and their evolution under the flow $\Phi_t$ of the equation. We call such a probability measure \emph{invariant} under the flow of the equation if
    \[
    	(\Phi_t)_{\#} \rho = \rho
    \]
    for all $t$. Equivalently, if $u_0$ is distributed according to $\rho$, then $\Phi_t(u_0)$ has the same law for every $t$. In this sense, invariant measures describe equilibrium states for the equation. We now recall the standard statistical ensembles.
    \subsubsection{Statistical ensembles and focusing Gibbs measures}
    \label{intro:gibb-ensemble}
    In statistical mechanics, Gibbs introduced the following three statistical ensembles. The first one is the \emph{microcanonical ensemble}. This is the uniform measure where the total mass and energy are both fixed. One may formally write
    \[
    	\mathbbm{1}_{\{M(u)=M_0\}} \, \mathbbm{1}_{\{E(u)=E_0\}} \, \de u.
    \]
    Next, we have the \emph{canonical ensemble}. Here the mass is again fixed, but we weight states by the energy via a Gibbs factor $e^{-\beta E}$. Formally, this measure may be written as
    \[
    	\mathbbm{1}_{\{M(u)=M_0\}} \exp(- \beta E(u)) \, \de u.
    \]
    Finally, we have the \emph{grand-canonical ensemble}. Here one allows both the mass and energy to fluctuate and weights states via $\exp(- \beta E(u) - \frac{\alpha}{2} M(u))$. Formally, this measure is given by
    \[
    	\exp(- \beta E(u) - \frac{\alpha}{2} M(u)) \, \de u.
    \]
    By analogy with the finite-dimensional setting, Liouville's theorem and the conservation of $M$ and $E$ suggest that these measures are invariant whenever they exist. In this paper, we mainly work with the grand-canonical ensemble at $\beta = 1$. Using the definition of the mass and energy, we formally write this measure as
    \begin{equation}\label{intro:rhoD}
            	\de \rho_D(u)
    	=
    	\frac{1}{Z} \exp(
    	\frac{\sigma}{p} \int_{D} |u|^p \, \de x  
    	-
    	\frac{1}{2} \int_D |\partial_x u|^2 \, \de x 
    	-
    	\frac{\alpha}{2} \int_D |u|^2 \, \de x	
    	)
    	\, \de u.
    \end{equation}
    Notice that the negative terms in the exponential are given by $- \frac{1}{2}\norm{u}_{H^1_{\alpha}(D)}^2$, where
    \[
    	\norm{u}_{H^1_{\alpha}(D)}^2 
    	\coloneqq
    	\int_D |\partial_x u|^2 \, \de x 
    	+
    	\alpha \int_D |u|^2 \, \de x.
    \]
    This part of the measure can be seen as Gaussian density,
    \[
    	\de \mu_{D}^\alpha(u)
    	=
    	\frac{1}{Z_{\alpha}}
    	 e^{- \frac{1}{2}\norm{u}_{H^1_{\alpha}(D)}^2 }
    	\, \de u,
    \]
    which can rigorously be defined as the Gaussian measure with inverse covariance $ \alpha - \Delta$. For $D = L \T$, this measure is the law of the massive Gaussian free field which can be defined as follows. Let $(g_n)_{n\in\Z}$ be a sequence of independent standard complex Gaussian random variables, i.e.\ $\Re g_n$ and $\Im g_n$ are independent real-valued mean-zero Gaussian random variables with variance $1$. In particular, $\mathbb{E} |g_n|^2 = 2$. For $\lambda_n \coloneqq \frac{2 \pi n}{L}$ and $x \in L\T$, let
    \[
    	X_L^{\alpha}(x) \coloneqq \sum_{n \in \Z} \frac{g_n}{\sqrt{\alpha + \lambda_n^2}} e_n(x), \qquad e_n(x) \coloneqq \frac{1}{\sqrt{L}} e^{i \lambda_n x},
    \]
    so that $(e_n)_{n \in \Z}$ is an $L^2(L\T)$-orthonormal basis for the Laplacian $- \Delta$ with eigenvalues $\lambda_n^2$. Then
    \[
    	\mu_L^{\alpha} \coloneqq \mu_{L\T}^\alpha = \Law(X_L^{\alpha}).
    \]
    With this construction at hand, one can then hope to define the grand-canonical Gibbs ensemble via
    \[
    	\de \rho_D(u) \coloneqq \frac{1}{Z} \exp(\frac{\sigma}{p} \int_D |u|^p \, \de x) \de \mu_{D}^\alpha(u).
    \]
    This expression is still formal. If the normalisation constant $Z$, also called \emph{partition function}, is finite, then it defines a probability measure. However, the positive sign of $\sigma$, which comes from the \emph{focusing} \eqref{intro:NLS}, causes problems as we will see in the next subsection.
    \subsubsection{Mass cutoffs and normalisability}\label{intro:constrGibbs}
    For $2 < p \leq 6$, the weight $\exp(\frac{\sigma}{p} \int_D |u|^p \, \de x)$ is not integrable with respect to $\mu_{D}^\alpha$, and hence $Z$ is infinite. This is already visible in one dimension, as
    \[
    	\int_{\R} e^{a |x|^p - b |x|^2} \, \de x = \infty
    \]
    for $a,b>0$ and $p>2$. Thus, we need some additional constraint in order to construct a probability measure. 
    
    In the seminal paper \cite{LRS}, Lebowitz, Rose, and Speer had the important idea that, since the mass is conserved, a mass cutoff $\mathbbm{1}_{\{M(u) \leq K\}}$ should still leave the measure invariant, at least formally. 
    Lebowitz, Rose, and Speer showed that this construction of the measure indeed constructs a non-trivial object when $2 < p < 6$ and when $p = 6$ and the mass cutoff is small enough. This result was then refined in \cite{BO94}, \cite{OST} and \cite{TW}. We refer to the introduction in \cite{OST} for more details. 
        
    In this paper, we will work in the mass-subcritical range $2 < p < 6$ on the large torus $L\T$. The main question is what happens when the size of the torus tends to infinity.
    \subsubsection{The critical scaling in the infinite-volume limit}
    \label{intro:critical-scaling}
    We now turn to the infinite-volume limit $L \to \infty$. In \cite{Chatterjee14}, Chatterjee approximated the microcanonical ensemble by a sequence of discrete measures on a finite grid and let the number of points go to infinity and then the grid size go to zero. He showed that a continuum limit of this sequence of probability measures exists in a certain sense and concentrates on a single ground-state soliton, up to translation and phase.
    
    For the canonical ensemble, McKean studied the infinite-volume limit $L \to \infty$ with mass fixed at $KL$ in \cite{McKean1996}. Here the prescribed mass is of order $L$, which is the natural scale since the expected mass of the underlying Gaussian on $L\T$ is also of order $L$. His proof contained a mistake and gave a wrong result, which was later corrected by Rider in \cite{Rider}. Rider considered the closely related ensemble with $M(u) \in [L(K - \delta),KL]$ for some fixed $\delta >0$. He showed that the measure concentrates on a single soliton $e^{i\theta_L}LQ(L(\cdot-x_L))$ of height $L$ and width $L^{-1}$. The translation invariance of the measure implies that the centre $x_L$ of the soliton is uniformly distributed on $L\T$. Thus, in the infinite-volume limit $L \to \infty$, the measure collapses weakly to the trivial measure $\delta_{u=0}$.
    
    While these results do provide a soliton resolution, they do not describe a scattering term, which is somewhat contrary to expectations. However, this is the case because they \emph{cannot} observe a soliton in the problem they considered. As already mentioned in \Cref{intro:nls-solitons}, the linear Schr\"odinger flow is given by convolution with the Schr\"odinger kernel,
    \[
    	S(t) u_0 (x) \coloneqq e^{it\Delta}u_0(x) = \frac{1}{\sqrt{4 \pi i t}}	\int_{\R} \exp(\frac{i(x-y)^2}{4t})u_0(y) \, \de y.
    \]
    If $u_0 \in L^1(\R)$, then we have the dispersive estimate
    \[
    	\norm{S(t) u_0}_{L^\infty(\R)} \leq \frac{1}{\sqrt{4 \pi t}} \norm{u_0}_{L^1(\R)}.
    \]
    Thus the linear solution is of size $t^{-1/2} \to 0$ as $t \to \infty$. Therefore, if we study invariant states for the equation, every radiation term must disappear in the limit. In order to see the radiation term, we need to multiply the field by $t^{1/2}$. Of course, in the stationary Gibbs measure setting there is no time variable. However, we can relate the time scale $t$ to the spatial size $L$.
    
    As it turns out, the linear solution is concentrated in an interval of size $t$. More precisely, if $u_0 \in L^1(\R)$, then
    \begin{equation}\label{eq:lin-support}
    	\lim_{A \to \infty} \limsup_{t \to \infty} \sqrt{t} \, \norm{S(t) u_0}_{L^\infty( |x| \geq At)} = 0.
    \end{equation}
    Indeed, expanding the phase gives
    \[
    	\frac{(x-y)^2}{4t} = \frac{x^2}{4t} - \frac{xy}{2t} + \frac{y^2}{4t}.
    \]
    Hence, with
    \[
    	u_{0,t}(y) \coloneqq e^{\frac{iy^2}{4t}} u_0(y),
    \]
    we obtain\footnote{Here we use the convention $\widehat{f}(\xi) \coloneqq \int_{\R} e^{-i x \xi} f(x) \, \de x$.}
    \[
    	S(t) u_0(x) 
    	= 
    	\frac{1}{\sqrt{4 \pi i t}} e^{\frac{i x^2}{4t}} \int_{\R} e^{-\frac{ixy}{2t}} u_{0,t}(y) \, \de y
    	=
    	\frac{1}{\sqrt{4 \pi i t}} e^{\frac{i x^2}{4t}} 
    	\widehat{u}_{0,t}\mleft( \frac{x}{2t} \mright).
    \]
    Since by the dominated convergence theorem $u_{0,t} \to u_0$ in $L^1(\R)$ as $t \to \infty$, we have
    \[
    	\smallnorm{ \widehat{u}_{0,t}- \widehat{u}_0}_{L^\infty(\R)}
    	\leq
    	\norm{u_{0,t} - u_0}_{L^1(\R)}
    	\to 0.
    \]
    It follows that
    \begin{equation}\label{intro:linear}
    	S(t) u_0(x) = \frac{1}{\sqrt{4 \pi i t}} e^{\frac{i x^2}{4t}} \widehat{u}_0\mleft( \frac{x}{2t} \mright)
    	+
    	o(t^{-1/2}),
    \end{equation}
    as $t \to \infty$, where $o(\cdot)$ is uniform in $x \in \R$. Therefore,
    \begin{equation*}
    	\lim_{t \to \infty} \sqrt{t} \, \norm{S(t) u_0}_{L^\infty(|x| \geq At)} = (4\pi)^{-1/2} \sup_{|\xi| \geq A/2} |\widehat{u}_0(\xi)|.
    \end{equation*}
    Finally, by the Riemann-Lebesgue lemma we obtain \eqref{eq:lin-support}.
    
    In this sense, the radiation term has size $t^{-1/2}$ and is concentrated on an interval of size $\sim t$. Consequently, in the infinite-volume limit $L \to \infty$, the domain size $L$ plays the role of the time scale $t$. To see the radiation, we therefore rescale the field by
    \[
    	v = L^{1/2}u.
    \]
    Then,
    \[
    	L M(u) = M(v),
    \]
    and
    \[
    	L E(u) = \frac{1}{2} \int_{L\T} |\partial_x v|^2 \, \de x - \frac{\sigma}{pL^{\frac{p}{2}-1}} \int_{L\T} |v|^p \, \de x.
    \]
    This calculation suggests that, in order to see a balance between the soliton part, coming from the nonlinear energy, and the Gaussian measure, which is invariant under the linear Schr\"odinger flow, one needs to allow the coupling constant in front of the nonlinearity to be $L$-dependent and of size $L^{1- \frac{p}{2}}$. In the measures below, we rename the rescaled field $v$ as $u$.
    
    In \cite{TW}, Tolomeo and Weber allowed a more general factor $L^{-\gamma}$ in front of the nonlinearity and observed a phase transition in the infinite-volume limit, depending on the value of $\gamma$. Theorem 1.1 from \cite{TW} can be summarised as follows.
    \begin{theorem}
    	Let $2 < p < 6$, $\alpha > 0$, $K> 1/\sqrt{\alpha}$, $\sigma > 0$, $\gamma_0(p) \coloneqq \frac{p}{2}-1$, and consider the measure
    	\begin{equation} \label{rhoL}
    	    \de \rho_{L}(u) =\frac{1}{Z} \exp 
    		(
    		\frac{\sigma}{p L^\gamma} \int_{L\T} \abs{u}^p \, \de x
    		)
    		\mathbbm{1}_{\{M(u) \leq KL\}}
    		\,
    		\de \mu_{L}^\alpha(u).
    	\end{equation}
    	Then, the following statements hold.
    	\begin{enumerate}[\normalfont(i)]
    		\item \emph{(supercritical case)} If $\gamma < \gamma_0(p)$, the measure concentrates around a single soliton, up to translation and phase, with mass $KL$. More precisely, it concentrates around the orbit
    		\[
    			\left\{  
    			e^{i\theta}L^{\frac{2-\gamma}{6-p}}Q\mleft(L^{\frac{p-2-2\gamma}{6-p}}(\cdot - x_0)
    			\mright)
    			:
    			x_0 \in L\T, \theta \in [0,2\pi)
    			\right\}.
    		\]
    		Here $Q$ denotes the optimiser of the corresponding variational problem on $\R$ with mass $K$. The concentration statement and the translation invariance of the measures imply that
    		\[
    			\rho_{L} \to \delta_{u=0},
    		\]
    		weakly as $L \to \infty$.
    		\item \emph{(subcritical case)} If $\gamma > \gamma_0(p)$, the nonlinear effects are sufficiently small so that 
    		\[
    			\rho_L \to \lim_{L \to \infty} \mu_{L}^\alpha = \mu_{\mathrm{OU}}^{\alpha},
    		\]
    		weakly as $L \to \infty$. Here $\mu_{\mathrm{OU}}^{\alpha}$ is the Ornstein-Uhlenbeck measure on $\R$ with inverse covariance $\alpha - \Delta$.\footnote{The condition $K > 1/\sqrt{\alpha}$ is to ensure that the mass parameter of the limiting measure is still $\alpha$. It comes from the fact that $L^{-1} \mathbb{E}_{\mu_{L}^\alpha} M(u) \to 1/\sqrt{\alpha}$.}
    		\item \emph{(critical case)} If $\gamma = \gamma_0(p)$, the large $L$ behaviour is determined by the size of $\sigma$.
    		\begin{itemize}
    			\item When $\sigma \ll 1$, the nonlinear effects are weak and $ \rho_{L} \to \mu_{\text{OU}}^{\alpha}$.
    			\item When $\sigma \gg 1$, no limit point of $\rho_L$ is equal to $\mu_{\text{OU}}^{\alpha}$.
    		\end{itemize}
    	\end{enumerate}
    \end{theorem}
    This result shows that a phase transition happens at $\gamma = \gamma_0(p)$. For $\gamma < \gamma_0(p)$, the result is similar to Rider's: the measure concentrates around a single soliton and collapses in the limit to the trivial measure $\delta_{u=0}$. When $\gamma > \gamma_0(p)$, the nonlinear effects are weak and the limiting measure is the same as that of the base Gaussian. In the supercritical regime, one only sees a soliton with full mass $KL$, while in the subcritical regime, one only sees the Gaussian background. At the critical value $\gamma = \gamma_0(p)$, the scaling argument from above suggests that the soliton part and the Gaussian part should be balanced. Therefore, one can hope to see both a soliton and a background Gaussian. This will be the content of our first main result.
    
    \begin{remark}
    	Recently, Seong and Sosoe \cite{SS24} studied the next-order fluctuations around the soliton in the cubic case considered by Rider. Their result roughly says that under the ensemble $\rho_L$, the field behaves like
    	\[
    		u
    		\approx
    		e^{i\theta_L}LQ(L(\cdot-x_L))
    		+
    		L^{-1}\xi,
    	\]
    	where $\xi$ denotes white noise. Thus the next-order fluctuation around the soliton is given by $L^{-1}$ times white noise. In the next section, we study the leading-order behaviour of the Gibbs measures at the critical threshold $\gamma = \gamma_0(p)$. In particular, we already observe a soliton resolution type picture at first order, and it would be interesting to study the next-order fluctuations in this regime, where a soliton arises.
    \end{remark}
    We finally remark that the possibility of a phase transition in the infinite-volume limit was already suggested by numerical simulations in \cite{LRS}.
    \subsection{Phase transitions and statistical soliton resolution}\label{subsec:mainRes1}
    We now study the infinite-volume limit of the mass-subcritical focusing Gibbs measure on the large torus $L\T$ under the critical scaling $\gamma = \gamma_0(p) = \frac{p}{2}-1$. For $2 < p < 6$, $\alpha > 0$, $K > 1/\sqrt{\alpha}$,\footnote{We will consider the case $0 < K \leq 1/\sqrt{\alpha}$ later.} and $\sigma > 0$, consider the measures
    \[
    	\de \rho_{L}(u) =\frac{1}{Z_L} \exp 
    	(
    	\frac{\sigma}{pL^{\frac{p}{2}-1}} \int_{L\T} \abs{u}^p \, \de x
    	)
    	\mathbbm{1}_{\{M(u) \leq KL\}}
    	\, \de \mu_{L}^\alpha(u),
    \]
    and
    \[
    	\de \widetilde{\rho}_L(u) =\frac{1}{\widetilde{Z}_L} \exp 
    	(
    	\frac{\sigma}{pL^{\frac{p}{2}-1}} \int_{L\T} \abs{u}^p \, \de x \, \mathbbm{1}_{\{M(u) \leq KL\}} 
    	)
    	\, \de \mu_{L}^\alpha(u).
    \]
    We need to introduce $\widetilde{\rho}_L$ for two reasons. First, $\widetilde{\rho}_L$ is equivalent to the base Gaussian $\mu_L^\alpha$, which is not the case for $\rho_L$ due to the hard mass cutoff $\mathbbm{1}_{\{M(u) \leq KL\}}$. The second reason is a more technical one. Later in the proof, we want to apply the Bou\'e-Dupuis variational formula (see \Cref{int:proofidea}). There, it is more convenient to have the mass cutoff inside the exponential. Let us also note that the two measures are exponentially close in total variation. Indeed, the normalisation constants satisfy
    \[
    	\widetilde{Z}_L = Z_L + \mu_L^{\alpha}(M(u) > KL).
    \]
    Since $\widetilde{Z}_L \geq 1$ and $K > 1/\sqrt{\alpha}$, a direct calculation gives
    \[
    	d_{\mathrm{TV}} (\rho_L, \widetilde{\rho}_L)
    	=
    	\frac{\mu_L^{\alpha}(M(u) > KL)}{\widetilde{Z}_L}
    	\lesssim
    	e^{-cL}.
    \]
    Thus moving the cutoff inside the exponential does not affect the infinite-volume limit.
    Our main result can be viewed from two perspectives. The first version is formulated in terms of a \emph{magic function} $\mathscr{F}$, whose origin will be explained in \Cref{int:proofidea}. The condition 
    \[
    	\sup_{x \in (0,K]} \mathscr{F}(x) > 0
    \]
    identifies a strongly nonlinear regime, in which the Gibbs measure admits a \emph{soliton resolution}. The second version focuses on the corresponding \emph{phase transition} in the coupling constant $\sigma$, with an explicit critical value $\sigma_0 >0$.
    \begin{theorem}[Version~I: Statistical soliton resolution]\label{mainres:SSR}
    	Let 
    	\[
    		\mathscr{F}(x) \coloneqq \mathscr{F}_{\sigma}(x) \coloneqq(K-x) \left( A_0 \sigma^{\frac{4}{6-p}}(K-x)^{\frac{2(p-2)}{6-p}}
    		-
    		\frac{\alpha}{2}
    		\right)
    		- \frac{(x \sqrt{\alpha} - 1)^2}{2x},
    	\]
    	where
    	\[
    		A_0 \coloneqq \sup_{\substack{u \in H^1(\R) \\ M(u) = 1}} \left\{ \frac{1}{p}  \int_{\R} \abs{u}^p \, \de x- \frac{1}{2} \int_{\R} \abs{\partial_xu}^2 \, \de x
    		\right\}.
    	\]
    	Then the following hold.
    	\begin{enumerate}[\normalfont(i)]
    		\item \emph{\textbf{Weak nonlinearity:}} Suppose that $\sup_{x\in(0,K]} \mathscr{F}(x) < 0$. Then
    		\[
    			\rho_{L} \to \mu_{\mathrm{OU}}^{\alpha},
    		\]
    		weakly as $L \to \infty$.
    		Furthermore, 
    		\begin{equation*}
    			\lim_{L \to \infty} \frac{1}{L} \Ent\mleft( \mu_L^\alpha \mid \widetilde{\rho}_L\mright) = 0.
    		\end{equation*}
    		\item \emph{\textbf{Strong nonlinearity:}} Suppose that $\sup_{x \in(0,K]} \mathscr{F}(x) > 0$. Then there is a unique maximiser
    		\[
    			\bar{x} \coloneqq \argmax_{x \in (0,K]} \mathscr{F}(x)
    		\]
    		of $\mathscr{F}$ and
    		\[
    			\rho_{L} \to \mu_{\mathrm{OU}}^{\bar{x}^{-2}},
    		\]
    		weakly as $L \to \infty$.
    		Furthermore, 
    		\begin{equation}\label{eq:SolRes}
    			\lim_{L \to \infty} \frac{1}{L} \Ent\mleft( \Law(X_L + Q_L) \mid \widetilde{\rho}_L\mright) = 0,
    		\end{equation}
    		where $\Law(X_L) = \mu_{L}^{\bar{x}^{-2}}$ and $Q_L$ denotes a sequence of solitons with height of order $\sqrt{L}$ and width of order one, satisfying
    		\[
    			\lim_{L \to \infty} \frac{1}{L} M(Q_L) = K - \bar{x}.
    		\]
    		Moreover, there exist couplings $\Gamma_L$ of $\rho_L$ and $\mu_L^{\bar{x}^{-2}}$ such that, for every $\delta > 0$,
    		\begin{equation}\label{eq:SolRes2}
    			\Gamma_L \mleft( \left\{ (u,X) : \inf_{x_0 \in L \T, \theta \in [0,2\pi)} \smallnorm{ u - X - e^{i\theta} Q_L(\cdot - x_0) }_{H^1(L\T)}^2 > \delta L \right\}  \mright) \to 0,
    		\end{equation}
    		as $L \to \infty$. 
    	\end{enumerate}
    \end{theorem}
    With 
    \[
    	\sigma_0 \coloneqq \inf \left\{ \sigma > 0 : \sup_{x \in (0,K]} \mathscr{F}_{\sigma}(x) > 0 \right\},
    \]
    which has an explicit formula given by \eqref{eq:form_sigma_0}, the \emph{phase transition} happens at the critical value $\sigma = \sigma_0$, and we can reformulate the convergence result as follows.
    \begin{theorem}[Version~II: Phase transition]
    	There exists an explicit $\sigma_0 = \sigma_0(K, p, \alpha) > 0$ such that the following hold.
    	\begin{enumerate}[\normalfont(i)]
    		\item \emph{\textbf{Weak nonlinearity:}} If $\sigma < \sigma_0$, then 
    		\[
    			\rho_{L} \to \mu_{\mathrm{OU}}^{\alpha},
    		\]
    		weakly as $L \to \infty$.
    		\item \emph{\textbf{Strong nonlinearity:}} If $\sigma > \sigma_0$, there exists $\widetilde{\alpha} = \widetilde{\alpha}(K, p, \sigma) > \alpha$ such that 
    		\[
    			\rho_{L} \to \mu_{\mathrm{OU}}^{\widetilde{\alpha}},
    		\]
    		weakly as $L \to \infty$.
    		Furthermore, for fixed $K>1 / \sqrt{\alpha}$ and $2 < p < 6$, we have
    		\begin{equation}\label{eq:convTildeAlpha}
    			\lim_{\sigma \to \infty} \widetilde{\alpha}(K, p, \sigma) = \infty.
    		\end{equation}
    	\end{enumerate}
    	We do not identify the limiting measure for $\sigma = \sigma_0$. 
    \end{theorem}
    Let us explain the results. In the \emph{supercritical} regime $\sup_{x \in(0,K]} \mathscr{F}(x) > 0$ or, equivalently, $\sigma > \sigma_0$, the parameter $\widetilde{\alpha}$ is given by 
    \[
    	\widetilde{\alpha} = \bar{x}^{-2}.
    \]
    In this regime, the nonlinear effects are strong enough for a soliton to form. 
    In the senses of the entropy statement \eqref{eq:SolRes} and the coupling statement \eqref{eq:SolRes2}, the Gibbs measure concentrates around a single soliton over a Gaussian background. At leading order, the soliton carries mass $L (K - \bar{x})$, whereas the Gaussian background carries mass $\frac{L}{\sqrt{\widetilde{\alpha}}} = L \bar{x}$. Thus, unlike in the concentrating regimes previously studied by \cite{Rider} and \cite{TW}, not all of the available mass $KL$ is carried by the soliton. 
    The Gaussian background plays the role of the radiation term, since $\mu_L^{\widetilde{\alpha}}$ is invariant under the linear Schr\"odinger flow on $L\T$, and its infinite-volume limit $\mu_{\mathrm{OU}}^{\widetilde{\alpha}}$ is invariant under the linear Schr\"odinger flow on $\R$.
    We call this phenomenon \emph{soliton resolution} of the Gibbs measure $\rho_L$. Since the soliton is uniformly centred on the torus $L\T$, it escapes to infinity in the local limit as $L\to\infty$. Hence the local limit only sees the background radiation $\mu_{\mathrm{OU}}^{\widetilde{\alpha}}$, with renormalised mass parameter $\widetilde{\alpha} > \alpha$. 
    The fact that $\widetilde{\alpha} = \widetilde{\alpha}(K,p,\sigma)$ is independent of the original Gaussian mass parameter $\alpha$ suggests that an analogous result may hold for the corresponding canonical ensemble at the critical scaling.
    
    The \emph{subcritical} regime $\sup_{x \in (0,K]} \mathscr{F}(x) < 0$ or, equivalently, $\sigma < \sigma_0$, is similar to the subcritical case $\gamma > \gamma_0$ from \cite{TW}. Here, the nonlinear effects are weak and it is energetically inconvenient for a soliton to form. Thus, the measure looks more and more like the background Gaussian, and we obtain the limiting measure $\mu_{\mathrm{OU}}^{\alpha} = \lim_{L \to \infty} \mu_L^{\alpha}$.
    
    We also note that our result is compatible with \cite{TW} in the following sense. If we let $\sigma \to \infty$, then \eqref{eq:convTildeAlpha} says that $\widetilde{\alpha} \to \infty$. Thus, we recover the local limit from \cite{TW} in the supercritical case $\gamma < \gamma_0$:
    \[
    	\lim_{\sigma \to \infty} \lim_{L \to \infty} \rho_{L}  =  \lim_{\widetilde{\alpha} \to \infty }  \mu_{\mathrm{OU}}^{\widetilde{\alpha}} = \delta_{u=0}.
    \]
    The following remark gives \eqref{eq:SolRes} a useful interpretation.
    \begin{remark}
    	For $\beta > 0$, let $\nu_L \coloneqq \Law(X_L + Q_L)$, where $X_L \sim \mu_L^{\widetilde{\alpha}}$ and $Q_L = \sqrt{L}Q$ for some fixed non-zero even $Q \in H^1(\R)$. A direct computation shows that
    	\begin{align*}
    		\Ent\mleft( \nu_L  \mid \mu_L^{\beta} \mright) 
    		&=
    		\frac{1}{2} \norm{Q_L}_{H^1_{\beta}(L\T)}^2 + \Ent\mleft( \mu_L^{\widetilde{\alpha}} \mid \mu_L^{\beta} \mright),
    		\shortintertext{and thus}
    		\lim_{L \to \infty} \frac{1}{L} \Ent\mleft( \nu_L  \mid \mu_L^{\beta} \mright)
    		&=
    		\frac{1}{2} \norm{Q}_{H^1_{\beta}(\R)}^2 + \frac{(\sqrt{\beta} - \sqrt{\widetilde{\alpha}})^2}{2 \sqrt{\widetilde{\alpha}}} >0.
    	\end{align*}
    	In particular, the entropy estimate in \eqref{eq:SolRes} is not a consequence of closeness to a Gaussian reference measure. On the other hand, writing $\de \widetilde{\rho}_L = \widetilde{Z}_L^{-1} \exp(f_L(u)) \, \de \mu_L^{\alpha}(u)$, we have
    	\begin{equation*}
    		\Ent\mleft( \nu_L \mid \widetilde{\rho}_L\mright) 
    		=
    		\Ent( \nu_L \mid \mu_L^\alpha)
    		+
    		\log \widetilde{Z}_L 
    		-
    		\mathbb{E}_{\nu_L} 
    		\mleft[
    		f_L
    		\mright].
    	\end{equation*}
    	Thus, the estimate \eqref{eq:SolRes} is equivalent to
    	\[
    		\mathbb{E}_{\nu_L} 
    		\mleft[
    		f_L
    		\mright]
    		-
    		\Ent( \nu_L \mid \mu_L^\alpha)
    		=	
    		\log \widetilde{Z}_L 
    		+
    		o(L).
    	\]
    	The quantity on the left hand side is the contribution of $\nu_L$ to the Gibbs variational problem for $\log \widetilde{Z}_L$. Hence, \eqref{eq:SolRes} says that the law of $X_L + Q_L$ gives the correct leading-order description of the Gibbs measure $\widetilde{\rho}_L$. This is the sense in which \eqref{eq:SolRes} is a soliton resolution statement for the Gibbs measure.
    \end{remark}
    A key part of the proof is a leading-order analysis of the partition function. This analysis explains why the \emph{magic function} $\mathscr{F}$ appears. More precisely, we show the following asymptotics for the log-partition function $\log Z_L$:
    \[
    	\lim_{L \to \infty} \frac{1}{L} \log Z_L = \max\bigg(\sup_{x \in(0,K]} \mathscr{F}(x),0 \bigg)
    	=
    	\begin{cases}
    		0, & \sigma \leq \sigma_0,\\
    		\mathscr{F}(\bar{x}), & \sigma > \sigma_0,
    	\end{cases}
    \]
    where $\bar{x} = \argmax_{x \in (0,K]} \mathscr{F}(x)$ is the unique maximiser of $\mathscr{F}$ in the supercritical case $\sigma >\sigma_0$.
    
    This explains why there are two different regimes in \Cref{mainres:SSR}. The leading-order asymptotics of $\log Z_L$ determine whether it is energetically favourable for a soliton to form. The quantity $x$ in $\mathscr{F}$ has the interpretation of the mass density of the Gaussian background. If the background carries mass $Lx$, then the remaining mass $L(K- x)$ is available for a soliton. 
    Consequently, the sign of $\sup_{x \in (0,K]} \mathscr{F}(x)$ determines the phase transition. If the supremum is negative, no such split gives a positive contribution of order $L$, and the Gaussian background remains dominant. If the supremum is positive, the leading contribution is attained at the unique maximiser $\bar{x}$. In this case, a soliton forms and carries mass $L(K- \bar{x})$, while the background carries mass $L \bar{x}$. Hence the effective Gaussian mass parameter of the limiting measure $\mu_{\mathrm{OU}}^{\widetilde{\alpha}}$ is $\widetilde{\alpha} = \bar{x}^{-2}$.
\subsubsection{The low mass case}
The results described above essentially hold also in the case $K < \frac{1}{\sqrt \alpha}$, with one caveat: the convergence to the Ornstein-Uhlenbeck measure $\mu_{\mathrm{OU}}^\alpha$ cannot hold even when $\s = 0$. Indeed, in this case we have that 
\[
    - \log \mu_L^\alpha(M(u) \leq KL) \sim \frac{(K \sqrt{\alpha} - 1)^2}{2K} L \to \infty,
\]
see \eqref{intro:Rdef}. This is because the Gaussian measure $\mu_L^\alpha$ conditioned on $\{M(u) \leq KL\}$ does not converge to $\mu^\al_{\mathrm{OU}}$, but instead to $\mu^{K^{-2}}_{\mathrm{OU}}$, where $K^{-2}$ is selected because it is the unique value of $\wt{\alpha}$ such that 
\[
    \lim_{L \to \infty} \frac{\int M(u) d\mu^{\wt{\al}}_{L}(u)}{L} = K.
\]
Once we take this into account, we prove the following results. 
 \begin{theorem}[Version~I: Statistical soliton resolution for $K \leq 1/\sqrt{\alpha}$]\label{mainres:SSRSmallK}
    Let $0 < K \leq 1/\sqrt{\alpha}$, and let
    \[
        \mathscr{F}(x) \coloneqq \mathscr{F}_{\sigma}(x) \coloneqq(K-x) \left( A_0 \sigma^{\frac{4}{6-p}}(K-x)^{\frac{2(p-2)}{6-p}}
        -
        \frac{\alpha}{2}
        \right)
        - \frac{(x \sqrt{\alpha} - 1)^2}{2x},
    \]
    where
    \[
        A_0 \coloneqq \sup_{\substack{u \in H^1(\R) \\ M(u) = 1}} \left\{ \frac{1}{p}  \int_{\R} \abs{u}^p \, \de x- \frac{1}{2} \int_{\R} \abs{\partial_xu}^2 \, \de x
        \right\}.
    \]
    Then the following hold.
    \begin{enumerate}[\normalfont(i)]
        \item \emph{\textbf{Weak nonlinearity:}} Suppose that $\mathscr{F}(x) < \mathscr{F}(K)$ for all $x \in (0,K)$. Then
        \[
            \rho_{L} \to \mu_{\mathrm{OU}}^{K^{-2}},
        \]
        weakly as $L \to \infty$.
        Furthermore,
        \begin{equation*}
            \lim_{L \to \infty} \frac{1}{L} \Ent\mleft( \mu_L^\alpha \mid \widetilde{\rho}_L\mright) = 0.
        \end{equation*}
        \item \emph{\textbf{Strong nonlinearity:}} Suppose that $\sup_{x \in(0,K]} \mathscr{F}(x) > \mathscr{F}(K)$. Then there is a unique maximiser
        \[
            \bar{x} \coloneqq \argmax_{x \in (0,K]} \mathscr{F}(x)
        \]
        of $\mathscr{F}$ and
        \[
            \rho_{L} \to \mu_{\mathrm{OU}}^{\bar{x}^{-2}},
        \]
        weakly as $L \to \infty$.
        Furthermore,
        \begin{equation}\label{eq:SolResSmallK}
            \lim_{L \to \infty} \frac{1}{L} \Ent\mleft( \Law(X_L + Q_L) \mid \widetilde{\rho}_L'\mright) = 0,
        \end{equation}
        where $\Law(X_L) = \mu_{L}^{\bar{x}^{-2}}$, the measure $\widetilde{\rho}_L'$ is given by
        \[
            \de \widetilde{\rho}_{L}'(u) = \frac{1}{\widetilde{Z}'_L} \exp
            (
            \mleft(
            \frac{\sigma}{p L^{\frac{p}{2} - 1}} \int_{L\T} \abs{u}^p \, \de x + \frac{\bar{x}^{-2} - \alpha}{2} \int_{L\T} \abs{u}^2 \, \de x
            \mright)
            \mathbbm{1}_{\{M(u) \leq KL\}}
            )
            \de \mu_{L}^{\bar{x}^{-2}}(u),
        \]
        and $Q_L$ denotes a sequence of solitons with height of order $\sqrt{L}$ and width of order one, satisfying
        \[
            \lim_{L \to \infty} \frac{1}{L} M(Q_L) = K - \bar{x}.
        \]
        Moreover, there exist couplings $\Gamma_L$ of $\rho_L$ and $\mu_L^{\bar{x}^{-2}}$ such that, for every $\delta > 0$,
        \begin{equation}\label{eq:SolRes2SmallK}
            \Gamma_L \mleft( \left\{ (u,X) : \inf_{x_0 \in L \T, \theta \in [0,2\pi)} \smallnorm{ u - X - e^{i\theta} Q_L(\cdot - x_0) }_{H^1(L\T)}^2 > \delta L \right\}  \mright) \to 0,
        \end{equation}
        as $L \to \infty$.
    \end{enumerate}
\end{theorem}    %
\begin{theorem}[Version~II: Phase transition for $K \leq 1/\sqrt{\alpha}$]
    Let $0 < K \leq 1/\sqrt{\alpha}$. There exists an explicit $\sigma_0 = \sigma_0(K, p) > 0$, given by \eqref{eq:formSigma0SmallK}, such that the following hold.
    \begin{enumerate}[\normalfont(i)]
        \item \emph{\textbf{Weak nonlinearity:}} If $\sigma < \sigma_0$, then
        \[
            \rho_{L} \to \mu_{\mathrm{OU}}^{K^{-2}},
        \]
        weakly as $L \to \infty$.
        \item \emph{\textbf{Strong nonlinearity:}} If $\sigma > \sigma_0$, there exists $\widetilde{\alpha} = \widetilde{\alpha}(K, p, \sigma) > K^{-2}$ such that
        \[
            \rho_{L} \to \mu_{\mathrm{OU}}^{\widetilde{\alpha}},
        \]
        weakly as $L \to \infty$.
        Furthermore, for fixed $0 < K \leq 1 / \sqrt{\alpha}$ and $2 < p < 6$, we have
        \begin{equation}\label{eq:convTildeAlphaSmallK}
            \lim_{\sigma \to \infty} \widetilde{\alpha}(K, p, \sigma) = \infty.
        \end{equation}
    \end{enumerate}
    We do not identify the limiting measure for $\sigma = \sigma_0$.
\end{theorem}
\subsection{Comparison with Part I} 
In Part I \cite{FOOT}, the authors focus on the case of $p=4$, and we look at the large scale behaviour of the measure \eqref{intro:rhoD}. 
Namely, instead of simply performing the change of variables $v = L^{\frac12} u$ that leads to \eqref{rhoL}, we also rescale the measure to the unit torus, i.e.~we replace 
\[
    u(x) \leadsto \be^{-\frac12}u(\be^{-\frac12} x),
\]
where $\be = L^{-2}$ is a small parameter, and obtain the measure 
\[
    \rho_{\be}(u)\sim\exp\Big(\sigma\beta\int_\T|u|^4-\frac\beta2\int_\T|\partial_xu|^2-\frac12\int_\T|u|^2\Big)\mathbbm{1}_{\{\int|u|^2\le K\beta^{-1/2}\}},
\]
and consider the limit $\be \to 0$. At this scale, the kinetic energy term $\int_\T|\partial_xu|^2$ disappears in the limit. 
However, if we track a fixed soliton $Q$ through the rescaling procedure, we obtain that 
\[
    Q(x) \leadsto \be^{-\frac12}Q(\be^{-\frac12} x) \to \Big(\int_\R Q(x) dx\Big) \dl_0(x), 
\]
so the soliton will not converge weakly to $0$, and persists within the weak limit. Indeed, the main result of Part I is the following.
\begin{theorem}{\cite[Theorem 1.1]{FOOT}}
    Let $K,\s > 0$, and consider the measure
    \begin{equation*}
        \rho_{\be,\s,K}(u) \sim \exp\Big(\s \be \int_{\T}|u|^4 - \frac\be2 \int_\T |\partial_x u|^2 - \frac12 \int_\T |u|^2 \Big)\ind_{\{M(u)\leq K\be^{-1/2}\}}.
    \end{equation*}
    For $\ld>0$, let $\mu_{\ld}$ be the centred Gaussian measure on distributions on $\T$ formally given by 
    \begin{equation*}
        \mu_{\ld} \sim \exp\Big(-\ld \int_\T |u|^2\Big),
    \end{equation*}
    i.e.\ the Gaussian measure with covariance $(2\ld)^{-1}\Id$.
    Then the following holds: 
    \begin{enumerate}[(i)]
        \item 
        If $0 < \s < \s_*$, then
        \begin{equation*}
            \rho_{\be,\s,K} \rightharpoonup 
            \begin{cases}
                \mu_{c_{\M}^2/(8K^2)}, & \text{if } K \leq \frac{c_{\M}}{2}, \\[1ex]
                \mu_{1/2}, & \text{if } K \geq \frac{c_{\M}}{2}.
            \end{cases}
        \end{equation*}
        \item If $\s > \s_*$, let $x_1=x_1(\s,K):=\frac K2+\frac12\sqrt{K^2-\frac{2c_{\M}}{\s}}$, and let $Q_{x_1} \in H^1(\R)$ be the positive, even optimiser of
        \begin{align*}
            \sup_{\|v\|_{L^2(\R)}^2=x_1}\bigg\{\s\int_{\R}|v|^4dx-\frac12\int_{\R}|\dx v|^2dx-\frac12\int_{\R}|v|^2dx\bigg\}.
        \end{align*}
        Let $U_{\mathrm{rad}}$, $Y$ and $\Theta$ be independent random variables with
        \begin{equation*}
            U_{\mathrm{rad}} \sim \mu_{c_{\M}^2/(8(K-x_1)^2)}, \qquad Y \sim \mathrm{Unif}(\T), \qquad
            \Theta \sim
            \begin{cases}
                \mathrm{Unif}(\{0,\pi\}), & \text{if } \M = \R, \\
                \mathrm{Unif}([0,2\pi]), & \text{if } \M = \CC.
            \end{cases}
        \end{equation*}
        Then
        \begin{equation*}
            \rho_{\be,\s,K} \rightharpoonup \Law\Big( U_{\mathrm{rad}} + \Big(\int_\R Q_{x_1}(x) dx\Big)\, e^{i\Theta}\delta_Y\Big).
        \end{equation*}
    \end{enumerate}
    Here, all convergences are intended as weak convergence over the space of probability measures on distributions.
\end{theorem}
Up to the different choice of normalisation of $\s$, the threshold $\s_*$ corresponds exactly to the parameter given in \Cref{lem:p=4}. 
The main difference between this result and \Cref{mainres:SSR} is that we give a less precise description of the radiation term of the measure, but we give a more precise description of the interaction between the radiation term and the soliton term. 
More specifically, at this scale, the soliton and the radiation become independent, however, the proof of this independence forces the authors to restrict their attention to the case $p=4$.

We also want to remark that this independence cannot hold close to the soliton in the setting of \Cref{mainres:SSR}. Indeed, if we consider the formal expansion of the measure around a soliton (only for real perturbation for simplicity), when $p=4$ we obtain a Gaussian measure with inverse covariance 
\[
    -3 Q^2 + \wt \alpha - \Delta.
\]
While the Green function for this operator decays exponentially, it has infinite range, which strongly indicates that the field cannot be independent from the soliton at finite distance from it.
\begin{remark}
    In \cite{FOOT}, the results are stated for both real-valued and complex-valued measures, while in this paper we focused on the complex setting. However, everything can easily be extended to the real setting as well. For the ensemble corresponding to the gKdV equation
        \[
            \partial_t u = \partial_x^3 u + \s \partial_x( |u|^{p-2}u),
        \]
    	the magic function takes the form 
        \[
            \mathscr{F}_{\sigma}(x) = (K-x) \left( A_0 \sigma^{\frac{4}{6-p}}(K-x)^{\frac{2(p-2)}{6-p}} - \frac{\alpha}{2} \right) - \frac{(2x \sqrt{\alpha} - 1)^2}{8x},
        \]
    	and the critical value $\sigma_0$ is given by 
        \begin{equation}
            \sigma_0
            =
            \begin{cases}
                \dfrac{1}{K^2} \left( \dfrac{c_p^{c_p}}{8 A_0 (c_p - 1)^{c_p - 1}} \right)^{\frac{6 - p}{4}},
                & \text{if } 0 < K \leq \dfrac{1}{2\sqrt{\alpha}}, \\[3ex]
                \dfrac{1}{K^2} \left( \dfrac{1}{32 A_0 c_p} \right)^{\frac{6 - p}{4}} \dfrac{(1 + c_p + D)^2}{(c_p - 1 + D)^{\frac{p - 2}{2}}},
                & \text{if } K > \dfrac{1}{2\sqrt{\alpha}},
            \end{cases}
        \end{equation}
        where $c_p \coloneqq (p + 2)/(6 - p)$ and
        \[
            D \coloneqq \sqrt{(1 + c_p)^2 + 16 c_p K \sqrt{\alpha} (K \sqrt{\alpha} - 1)}.
        \]
    	The argument applies with only minor modifications and gives the same qualitative picture.
\end{remark} 	
    In the next section, we explain why the asymptotics of the log-partition function $\log Z_L$ are related to the supremum of the function $\mathscr{F}$ and outline the proof strategy.
    
    \subsection{Proof strategy}\label{int:proofidea}
    We now explain the origin of the magic function $\mathscr{F}$ and the proof strategy behind the main result in \Cref{subsec:mainRes1}. The starting point is the Bou\'e-Dupuis variational formula, which rewrites the logarithm of the partition function as a variational problem over progressively measurable drifts. This formula was originally introduced by Bou\'e and Dupuis \cite{BD} in large deviation theory, but has been recently applied to mathematical physics. In the seminal paper \cite{BG}, Barashkov and Gubinelli first used the Bou\'e-Dupuis formula in the context of constructive quantum field theory, where they applied the formula to prove ultraviolet stability of the $\Phi^4_3$ model. Since then, it has been used extensively in the analysis of Gibbs measures and related stochastic and dispersive PDE problems.
    
    \subsubsection{The Bou\'e-Dupuis variational formula}\label{intro:BD}
    
    Let $(W,H,\mu)$ be an abstract Wiener space, and let $(X(t))_{t \in [0,1]}$ be a cylindrical Brownian motion on $H$ with $X \in C([0,1],W)$ and $X(1) \sim \mu$. For concreteness, let $H = H^1_{\alpha}(L\T)$, $W = H^s(L\T)$ for $s < 1/2$, and $\mu = \mu_L^\alpha$ in this subsection. Then, the Bou\'e-Dupuis variational formula says that for a suitable real-valued functional $F$,
    \[
    	\log \E{e^{F(X(1))}} 
    	=
    	\sup_{h} \E{F \mleft( X(1) + \int_0^1 h(s) \, \de s\mright) - \frac{1}{2} \int_0^1  \norm{h(s)}^2_H \, \de s},
    \]
    where the supremum runs over all drifts $h \colon[0,1] \to H$ that are progressively measurable with respect to the natural filtration induced by $(X(t))_{t \in [0,1]}$ and satisfy
    \[
    	\E{\int_0^1  \norm{h(s)}^2_H \, \de s} <\infty.
    \]

    To motivate the Bou\'e-Dupuis variational formula, let us recall the very general Gibbs variational principle. For probability measures $\PP$ and $\Q$ on a measurable space $(\Omega,\mathcal{F})$, the relative entropy is defined by
    \[
    	\Ent(\Q \mid \PP)
    	\coloneqq 
    	\begin{cases}
    		\mathbb{E}_{\PP}\mleft[ \frac{\de \Q}{\de \PP} \log(\frac{\de \Q}{\de \PP}) \mright]
    		=
    		\mathbb{E}_{\Q}\mleft[ \log(\frac{\de \Q}{\de \PP}) \mright], & \text{if}\ \Q \ll \PP, \\
    		+ \infty, & \text{else}.
    	\end{cases}
    \]
    Then, the Gibbs variational principle says that
    \[
    	\log \int e^{F} \, \de \mathbb{P} = \sup_{\mathbb{Q} \ll \mathbb{P}} \left[ \int  F  \, \de \mathbb{Q} -  \Ent(\mathbb{Q} \mid \mathbb{P})\right],
    \]
    with the supremum attained at 
    \[
    	\de \Q^{\mathrm{opt}}(u) = \frac{\exp(F(u))}{\mathbb{E}_{\PP}[\exp(F)]} \de \PP(u).
    \]
    The Bou\'e-Dupuis formula can be viewed as a special case of the Gibbs variational principle where $\Omega = C([0,1], W)$ and $\PP$ is the law of the cylindrical Brownian motion $X$. Indeed, let $h$ be a sufficiently regular progressively measurable drift. Following Section 8.1 of \cite{BudDup}, we let $\tilde{h}$ be another sufficiently regular progressively measurable drift, chosen below, and define
    \[
    	X^{\tilde{h}}(t) \coloneqq X(t) - \int_0^t \tilde{h}(s) \, \de s,
    \]
    and
    \[
    	\frac{\de \mathbb{Q}^{\tilde{h}}}{\de \mathbb{P}}
    	\coloneqq
    	\exp(
    	\int_0^1 \innerprod{\tilde{h}(s)}{\de X(s)}_{H} 
    	- \frac{1}{2} \int_0^1 \smallnorm{\tilde{h}(s)}_{H}^2 \, \de s
    	).
    \]
    By Girsanov's theorem (see Theorem 10.14 in~\cite{DZ14}), $X^{\tilde{h}}$ is again a cylindrical Brownian motion under the probability measure $\mathbb{Q}^{\tilde{h}}$. Moreover, by Lemma 8.7 of~\cite{BudDup}, we can choose $\tilde{h}$ such that the law of $(X^{\tilde{h}},\tilde{h})$ under $\Q^{\tilde{h}}$ is the same as that of $(X,h)$ under $\PP$. Applying the Gibbs variational principle with $\Q = \Q^{\tilde{h}}$, we get
    \[
    	\log \mathbb{E}_{\mathbb P} \mleft[ e^{F(X(1))}\mright]
    	\geq
    	\mathbb{E}_{\mathbb{Q}^{\tilde{h}}} \mleft[ F (X(1))\mright] - \Ent(\Q^{\tilde{h}} \mid \mathbb{P}).
    \]
    Next, we compute the entropy
    \begin{align*}
    	\Ent(\Q^{\tilde{h}} \mid \PP)
    	&=
    	\mathbb{E}_{\Q^{\tilde{h}} }\mleft[  \int_0^1 \innerprod{\tilde{h}(s)}{\de X(s)}_{H} 
    	- \frac{1}{2} \int_0^1 \smallnorm{\tilde{h}(s)}_{H}^2 \, \de s \mright]
    	\\
    	&=
    	\mathbb{E}_{\Q^{\tilde{h}} }\mleft[  \int_0^1 \innerprod{\tilde{h}(s)}{\de X^{\tilde{h}}(s)}_{H} 
    	+ \frac{1}{2} \int_0^1 \smallnorm{\tilde{h}(s)}_{H}^2 \, \de s \mright]
    	\\
    	&=
    	\frac{1}{2} \mathbb{E}_{\Q^{\tilde{h}} }\mleft[ \int_0^1 \smallnorm{\tilde{h}(s)}_{H}^2 \, \de s \mright]
    	\\
    	&=
    	\frac{1}{2} \mathbb{E}_{\PP }\mleft[ \int_0^1 \smallnorm{h(s)}_{H}^2 \, \de s \mright],
    \end{align*}
    where we substituted $\de X(s) = \de X^{\tilde{h}}(s) + \tilde{h}(s) \, \de s$, used that the second stochastic integral has expectation zero since $X^{\tilde{h}}$ is a cylindrical Brownian motion under $\Q^{\tilde{h}}$, and then used that the law of $\tilde{h}$ under $\Q^{\tilde{h}}$ is the same as the law of $h$ under $\PP$.
    Finally, 
    \[
    	\mathbb{E}_{\Q^{\tilde{h}}} \mleft[ F (X(1))\mright]
    	=
    	\mathbb{E}_{\Q^{\tilde{h}}} \mleft[ F \mleft( X^{\tilde{h}}(1) + \int_0^1 \tilde{h}(s) \, \de s\mright)\mright]
    	=
    	\mathbb{E}_{\mathbb{P}} \mleft[ F \mleft( X(1) + \int_0^1 h(s) \, \de s\mright)\mright].
    \]
    This calculation indicates that expectations under $\Q$ should be interpreted as shifts on the Brownian path, and $\frac{1}{2} \E{\int_0^1 \norm{h(s)}_H^2 \, \de s}$ plays the role of the entropy. For the full proof of the Bou\'e-Dupuis variational formula, one has to approximate an arbitrary drift $h \in \mathbb{H}_a$ by sufficiently regular ones to complete the proof of the lower bound, and then show the converse upper bound.
    
    Let us note that the Bou\'e-Dupuis variational formula also holds for suitable functionals $\Phi$ of the whole Brownian path
    \[
    	\log \E{e^{\Phi(X)}} 
    	=
    	\sup_{h} \E{\Phi \mleft( X + \int_0^{\cdot} h(s) \, \de s\mright) - \frac{1}{2} \int_0^1  \norm{h(s)}^2_H \, \de s}.
    \]
    The endpoint version above is obtained by taking $\Phi(X) = F(X(1))$.
    
    In our proofs, we are going to use a slightly different version of the Bou\'e-Dupuis variational formula. After a change of variables
    \[
    	V(t) = \int_0^t h(s) \, \de s,
    \]
    applying the Bou\'e-Dupuis variational formula with $\mu = \mu_L^\alpha$, $X_L \coloneqq X(1) \sim \mu_L^\alpha$, and $H = H^1_{\alpha}(L\T)$, we obtain the following variational representation of the log-partition function
    \[
    	\log \widetilde{Z}_L
    	=
    	\sup_{V \in \mathbb{H}_a^1}
    	\E{
    	\frac{\sigma}{p L^{\frac{p}{2}-1}} \int_{L\T} |X_L + V(1)|^p \, \de x \, \mathbbm{1}_{\{ M(X_L + V(1)) \leq KL \}} - \frac{1}{2} \int_0^1 \smallnorm{\dot{V}(t)}^2_{H^1_{\alpha}} \, \de t
    	},
    \]
    where $\mathbb{H}_a^1$ denotes the space of all progressively measurable drifts $V \colon [0,1] \to H^1_{\alpha}(L\T)$ such that $V(0)= 0$ and
    \[
    	\E{\int_0^1 \smallnorm{\dot{V}(t)}^2_{H^1_{\alpha}} \, \de t} <\infty.
    \]
    In the next subsection, we are going to apply this representation to show that $\log \widetilde{Z}_L$ is finite.

    \subsubsection{A first application of the Bou\'e-Dupuis variational formula}\label{intro:normalisability}
    As a warm-up, we are now going to show how to use the Bou\'e-Dupuis variational formula to construct the Gibbs measure $\widetilde{\rho}_L$. More precisely, we are going to show that for $2 < p <6$, $L \geq 1$, $C >0$, $K > 0$, and $X_L \sim \mu_L^\alpha$,
    	\begin{equation}\label{eq:BDwarmup}
    		\sup_{V \in \mathbb{H}_a^1} \E{F(X_L + V(1)) - \frac{1}{2} \int_0^1  \smallnorm{\dot{V}(t)}^2_{H^1_{\alpha}(L\T)} \, \de t} < \infty,
    	\end{equation}
    	where
    	\[
    		F(u) \coloneqq 
    		C \int_{L \T} \normalabs{u(x)}^p \, \de x 
    		\, \mathbbm{1}_{\{M(u) \leq KL\}}.
    	\]
    	In particular, applying the Bou\'e-Dupuis variational formula for any $\sigma > 0$ and $L\geq 1$,
    	\[
    		\log \widetilde{Z}_L < \infty.
    	\]
    	To show \eqref{eq:BDwarmup}, let $V \in \mathbb{H}^1_a$. We will write $X$ for $X_L$. Then, since $V(0)=0$, we obtain by Jensen's inequality
    	\[
    		\E{F(X + V(1)) - \frac{1}{2} \int_0^1  \smallnorm{\dot{V}(t)}^2_{H^1_{\alpha}} \, \de t}
    		\leq
    		\E{F(X + V(1)) - \frac{1}{2} \smallnorm{V(1)}^2_{H^1_{\alpha}}}.
    	\]
    	Hence,
    	\begin{equation}\label{eq:BDwarmup1}
    		\sup_{V \in \mathbb{H}^1_a} \E{F(X + V(1)) - \frac{1}{2} \int_0^1  \smallnorm{\dot{V}(t)}^2_{H^1_{\alpha}} \, \de t}
    		\leq
    		\E{ \sup_{W \in H^1_{\alpha}} \left\{ F(X + W) - \frac{1}{2} \smallnorm{W}^2_{H^1_{\alpha}} \right\} }.
    	\end{equation}
    	By the elementary inequality 
    	\[
    		|a+b|^p \lesssim |a|^p + |b|^p,
    	\]
    	we have
    	\[
    		F(X+W) \lesssim 
    		\norm{W}_{L^p}^p \, \mathbbm{1}_{\{M(X+W) \leq KL\}}
    		+
    		\norm{X}_{L^p}^p
    		.
    	\]
    	Furthermore, on $\{M(X+W) \leq KL\}$ we have
    	\[
    		\norm{W}_{L^2} \leq \norm{X+W}_{L^2} + \norm{X}_{L^2} \leq (KL)^{\frac{1}{2}} + \norm{X}_{L^2} \eqqcolon R(X).
    	\]
    	Thus, by the Gagliardo-Nirenberg-Sobolev inequality \eqref{GNS} on $L\T$,
    	\[
    		\norm{W}_{L^p}^p \, \mathbbm{1}_{\{M(X+W) \leq KL\}}
    		\lesssim R(X)^{\frac{p+2}{2}} \norm{\partial_xW}_{L^2}^{\frac{p-2}{2}} + R(X)^p,
    	\]
    	and hence,
    	\[
    		F(X+W) - \frac{1}{2} \smallnorm{W}^2_{H^1_{\alpha}}
    		\leq
    		C'R(X)^{\frac{p+2}{2}} \norm{\partial_xW}_{L^2}^{\frac{p-2}{2}} 
    		- \frac{1}{2} \norm{\partial_xW}^2_{L^2}
    		+ C' \mleft(R(X)^p + \norm{X}_{L^p}^p \mright).
    	\]
    	To bound this term, let
    	\[
    		y \coloneqq \norm{\partial_xW}_{L^2} \qquad \text{and} \qquad A \coloneqq C'R(X)^{\frac{p+2}{2}}.
    	\]
    	Then,
    	\[
    		\sup_{y \geq 0} \left\{ A y^{\frac{p-2}{2}} - \frac{1}{2} y^2\right\} \leq C_p' A^{\frac{4}{6-p}},
    	\]
    	and thus
    	\begin{align}
    		\E{ \sup_{W \in H^1_{\alpha}} \left\{ F(X + W) - \frac{1}{2} \smallnorm{W}^2_{H^1_{\alpha}} \right\} } 
    		&\leq
    		C_p'
    		\E{ R(X)^{\frac{2(p+2)}{6-p}} + R(X)^p + \norm{X}_{L^p}^p }
    		\nonumber\\
    		&< \infty, \label{eq:BDwarmup2}
    	\end{align}
    	where we used that all moments of $\norm{X}_{L^p}$ are finite. Combining \eqref{eq:BDwarmup1} and \eqref{eq:BDwarmup2} completes the proof of \eqref{eq:BDwarmup}.
    \subsubsection{Proof strategy}
    The Bou\'e-Dupuis variational formula not only allows us to bound and even compute log-partition functions, but also gives a description of the Gibbs measure itself. More precisely, let $X \sim \mu$, let $f$ be a suitable real-valued functional, and let
    \[
    	\de \rho_f (u) \coloneqq \frac{\exp(f(u))}{Z_f} \, \de \mu(u), \qquad \text{where } Z_f \coloneqq \int \exp(f(u)) \, \de \mu(u) \in (0,\infty).
    \]
    Then, if $V$ is an optimiser for the Bou\'e-Dupuis variational formula for the log-partition function $\log Z_f$, the Gibbs measure $\rho_f$ is equal to the law of $X + V(1)$. We will use the following quantitative version of this statement, which says that if $V$ is an almost optimiser, then the law of $X + V(1)$ gives a good approximation to the Gibbs measure in relative entropy. This is the mechanism behind the entropy statement \eqref{eq:SolRes}.

    \begin{proposition}[Quantitative version of the Bou\'e-Dupuis variational formula]
    	Let $\delta > 0$ and let $V_\delta \in \mathbb{H}^1_a$ be a $\delta$-optimiser for the variational formula associated with $\log Z_f$, i.e.\
    	\begin{align*}
    		\log Z_f
    		&=
    		\sup_{V \in \mathbb{H}^1_a} \E{f(X + V(1)) - \frac{1}{2} \int_0^1 \smallnorm{\dot{V}(t)}^2_H \, \de t}				
    		\\
    		&\leq
    		\E{f(X + V_\delta(1)) - \frac{1}{2} \int_0^1 \smallnorm{\dot{V}_\delta(t)}^2_H \, \de t} + \delta.
    	\end{align*}
    	Then, for $\nu \coloneqq \Law(X + V_{\delta}(1))$, we have
    	\[
    		\Ent(\nu \mid \rho_f) \leq \delta.
    	\]
    \end{proposition}
    Thus, to prove the entropy statements in \Cref{mainres:SSR}, it is enough to construct $o(L)$-optimisers for the variational formula associated with $\log \widetilde{Z}_L$.
    
    Let us first recall what happens in the regimes studied in \cite{TW} away from the critical scaling $\gamma = \frac{p}{2}-1$. There, either the Gaussian field $X_L$ can be treated as a lower-order perturbation or the zero drift is essentially optimal. This can be seen from the size $L^{\frac{p+2-4\gamma}{6-p}}$ of the deterministic variational problem for the energy under a mass constraint of order $L$. In the supercritical regime $\gamma < \frac{p}{2}-1$, the power is greater than $1$, which leads to concentration around a single soliton of mass $KL$, while in the subcritical regime $\gamma > \frac{p}{2}-1$, the power is smaller than $1$ and the original Gaussian background $X_L \sim \mu_L^\alpha$ remains dominant. At the critical scaling $\gamma = \frac{p}{2}-1$ considered here, this perturbative picture breaks down since the power is exactly $1$ and the soliton and the Gaussian background contribute at the same order. 
    
    We now explain how to use the Bou\'e-Dupuis variational formula to obtain the asymptotics of $\log \widetilde{Z}_L$ and the soliton resolution statement. We first obtain an upper bound for the partition function by decomposing an almost optimiser into a localised component and a non-localised component. This reduces the leading-order upper bound to a one-dimensional maximisation problem for the normalised mass of the Gaussian background. In the strongly nonlinear regime, its unique maximiser $\bar{x}$ determines $\widetilde{\alpha} = \bar{x}^{-2}$, while in the weakly nonlinear regime we take $\widetilde{\alpha} = \alpha$. We then change the Gaussian reference measure from $\mu_L^{\alpha}$ to $\mu_L^{\widetilde{\alpha}}$ and obtain matching lower bounds by choosing the zero drift in the weakly nonlinear regime or a suitable soliton drift in the strongly nonlinear regime. The quantitative Bou\'e-Dupuis formula then gives the entropy statements. Finally, a separate analysis of arbitrary almost optimisers gives the coupling statement and, together with a translation invariance argument, the local convergence. In the following, we first assume that $K > 1/\sqrt{\alpha}$ and explain in the last step how to modify the argument for $0 < K \leq 1/\sqrt{\alpha}$.
    
    As mentioned in \Cref{intro:BD}, applying the Bou\'e-Dupuis formula to $\log \widetilde{Z}_L$, we have
    \[
    	\log \widetilde{Z}_L
    	=\!
    	\sup_{V_L \in \mathbb{H}_a^1}
    	\E{
    		\frac{\sigma}{p L^{\frac{p}{2}-1}} \int_{L\T}\! |X_L + V_L(1)|^p \, \de x \, \mathbbm{1}_{\{ M(X_L + V_L(1)) \leq KL \}} - \frac{1}{2} \int_0^1  \smallnorm{\dot{V}_L(t)}^2_{H^1_{\alpha}} \, \de t
    	}.
    \]
    We begin with the upper bound.
    
    \textbf{Step 1: Decomposition of almost optimisers.} The first step in the proof is to decompose any almost optimiser $V_L$ into a localised component $\mathcal{Q}_L$ and a non-localised component $\mathcal{W}_L$,
    \[
    	V_L = \mathcal{Q}_L + \mathcal{W}_L,
    \]
    so that, up to lower-order errors, $\mathcal{Q}_L$ does not interact with either $X_L$ or $\mathcal{W}_L$. Later in the proof, we construct such a decomposition explicitly from $V_L$. Since for any $p > 2$
    \[
    	\frac{\sigma}{pL^{\frac{p}{2} -1}}\mathbb{E} \left[ \int_{L\T} |X_L|^p \, \de x \right]=  \frac{\sigma}{pL^{\frac{p}{2} -1}}\int_{L\T} \mathbb{E} |X_L|^p \, \de x \sim_{\alpha,\sigma,p} L^{2 - \frac{p}{2}} = o(L),
    \]
    we can view $X_L$ as a perturbation in the nonlinearity. In contrast, $M(X_L)$ is itself of order $L$, so that $X_L$ remains essential in the mass constraint. At leading order, the variational expression is therefore bounded by
    \begin{align*}
    	\mathbb{E}\bigg[ &\frac{\sigma}{pL^{\frac{p}{2} - 1}}  \int_{L\T} \abs{\mathcal{Q}_L(1)}^p \, \de x \, \mathbbm{1}_{\{ M(\mathcal{Q}_L(1))  \leq KL - M(X_L + \mathcal{W}_L(1)) \}}
    	- \frac{1}{2} \int_0^1 \smallnorm{\dot{\mathcal{Q}}_L(t)}^2_{H^1_{\alpha}} \, \de t
    	\\
    	&\quad- \frac{1}{2} \int_0^1 \smallnorm{\dot{\mathcal{W}}_L(t)}^2_{H^1_{\alpha}} \, \de t \bigg].
    \end{align*}
    By Jensen's inequality, we can bound the first line inside this expectation by
    \begin{align*}
    	&\frac{\sigma}{pL^{\frac{p}{2} - 1}}  \int_{L\T} \abs{\mathcal{Q}_L(1)}^p \, \de x \, \mathbbm{1}_{\{ M(\mathcal{Q}_L(1))  \leq KL - M(X_L + \mathcal{W}_L(1)) \}}
    	- \frac{1}{2} \int_0^1 \smallnorm{\dot{\mathcal{Q}}_L(t)}^2_{H^1_{\alpha}} \, \de t
    	\\
    	&
    	\leq
    	\left(
    	\int_{L\T} \frac{\sigma}{pL^{\frac{p}{2} - 1}}  \abs{\mathcal{Q}_L(1)}^p 
    	- \frac{\alpha}{2}   \abs{\mathcal{Q}_L(1)}^2
    	- \frac{1}{2}  \abs{\partial_x \mathcal{Q}_L(1)}^2 \, \de x
    	\right)
    	\mathbbm{1}_{\{ M(\mathcal{Q}_L(1))  \leq KL - M(X_L + \mathcal{W}_L(1)) \}}
    	\\
    	&
    	\leq
    	A(KL - M(X_L + \mathcal{W}_L(1))) + o(L),
    \end{align*}
    as $L \to \infty$, where, with $N_+ \coloneqq \max(N,0)$,
    \[
    	A(N) = \sup_{\substack{u \in H^1(\R) \\ M(u)\leq N_+}} \left\{ \frac{\sigma}{pL^{\frac{p}{2}-1}}  \int_{\R} \abs{u}^p \, \de x - \frac{\alpha}{2} \int_{\R} \abs{u}^2 \, \de x- \frac{1}{2} \int_{\R} \abs{\partial_xu}^2 \, \de x
    	\right\}.
    \]

    \textbf{Step 2: A second application of the Bou\'e-Dupuis formula.}
    Taking the supremum over all possible drifts $\mathcal{W}$ and applying the Bou\'e-Dupuis variational formula a second time, we obtain
    \begin{align*}
    	\log \widetilde{Z}_L
    	&\leq  \sup_{\mathcal{W} \in \mathbb{H}^1_a} \E{A(KL - M(X_L+\mathcal{W}(1)))  - \frac{1}{2} \int_0^1 \smallnorm{\dot{\mathcal{W}}(t)}^2_{H^1_{\alpha}} \, \de t} 
    	+
    	o(L)
    	\\
    	&= \log \mathbb{E}\big[ \exp(A(KL - M(X_L))) \big] + o(L),
    \end{align*}
    as $L \to \infty$. It remains to analyse the expectation
    \[
    	 \log \mathbb{E}\big[ \exp(A(KL - M(X_L))) \big]
    \]
    using the large-deviation behaviour of $M(X_L)$.

    \textbf{Step 3: Large-deviation analysis.} We write $A(Lx) = LH(x)$ with the convention that $H(x) = 0$ for $x < 0$. Then, for $x \geq 0$, one can compute
    \[
    	H(x) = \max(0,G(x))
    	\qquad 
    	\text{with}
    	\qquad
    	G(x) \coloneqq A_0 \sigma^{\frac{4}{6-p}}x^{\frac{p+2}{6-p}} - \frac{\alpha}{2}x.
    \]
    By Fubini's theorem, we have
    \begin{align*}
    	&\log \mathbb{E}\big[ \exp(A(KL - M(X_L))) \big] 
    	\\
    	&\qquad= 
    	\log(1 + \E{\int_{\frac{M(X_L)}{L}}^K LH'(K-x) e^{LH(K-x)} \, \de x})
    	\\
    	&\qquad= 
    	\log(1 + \int_0^K LH'(K-x) e^{L H(K-x)} \mu_L^\alpha( M(X_L) \leq Lx) \, \de x).
    \end{align*}
    By a large deviation estimate, we have
    \[
    	\mu_L^\alpha( M(X_L) \leq Lx) \leq \exp(L R(x)),
    \]
    where
    \begin{equation} \label{intro:Rdef}
    	R(x) 
    	\coloneqq 
    	\begin{cases}
    		- \frac{(x \sqrt{\alpha} - 1)^2}{2x}, & \text{if}\  0 < x \leq \frac{1}{\sqrt{\alpha}}, \\
    		0 & \text{if}\ x > \frac{1}{\sqrt{\alpha}}.
    	\end{cases}
    \end{equation}
    Hence, defining
    \[
    	\widetilde{\mathscr{F}}(x) \coloneqq H(K-x) + R(x),
    \]
    we have
    \begin{equation*}
    	\log \mathbb{E}\big[ \exp(A(KL - M(X_L))) \big]
    	\leq
    	\log(1 + \int_0^K LH'(K-x) e^{L\widetilde{\mathscr{F}}(x)} \, \de x).
    \end{equation*}
    Here $x$ arises from the normalised Gaussian mass $M(X_L)/L$, so that $Lx$ represents the mass of the Gaussian background. The mass constraint from Step 1 then leaves at most $L(K-x)$ available for the localised component. Taking the supremum defining $A$ gives the contribution $LH(K-x)$, while the Gaussian large-deviation estimate gives $LR(x)$.
    
    \textbf{Step 4: Analysis of the maximisation problem.}
    The integral
    \begin{align*}
    	\int_0^K LH'(K-x) e^{L \widetilde{\mathscr{F}}(x)} \, \de x
    \end{align*}
    concentrates around 
    \[
    	\bar{x} \coloneqq \argmax_{0<x\leq K} \widetilde{\mathscr{F}}(x),
    \]
    whenever $\bar{x}$ exists and is unique. It turns out that this is the case when $\sup_{x \in(0,K]} \widetilde{\mathscr{F}}(x) > 0$. In all other cases, the supremum is zero, and the integral is at most of order $L$. This gives the upper bound
    \[
    	\frac{1}{L} \log \widetilde{Z}_L \leq \sup_{x \in(0,K]} \widetilde{\mathscr{F}}(x) + o(1),
    \]
    as $L \to \infty$. 
    The function $\widetilde{\mathscr{F}}$ arises naturally from the upper bound argument. Although it is not equal to the magic function $\mathscr{F}$ from \Cref{subsec:mainRes1}, we still have
    \[
    	\sup_{x \in (0,K]} \widetilde{\mathscr{F}}(x) = \max\left\{0, \sup_{x \in (0,K]} \mathscr{F}(x)\right\}.
    \]
    When this value is positive, the two functions have the same unique maximiser $\bar{x}$. In particular, they determine the same critical value $\sigma_0$.
    When $\sup_{x \in (0,K]} \mathscr{F}(x) < 0$, we take $\widetilde{\alpha} = \alpha$. When the supremum is positive, the maximiser $\bar{x}$ determines\footnote{We recall here that $\mathbb{E}_{\mu_L^{\widetilde{\alpha}}}[M(u)] = \frac{L}{\sqrt{\widetilde{\alpha}}} + o(1)$, as $L \to \infty$.}
    \[
    	\widetilde{\alpha} = \bar{x}^{-2} > \alpha.
    \]
    This suggests that $\mu_L^{\widetilde{\alpha}}$ should describe the non-localised component. The remaining mass $L( K - \bar{x})$ is available for the localised component. Since the variational problem defining $A$ is optimised by solitons, this suggests that $\mathcal{Q}_L(1)$ should be close to a soliton carrying this mass.
    
    \textbf{Step 5: Change of Gaussian reference measure.} Now that we have a good guess at what the renormalised mass parameter $\widetilde{\alpha}$ of the Gaussian radiation should be, we go back to the beginning and perform a change of the Gaussian reference measure. Changing the reference measure from $\mu_L^{\alpha}$ to $\mu_L^{\widetilde{\alpha}}$ introduces the additional mass term $\frac{\widetilde{\alpha} - \alpha}{2} M(u)$. We then move the mass cutoff inside the exponential as before and obtain the auxiliary measure
    \[
    	\de \widetilde{\rho}_{L}'(u) = \frac{1}{\widetilde{Z}'_L} \exp 
    	(
    	\mleft(
    	\frac{\sigma}{p L^{\frac{p}{2} - 1}} \int_{L\T} \abs{u}^p \, \de x + \frac{\widetilde{\alpha} - \alpha}{2} \int_{L\T} \abs{u}^2 \, \de x
    	\mright)
    	\mathbbm{1}_{\{M(u) \leq KL\}}
    	)
    	\de \mu_{L}^{\widetilde{\alpha}}(u).
    \]
    As before, $\widetilde{\rho}_{L}'$ is exponentially close to $\rho_L$ in total variation since
    \[
    	K > \frac{1}{\sqrt{\alpha}} \geq \frac{1}{\sqrt{\widetilde{\alpha}}}.
    \]
    Let $\widetilde{X}_L$ be distributed according to $\mu_L^{\widetilde{\alpha}}$. Applying the Bou\'e-Dupuis formula with this Gaussian reference measure gives
    \begin{align*}
    	\log \widetilde{Z}_L' =  
    	&\sup_{V \in \mathbb{H}_a^1}
    	\mathbb{E}\bigg[
    	\bigg(\frac{\sigma}{p L^{\frac{p}{2}-1}} \int_{L\T} |\widetilde{X}_L + V(1)|^p \, \de x
    	\\
    	&\qquad+ \frac{\widetilde{\alpha} - \alpha}{2} \int_{L\T} |\widetilde{X}_L + V(1)|^2 \, \de x
    	\bigg)
    	\mathbbm{1}_{\{ M(\widetilde{X}_L + V(1)) \leq KL \}} 
    	- \frac{1}{2} \int_0^1 \smallnorm{\dot{V}(t)}^2_{H^1_{\widetilde{\alpha}}} \, \de t
    	\bigg].
    \end{align*}
    If $V_L$ is a $\delta$-optimiser for this variational problem, then the quantitative version of the Bou\'e-Dupuis formula gives
    \[
    	\Ent\mleft( \Law\mleft(\widetilde{X}_L + V_L(1)\mright) \mid \widetilde{\rho}_{L}'\mright) \leq \delta.
    \]

    \textbf{Step 6: Lower bound.} We next obtain lower bounds that match the upper bounds from Step 4 by choosing suitable deterministic drifts in the Bou\'e-Dupuis variational formula. When $\widetilde{\alpha} = \alpha$, the zero drift gives the correct leading-order contribution. When $\widetilde{\alpha} = \bar{x}^{-2}$, we choose a drift of the form
    \[
    	V_L(t) = t Q_L,
    \]
    where $Q_{L}$ is a soliton maximising the variational problem defining $A\big(KL - \mathbb{E} M(\widetilde{X}_L) - r_L\big)$ for a suitably chosen $r_L = o(L)$ as $L \to \infty$.
    The mass deficit $r_L$ ensures that the mass cutoff holds with high probability, while the resulting loss in the variational problem is $o(L)$. Together with the upper bounds from Step 4 and the change of Gaussian measure from Step 5, this proves the asymptotics of the partition function. It also shows that in the weakly nonlinear regime the zero drift is an $o(L)$-almost optimiser, while in the strongly nonlinear regime the drift $V_L(t) = t Q_{L}$ is an $o(L)$-almost optimiser. Thus, the quantitative Bou\'e-Dupuis formula gives the entropy statements in \Cref{mainres:SSR}.
    
    \textbf{Step 7: Almost optimisers, the coupling statement, and local convergence.}
    The entropy statements obtained above do not directly imply either the coupling statement or the local convergence, since the relative entropy is only controlled up to $o(L)$. To prove these statements, we choose an $e^{-L}$-almost optimiser $V_L$ for the variational problem with Gaussian reference measure $\mu_L^{\widetilde{\alpha}}$ and repeat the upper bound argument for this almost optimiser. In the strongly nonlinear regime, this gives a decomposition
    \[
    	V_L = \mathcal{Q}_L + \mathcal{W}_L,
    \]
    where the mass of $\mathcal{Q}_L(1)$ is close to $L(K - \bar{x})$, its energy is close to that of the energy-minimising soliton with mass $L(K - \bar{x})$, and the contribution of $\mathcal{W}_L$ is small. A stability result for solitons then shows that $\mathcal{Q}_L(1)$ is close in $H^1$ to the orbit of this soliton. These bounds on the almost optimisers give the coupling statement \eqref{eq:SolRes2}. In the weakly nonlinear regime, the corresponding argument shows directly that
    \[
    	\E{\int_0^1 \smallnorm{\dot{V}_L(t)}_{H_{\alpha}^1(L\T)}^2 \, \de t} = o(L).
    \]

    Finally, we use a translation invariance argument. We average the law of $\widetilde{X}_L + V_L(1)$ over an independent uniform translation on $L\T$, which does not increase its relative entropy with respect to the auxiliary Gibbs measure. To identify the limit with $\mu_{\mathrm{OU}}^{\widetilde{\alpha}}$, it remains to show that the uniformly translated drift converges to zero locally in probability. In the weakly nonlinear regime, this follows directly from the smallness of $V_L$. In the strongly nonlinear regime, it follows because $\mathcal{Q}_L(1)$ is close to a localised soliton whose centre, after the uniform translation, lies outside every fixed compact interval with high probability, while $\mathcal{W}_L(1)$ is small. Since the translated Gaussian field still has law $\mu_L^{\widetilde{\alpha}}$, whose infinite-volume limit is $\mu_{\mathrm{OU}}^{\widetilde{\alpha}}$, this proves the convergence of the auxiliary Gibbs measure. Since the auxiliary and original Gibbs measures are exponentially close in total variation, the same convergence holds for $\rho_L$.

    \textbf{Step 8: The case $0 < K \leq 1/\sqrt{\alpha}$.} We first note that already for $\sigma = 0$, we have
    \[
        \lim_{L \to \infty} \frac{1}{L} \log Z_{L, 0, \alpha} = R(K) = - \frac{(K\sqrt{\alpha} - 1)^2}{2K},
    \]
    which is strictly negative for $K < 1/\sqrt{\alpha}$. Thus, in order to determine whether it is energetically convenient for a soliton to form, we will compare the maximum of $\mathscr{F}_{\sigma}$ with $R(K)$ instead of $0$.
    We will now explain how we can use the results obtained so far for $K > 1/\sqrt{\alpha}$ for the case when $0 < K \leq 1/\sqrt{\alpha}$. Let $\alpha' > 1/K^2$ so that $K > 1/\sqrt{\alpha'}$. A direct computation shows that
    \[
        \restr{\mathscr{F}_{\sigma}(x)}{\alpha = \alpha'} = \mathscr{F}_{\sigma}(x) - R(K) - \frac{K}{2} \left( \sqrt{\alpha'} - \frac{1}{K} \right)^2,
    \]
    where the left hand side denotes the magic function $\mathscr{F}_{\sigma}(x)$ with $\alpha$ replaced by $\alpha'$. In particular, $\mathscr{F}_{\sigma}(x) - R(K)$ and hence also the critical value $\sigma_0$ are independent of $\alpha$.

    Suppose first that $\sigma \leq \sigma_0$. Then, the maximum of the function on the left hand side is strictly negative for any $\alpha' > 1/K^{2}$ and hence $\sigma < \sigma_0(K,p,\alpha')$. Changing the Gaussian reference measure from $\mu_L^\alpha$ to $\mu_L^{\alpha'}$ and using the log-partition function asymptotics from the case $K > 1/\sqrt{\alpha'}$, we obtain the desired log-partition function asymptotics by letting $\alpha' \downarrow 1/K^{2}$.

    When $\sigma < \sigma_0$, the maximum of $\mathscr{F}_{\sigma}$ is attained uniquely at $x = K$. Hence, following the discussion in Step 4, we expect the limiting measure to be $\mu_{\mathrm{OU}}^{\widetilde{\alpha}}$ with $\widetilde{\alpha} = 1/K^2$. Since $K = 1/\sqrt{\widetilde{\alpha}}$, we need to modify the definition of the auxiliary measure in Step 5 to ensure that it is exponentially close to $\rho_L$ in total variation. With a suitable choice of the auxiliary measure, we can still show that 
    \[
    	\E{\int_0^1 \smallnorm{\dot{V}_L(t)}_{H_{\widetilde{\alpha}}^1(L\T)}^2 \, \de t} = o(L),
    \]
    and afterwards follow the translation invariance argument from Step 7.

    Suppose now that $\sigma > \sigma_0$. Then, since the maximum of $\mathscr{F}_{\sigma}$ is strictly larger than $R(K)$, we can choose $\alpha' > 1/K^2$ sufficiently close to $1/K^2$ such that $\sigma > \sigma_0(K,p,\alpha')$. Moreover, since $\restr{\mathscr{F}_{\sigma}(x)}{\alpha = \alpha'}$ and $\mathscr{F}_{\sigma}(x)$ differ only by a constant, they have the same unique maximiser $\bar{x}$. In particular, the choice of the Gaussian reference measure $\mu_L^{\widetilde{\alpha}}$ in Step 5 is the same for $\alpha$ and $\alpha'$. The main observation now is that any $e^{-L}$-almost optimiser for the variational problem in Step 5 is also an $o(L)$-almost optimiser for the same variational problem with $\alpha$ replaced by $\alpha'$. Since $K > 1/\sqrt{\alpha'}$ and $o(L)$-almost optimality suffices for the analysis of almost optimisers in Step 7, we can reuse most of the arguments from the strongly nonlinear case considered above.
    

	Let $L \geq 1$ be an integer. For $2  < p < 6$, $\alpha > 0$, $K > 1/\sqrt{\alpha}$, and $\sigma > 0$, we consider the Gibbs measure
	\[
		\de \rho_{L,\sigma,\alpha}(u) =\frac{1}{Z_{L,\sigma,\alpha}} \exp 
		(
		\frac{\sigma}{pL^{\frac{p}{2}-1}} \int_{L\T} \abs{u}^p \, \de x
		)
		\mathbbm{1}_{\{M(u) \leq KL\}}
		\, \de \mu_{L}^\alpha(u),
	\]
	and the auxiliary measure
	\[
		\de \widetilde{\rho}_{L,\sigma,\alpha}(u) =\frac{1}{\widetilde{Z}_{L,\sigma,\alpha}} \exp 
		(
		\frac{\sigma}{pL^{\frac{p}{2}-1}} \int_{L\T} \abs{u}^p \, \de x \, \mathbbm{1}_{\{M(u) \leq KL\}} 
		)
		\, \de \mu_{L}^\alpha(u).
	\]
	Here
	\[
		M(u) \coloneqq \int_{L\T} |u|^2 \, \de x,
	\]
	and $Z_{L,\sigma,\alpha}$ and $\widetilde{Z}_{L,\sigma,\alpha}$ denote the corresponding partition functions. The measure $\mu_L^{\alpha}$ is the centred complex Gaussian measure on $L\T$ with inverse covariance $\alpha - \Delta$. We denote by $\mu_{\mathrm{OU}}^{\alpha}$ the corresponding centred complex Gaussian measure on $\R$ with inverse covariance $\alpha - \Delta$.
	\begin{theorem}[Infinite-volume limit of focusing Gibbs measures]\label{thm:conv}
		Let $2 < p <6$, $\alpha > 0$, $K > 1/\sqrt{\alpha}$, and $\sigma >0$. 
		Let $\rho_{L,\sigma,\alpha}^{\R}$ denote the pushforward of $\rho_{L,\sigma,\alpha}$ under periodic extension. There exists $\sigma_0 = \sigma_0(K,p,\alpha) > 0$ given by \eqref{eq:form_sigma_0} such that for every $0 \le h < 1/2$ the following hold. 
		\begin{enumerate}[\normalfont(i)]
			\item If $\sigma < \sigma_0$, then 
			\[
				\rho_{L,\sigma,\alpha}^{\R} \to \mu_{\mathrm{OU}}^{\alpha} 
			\]
			weakly in $C_{\loc}^{h}(\R)$ as $L \to \infty$.
			\item If $\sigma > \sigma_0$, set
			\[
				\widetilde{\alpha} \coloneqq (x_{\max}(\sigma))^{-2},
			\]
			where $x_{\max}(\sigma) = x_{\max}(K, p, \sigma)$ is defined in \Cref{prop:Maximiser}. Then, $\widetilde{\alpha} > \alpha$, and
			\[
				\rho_{L,\sigma,\alpha}^{\R} \to \mu_{\mathrm{OU}}^{\widetilde{\alpha}} 
			\]
			weakly in $C_{\loc}^{h}(\R)$ as $L \to \infty$.
		\end{enumerate}
	\end{theorem}
	In the subcritical regime $\sigma < \sigma_0$, the Gibbs measure has the same limit as the underlying Gaussian free field with mass parameter $\alpha$. In the supercritical regime $\sigma > \sigma_0$, the limit is instead the Ornstein-Uhlenbeck measure with a renormalised mass parameter $\widetilde{\alpha} > \alpha$. The proof of \Cref{thm:conv} is given in \Cref{SEC:MeasureConvergence}: After passing from the measure $\rho_{L,\sigma,\alpha}$ to its periodic extension $\rho_{L,\sigma,\alpha}^{\R}$, we treat the two regimes separately.
	
	Let 
	\begin{equation}\label{eq:def-F}
		\widetilde{\mathscr{F}}_{\sigma}(x) \coloneqq \left( A_0 \sigma^{\frac{4}{6-p}} (K-x)^{\frac{p+2}{6-p}} -\frac{\alpha}{2}(K-x)\right)_+ + R(x),
	\end{equation}
	where $y_+ \coloneqq \max(y,0)$,
	\[
		A_0 \coloneqq \sup_{\substack{u \in H^1(\R) \\ \norm{u}_{L^2(\R)} = 1}} \left\{ \frac{1}{p}  \int_{\R} \abs{u}^p \, \de x- \frac{1}{2} \int_{\R} \abs{\partial_xu}^2 \, \de x
		\right\},
	\]
	and
	\[
		R(x) 
		\coloneqq 
		\begin{cases}
			- \frac{(x \sqrt{\alpha} - 1)^2}{2x}, & \text{if}\  0 < x \leq \frac{1}{\sqrt{\alpha}}, \\
			0 & \text{if}\ x > \frac{1}{\sqrt{\alpha}}.
		\end{cases}
	\]
	The critical value $\sigma_0$ from \Cref{thm:conv} is characterised by
	\begin{equation}\label{eq:defsigma_0}
		\sigma_0 = \inf \left\{ \sigma > 0 : \sup_{x \in (0,K]} \widetilde{\mathscr{F}}_{\sigma}(x) > 0 \right\}.
	\end{equation}
	Its explicit value is computed in \eqref{eq:form_sigma_0}.
	In the remainder of this paper, we write $\widetilde{\mathscr{F}}= \widetilde{\mathscr{F}}_{\sigma}$.
	\begin{theorem}[Log-partition function asymptotics]\label{thm:logpartfct}
		Let $2 < p <6$, $\alpha > 0$, $K > 1 /\sqrt{\alpha}$, and $\sigma > 0$. Then
		\[
			\lim_{L \to \infty} \frac{1}{L} \log Z_{L,\sigma,\alpha}
			=
			\lim_{L \to \infty} \frac{1}{L} \log \widetilde{Z}_{L,\sigma,\alpha}
			=
			\sup_{x \in (0,K]} \widetilde{\mathscr{F}}_{\sigma}(x)
			=
			\begin{cases}
				0, & \sigma \leq \sigma_0,\\
				\widetilde{\mathscr{F}}_{\sigma}(x_{\max}(\sigma)), & \sigma > \sigma_0.
			\end{cases}
		\]
	\end{theorem}
	If the Gaussian background carries mass $Lx$, then the remaining mass $L(K-x)$ is available for a soliton. When $\sigma < \sigma_0$, no choice of $x$ gives a positive contribution of order $L$. At $\sigma = \sigma_0$, the supremum of $\widetilde{\mathscr{F}}_{\sigma_0}$ is still zero. When $\sigma > \sigma_0$, the leading-order contribution is attained at the unique maximiser $x_{\max}(\sigma)$.
	\begin{theorem}[Statistical soliton resolution]\label{thm:statSolRes}
		Let $2 < p <6$, $\alpha >0$, $K> 1/\sqrt{\alpha}$, and $\sigma >0$. Then the following hold.
		\begin{enumerate}[\normalfont(i)]
			\item If $\sigma \leq \sigma_0$, then
			\begin{equation}\label{eq:EntWeakNonl}
				\lim_{L \to \infty} \frac{1}{L} \Ent\mleft( \mu_L^\alpha \mid \widetilde{\rho}_{L,\sigma,\alpha}\mright) = 0.
			\end{equation}
			\item If $\sigma > \sigma_0$, set $\widetilde{\alpha} \coloneqq (x_{\max}(\sigma))^{-2}$. Then there exists a sequence of solitons $Q_L$ satisfying
			\[
				\lim_{L \to \infty} \frac{1}{L} M(Q_L) = K - x_{\max}(\sigma),
			\]
			such that, for $X_L \sim  \mu_{L}^{\widetilde{\alpha}}$,
			\begin{equation}\label{eq:EntStrongNonl}
				\lim_{L \to \infty} \frac{1}{L} \Ent\mleft( \Law(X_L + Q_L) \mid \widetilde{\rho}_{L,\sigma,\alpha}\mright) = 0.
			\end{equation}
			Moreover, there exist couplings $\Gamma_L$ of $\rho_{L,\sigma,\alpha}$ and $\mu_L^{\widetilde{\alpha}}$ such that, for every $\delta > 0$,
			\begin{equation}\label{eq:Coupling}
				\Gamma_L \mleft( \left\{ (u,X) : \inf_{x_0 \in L \T, \theta \in [0,2\pi)} \smallnorm{ u - X - e^{i\theta} Q_L(\cdot - x_0) }_{H^1(L\T)}^2 > \delta L \right\}  \mright) \to 0,
			\end{equation}
			as $L \to \infty$. Here $Q_L$ denotes the restriction of the corresponding even soliton on $\R$ to $[-L/2,L/2]$, viewed as a function on $L\T$, and $Q_L(\cdot - x_0)$ denotes its translation on $L\T$.
		\end{enumerate}
	\end{theorem}
	In the subcritical regime, the Gaussian reference measure gives the correct leading-order description of the auxiliary Gibbs measure. In the supercritical regime, the leading-order description is a soliton over a Gaussian background. The soliton has height of order $\sqrt{L}$, width of order one, and mass $L(K - x_{\max}(\sigma)) + o(L)$, while the Gaussian background has expected mass $L x_{\max}(\sigma) + o(L)$. The coupling statement gives a complementary description in terms of the $H^1$ distance modulo phase and translation.
	\subsubsection{Structure}
	The remainder of the paper is organised as follows. In \Cref{SEC:2}, we introduce the notation and collect basic inequalities and results on deterministic variational problems used throughout the paper. In \Cref{SEC:upper}, we apply the Bou\'e-Dupuis variational formula and decompose an almost optimiser into a localised component and a remaining component. Together with a large deviation estimate for the Gaussian mass, this reduces the leading-order upper bound to the maximisation of $\widetilde{\mathscr{F}}$. In \Cref{SEC:lower}, we construct a deterministic soliton drift and prove a matching lower bound in the supercritical regime. At the beginning of \Cref{SEC:AlmostOptimiser}, we combine these bounds to prove the log-partition function asymptotics and the relative entropy statements, and then analyse almost optimisers in the supercritical regime, showing that their localised component is close to a soliton while the remainder is small. \Cref{SEC:MeasureConvergence} uses these estimates to prove the coupling statement and, together with a translation invariance argument, the local convergence of the Gibbs measures. Finally, \Cref{SEC:appendix} contains auxiliary results concerning the maximiser of $\widetilde{\mathscr{F}}$, solitons, the Bou\'e-Dupuis variational formula, and the Gaussian free field.
\subsection*{Acknowledgements}
J.F.~was partially supported by the ARC project FT230100588. 
F.H.~was funded by the Deutsche Forschungsgemeinschaft (DFG, German Research Foundation) under Germany's Excellence Strategy EXC 2044--390685587, Mathematics M\"unster: Dynamics--Geometry--Structure and supported by the EPSRC grant APP57502.
L.T.~was funded by the European Union, via the ERC Starting Grant ``CritPDEsRand'', grant agreement no.~101219486. 

Views and opinions expressed are however those of the authors only and do not necessarily reflect those of the European Union or the European Research Council Executive Agency. Neither the European Union nor the granting authority can be held responsible for them. 

\subsection{Declaration on the use of AI}\label{SUBSEC:AI}
A complete first draft of this paper in the case $K > 1/\sqrt{\alpha}$, with full arguments including technical steps, was written before any use of AI.
We wish to remark that this project started in September 2024, and its results have been presented in talks by the last author since May 2025. Moreover, a large portion of this paper is contained in the second author's Ph.D. thesis \cite{Hoefer}, and he has presented these results in talks since September 2025.

The second author used versions 5.5 and 5.6 Sol ChatGPT (OpenAI) as an auxiliary tool for proofreading, improving the exposition, and checking the notation, internal consistency, and mathematical arguments of the manuscript. In addition to pointing out a number of minor errors and gaps in the proofs, ChatGPT identified a missing contribution to the mass term in the proof of \Cref{prop:Wsmall} and suggested how to account for it in the proofs of \Cref{prop:Wsmall,prop:energyU}. 

For the case $0 < K \leq 1/\sqrt{\alpha}$, the second author also used ChatGPT~6.2 and~6.3 Astra to assist with the presentation of the arguments contained in his handwritten notes. In this process, ChatGPT pointed out a few minor gaps and suggested some simplifications.

The last author used the AI assistant Claude Opus~5.5 (Anthropic) to check that the statements, notation and constants of this paper are consistent with those of Part~I \cite{FOOT}, and to help with the literature review. 

\newpage

\section{Preliminaries}
	\label{SEC:2}
	For an integer $L\geq 1$, we write
	\[
		L\T \coloneqq \R / (L\Z),
	\]
	and identify $L\T$ with the interval $[-L/2, L/2]$ with periodic boundary conditions. Addition and subtraction on $L\T$ are always understood modulo $L$. If $x,y \in L\T$, then $|x-y|$ denotes the periodic distance
	\[
		|x-y| \coloneqq \min_{n \in \Z} |x - y+nL|.
	\]
	H\"older norms on $L\T$ are defined using this distance.
	Furthermore, for a function $u \colon L\T \to \CC$, we also write $u$ for its $L$-periodic extension on $\R$. In this case, $|x-y|$ denotes the usual Euclidean distance on $\R$.
	In the following, $D$ denotes either $\R$ or $L\T$. Let 
	\[
		M_D(u) \coloneqq \int_{D} |u|^2 \, \de x
	\]
	denote the mass. For $\gamma>0$ and $\alpha>0$, let
	\[
		E_{\gamma,D} (u) \coloneqq \frac{\sigma}{pL^{\frac{p}{2} -1}} \int_{D} |u|^p \, \de x - \gamma \int_{D} |\partial_x u|^2 \, \de x - \gamma \alpha \int_{D} |u|^2 \, \de x
	\]
	denote the energy, and let
	\[
		\norm{u}_{H^1_{\alpha}(D)}^2 \coloneqq \int _{D}|\partial_x u|^2 \, \de x + \alpha \int_{D} |u|^2 \, \de x.
	\]
	We will often write $M(u)$ for $M_D(u)$ and $E_{\gamma}$ for $E_{\gamma,D}$. For complex-valued functions $f$ and $g$ we use the complex inner product
	\[
		\langle f,g \rangle_{\CC,D} \coloneqq \int_{D} f \overline{g} \, \de x.
	\]
	Furthermore, we view $L^2(D)$ and $H^1_{\alpha}(D)$ as real vector spaces with inner product given by
	\[
		\langle f,g \rangle_{L^2(D)} \coloneqq \Re \,\langle f,g \rangle_{\CC,D}, 
	\]
	and, for $\alpha > 0$,
	\[
		\langle f,g \rangle_{H^1_{\alpha}(D)}\coloneqq \Re \,\langle \partial_x f, \partial_x g \rangle_{\CC,D} + \alpha \Re \, \langle f,g \rangle_{\CC,D}.
	\]
	Let $(g_n)_{n\in\Z}$ be a sequence of independent standard complex Gaussian random variables, i.e.\ $\Re g_n$ and $\Im g_n$ are  independent real-valued mean-zero Gaussian random variables with variance $1$. For $\lambda_n \coloneqq \frac{2 \pi n}{L}$ and $x \in L\T$ define the massive complex Gaussian free field on $L\T$ with mass parameter $\alpha$ by
	\[
		X_L^{\alpha}(x) \coloneqq \sum_{n \in \Z} \frac{g_n}{\sqrt{\alpha + \lambda_n^2}} e_n(x), \qquad e_n(x) \coloneqq \frac{1}{\sqrt{L}} e^{i \lambda_n x},
	\]
	so that $(e_n)_{n \in \Z}$ is an $L^2(L\T)$-orthonormal basis for the Laplacian $- \Delta$ with eigenvalues $\lambda_n^2$. Let $\mu_L^{\alpha}$ denote the Gaussian measure with inverse covariance $\alpha - \Delta$, which is formally given by
	\[
		\de \mu_L^{\alpha}(u) = \frac{1}{Z} \exp( - \frac{1}{2} \int_{L\T} | \partial_x u|^2 \, \de x - \frac{\alpha}{2} \int_{L\T} |u|^2 \, \de x) \, \de u \, \de \overline{u}.
	\]
	Then, $\mu_L^{\alpha} = \Law X_L^{\alpha}$. Finally, let $\mu_{\mathrm{OU}}^{\alpha}$ denote the Ornstein-Uhlenbeck measure with mass parameter $\alpha$, namely the centred, complex-valued Gaussian measure on $C(\R)$ with inverse covariance operator $\alpha - \Delta$, formally given by
	\[
		\de \mu_{\mathrm{OU}}^{\alpha}(u) = \frac{1}{Z} \exp( - \frac{1}{2} \int_{\R} | \partial_x u|^2 \, \de x - \frac{\alpha}{2} \int_{\R} |u|^2 \, \de x) \, \de u \, \de \overline{u},
	\]
	i.e.\ 
	\[
		\mathbb{E}_{\mu_{\mathrm{OU}}^{\alpha}} \mleft[ \langle u, f\rangle \overline{\langle u, g\rangle} \mright] = 2 \overline{ \langle (\alpha - \Delta)^{-1} f, g\rangle}
	\]
	and
	\[
		\mathbb{E}_{\mu_{\mathrm{OU}}^{\alpha}} \mleft[ \langle u, f\rangle \langle u, g\rangle \mright] = 0
	\]
	for all $f,g \in C_c^{\infty}(\R)$ where $\langle \cdot, \cdot \rangle \coloneqq \langle \cdot, \cdot \rangle_{\CC,\R}$.
	As we will show in \Cref{lem:muConv}, $\mu_L^{\alpha}$ converges weakly to $\mu_{\mathrm{OU}}^{\alpha}$ as $L \to \infty$.
	
	For $0 \leq h < \frac{1}{2}$, we equip $C_{\loc}^{h}(\R)$ with the following topology:
	\[
		u_n \to u \qquad \iff \qquad \forall k \in \N: \norm{u_n - u}_{C^{h}([-k,k])} \to 0.
	\]
	Then this topology is generated by the metric
	\[
		d(u,v) \coloneqq \sum_{k=1}^{\infty} 2^{-k} \min\mleft(1, \norm{u-v}_{C^{h}([-k,k])}\mright).
	\]
	For $s \in \R$, we define
	\[
		\norm{u}_{H^s(L\T)}^2 \coloneqq \sum_{n \in \Z} \mleft( 1 + \lambda_n^2 \mright)^s |\langle u,e_n \rangle_{\CC,L\T}|^2.
	\]

	Throughout this paper, $c,c', \widetilde{c},C,C'$ denote positive constants which may change from line to line. Dependencies are displayed when relevant. If $\mathcal{A}$ is a finite list of fixed parameters, then $O_{\mathcal{A}}(\cdot)$, $o_{\mathcal{A}}(\cdot)$ indicate that implicit constants or rates may depend on $\mathcal{A}$, but not on $L$. Unless stated otherwise, all $O$ and $o$ notation refers to the limit $L \to \infty$.
	\begin{lemma}[Gagliardo-Nirenberg-Sobolev inequality on $L \T$, see {\cite[Lemma~2.2]{TW}}]
		Let $f \in H^1(L\T)$ and let
		\begin{align*}
			P_0f &\coloneqq \frac{1}{L} \int_{L\T} f(x) \, \de x,
			\\
			P_{\neq 0}f(x) &\coloneqq f(x) - P_0f.
		\end{align*}
		Then, for $2 < p \leq 6$, we have
		\begin{equation}\label{GNSMZ}
			\norm{P_{\neq 0}f}_{L^p(L\T)}^p \leq C_{\mathrm{GNS}} \norm{P_{\neq 0}f}_{L^2(L\T)}^{\frac{p+2}{2}}\norm{\partial_x f}_{L^2(L\T)}^{\frac{p-2}{2}},
		\end{equation}
		where $C_{\mathrm{GNS}} = C_{\mathrm{GNS}}(p)$ is the optimal constant for the Gagliardo-Nirenberg-Sobolev inequality on $\R$. Furthermore, for every $\e > 0$, there exists $C_\e > 0$ such that
		\begin{equation}\label{GNS}
			\norm{f}_{L^p(L\T)}^p \leq (1 + \e) C_{\mathrm{GNS}} \norm{f}_{L^2(L\T)}^{\frac{p+2}{2}}\norm{\partial_x f}_{L^2(L\T)}^{\frac{p-2}{2}} 
			+ 
			C_\e L^{1-\frac{p}{2}} \norm{f}_{L^2(L\T)}^p.
		\end{equation}
	\end{lemma}
	\begin{lemma}[Uniform Sobolev and Morrey's inequalities]\label{lem:SobMor}
		Let $D=L\T$ with $L \geq 1$ or let $D = I \subset \R$ be an interval with $|I| \geq 1$. Then there exist constants $C,C_r>0$ independent of $L$ or the length of $I$ such that for all $u \in H^1(D)$,
		\[
			\norm{u}^2_{L^\infty(D)} \leq C \norm{u}_{L^2(D)} \norm{u}_{H^1(D)}.
		\]
		Moreover,
		\[
			[u]_{C^{1/2}(D)} \coloneqq \sup_{x \neq y} \frac{|u(x) - u(y)|}{|x-y|^{1/2}} \leq \norm{\partial_x u}_{L^2(D)},
		\]
		and consequently
		\[
			\norm{u}_{C^{h}(D)} \leq 3 \norm{u}_{C^{1/2}(D)} \leq C \norm{u}_{H^1(D)},
		\]
		for every $0 \leq h < 1/2$. Finally, for every $2 \leq r < \infty$,
		\begin{align*}
			\norm{u}_{L^r(D)}^r &\leq C_r \norm{u}_{L^2(D)}^{\frac{r+2}{2}} \norm{u}_{H^1(D)}^{\frac{r-2}{2}},\\
			\norm{u}_{L^r(L\T)} &\leq C_{r} \norm{u}_{H^{\frac{1}{2}-\frac{1}{r}}(L\T)},
			\intertext{and, if in addition $u$ has mean zero on $D$, then}
			\norm{u}_{L^r(D)}^r &\leq C_r \norm{u}_{L^2(D)}^{\frac{r+2}{2}}\norm{\partial_x u}_{L^2(D)}^{\frac{r-2}{2}}.
		\end{align*}
	\end{lemma}
	\begin{proof}
		By density we may assume without loss of generality that $u \in C^\infty(D) \cap H^1(D)$. Let $J \subset D$ with $|J| = 1$ be a unit interval. Then, there is a $y \in J$ with
		\[
			|u(y)|^2 \leq \norm{u}_{L^2(J)}^2,
		\]
		and we get for all $x \in J$,
		\[
			|u(x)|^2 \leq |u(y)|^2 + \int_y^x \partial_z |u(z)|^2 \, \de z \leq |u(y)|^2 + 2 \int_J |u(z)| |\partial_z u(z)| \, \de z.
		\]
		Since any point of $D$ lies in such a unit interval, we obtain  
		\[
			\norm{u}_{L^\infty(D)}^2 \leq 3 \norm{u}_{L^2(D)}\norm{u}_{H^1(D)}.
		\]
		For Morrey's inequality, let first $D = I$ and let $x,y \in I$. Then, by H\"older's inequality
		\[
			|u(x)-u(y)| \leq \int_x^y |\partial_z u(z)| \, \de z \leq \norm{\partial_x u}_{L^2(D)} |x-y|^{\frac{1}{2}}.
		\]
		When $D=L\T$, we follow the same proof but integrating along the shortest path from $x$ to $y$. Hence, 
		\[
			[u]_{C^{1/2}(D)} \leq \norm{\partial_xu}_{L^2(D)}.
		\]
		Together with the $L^\infty$-bound this implies Morrey's inequality. Next, we use again the $L^\infty$-bound to obtain
		\[
			\norm{u}_{L^r(D)}^r \leq \norm{u}_{L^\infty}^{r-2} \norm{u}_{L^2(D)}^2
			\leq 3^{\frac{r-2}{2}} \norm{u}_{L^2(D)}^{2+ \frac{r-2}{2}} \norm{u}_{H^1(D)}^{\frac{r-2}{2}}.
		\]
		Next, let $v(y) \coloneqq L^{1/2} u(Ly)$. By the standard Sobolev embedding on the unit torus $\T$, we obtain
		\[
			\norm{u}_{L^r(L\T)} = L^{\frac{1}{r} - \frac{1}{2}} \norm{v}_{L^r(\T)} \leq C_r  L^{\frac{1}{r} - \frac{1}{2}} \norm{v}_{H^{\frac{1}{2}-\frac{1}{r}}(\T)}.
		\]
		Since
		\[
			\norm{v}_{H^{\frac{1}{2}-\frac{1}{r}}(\T)} \leq L^{\frac{1}{2}-\frac{1}{r}} \norm{u}_{H^{\frac{1}{2}-\frac{1}{r}}(L\T)},
		\]
		we obtain
		\[
			\norm{u}_{L^r(L\T)} \leq C_r \norm{u}_{H^{\frac{1}{2}-\frac{1}{r}}(L\T)}.
		\]
		Finally, suppose that $u$ has mean zero. For unbounded $I$, the last estimate follows from the GNS inequality on $\R$, using even reflection if $I$ is a half-line. Thus, we may assume that $|D|< \infty$. As above, there exists $y \in D$ such that
		\[
			|u(y)|^2 \leq |D|^{-1} \norm{u}_{L^2(D)}^2.
		\]
		Then, as above
		\[
			|u(x)|^2 \leq |u(y)|^2 + 2 \int_D |u(z)| |\partial_z u(z)| \, \de z \leq |D|^{-1} \norm{u}_{L^2(D)}^2 + 2 \norm{u}_{L^2(D)}\norm{\partial_x u}_{L^2(D)}.
		\]
		The mean-zero Poincar\'e inequality gives
		\[
			|D|^{-1} \norm{u}_{L^2(D)}^2 \leq C \norm{u}_{L^2(D)}\norm{\partial_x u}_{L^2(D)}
		\]
		and hence
		\[
			\norm{u}_{L^\infty(D)}^2 \leq C \norm{u}_{L^2(D)}\norm{\partial_x u}_{L^2(D)}.
		\]
		Then, 
		\[
			\norm{u}_{L^r(D)}^r \leq \norm{u}_{L^\infty}^{r-2} \norm{u}_{L^2(D)}^2
			\leq
			C_r  \norm{u}_{L^2(D)}^{\frac{r+2}{2}}\norm{\partial_x u}_{L^2(D)}^{\frac{r-2}{2}}.
		\]
		This concludes the proof.
	\end{proof}
	\begin{lemma}[Elementary inequalities]\label{lem:elementary_ineq}
		Let $q>1$. There exists a constant $c_q>0$ such that for every $0<\eta<1$ and all $a, b \in \CC$,
		\begin{align*}
			|a+b|^q &\leq (1+\eta) |a|^q + c_q \eta^{-(q-1)} |b|^q, \\
			|a+b|^q &\geq (1-\eta) |a|^q - c_q \eta^{-(q-1)} |b|^q.
			\intertext{Moreover, for all $a,b \geq 0$ and any $\eta > 0$,}
			a^q - b^q &\leq \eta a^q + c_q \eta^{-(q -1)} | a-b|^q.
		\end{align*}
	\end{lemma}
	\begin{proof}
		Let $0 < \eta < 1$ and choose
		\[
			r_{\eta} \coloneqq  1 - (1 + \eta)^{-\frac{1}{q-1}} \in (0,1).
		\]
		By convexity of $a \mapsto |a|^q$,
		\begin{equation*}
			|a+b|^q
			=
			\abs{(1-r_{\eta}) \frac{a}{1 - r_{\eta}} + r_{\eta} \frac{b}{r_\eta}}^q
			\leq
			(1- r_{\eta})^{1-q} |a|^q + r_{\eta}^{1-q} |b|^q.
		\end{equation*}
		By the definition of $r_\eta$, we have $(1- r_{\eta})^{1-q} = 1 + \eta$. Moreover, by the mean value theorem, $r_\eta \geq c_q \eta$ for $0 < \eta < 1$. Thus,
		\[
			(1- r_{\eta})^{1-q} |a|^q + r_{\eta}^{1-q} |b|^q
			\leq
			(1 + \eta) |a|^q + c_q \eta^{-{(q-1)}} |b|^q.
		\]
		This proves the first inequality. To prove the second, we apply the first to $a = (a+b)-b$. This gives
		\[
			|a|^q \leq (1 + \eta) |a+b|^q + c_q \eta^{-{(q-1)}} |b|^q.
		\]
		Since $(1 + \eta)^{-1} \geq 1 - \eta$, this proves the second inequality, after increasing $c_q$ if necessary. For the third inequality, if $a\leq b$ there is nothing to prove, so assume that $a > b$. Then, by Young's inequality
		\[
			a^q - b^q = q \int_b^a t^{q-1} \, \de t \leq qa^{q-1} |a-b| \leq \eta a^q + c_q\eta^{-(q-1)} |a-b|^q.
		\]
		This concludes the proof.
	\end{proof}
	For $K, \alpha \geq 0$ and $L, \sigma, \gamma > 0$ let
	\begin{align*}
		A_{\gamma, \alpha}(K,L,p,\sigma) &\coloneqq \sup_{\substack{v \in H^1(\R), \\ \norm{v}_{L^2(\R)}^2 = K}} \left\{ \frac{\sigma}{p L^{\frac{p}{2}-1}} \int_{\R} |v|^p \, \de x  - \gamma \int_{\R} | \partial_x v|^2 \, \de x - \gamma \alpha \int_{\R} |v|^2 \, \de x \right\},
		\\
		B_{\gamma, \alpha, \R}(K,L,p, \sigma) &\coloneqq \sup_{\substack{v \in H^1(\R), \\ \norm{v}_{L^2(\R)}^2 \leq K}} \left\{ \frac{\sigma}{p L^{\frac{p}{2}-1}} \int_{\R} |v|^p \, \de x  - \gamma \int_{\R} | \partial_x v|^2 \, \de x - \gamma \alpha \int_{\R} |v|^2 \, \de x \right\}, \nonumber
		\\ 
		B_{\gamma, \alpha, L \T}(K,L,p, \sigma) &\coloneqq \sup_{\substack{v \in H^1(L \T), \\ \norm{v}_{L^2(L \T)}^2 \leq K, \\ \int_{ L\T }v \, \de x = 0 }}  \left\{ \frac{\sigma}{p L^{\frac{p}{2}-1}} \int_{L \T} \! |v|^p \de x  - \gamma \int_{L \T} \! | \partial_x v|^2 \de x - \gamma \alpha \int_{L \T} \! |v|^2 \de x \right\}. \nonumber
	\end{align*}
	Furthermore, define for $K > 0$
	\[
		A_{\gamma, \alpha}(K,L,p,\sigma) _+ \coloneqq \max(A_{\gamma, \alpha}(K,L,p,\sigma), 0)
	\]
	and for $K \leq 0$
	\[
		A_{\gamma, \alpha}(K,L,p,\sigma) _+ \coloneqq 0.
	\]
	\begin{lemma}\label{lem:A_gamma}
		Let $2 < p <6$ and $\alpha, \sigma, \gamma, L, K> 0$. Then,
		\begin{equation} \label{Arescale}
			A_{\gamma, \alpha} (K,L, p, \sigma) = K \Bigg\{ \mleft(\frac{K^{\frac{p}{2}-1} \sigma}{L^{\frac{p}{2}-1}}\mright)^{\frac{4}{6 - p}} A_0^\gamma - \gamma \alpha \Bigg\},
		\end{equation}
		where
		\begin{equation*}
			A_0^\gamma \coloneqq \sup_{v \in H^1(\R), \, \norm{v}_{L^2(\R)}^2 = 1} \left\{ \frac{1}{p} \int_{\R} |v|^p \, \de x  - \gamma \int_{\R} | \partial_x v|^2 \, \de x \right\}.
		\end{equation*}
		Let $A_0 \coloneqq A_0^{\gamma=1/2}$, which has an explicit formula, see \eqref{eq:A_0}. Then
		\begin{equation}\label{eq:A_0^gamma}
			A_0^\gamma = (2\gamma)^{-\frac{p-2}{6-p}} A_0 \in (0,\infty).
		\end{equation}
		Furthermore, 
		\begin{equation}\label{AA0}
			B_{\gamma, \alpha, L\T}(K,L,p, \sigma) \leq B_{\gamma, \alpha, \R}(K,L,p, \sigma) = A_{\gamma, \alpha} (K,L, p, \sigma)_+.
		\end{equation}
		Finally,
		\begin{align}\label{ALip}
			&\abs{A_{\gamma, \alpha}(K_1, L ,p ,\sigma)_+ - A_{\gamma, \alpha}(K_2, L ,p ,\sigma)_+} 
			\nonumber
			\\
			&\quad \leq 
			\frac{p+2}{6-p} \left( \frac{\sigma}{L^{\frac{p}{2}-1}} \right)^{\frac{4}{6-p}} A_0^\gamma \max(K_1, K_2)^{\frac{2p-4}{6-p}} \abs{K_1 - K_2}
		\end{align}
		for any $K_1, K_2 \geq 0$.
	\end{lemma}
	\begin{proof}
		The identity \eqref{Arescale} is obtained by the following scaling argument. Let $u \in H^1(\R)$ with $\norm{u}_{L^2(\R)}^2 = K$, and let
		\[
			v(x) \coloneqq \mu u ( \nu x )
		\]
		with $\mu = \left(\frac{\sigma K^2}{L^{\frac{p}{2} - 1}}\right)^{- \frac{1}{6-p}}$ and $\nu = \left(\frac{\sigma K^{\frac{p}{2}-1}}{L^{\frac{p}{2} - 1}}\right)^{- \frac{2}{6-p}}$, so that $v$ has unit mass. Then
		\begin{equation*}
			\frac{\sigma}{p L^{\frac{p}{2}-1}} \int_{\R} |u|^p \, \de x  - \gamma \int_{\R} | \partial_x u|^2 \, \de x
			=
			\left( \frac{\sigma}{L^{\frac{p}{2}-1}}\right)^{\frac{4}{6-p}}K^{\frac{p+2}{6-p}}  \left\{ \frac{1}{p} \int_{\R} |v|^p \, \de x  - \gamma \int_{\R} | \partial_x v|^2 \, \de x \right\}.
		\end{equation*}
		Since this change of variables is invertible, taking suprema in both directions proves \eqref{Arescale}.
		
		To show \eqref{eq:A_0^gamma}, we use the scaling
		\[
			T_a v(x) \coloneqq a^{\frac{1}{2}} v(ax).
		\]
		Then, we obtain with $a = (2\gamma)^{-\frac{2}{6-p}}$
		\[
			\frac{1}{p} \int_{\R} |T_av|^p \, \de x - \gamma \int_{\R} |\partial_x T_a v|^2 \, \de x  
			=
			(2\gamma)^{-\frac{p-2}{6-p}} \left( \frac{1}{p}  \int_{\R} |v|^p \, \de x  - \frac{1}{2} \int_{\R} |\partial_x v|^2 \, \de x  \right).
		\]
		Taking the supremum over all $v \in H^1(\R)$ with $\norm{v}_{L^2(\R)} = 1$ gives
		\[
			A_0^\gamma =(2\gamma)^{-\frac{p-2}{6-p}} A_0.
		\]
		Finally, by \eqref{eq:A_0}, we know that $A_0 \in (0,\infty)$. This shows \eqref{eq:A_0^gamma}.
		
		To show \eqref{AA0}, we first note that 
		\begin{align}\label{eq:BeqA}
			B_{\gamma, \alpha, \R}(K,L,p, \sigma) 
			&= 
			\sup_{0 \leq m \leq K} \! \sup_{\substack{u \in H^1(\R) \\ \norm{u}_{L^2(\R)}^2 = m}} \! \! \!\left\{ \frac{\sigma}{p L^{\frac{p}{2}-1}} \int_{\R} |u|^p \, \de x  - \gamma \! \int_{\R} | \partial_x u|^2 \, \de x - \gamma \alpha \! \int_{\R} |u|^2 \, \de x \right\}
			\nonumber
			\\
			&=
			\sup_{0 \leq m \leq K} A_{\gamma, \alpha} (m,L, p, \sigma).
		\end{align}
		By \eqref{Arescale}, we know that
		\[
			A_{\gamma, \alpha} (m,L, p, \sigma)
			=
			c m^{\frac{p+2}{6-p}} - \gamma \alpha m,
			\qquad \text{where } c = \mleft(\frac{ \sigma}{L^{\frac{p}{2}-1}}\mright)^{\frac{4}{6 - p}}A_0^\gamma > 0.
		\]
		Hence, $m \mapsto A_{\gamma, \alpha} (m,L, p, \sigma)$ has exactly two zeros, namely $0$ and
		\[
			m_0 = \left( \frac{\gamma \alpha}{c} \right)^{\frac{6-p}{2(p-2)}}.
		\]
		Furthermore, we have
		\[
			A_{\gamma, \alpha} (m,L, p, \sigma) < 0 \qquad \text{for } 0< m < m_0,
		\]
		and
		\[
			A_{\gamma, \alpha}' (m,L, p, \sigma) 
			=
			\frac{p+2}{6-p} c m^{\frac{2(p-2)}{6-p}} - \gamma \alpha,\qquad
			A_{\gamma, \alpha}'' (m,L, p, \sigma) 
			=
			\frac{2(p^2-4)}{(6-p)^2}  c m^{\frac{3p-10}{6-p}}.
		\]
		Then, $A_{\gamma, \alpha}'' > 0$ on $(0,\infty)$, and thus $A_{\gamma, \alpha}'$ is increasing, and at $m = m_0$,
		\[
			A_{\gamma, \alpha}' (m_0,L, p, \sigma) 
			=
			\left( \frac{p+2}{6-p} - 1 \right) \gamma \alpha > 0.
		\]
		Hence, $A_{\gamma, \alpha}$ is strictly increasing on $[m_0, \infty)$. Therefore,
		\begin{equation}\label{eq:equalA}
			\sup_{0 \leq m \leq K} A_{\gamma, \alpha} (m,L, p, \sigma) = A_{\gamma, \alpha} (K,L, p, \sigma)_+.
		\end{equation}
		Combining \eqref{eq:BeqA} with \eqref{eq:equalA}, we obtain the equality in \eqref{AA0}. For the inequality, let $u \in H^1(L\T)$ be such that $m \coloneqq \norm{u}_{L^2(L \T)}^2 \leq K$ and $\int_{ L\T } u \, \de x = 0$. Then, by \eqref{GNSMZ} we obtain
		\[
			\norm{u}_{L^p(L\T)}^p \leq C_{\mathrm{GNS}} m^{\frac{p+2}{4}} \norm{\partial_x u}_{L^2(L\T)}^{\frac{p-2}{2}},
		\]
		and hence
		\begin{align*}
			&\frac{\sigma}{p L^{\frac{p}{2}-1}} \int_{L\T} |u|^p \, \de x  - \gamma \int_{L\T} | \partial_x u|^2 \, \de x - \gamma \alpha \int_{L\T} |u|^2 \, \de x
			\\
			&\quad\leq
			\frac{\sigma C_{\mathrm{GNS}} }{p L^{\frac{p}{2}-1}} m^{\frac{p+2}{4}} \norm{\partial_x u}_{L^2(L\T)}^{\frac{p-2}{2}}  - \gamma  \norm{\partial_x u}_{L^2(L\T)}^2 - \gamma \alpha m.
		\end{align*}
		Writing the right hand side as
		\[
			f(s) \coloneqq a s^{\frac{p-2}{4}} - \gamma s - \gamma \alpha m, \qquad \text{where } a \coloneqq \frac{\sigma C_{\mathrm{GNS}} }{p L^{\frac{p}{2}-1}} m^{\frac{p+2}{4}} \quad \text{and} \quad s \coloneqq  \norm{\partial_x u}_{L^2(L\T)}^2 \geq 0,
		\]
		a direct calculation shows that $f$ attains its global maximum at $s_* = \left( \frac{a(p-2)}{4\gamma} \right)^{\frac{4}{6-p}}$ with
		\[
			f(s) \leq f(s_*) = A_{\gamma, \alpha} (m,L, p, \sigma),
		\]
		where we used the explicit formulas \eqref{Arescale} and \eqref{eq:A_0^gamma} for the equality. Taking the supremum over all such $u$, and using \eqref{eq:equalA}, we obtain
		\begin{equation*}
			B_{\gamma, \alpha, L\T}(K,L,p, \sigma) \leq A_{\gamma, \alpha} (K,L, p, \sigma)_+.
		\end{equation*}
		To prove \eqref{ALip}, we can assume without loss of generality that $K_1 > K_2$. If $K_1 \leq m_0$, where $m_0$ is the positive zero of $A_{\gamma, \alpha}$, then there is nothing to show. Hence, we can also assume $K_1 \geq m_0$. Then, if $K_2 \geq m_0$ we have that
		\begin{align*}
			&\abs{A_{\gamma, \alpha}(K_1, L ,p ,\sigma)_+ - A_{\gamma, \alpha}(K_2, L ,p ,\sigma)_+} 
			\\
			&\quad=
			K_1 \Bigg\{ \mleft(\frac{K_1^{\frac{p}{2}-1} \sigma}{L^{\frac{p}{2}-1}}\mright)^{\frac{4}{6 - p}} A_0^\gamma - \gamma \alpha \Bigg\}
			-
			K_2 \Bigg\{ \mleft(\frac{K_2^{\frac{p}{2}-1} \sigma}{L^{\frac{p}{2}-1}}\mright)^{\frac{4}{6 - p}} A_0^\gamma - \gamma \alpha \Bigg\}
			\\
			&\quad=
			\mleft(\frac{\sigma}{L^{\frac{p}{2}-1}}\mright)^{\frac{4}{6 - p}} A_0^\gamma \left( K_1^{\frac{p+2}{6-p}} - K_2^{\frac{p+2}{6-p}} \right) - \gamma \alpha (K_1 - K_2)
			\\
			&\quad\leq
			\frac{p+2}{6-p}
			\mleft(\frac{\sigma}{L^{\frac{p}{2}-1}}\mright)^{\frac{4}{6 - p}}
			A_0^\gamma
			(K_1 - K_2)K_1^{\frac{2p-4}{6-p}},
		\end{align*}
		where we used that for $a > b > 0$ and $q >1$
		\[
			a^q - b^q = q \int_b^a x^{q-1} \, \de x \leq q (a-b) a^{q-1}.
		\]
		If $K_2 < m_0$, then  by the previous case
		\begin{align*}
			\abs{A_{\gamma, \alpha}(K_1, L ,p ,\sigma)_+ - A_{\gamma, \alpha}(K_2, L ,p ,\sigma)_+} 
			&=
			A_{\gamma, \alpha}(K_1, L ,p ,\sigma)_+
			\\
			&=	
			A_{\gamma, \alpha}(K_1, L ,p ,\sigma)_+ - A_{\gamma, \alpha}(m_0, L ,p ,\sigma)_+
			\\
			&\leq
			\frac{p+2}{6-p}
			\mleft(\frac{\sigma}{L^{\frac{p}{2}-1}}\mright)^{\frac{4}{6 - p}}
			A_0^\gamma
			(K_1 - m_0)K_1^{\frac{2p-4}{6-p}}
			\\
			&\leq
			\frac{p+2}{6-p}
			\mleft(\frac{\sigma}{L^{\frac{p}{2}-1}}\mright)^{\frac{4}{6 - p}}
			A_0^\gamma
			(K_1 - K_2)K_1^{\frac{2p-4}{6-p}},
		\end{align*}
		which completes the proof of \eqref{ALip}.
	\end{proof}
	We remark that the same scaling argument also gives
	\begin{equation}\label{eq:Agam0}
		A_{\gamma, 0} (K,L, p, \sigma) = K \mleft(\frac{K^{\frac{p}{2}-1} \sigma}{L^{\frac{p}{2}-1}}\mright)^{\frac{4}{6 - p}} A_0^\gamma.
	\end{equation}
	Next, let
	\[
		x_0(\sigma) \coloneqq \left( \frac{\alpha}{2 A_0 \sigma^{\frac{4}{6-p}}}\right)^{\frac{6-p}{2(p-2)}},
	\]
	and for $0<\gamma \leq 1/2$ and $m_0 > x_0(\sigma)$ let $Q_{\gamma,L} \in H^1(\R)$ be the unique positive, even and exponentially decaying maximiser of 
	\[
		A_{\gamma,\alpha}(Lm_0, L, p, \sigma),
	\]
	whose existence and explicit formula are given by \Cref{cor:Q}.
	\begin{lemma}[Stability of optimisers of $E_{\gamma}$]\label{lem:stabE}
		Let $2 < p <6$, $\gamma = \frac{1-\eps}{2}$, $0< \eps < \frac{1}{2}$, and let $L,\alpha, \sigma > 0$ and $m_0 > x_0(\sigma)$. Then, there exists $\eta_0 = \eta_0(m_0,p,\alpha, \sigma) > 0$ such that for all $0 < \eta < \eta_0$ there exists $e(\eta)>0$, with $e(\eta) \to 0$ as $\eta \to 0$, such that
		\[
			\inf_{x \in \R, \theta \in [0,2\pi)} \smallnorm{u - e^{i \theta} Q_{\gamma,L}(\cdot-x)}_{H^1(\R)}^2 < e(\eta) L
		\]
		for all $u \in H^1(\R)$ satisfying
		\[
			\abs{M(u) - Lm_0 } < \eta L \qquad \text{and} \qquad A_{\gamma,\alpha}(Lm_0, L, p, \sigma) - \eta L < E_{\gamma}(u).
		\]

	\end{lemma}
	\begin{proof}
		Let $u \in H^1(\R)$ satisfy the assumptions of the lemma.
		\textbf{Step 1:} Normalisation. Set 
		\[
			b_0 \coloneqq (\sigma m_0^{p/2-1})^{\frac{2}{6-p}} \qquad \text{and} \qquad
			c_0
			\coloneqq
			(L m_0b_0)^{\frac{1}{2}},
		\]
		and define
		\[
			v(x) \coloneqq c_0^{-1} u(b_0^{-1}x).
		\]
		Then
		\[
			M(v) = (L m_0)^{-1} M(u),
		\]
		and hence
		\begin{equation}\label{eq:rescaledMass}
			|M(v)-1| < \frac{\eta}{m_0} = C_1 \eta,
		\end{equation}
		with $C_1 = m_0^{-1}$.
		Defining the functional
		\[
			\mathcal{F}_{\overline{\gamma}} (v) \coloneqq \frac{1}{p} \int_\R |v|^p \, \de x - \overline{\gamma} \int_{\R} |\partial_x v|^2 \, \de x
		\]
		for $\overline{\gamma}>0$, a direct computation shows
		\begin{equation}\label{eq:rescaledEnergy}
			E_{\gamma}(u) = Lm_0 \mleft( b_0^2 \mathcal{F}_\gamma(v) - \gamma \alpha M(v)\mright).
		\end{equation}
		Furthermore, by \eqref{Arescale}, we have
		\begin{equation}\label{eq:Agamma}
			A_{\gamma,\alpha}(Lm_0,L,p,\sigma) = L m_0\mleft( b_0^2 A
			_0^\gamma - \gamma \alpha \mright).
		\end{equation}
		Thus, the assumption 
		\[
			A_{\gamma,\alpha}(Lm_0, L, p, \sigma) - \eta L < E_{\gamma}(u)
		\]
		together with \eqref{eq:rescaledEnergy} and \eqref{eq:Agamma} yields
		\[
			L m_0\mleft( b_0^2 A_0^\gamma - \gamma \alpha \mright)
			- \eta L
			<
			Lm_0 \mleft( b_0^2 \mathcal{F}_\gamma(v) - \gamma \alpha M(v)\mright).
		\]
		Dividing by $L$ and rearranging we obtain
		\[
			m_0 b_0^2 \mleft( A_0^\gamma - \mathcal{F}_\gamma(v) \mright) 
			<
			\eta + \gamma \alpha m_0 |1 - M(v)|.
		\]
		Hence, using \eqref{eq:rescaledMass}, we obtain
		\begin{equation}\label{eq:rescaledEnergyInequality}
			A_0^\gamma - \mathcal{F}_\gamma(v) < C_2 \eta,
		\end{equation}
		where $C_2 = C_2(m_0, p, \alpha, \sigma, \gamma) = (m_0b_0^2)^{-1}(1 + \gamma \alpha)$.
		
		\textbf{Step 2:} Removing the $\gamma$ dependence. Define for $a>0$
		\[
			T_{a} u (x) \coloneqq a^{\frac{1}{2}} u(ax)
		\]
		and set
		\[
			w \coloneqq T_{a_\gamma}^{-1} v \qquad \text{with }  a_\gamma = (2\gamma)^{-\frac{2}{6-p}}.
		\]
		By \eqref{eq:rescaledMass}, we then have
		\begin{equation}\label{eq:rescaledMass2}
			|M(w)-1| < C_1 \eta,
		\end{equation}
		and a direct computation shows that
		\begin{equation}\label{eq:rescaledF}
			\mathcal{F}_\gamma(v) = a_\gamma^{\frac{p}{2}-1}\mathcal{F}_{1/2}(w).
		\end{equation}
		Combining \eqref{eq:rescaledEnergyInequality} and \eqref{eq:rescaledF} with \eqref{eq:A_0^gamma}, we obtain
		\begin{equation*}
			a_\gamma^{\frac{p}{2}-1}A_0 - C_2 \eta < a_\gamma^{\frac{p}{2}-1}\mathcal{F}_{1/2}(w),
		\end{equation*}
		and hence
		\begin{equation}\label{eq:rescaledEnergyInequality2}
			A_0 - C_3 \eta < \mathcal{F}_{1/2}(w),
		\end{equation}
		for $C_3 = C_3(m_0, p, \alpha, \sigma, \gamma) = C_2 (a_\gamma)^{1-\frac{p}{2}}$.
		
		\textbf{Step 3:} Stability in the normalised setting.
		We claim that for every $\delta > 0$ there exists $\rho(\delta)>0$ such that if $w \in H^1(\R)$ satisfies
		\[
			|M(w) - 1| < \rho(\delta) \qquad \text{and} \qquad A_0 - \rho(\delta) < \mathcal{F}_{1/2}(w),
		\]
		then
		\[
			\inf_{x \in \R, \theta \in [0,2\pi)} \smallnorm{w - e^{i \theta} Q_{p}(\cdot-x)}_{H^1(\R)}^2 < \delta,
		\]
		where $Q_p \in H^1(\R)$ is the unique positive, even and exponentially decaying maximiser of $A_0$, see \Cref{rem:Q_p}. Assume for sake of contradiction that this claim is false. Then, there exists $\delta_0 > 0$ and $w_n \in H^1(\R)$ such that 
		\[
			M(w_n) \to 1 \qquad \text{and} \qquad \liminf_{n \to \infty} \mathcal{F}_{1/2}(w_n) \geq A_0
		\]
		but
		\begin{equation}\label{eq:stabContrad}
			\inf_{x \in \R, \theta \in [0,2\pi)} \smallnorm{w_n - e^{i \theta} Q_{p}(\cdot-x)}_{H^1(\R)}^2 \geq \delta_0 \qquad \text{for all } n.
		\end{equation}
		By \eqref{eq:Agam0}, we have that
		\[
			\mathcal{E}(m) \coloneqq \sup_{v \in H^1(\R), M(v)=m} \mathcal{F}_{1/2}(v)
			=
			A_{\frac{1}{2},0}(m,1,p,1) 
			=
			m^{\frac{p+2}{6-p}}A_0
		\]
		is continuous at $m=1$, and hence
		\[
			\limsup_{n \to \infty} \mathcal{F}_{1/2}(w_n) \leq \limsup_{n \to \infty} \mathcal{E}(M(w_n)) = A_0.
		\]
		Thus,
		\[
			M(w_n) \to 1 \qquad \text{and} \qquad \lim_{n \to \infty} \mathcal{F}_{1/2}(w_n) = A_0.
		\]
		Hence, by combining Proposition 8.3.6 in \cite{Cazenave} with \Cref{rem:Q_p}, we conclude that there exist a subsequence $(w_{n_k})_{k \in \N}$, a family $(x_k)_{k \in \N} \subseteq \R$, $\theta_0 \in [0,2\pi)$, and $x_0 \in \R$ such that 
		\[
			w_{n_k}(\cdot - x_{k}) \to e^{i \theta_0} Q_p(\cdot - x_0)
		\]
		in $H^1(\R)$ as $k \to \infty$, which contradicts \eqref{eq:stabContrad}.
		Applying this claim to the function $w$ obtained in Step 2, and using \eqref{eq:rescaledMass2} and \eqref{eq:rescaledEnergyInequality2}, we obtain for sufficiently small $\eta_0 = \eta_0(m_0,p,\alpha, \sigma)$ and all $0 < \eta < \eta_0$, that
		\begin{equation}\label{eq:wcloseQ}
			\inf_{x \in \R, \theta \in [0,2\pi)} \smallnorm{w - e^{i \theta} Q_{p}(\cdot-x)}_{H^1(\R)}^2 
			<
			\widetilde{e}(\eta)
		\end{equation}
		for some function $\widetilde{e}(\eta) \to 0$ as $\eta \to 0$.
		
		\textbf{Step 4:} Returning to the original setting. Recall that $v = T_{a_\gamma}w$ and let $Q_{\gamma,p} = T_{a_\gamma} Q_p$. Since $T_{a_\gamma}$ is a bounded isomorphism of $H^1(\R)$, \eqref{eq:wcloseQ} implies
		\begin{equation}\label{eq:vcloseQ}
			\inf_{x \in \R, \theta \in [0,2\pi)} \smallnorm{v - e^{i \theta} Q_{\gamma,p}(\cdot-x)}_{H^1(\R)}^2 
			<
			C(\gamma,p)\widetilde{e}(\eta).
		\end{equation}
		Undoing the two changes of variables, namely $u(x) = c_0v(b_0x)$ and
		\[
			Q_{\gamma,L}(x) = c_0 Q_{\gamma,p}(b_0 x),
		\]
		we obtain for $x_0 \in \R$ and $\theta_0 \in [0,2\pi)$,
		\[
			\smallnorm{u - e^{i \theta_0} Q_{\gamma,L}(\cdot-x_0/b_0)}_{L^2(\R)}^2 
			=
			Lm_0 \smallnorm{v - e^{i \theta_0} Q_{\gamma,p}(\cdot-x_0)}_{L^2(\R)}^2,
		\]
		and
		\[
			\smallnorm{\partial_x (u - e^{i \theta_0} Q_{\gamma,L}(\cdot-x_0/b_0))}_{L^2(\R)}^2 
			=
			Lm_0b_0^2 \ \smallnorm{\partial_x(v - e^{i \theta_0} Q_{\gamma,p}(\cdot-x_0))}_{L^2(\R)}^2.
		\]
		Therefore, using \eqref{eq:vcloseQ}
		\begin{align*}
			&\inf_{x \in \R, \theta \in [0,2\pi)} \smallnorm{u - e^{i \theta} Q_{\gamma,L}(\cdot-x)}_{H^1(\R)}^2 
			\\
			&\qquad\leq
			C'(m_0,\sigma,p,\gamma)
			L
			\inf_{x \in \R, \theta \in [0,2\pi)} \smallnorm{v - e^{i \theta} Q_{\gamma,p}(\cdot-x)}_{H^1(\R)}^2 
			\\
			&\qquad<
			e(\eta)L,
		\end{align*}
		where $e(\eta)\coloneqq C'C\widetilde{e}(\eta) \to 0$ as $\eta \to 0$. Since $\gamma = \frac{1-\e}{2} \in (1/4, 1/2)$, the constants above are uniform in $\eps \in (0, 1/2)$. Thus $e(\eta)$ can be chosen independently of $\e$. This concludes the proof.
	\end{proof}

	\newpage

	\section{Upper bound for the partition function}
		\label{SEC:upper}
		In this section we prove an upper bound for the partition function 
		\[
			\widetilde{Z}_{L,\sigma,\alpha,\widetilde{\alpha}} \coloneqq \mathbb{E}_{\mu_L^{\widetilde{\alpha}}}\mleft[\exp(\left( \frac{\sigma}{p L^{\frac{p}{2} - 1}} \int_{L \T} \normalabs{u}^p \, \de x + \frac{\widetilde{\alpha} - \alpha}{2} \int_{L \T} \normalabs{u}^2 \, \de x \right) \mathbbm{1}_{\{M(u) \leq KL\}} )\mright],
		\]
		see \eqref{upper}, where $\widetilde{\alpha} \geq \alpha$ is a fixed parameter. In the subcritical regime we will later choose $\widetilde{\alpha} = \alpha$, while in the supercritical regime we will choose $\widetilde{\alpha} = x_{\max}(\sigma)^{-2}$ with $x_{\max}(\sigma)$ defined in \Cref{prop:Maximiser}.
		
		The parameter $\widetilde{\alpha}$ is introduced in order to separate the Gaussian background $\mu_L^{\widetilde{\alpha}}$ from the part of the measure which may concentrate on a soliton. After changing the Gaussian reference measure from $\mu_L^\alpha$ to $\mu_L^{\widetilde{\alpha}}$, one obtains the additional mass term
		\[
			\frac{\widetilde{\alpha} - \alpha}{2} \int_{L \T} \normalabs{u}^2 \, \de x.
		\]
		We will start in \Cref{subsec:pathwise_upper} by applying the Bou\'e-Dupuis formula to $\log \widetilde{Z}_{L,\sigma,\alpha,\widetilde{\alpha}}$ and analysing almost optimisers. The key step in the upper bound is to decompose an almost optimiser of this variational problem into a localised component and a remaining component, see \Cref{rem:dec_ELM<}. The localised component is estimated by the variational problem $A_{\gamma,\alpha}$, whose optimisers are solitons, while the remaining component is reinserted into another use of the Bou\'e-Dupuis variational formula.
		
		After this decomposition, the leading order contribution is reduced to a one-dimensional optimisation problem 
		\[
			\widetilde{\mathscr{F}}(x) = H(K-x) + R(x),
		\]
		where  $Lx$ represents the mass of the Gaussian background radiation, and $L(K-x)$ the mass available for the soliton. The analysis of this function $\widetilde{\mathscr{F}}$ is carried out in \Cref{SUBSEC:computing-widetilde{alpha}}. 
		
		Throughout \Cref{SEC:upper}, we fix $\widetilde{\alpha} \geq \alpha$.
		Let $(\beta_n)_{n \in \Z}$ be i.i.d.~standard complex-valued Brownian motions and define for $0 \leq t \leq 1$ and $x \in L\T$ the cylindrical Brownian motion with Hilbert space $H^1_{\widetilde{\alpha}}(L\T)$ by
		\begin{equation}\label{def:X_L(t)}
			X_{L}^{\widetilde{\alpha}}(t,x) \coloneqq \sum_{n \in \Z} \frac{\beta_n(t)}{\sqrt{\widetilde{\alpha} + \lambda_n^2}} e_n(x).
		\end{equation}
		Then,
		\[
			\Law(X_L^{\widetilde{\alpha}}(1)) = \mu_L^{\widetilde{\alpha}}.
		\]
		We will simply write $X_L = X^{\widetilde{\alpha}}_L(1)$.  Let $\mathbb{H}^1_a$ denote the space of all stochastic processes $V \colon [0,1] \to H^1_{\widetilde{\alpha}}(L\T)$ which are progressively measurable with respect to the natural filtration generated by $(X_L^{\widetilde{\alpha}}(t))_{t \in [0,1]}$, such that $V(0) = 0$ and
		\[
			\E{\int_0^1 \smallnorm{\dot{V}(t)}^2_{H^1_{\widetilde{\alpha}}(L\T)} \, \de t} < \infty.
		\]
		We always write $V(1)$ for their terminal value.
		
		Let
		\begin{align*}
			G(X,V) &\coloneqq \left( \frac{\sigma}{p L^{\frac{p}{2} - 1}} \int_{L \T} \normalabs{X + V(1)}^p \, \de x + \frac{\widetilde{\alpha} - \alpha}{2} \int_{L \T} \normalabs{X+ V(1)}^2 \, \de x \right) \mathbbm{1}_{\{M(X+V(1)) \leq KL\}} 
			\\
			&\qquad - \frac{1}{2} \int_{0}^{1} \smallnorm{\dot{V}(t)}_{H^1_{\widetilde{\alpha}}(L\T)}^2 \, \de t.
		\end{align*}
		The functional defining $\log \widetilde{Z}_{L,\sigma,\alpha,\widetilde{\alpha}}$ satisfies the hypotheses of \Cref{prop:BD} by \Cref{lem:BD-applicability}. Hence, we may choose $V_L \in \mathbb{H}^1_a$ such that
		\begin{equation}\label{almostopt}
			\log \widetilde{Z}_{L,\sigma,\alpha,\widetilde{\alpha}} - e^{-L} \leq \E{G(X_L, V_L)} \leq \log \widetilde{Z}_{L,\sigma,\alpha,\widetilde{\alpha}}.
		\end{equation}
		Let
		\begin{align*}
			I(X,V) &\coloneqq \left( \frac{(1+ \overline{\delta})\sigma}{p L^{\frac{p}{2}-1}} \norm{V(1)}_{L^p}^p + \frac{\widetilde{\alpha} - \alpha}{2} \norm{X + V(1)}_{L^2}^2  \right) \mathbbm{1}_{\{M(X+V(1)) \leq KL\}} \\
			& \qquad- \frac{1}{2} \smallnorm{\dot{V}}_{L_t^2([0,1]; H^1_{\widetilde{\alpha}})}^2.
		\end{align*}
		By \Cref{lem:elementary_ineq}, we have
		\[
			\frac{\sigma}{p L^{\frac{p}{2} - 1}} \int_{L \T} \normalabs{X_L + V_L(1)}^p \, \de x 
			\leq  \frac{(1 + \overline{\delta})\sigma}{p L^{\frac{p}{2} - 1}} \int_{L \T} \normalabs{V_L(1)}^p \, \de x + \frac{\sigma}{pL^{\frac{p}{2}-1}} C_{\overline{\delta}} \int_{L \T} \normalabs{X_L}^p \, \de x.
		\]
		Hence, using that $\mathbb{E} \int_{L\T} \normalabs{X_L}^p \, \de x = \int_{L\T} \mathbb{E} \normalabs{X_L}^p \, \de x \sim_{p, \widetilde{\alpha}} L$, we get
		\begin{equation}\label{Gbd}
			G(X_L,V_L)
			\leq
			I(X_L,V_L) + B(X_L, L, p, \overline{\delta}, \sigma, \widetilde{\alpha})
		\end{equation}
		with
		\[
			\E{B(X_L, L, p, \overline{\delta}, \sigma, \widetilde{\alpha})} \leq C(p, \overline{\delta}, \widetilde{\alpha}) \sigma L^{2 - \frac{p}{2}}.
		\]

		\subsection{Pathwise bounds}\label{subsec:pathwise_upper}
		
		We fix $\sigma>0$, $K > 1/\sqrt{\alpha} $ and $0 < \e, \overline{\delta} < 1$. We keep $\e$ and $\overline{\delta}$ free for now and choose them later. In this section we want to bound $I(X_L,V_L)$ pathwise. 
		The pathwise localisation and decomposition arguments in \Cref{LEM:part0,LEM:part1,LEM:part2,LEM:Wdrift,lem:propW,LEM:Uprops} and \Cref{PROP:part3} are closely related to Sections~4.2 and 4.3 of \cite{FOOT}. The choice of the cutoff scales in the proof of \Cref{PROP:UPPER} draws on the argument in Proposition~4.12 from \cite{FOOT}. These arguments require substantial modifications in the present setting.
		
		First, we split
		\[
			I(X_L,V_L) = I(X_L,V_L) \mathbbm{1}_{\{\norm{X_L}_{L^2}^2 < KL\}} + I(X_L,V_L) \mathbbm{1}_{\{\norm{X_L}_{L^2}^2 \geq KL\}}.
		\]
		The following lemma estimates the second term.
		\begin{lemma}\label{LEM:part0}
			There exists a non-negative random variable 
			\[
				B_0 = B_0(X_L,K, L, p, \overline{\delta}, \sigma, \e, \alpha, \widetilde{\alpha})
			\]
			such that
			\[
				 I(X_L,V_L) \mathbbm{1}_{\{\norm{X_L}_{L^2}^2 \geq KL\}}
				 \leq 
				 - \frac{1- \e}{2} \smallnorm{\dot{V}_L}_{L_t^2([0,1]; H^1_{\widetilde{\alpha}})}^2
				 \mathbbm{1}_{\{\norm{X_L}_{L^2}^2 \geq KL\}} + B_0
			\]
			and
			\[
				\E{B_0} = o_{K,p, \overline{\delta},\sigma, \e, \alpha, \widetilde{\alpha}}(1)
			\]
			as $L \to \infty$.
		\end{lemma}
		\begin{proof}
			Using that $V_L(0)=0$ and Jensen's inequality we have
			\begin{align*}
				&I(X_L,V_L) \mathbbm{1}_{\{\norm{X_L}_{L^2}^2 \geq KL\}}
				\\
				&\quad\leq 
				- \frac{1- \e}{2} \smallnorm{\dot{V}_L}_{L_t^2([0,1]; H^1_{\widetilde{\alpha}})}^2
				\mathbbm{1}_{\{\norm{X_L}_{L^2}^2 \geq KL\}} 
				+
				\bigg( \frac{(1+ \overline{\delta})\sigma}{p L^{\frac{p}{2}-1}} \norm{V_L(1)}_{L^p}^p 
				\\
				&\qquad\qquad\qquad\quad+ \frac{\widetilde{\alpha} - \alpha}{2} \norm{X_L + V_L(1)}_{L^2}^2 - \frac{\e}{2} \norm{V_L(1)}_{H^1_{\widetilde{\alpha}}}^2 \bigg) \mathbbm{1}_{\{\norm{X_L + V_L(1)}_{L^2}^2 \leq KL \leq \norm{X_L}_{L^2}^2\}}. 
			\end{align*}
			Next, we write
			\begin{align*}
				&\left( \frac{(1+ \overline{\delta})\sigma}{p L^{\frac{p}{2}-1}} \norm{V_L(1)}_{L^p}^p 
				- \frac{\e}{2} \norm{V_L(1)}_{H^1_{\widetilde{\alpha}}}^2 \right) \mathbbm{1}_{\{\norm{X_L + V_L(1)}_{L^2}^2 \leq KL \leq \norm{X_L}_{L^2}^2\}}  
				\\
				&= \!
				\sum_{N \in 2^{\N}} \!\left( \frac{(1+ \overline{\delta})\sigma}{p L^{\frac{p}{2}-1}} \norm{V_L(1)}_{L^p}^p 
				- \frac{\e}{2} \norm{V_L(1)}_{H^1_{\widetilde{\alpha}}}^2 \right)\! \mathbbm{1}_{\{\norm{X_L + V_L(1)}_{L^2}^2 \leq KL \}}  \mathbbm{1}_{\{NKL \leq \norm{X_L}_{L^2}^2 < 2NKL \}}.
			\end{align*}
			Then, on the event $\{ \norm{X_L+V_L(1)}_{L^2}^2 \leq KL\}$ we have
			\[
				\norm{V_L(1)}_{L^2}^2 \leq 2 \norm{X_L + V_L(1)}_{L^2}^2 + 2 \norm{X_L}_{L^2}^2 \leq 2KL + 2 \norm{X_L}_{L^2}^2
			\]
			and restricting further on the event $\{NKL \leq \norm{X_L}_{L^2}^2 < 2NKL \}$ gives
			\begin{equation}\label{L2bdV}
				\norm{V_L(1)}_{L^2}^2 \leq 6NKL.
			\end{equation}
			By the Gagliardo-Nirenberg-Sobolev inequality \eqref{GNS}, Young's inequality and \eqref{L2bdV}
			\begin{align}
				&\frac{(1+ \overline{\delta})\sigma}{p L^{\frac{p}{2}-1}} \norm{V_L(1)}_{L^p}^p 
				\nonumber
				\\
				&\leq
				\frac{(1+ \overline{\delta})^2\sigma}{p L^{\frac{p}{2}-1}}C_{\mathrm{GNS}} \norm{V_L(1)}_{L^2}^{\frac{p+2}{2}} \norm{\partial_x V_L(1)}_{L^2}^{\frac{p-2}{2}} + C_{p, \overline{\delta}}\sigma L^{2-p} \norm{V_L(1)}_{L^2}^p \nonumber
				\\
				&\leq 
				\lambda \norm{\partial_x V_L(1)}_{L^2}^2 + C_p \frac{(1+ \overline{\delta})^{\frac{8}{6-p}}\sigma^{\frac{4}{6-p}}}{L^{\frac{2(p-2)}{6-p}}} \lambda^{-\frac{p-2}{6-p}} \norm{V_L(1)}_{L^2}^{\frac{2(p+2)}{6-p}} + C_{p, \overline{\delta}}\sigma L^{2-p} \norm{V_L(1)}_{L^2}^p
				\label{GNSYoung}
				\\
				&\leq
				\lambda \norm{V_L(1)}_{H^1_{\widetilde{\alpha}}}^2 + C_{K, p, \sigma}\lambda^{-\frac{p-2}{6-p}} N^{\frac{p+2}{6-p}} L + C_{K, p, \overline{\delta},\sigma}N^{\frac{p}{2}}L^{2 - \frac{p}{2}} \nonumber
			\end{align}
			for any $\lambda>0$. Choosing $\lambda = \frac{\e}{2}$ we obtain
			\begin{align*}
				&\sum_{N \in 2^{\N}} \left( \frac{(1+ \overline{\delta})\sigma}{p L^{\frac{p}{2}-1}} \norm{V_L(1)}_{L^p}^p 
				- \frac{\e}{2} \norm{V_L(1)}_{H^1_{\widetilde{\alpha}}}^2 \right) \mathbbm{1}_{\{\norm{X_L + V_L(1)}_{L^2}^2 \leq KL \}}  \mathbbm{1}_{\{NKL \leq \norm{X_L}_{L^2}^2 < 2NKL \}}
				\\
				&
				\qquad
				\leq \sum_{N \in 2^{\N}} \left( C_{K, p, \sigma, \e} N^{\frac{p+2}{6-p}} L + C_{K, p,\overline{\delta},\sigma}N^{\frac{p}{2}}L^{2 - \frac{p}{2}} \right) \mathbbm{1}_{\{NKL \leq \norm{X_L}_{L^2}^2 < 2NKL \}}
				\\
				&
				\qquad
				\eqqcolon \widetilde{B}_0(X_L,K, L, p, \overline{\delta}, \sigma, \e).
			\end{align*}
			Let us define
			\[
				B_0(X_L,K, L, p, \overline{\delta}, \sigma, \e, \alpha, \widetilde{\alpha}) \coloneqq \widetilde{B}_0(X_L,K, L, p, \overline{\delta}, \sigma, \e) + \frac{\widetilde{\alpha} - \alpha}{2} KL\, \mathbbm{1}_{\{\norm{X_L}_{L^2}^2 \geq KL\}}.
			\]
			Then, by \Cref{lem:LargeDeviationEstimate}, using $K > 1/\sqrt{\alpha} \geq 1/\sqrt{\widetilde{\alpha}}$ and \Cref{lem:MassGauss}, we conclude
			\begin{align*}
				&\E{B_0(X_L,K, L, p, \overline{\delta}, \sigma, \e, \alpha, \widetilde{\alpha})}
				\\
				&\qquad\leq 
				\sum_{N \in 2^{\N}} \left( C_{K, p, \sigma, \e} N^{\frac{p+2}{6-p}} L + C_{K, \overline{\delta},\sigma}N^{\frac{p}{2}}L^{2 - \frac{p}{2}} \right) \mathbb{P}(NKL \leq \norm{X_L}_{L^2}^2 < 2NKL) 
				\\
				&\qquad\phantom{\leq a}+ 
				\frac{\widetilde{\alpha} - \alpha}{2}  KL \,  \mathbb{P}( \norm{X_L}_{L^2}^2 \geq KL) 
				\\
				&\qquad
				\leq
				\sum_{N \in 2^{\N}} \left( C_{K, p, \sigma, \e} N^{\frac{p+2}{6-p}} L + C_{K, \overline{\delta},\sigma}N^{\frac{p}{2}}L^{2 - \frac{p}{2}} \right) e^{-C_{K,\widetilde{\alpha}} LN} + 
				\frac{\widetilde{\alpha} - \alpha}{2}  KLe^{-C_{K, \widetilde{\alpha}} L} 
				\\
				&\qquad= 
				o_{K,p, \overline{\delta},\sigma, \e, \alpha, \widetilde{\alpha}}(1)
			\end{align*}
			as $L \to \infty$.
		\end{proof}
		 In view of \Cref{LEM:part0}, we will from now on focus on the event
		\[
			\{ \norm{X_L}_{L^2}^2 < KL\}
		\]
		and split according to the size of $\norm{X_L}_{L^p}^p$
		\begin{align*}
			I(X_L,V_L)  \mathbbm{1}_{\{\norm{X_L}_{L^2}^2 < KL\}}  
			&= 
			I(X_L,V_L) \mathbbm{1}_{\{\norm{X_L}_{L^2}^2 < KL,\, \norm{X_L}_{L^p}^p < \widetilde{K}L\}}
			\\
			&\quad + I(X_L,V_L)  \mathbbm{1}_{\{\norm{X_L}_{L^2}^2 < KL,\, \norm{X_L}_{L^p}^p \geq \widetilde{K}L\}}
		\end{align*}
		where $\widetilde{K}$ is such that $\widetilde{K} > \mathbb{E}{|X_L(0)|^p} + c$ for sufficiently large $L$ and some $c>0$. This is possible in view of \Cref{lem:MassGauss}, since $\mathbb{E}{|X_L(0)|^p}= c_p \left( \mathbb{E} |X_L(0)|^2 \right)^{p/2}$ with $c_p$ independent of $L$. We first estimate the second term. The first term will be treated in the next subsection.
		
		On the event $\{ \norm{X_L + V_L(1)}_{L^2}^2 \leq KL, \norm{X_L}_{L^2}^2 < KL\}$ we have the deterministic bound
		\begin{equation}\label{L2control}
			\norm{V_L(1)}_{L^2}^2 \leq 2 \norm{X_L + V_L(1)}_{L^2}^2 + 2 \norm{X_L}_{L^2}^2  \leq 4KL.
		\end{equation}
		\begin{lemma}\label{LEM:part1}
			There exists a non-negative random variable 
			\[
				B_1 = B_1(X_L,K, \widetilde{K}, L, p, \overline{\delta},\sigma, \e, \alpha, \widetilde{\alpha})
			\]
			such that
			\begin{align*}
			I(X_L,V_L) \mathbbm{1}_{\{\norm{X_L}_{L^2}^2 < KL,\, \norm{X_L}_{L^p}^p \geq \widetilde{K}L\}} 
			&\leq 
			- \frac{1- \e}{2} \smallnorm{\dot{V}_L}_{L_t^2([0,1]; H^1_{\widetilde{\alpha}})}^2
			\mathbbm{1}_{\{\norm{X_L}_{L^2}^2 < KL, \,\norm{X_L}_{L^p}^p \geq \widetilde{K}L\}}  
			\\*
			&\phantom{{}....} + B_1
			\end{align*}
			and
			\[
			\E{B_1}
			=
			o_{K, \widetilde{K}, p, \overline{\delta},\sigma, \e, \alpha, \widetilde{\alpha}}(1)
			\]
			as $L \to \infty$.
		\end{lemma}
		\begin{proof}
			The proof is similar to that of \Cref{LEM:part0}.
			Using that $V_L(0)=0$ and Jensen's inequality we have
			\begin{align*}
				&I(X_L,V_L) \mathbbm{1}_{\{\norm{X_L}_{L^2}^2 < KL, \, \norm{X_L}_{L^p}^p \geq \widetilde{K}L\}}
				\\
				&\leq 
				- \frac{1- \e}{2} \smallnorm{\dot{V}_L}_{L_t^2([0,1]; H^1_{\widetilde{\alpha}})}^2
				\mathbbm{1}_{\{\norm{X_L}_{L^2}^2 < KL, \, \norm{X_L}_{L^p}^p \geq \widetilde{K}L\}}
				\\
				&\phantom{ {} ....} + 
				\left( \frac{(1+ \overline{\delta})\sigma}{p L^{\frac{p}{2}-1}} \norm{V_L(1)}_{L^p}^p + \frac{\widetilde{\alpha} - \alpha}{2} \norm{X_L + V_L(1)}_{L^2}^2 - \frac{\e}{2} \norm{V_L(1)}_{H^1_{\widetilde{\alpha}}}^2 \right) \times
				\\
				&\qquad\quad\times \mathbbm{1}_{\{\norm{X_L + V_L(1)}_{L^2}^2 \leq KL\}} \mathbbm{1}_{\{\norm{X_L}_{L^2}^2 < KL, \, \norm{X_L}_{L^p}^p \geq \widetilde{K}L\}}.
			\end{align*}
			As in \eqref{GNSYoung}, by the Gagliardo-Nirenberg-Sobolev inequality \eqref{GNS}, Young's inequality and \eqref{L2control} with $\lambda = \frac{\e}{2}$ we have
			\begin{align*}
				&\left( \frac{(1+ \overline{\delta})\sigma}{p L^{\frac{p}{2}-1}} \norm{V_L(1)}_{L^p}^p - \frac{\e}{2} \norm{V_L(1)}_{H^1_{\widetilde{\alpha}}}^2 \right) \mathbbm{1}_{\{\norm{X_L + V_L(1)}_{L^2}^2 \leq KL\}} \mathbbm{1}_{\{\norm{X_L}_{L^2}^2 < KL, \, \norm{X_L}_{L^p}^p \geq \widetilde{K}L\}}
				\\
				&\qquad\leq
				\left( C_{K, p, \sigma, \e} L + C_{K, \overline{\delta},\sigma}L^{2 - \frac{p}{2}} \right) \mathbbm{1}_{\{\norm{X_L}_{L^p}^p \geq \widetilde{K}L\}}
				\\
				&\qquad\eqqcolon
				\widetilde{B}_1(X_L,K, \widetilde{K}, L, p, \overline{\delta},\sigma, \varepsilon).
			\end{align*}
			We define
			\begin{align*}
				B_1(X_L,K, \widetilde{K}, L, p, \overline{\delta},\sigma, \e, \alpha, \widetilde{\alpha}) 
				&\coloneqq \widetilde{B}_1(X_L,K, \widetilde{K}, L, p, \overline{\delta},\sigma, \e) 
				+
				\frac{\widetilde{\alpha} - \alpha}{2} KL \,\mathbbm{1}_{\{ \norm{X_L}_{L^p}^p \geq \widetilde{K}L \}}.
			\end{align*}
			Then, by \Cref{lem:LargeDeviationEstimate}, and using that $\widetilde{K} > \mathbb{E}{|X_L(0)|^p} + c$ for sufficiently large $L$ and some $c>0$, we have
			\begin{align*}
					&\E{B_1(X_L,K, \widetilde{K}, L, p, \overline{\delta},\sigma, \e, \alpha, \widetilde{\alpha})} 
					\\
					&\quad\leq
					\left( C_{K, p, \sigma, \e} L + C_{K, \overline{\delta},\sigma}L^{2 - \frac{p}{2}} + \frac{\widetilde{\alpha} - \alpha}{2}KL \right) \mathbb{P}(\norm{X_L}_{L^p}^p \geq \widetilde{K}L)
					\\
					&\quad\leq
					\left( C_{K, p, \sigma, \e} L + C_{K, \overline{\delta},\sigma}L^{2 - \frac{p}{2}} + \frac{\widetilde{\alpha} - \alpha}{2}KL \right)
					e^{-C_{\widetilde{K}, p, \widetilde{\alpha}}L^{\frac{2}{p}}}
					\\
					&\quad=
					o_{K, \widetilde{K}, p, \overline{\delta},\sigma, \e, \alpha, \widetilde{\alpha}}(1)
			\end{align*}
			as $L \to \infty$.
		\end{proof}

		\subsection{Main contribution}
		
		The goal of this section is to control 
		\[
			I(X_L,V_L) \mathbbm{1}_{\{\norm{X_L}_{L^2}^2 < KL, \norm{X_L}_{L^p}^p < \widetilde{K}L\}}.
		\]
		The bound crucially relies on a decomposition of $V_L$, and it requires several preparatory steps.
		
		Let 
		\[
			D_L \coloneqq \{ \norm{X_L}_{L^2}^2 < KL, \norm{X_L}_{L^p}^p < \widetilde{K}L \}
		\]
		and define for $M > 1$
		\[
			E_{L,M} \coloneqq \left\{ M^{-1} L \leq \int_{0}^{1} \smallnorm{\dot{V}_L(t)}_{H^1_{\widetilde{\alpha}}}^2 \, \de t \leq ML \right\}.
		\]
		Note that on this event, by the fact that $V_{L} (0) = 0$ and Jensen's inequality,
		\begin{equation}\label{VL2bd}
			\smallnorm{V_{L}(t)}_{L^2}^2
			\leq  
			\int_0^1 \smallnorm{\dot{V}_{L}(s)}_{L^2}^2 \, \de s
			\leq
			\frac{ML}{\widetilde{\alpha}}.
		\end{equation}
		We will perform a last decomposition
		\[
			I(X_L,V_L) \mathbbm{1}_{D_L} = 	I(X_L,V_L) \mathbbm{1}_{D_L \cap E_{L,M}} + I(X_L,V_L) \mathbbm{1}_{D_L \cap E_{L,M}^{\mathsf{c}}}.
		\]
		The first summand is bounded in \Cref{PROP:part3} while the second one is controlled via the next lemma. In order to control $I(X_L,V_L)$ on $E_{L,M}^{\mathsf{c}}$, we will decompose $E_{L,M}^{\mathsf{c}}$ into the disjoint union of $E_{L,M, >}$ and $E_{L,M, <}$ where
		\begin{align*}
			E_{L,M, >} &\coloneqq \left\{  \int_{0}^{1} \smallnorm{\dot{V}_L(t)}_{H^1_{\widetilde{\alpha}}}^2 \, \de t  > ML \right\},
			\\
			E_{L,M, <} &\coloneqq \left\{  \int_{0}^{1} \smallnorm{\dot{V}_L(t)}_{H^1_{\widetilde{\alpha}}}^2 \, \de t  < M^{-1}L \right\}.
		\end{align*}
		\begin{lemma} \label{LEM:part2}
			There exists $L_0 = L_0(K, p, \overline{\delta}, \sigma, \widetilde{\alpha})> 0 $ such that
			\begin{equation}\label{boundELM>}
				\sup_{L > L_0} \mathbb{P}( E_{L , M, >}) \leq C_{K, p, \sigma, \alpha, \widetilde{\alpha}} M^{-1}.
			\end{equation}
			Furthermore, given $0 < \varepsilon < 1$, there exists $M_0 = M_0(p, \sigma, \e, \widetilde{\alpha}) > 0$ such that for all $M \geq M_0$ and $L \geq L_0$
			\begin{align}
				 I(X_L,V_L) \mathbbm{1}_{D_L \cap E_{L,M}^{\mathsf{c}}}
				 \leq
				 &- 
				 \frac{1- \frac{\e}{2}}{2}
				 \int_{0}^{1} \smallnorm{\dot{V}_L(t)}_{H^1_{\widetilde{\alpha}}}^2 \, \de t \, \mathbbm{1}_{D_L \cap E_{L,M}^{\mathsf{c}}} 
				 \nonumber
				 \\
				 &+
				 \frac{\widetilde{\alpha} - \alpha}{2} \norm{X_L + V_L(1)}_{L^2}^2  \mathbbm{1}_{\{ \norm{X_L+V_L(1)}_{L^2}^2 \leq KL \} \cap D_L \cap E_{L,M}^{\mathsf{c}}} \nonumber
				 \\
				 &+ 
				 \left( C_p \sigma^{\frac{4}{6-p}} \e^{-\frac{p-2}{6-p}} K^{\frac{p+2}{6-p}} L
				 +
				 C_{p, \overline{\delta}}\sigma K^{\frac{p}{2}} L^{2-\frac{p}{2}} \right) \mathbbm{1}_{E_{L,M, >}}. \label{onELMc}
			\end{align}
		\end{lemma}
		\begin{proof}
			We start with the proof of \eqref{boundELM>}. Using \eqref{Gbd} we have
			\begin{equation}\label{boundbyE1E2}
				\log \widetilde{Z}_{L,\sigma,\alpha,\widetilde{\alpha}}
				\leq
				\E{I(X_L, V_L)} + C_{p, \overline{\delta}} \sigma L^{2 - \frac{p}{2}} + e^{-L}
				= E_1 + E_2 + C_{p, \overline{\delta}} \sigma L^{2 - \frac{p}{2}} + e^{-L},
			\end{equation}
			where
			\begin{align*}
				E_1 &\coloneqq \E{ I(X_L,V_L) \mathbbm{1}_{ E_{L,M, >} } },
				\\
				E_2 &\coloneqq \E{ I(X_L,V_L) \mathbbm{1}_{ E_{L,M, >}^{\mathsf{c}} } }.
			\end{align*}
			Then, using that $V_L(0)=0$ and Jensen's inequality, and using the Gagliardo-Nirenberg-Sobolev inequality \eqref{GNS} and Young's inequality as in \eqref{GNSYoung} with $\lambda = \frac{1}{4}$ we obtain
			\begin{align*}
				E_1
				&\leq
				\mathbb{E}\bigg[
				\left( \frac{(1+ \overline{\delta})\sigma}{p L^{\frac{p}{2}-1}} \norm{V_L(1)}_{L^p}^p 
				+ \frac{\widetilde{\alpha} - \alpha}{2} \norm{X_L + V_L(1)}_{L^2}^2  
				-
				\frac{1}{4} \smallnorm{\dot{V}_L}_{L_t^2([0,1]; H^1_{\widetilde{\alpha}})}^2 
				\right)
				\times
				\\
				&\quad\qquad\times
				\mathbbm{1}_{\{M(X_L+V_L(1)) \leq KL\}} 
				\mathbbm{1}_{ E_{L,M, >} }
				\bigg]
				- \frac{ML}{4} \mathbb{P}(E_{L,M, >})
				\\
				&\leq
				\mathbb{E}
				\Bigg[
				\left( 
				\frac{(1+ \overline{\delta})^{\frac{8}{6-p}}\sigma^{\frac{4}{6-p}}}{L^{\frac{2(p-2)}{6-p}}}C_p \norm{V_L(1)}_{L^2}^{\frac{2(p+2)}{6-p}} 
				+
				C_{p, \overline{\delta}}\sigma L^{2-p} \norm{V_L(1)}_{L^2}^p
				+
				\frac{\widetilde{\alpha} - \alpha}{2} KL 
				\right)
				\times
				\\
				&\quad \qquad
				\times
				\mathbbm{1}_{\{M(X_L+V_L(1)) \leq KL\}} 
				\Bigg]
				- \frac{ML}{4} \mathbb{P}(E_{L,M, >}).
			\end{align*}
			Next, we note that on the event $\norm{X_L + V_L(1)}_{L^2}^2 \leq KL$ we have
			\[
				\norm{V_L(1)}_{L^2} \leq \norm{X_L + V_L(1)}_{L^2} + \norm{X_L}_{L^2} \leq \sqrt{KL} + \norm{X_L}_{L^2}
			\]
			and hence for any $q \geq 1$
			\begin{equation}\label{L2boundVL3}
				\norm{V_L(1)}_{L^2}^q \lesssim_q (KL)^{\frac{q}{2}} + \norm{X_L}_{L^2}^q.
			\end{equation}
			Thus, by \eqref{L2boundVL3} and \Cref{lem:boundHs} we have 
			\begin{align*}
				E_1 
				&\leq
				\mathbb{E}\Bigg[
					\frac{C_{p, \sigma} }{L^{\frac{2(p-2)}{6-p}}}\left( (KL)^{\frac{p+2}{6-p}} + \norm{X_L}_{L^2}^{\frac{2(p+2)}{6-p}} \right)
					+
					C_{p, \overline{\delta}, \sigma} L^{2-p}  \left( (KL)^{\frac{p}{2}} + \norm{X_L}_{L^2}^{p} \right)
					\\
					&\qquad\quad+
					\frac{\widetilde{\alpha} - \alpha}{2} KL
				\Bigg]
				- \frac{ML}{4} \mathbb{P}(E_{L,M, >})
				\\
				&\leq
				C_{K, p, \sigma, \alpha, \widetilde{\alpha}} \, L + C_{K, p, \overline{\delta}, \sigma, \widetilde{\alpha}} L^{2 - \frac{p}{2}}
				- \frac{ML}{4} \mathbb{P}(E_{L,M, >}).
			\end{align*}
			In the same way, we can obtain the following bound for $E_2$
			\[
				E_2 \leq C_{K, p, \sigma, \alpha, \widetilde{\alpha}} \, L + C_{K, p, \overline{\delta}, \sigma, \widetilde{\alpha}} L^{2 - \frac{p}{2}}.
			\]
			Combining the bounds for $E_1$ and $E_2$ with \eqref{boundbyE1E2} and recalling that $2 < p < 6$, we obtain for any $L \geq L_0(K, p, \overline{\delta}, \sigma, \widetilde{\alpha})$
			\[
				\mathbb{P}(E_{L,M, >}) + \frac{4}{ML} \log \widetilde{Z}_{L,\sigma,\alpha,\widetilde{\alpha}} 
				\leq \frac{1}{M} C_{K, p, \sigma, \alpha, \widetilde{\alpha}} + \frac{1}{M} C_{K, p, \overline{\delta}, \sigma, \widetilde{\alpha}} L^{1 - \frac{p}{2}} + \frac{4e^{-L}}{ML}
				\leq \frac{1}{M} C_{K, p, \sigma, \alpha, \widetilde{\alpha}} .
			\]
			Since $\log \widetilde{Z}_{L,\sigma,\alpha,\widetilde{\alpha}} \geq \log e^0 = 0$, this concludes the proof of \eqref{boundELM>}.
			
			To prove \eqref{onELMc}, we use \eqref{GNSYoung} with $\lambda = \frac{\e}{4}$, \eqref{L2control} and the fact that $V_L(0) = 0$ together with Jensen's inequality to obtain on $\{ \norm{X_L + V_L(1)}_{L^2}^2 \leq KL, \norm{X_L}_{L^2}^2 < KL\}$ 
			\begin{align*}
				&\frac{(1+ \overline{\delta})\sigma}{p L^{\frac{p}{2}-1}} \norm{V_L(1)}_{L^p}^p 
				\\
				&\quad\leq
				\frac{\e}{4} \norm{\partial_x V_L(1)}_{L^2}^2 
				+
				C_p \frac{(1+ \overline{\delta})^{\frac{8}{6-p}}\sigma^{\frac{4}{6-p}}}{L^{\frac{2(p-2)}{6-p}}} \e^{-\frac{p-2}{6-p}} \norm{V_L(1)}_{L^2}^{\frac{2(p+2)}{6-p}} 
				+
				C_{p, \overline{\delta}}\sigma L^{2-p} \norm{V_L(1)}_{L^2}^p
				\\
				&\quad\leq
				\frac{\e}{4} \smallnorm{\dot{V}_L}_{L_t^2([0,1]; H^1_{\widetilde{\alpha}})}^2
				+
				C_p \frac{\sigma^{\frac{4}{6-p}}}{L^{\frac{2(p-2)}{6-p}}} \e^{-\frac{p-2}{6-p}} (KL)^{\frac{p+2}{6-p}} 
				+
				C_{p, \overline{\delta}}\sigma L^{2-p} (KL)^{\frac{p}{2}}
				\\
				&\quad=
				\frac{\e}{4} \smallnorm{\dot{V}_L}_{L_t^2([0,1]; H^1_{\widetilde{\alpha}})}^2
				+
				C_p \sigma^{\frac{4}{6-p}} \e^{-\frac{p-2}{6-p}} K^{\frac{p+2}{6-p}} L
				+
				C_{p, \overline{\delta}}\sigma K^{\frac{p}{2}} L^{2-\frac{p}{2}}.
			\end{align*}
			This gives the contribution on $E_{L , M , >}$. On $E_{L , M , <}$ we have by the Gagliardo-Nirenberg-Sobolev inequality \eqref{GNS} and by the fact that $V_L(0)=0$ and Jensen's inequality for all $L \geq L_0(\overline{\delta})$
			\begin{align*}
				\frac{(1+ \overline{\delta})\sigma}{p L^{\frac{p}{2}-1}} \norm{V_L(1)}_{L^p}^p 
				&\leq
				\frac{(1+ \overline{\delta})^2\sigma}{p L^{\frac{p}{2}-1}}C_{\mathrm{GNS}} \norm{V_L(1)}_{L^2}^{\frac{p+2}{2}} \norm{\partial_x V_L(1)}_{L^2}^{\frac{p-2}{2}} + C_{p, \overline{\delta}}\sigma L^{2-p} \norm{V_L(1)}_{L^2}^p
				\\
				&\leq
				\left(
				C_{p, \sigma, \widetilde{\alpha}}L^{1 - \frac{p}{2}}
				+
				C_{p, \overline{\delta}, \sigma, \widetilde{\alpha}}  L^{2-p}
				\right)
				\smallnorm{\dot{V}_L}_{L_t^2([0,1]; H^1_{\widetilde{\alpha}})}^{p-2} \smallnorm{\dot{V}_L}_{L_t^2([0,1]; H^1_{\widetilde{\alpha}})}^2
				\\
				&\leq
				C_{p, \sigma, \widetilde{\alpha}} 	
				\left(
				L^{1 - \frac{p}{2}}
				+
				C_{\overline{\delta}}  L^{2-p}
				\right)
				(M^{-1}L)^{\frac{p-2}{2}} \smallnorm{\dot{V}_L}_{L_t^2([0,1]; H^1_{\widetilde{\alpha}})}^2
				\\
				&=
				C_{p, \sigma, \widetilde{\alpha}} 	
				\left(
				1
				+
				C_{\overline{\delta}}  L^{1-\frac{p}{2}}
				\right)
				M^{-\frac{p-2}{2}} \smallnorm{\dot{V}_L}_{L_t^2([0,1]; H^1_{\widetilde{\alpha}})}^2
				\\
				&\leq \frac{\e}{4} \smallnorm{\dot{V}_L}_{L_t^2([0,1]; H^1_{\widetilde{\alpha}})}^2
			\end{align*}
			if we choose $M \geq M_0$ with $M_0 = M_0(p, \sigma, \e, \widetilde{\alpha})$ sufficiently large. 
		\end{proof}
		\begin{remark}
			We only used the $e^{-L}$-almost optimality of $V_L$ in the proof of \eqref{boundELM>}. All the other estimates work for general $V \in \mathbb{H}^1_a$.
		\end{remark}
		Now, we start the decomposition of our almost optimiser $V_L$. To this end, we construct a new drift $W_{L,\delta}$.
		\begin{lemma}\label{LEM:Wdrift}
			Let $0 < \beta < 1$ and $0 < \delta < 1$. Define $W_{L,\delta} \colon [0,1] \times L\T \to \CC$ by
			\begin{equation}\label{Wdef}
				W_{L,\delta} (t,x) \coloneqq \int_0^t \chi_{L, \delta}\mleft( \int_0^s \int_{\R} e^{- \kappa \abs{x-y}} | \dot{V}_L(s',y) |^2 \, \de y \, \de s' \mright) \dot{V}_L(s,x) \, \de s,
			\end{equation}
			where $\kappa \coloneqq L^{-\beta}$ and $\chi_{L, \delta}(y) \coloneqq \chi(\delta^{-1} L^{-1}y)$ where $\chi$ is a smooth function supported on $[-1,2]$, $0 \leq \chi \leq 1$, $\chi \equiv 1$ on $[0,1]$, decreasing on $[1,2]$ and increasing on $[-1,0]$. Then, $W_{L,\delta} \in \mathbb{H}^1_a$. Furthermore, for every $0< \eps < 1$,
			\begin{equation}\label{WbyV}
				\int_0^1 \smallnorm{\dot{W}_{L,\delta}(t)}_{H^1_{\widetilde{\alpha}}}^2 \, \de t \leq \left( 1 + \e + C \widetilde{\alpha}^{-1} \e^{-1} \kappa ^2 \right) \int_0^1 \smallnorm{\dot{V}_{L}(t)}_{H^1_{\widetilde{\alpha}}}^2 \, \de t.
			\end{equation}
		\end{lemma}
		\begin{proof}
			Since $V_L \in \mathbb{H}^1_a$, we can choose a progressively measurable representative of 
            \[
                \dot{V}_L(s) = \lim_{h \downarrow 0} \frac{V_L(s) - V_L(s - h)}{h}.
            \]    
            Then $W_{L,\delta}(t)$ is adapted. Estimate \eqref{WbyV} implies that $\dot{W}_{L,\delta} \in L^2 \mleft( [0,1]; H^1_{\widetilde{\alpha}}(L\T) \mright)$, so $t \mapsto W_{L,\delta}(t)$ has continuous $H^1_{\widetilde{\alpha}}(L\T)$-valued paths. Hence, $W_{L, \delta}$ is progressively measurable. In the following, we show that $\partial_x \dot{W}_{L,\delta}$ exists and that \eqref{WbyV} holds. It then follows immediately that 
			\[
				\E{\int_0^1 \smallnorm{\dot{W}_{L,\delta} (t)}^2_{H^1_{\widetilde{\alpha}}(L\T)} \, \de t} < \infty.
			\]
			In all integrals over $\R$, functions originally defined on $L\T$ are understood through their $L$-periodic extensions. 
			Let 
			\begin{equation}\label{F}
				F(t,x) \coloneqq \int_0^t \int_{\R} e^{- \kappa \abs{x-y}} | \dot{V}_L(s,y) |^2 \, \de y \, \de s.
			\end{equation}
			Then
			\begin{equation}\label{defdotW}
				\dot{W}_{L,\delta} = \left( \chi_{L, \delta} \circ F \right) \dot{V}_L.
			\end{equation}
			Since $0 \leq \chi \leq 1$, we get 
			\[
				\int_0^1 \widetilde{\alpha} \smallnorm{\dot{W}_{L,\delta}(t)}_{L^2}^2 \, \de t \leq\int_0^1 \widetilde{\alpha} \smallnorm{\dot{V}_{L}(t)}_{L^2}^2 \, \de t.
			\]
			Next, we show that $\partial_x F$ exists. Since $\frac{1}{2\kappa}e^{- \kappa |x-y|}$ is the integral kernel for the operator $(- \partial_x^2 + \kappa^2)^{-1}$ we get for the $L$-periodic extensions of $U, V \in  L_t^2 \mleft([0,1]; H^1_{\widetilde{\alpha}}(L\T) \mright)$
			\begin{align*}
				I[U,V](t,x) &\coloneqq \int_0^t \int_{\R} e^{- \kappa |x-y|} U(s,y) \overline{V(s,y)} \, \de y \, \de s 
				\\
				&=
				2 \kappa \int_0^t (- \partial_x^2 + \kappa^2)^{-1} (U\overline{V})(s,x) \, \de s.
			\end{align*}
			Hence, $\partial_x I[U,V](t,x)$ exists and
			\begin{align*}
				\partial_x I[U,V](t,x) 
				&=
				2 \kappa \int_0^t \partial_x (- \partial_x^2 + \kappa^2)^{-1} (U\overline{V})(s,x) \, \de s 
				\\
				&=
				- \kappa \int_0^t \int_{\R} \sign(x-y) e^{- \kappa |x-y|} U(s,y) \overline{V(s,y)} \, \de y \, \de s.
			\end{align*}
			Since $F(t,x) = I[\dot{V}_L, \dot{V}_L](t,x)$ we conclude that $\partial_x F(t,x)$ exists and
			\begin{align}
				\partial_x F(t,x) 
				&=
				\partial_x I[\dot{V}_L, \dot{V}_L](t,x) \nonumber
				\\
				&=
				- \kappa \int_0^t \int_{\R} \sign(x-y) e^{- \kappa |x-y|} | \dot{V}_L(s,y) |^2 \, \de y \, \de s.   \label{dxF}
			\end{align}
			Since $F(t, \cdot) \in W_{\loc}^{1, \infty}(\R)$ and $\chi$ is smooth with bounded derivative, we obtain by the weak chain and product rule
			\begin{equation}\label{dxW}
				\partial_x \dot{W}_{L,\delta} =  \left( \chi_{L, \delta} \circ F \right) \partial_x \dot{V}_L + \frac{1}{\delta L} (\partial_xF) \left( \chi_{L, \delta}' \circ F \right) \dot{V}_L.
			\end{equation}
			Here we write $\chi_{L, \delta}'(y) \coloneqq \chi'(\delta^{-1} L^{-1}y)$. Hence, using \Cref{lem:elementary_ineq},
			\begin{align}
				\smallnorm{\partial_x \dot{W}_{L,\delta}}_{L^2_{t,x}}^2 
				&\leq (1 + \e) \smallnorm{ \left( \chi_{L, \delta} \circ F \right) \partial_x \dot{V}_L}_{L^2_{t,x}}^2 + C\e^{-1} \frac{1}{(\delta L)^2}  \smallnorm{(\partial_xF) \left( \chi_{L, \delta}' \circ F \right) \dot{V}_L}_{L^2_{t,x}}^2 \nonumber
				\\
				&\leq (1 + \e) \smallnorm{ \partial_x \dot{V}_L}_{L^2_{t,x}}^2 + C \e^{-1} \frac{1}{(\delta L)^2}  \smallnorm{(\partial_xF) \left( \chi_{L, \delta}' \circ F \right) \dot{V}_L}_{L^2_{t,x}}^2. \label{WbyVpart1}
			\end{align}
			Next, let $x \in B(x_0, \kappa^{-1})$, where $B(x,r) \coloneqq (x-r,x+r) \subset \R$. Then,
			\begin{align}
				F(t,x_0)
				&=
				\int_0^t \int_{\R} e^{- \kappa \abs{x_0-y}} | \dot{V}_L(s,y) |^2 \, \de y \, \de s
				\nonumber \\
				&\leq
				e \int_0^t \int_{\R} e^{- \kappa \abs{x-y}} | \dot{V}_L(s,y) |^2 \, \de y \, \de s
				\nonumber \\
				 &=
				 eF(t,x), \label{locale1}
			\end{align}
			where we used that
			\begin{equation}\label{exp}
				e^{- \kappa \left( \abs{x_0-y} - \abs{x-y} \right)} \leq e^{\kappa \abs{x-x_0}} \leq e^{\kappa\kappa^{-1}} = e.
			\end{equation}
			In the same way we obtain
			\begin{equation}\label{locale2}
				F(t,x) \leq e F(t,x_0).
			\end{equation}
			Using \eqref{dxF} together with \eqref{locale2} we obtain the bound
			\begin{align}
				\sup_{x \in B(x_0, \kappa^{-1})} \abs{\partial_x F (t,x)}^2 
				&=
				\sup_{x \in B(x_0, \kappa^{-1})} \big| \partial_x I[\dot{V}_L, \dot{V}_L](t,x) \big|^2 \nonumber
				\\
				&\leq
				 \sup_{x \in B(x_0, \kappa^{-1})} \kappa^2 | F(t,x) |^2 \nonumber
				 \\
				 &\leq \kappa^2 e^2 |F(t,x_0)|^2. \label{supdxF}
			\end{align}
			Now, by the support property of $\chi_{L,\delta}$, \eqref{locale1} and \eqref{supdxF}
			\begin{align}
				\int_{ B(x_0, \kappa^{-1}) } &\big| (\partial_xF)(t,x)  \chi'_{L, \delta}(F(t,x)) \dot{V}_L(t,x) \big| ^2  \, \de x \nonumber
				\\
				&\leq C
				\int_{ B(x_0, \kappa^{-1}) } \big|  (\partial_xF)(t,x)   \dot{V}_L(t,x) \big| ^2\, \mathbbm{1}_{\{ (t,x) : F(t,x) \leq 2 \delta L \}} \, \de x \nonumber
				\\
				&\leq C \mathbbm{1}_{\{ t : F(t,x_0) \leq 2 e \delta L \}}
				\int_{ B(x_0, \kappa^{-1}) } \big|  (\partial_xF)(t,x)   \dot{V}_L(t,x) \big| ^2\,  \de x \nonumber
				\\
				&\leq C \kappa^2  \abs{F(t,x_0)}^2 \mathbbm{1}_{\{ t : F(t,x_0) \leq 2 e \delta L \}} 
				\int_{ B(x_0, \kappa^{-1}) } | \dot{V}_L(t,x) | ^2\, \de x \nonumber
				\\
				&\leq
				C \delta^2 L^2  \kappa^2 \int_{ B(x_0, \kappa^{-1}) } | \dot{V}_L(t,x) | ^2\, \de x . \label{dxWdot1}
			\end{align}
			Next, we cover $L\T$ by disjoint intervals $I_j$ of length comparable to $\kappa^{-1}$. Applying \eqref{dxWdot1} on each $I_j$ and summing over $j$ gives
			\begin{equation}\label{dxWdot1.5}
				\int_{L\T} \big| (\partial_xF)(t,x)  \chi'_{L, \delta}(F(t,x)) \dot{V}_L(t,x) \big| ^2  \, \de x
				\leq C \delta^2  L^2 \kappa^2 \int_{ L\T } | \dot{V}_L(t,x) | ^2\, \de x .
			\end{equation}
			Integrating over $t \in [0,1]$ we get
			\begin{equation}\label{dxWdot2}
				\int_0^1 \int_{L\T} \big| (\partial_xF)(t,x)  \chi'_{L, \delta}(F(t,x)) \dot{V}_L(t,x) \big| ^2  \, \de x \, \de t
				\leq 
				C \delta^2 L^2 \kappa^2 \int_0^1 \int_{ L\T } | \dot{V}_L(t,x) | ^2\, \de x \, \de t,
			\end{equation}
			which, combined with \eqref{WbyVpart1}, concludes the proof of \eqref{WbyV}.
		\end{proof}
        \begin{remark}
			\Cref{LEM:Wdrift} shows that $W_{L,\delta}$ is a valid choice for a drift. In the following, we keep $\beta \in (0,1)$ fixed, while the cutoff scale $\delta$ is chosen in the proof of \Cref{PROP:UPPER}. In the subcritical regime, in the proof of \Cref{cor:logZ}, we will take $\beta = 3/4$, while in the supercritical regime any fixed $\beta \in (0,1)$ works.
		\end{remark}
		\begin{proposition}\label{PROP:part3}
			Let $0 < \beta < 1$ and $0<\e<1/8$. There exist $M_0 = M_0(p, \sigma, \e, \widetilde{\alpha}) >1$ and $L_0 = L_0(p, \widetilde{\alpha},\beta) > 1$ such that for every $M \geq M_0$, there is
			\begin{align*}
				0 < \delta_* &= \delta_*(K, \widetilde{K}, M, p, \sigma, \e, \widetilde{\alpha}) < 1,\\
			\intertext{with the following property. For every $0 < \delta <\delta_*$, there are parameters}
				0 < \e_2 &= \e_2(K, \widetilde{K}, M, p, \sigma, \e, \widetilde{\alpha}) < 1,\\
				0 < \e_3 &= \e_3(K, \widetilde{K}, M, p, \delta, \sigma, \e, \widetilde{\alpha}, \beta) < 1, \\
				0 < \e_4 &= \e_4(M, \e, \widetilde{\alpha}, \beta) < 1,
			\end{align*}
			such that for all $0<\e_1<1$, $0< \overline{\delta}<1$, and all $L \geq L_0$ the following bound holds on $D_L \cap E_{L,M}$,
			\begin{align*}
				I(X_L, V_L)  
				&\leq
				A_{\gamma, \alpha} \big( KL - \norm{X_L + W_{L, \delta}(1)}_{L^2}^2, L , p, (1 + \overline{\delta})(1 + \varepsilon_1) \sigma \big)_+
				\nonumber
				\\
				&\quad+ (1-4\e) \frac{\widetilde{\alpha} - \alpha}{2} \smallnorm{X_L + W_{L, \delta}(1)}_{L^2}^2 
				- \frac{1 - \varepsilon}{2} \smallnorm{\dot{W}_{L, \delta}}_{L_t^2([0,1]; H^1_{\widetilde{\alpha}})}^2
				\nonumber
				\\
				&\quad 
				- \frac{\e}{4} \smallnorm{\dot{V}_L}_{L_t^2([0,1]; H^1_{\widetilde{\alpha}})}^2
				+ 5\varepsilon \frac{\widetilde{\alpha} - \alpha}{2} K L
				+ 
				\varepsilon_2^{-1} 
				\smallnorm{\dot{W}_{L, \delta} - \dot{W}_{L, \delta^{1/2}}}_{L_t^2([0,1]; H^1_{\widetilde{\alpha}})}^2  
				\nonumber
				\\
				&\quad
				+
				C \varepsilon_1^{- (p-1)} \sigma \widetilde{\alpha}^{- \frac{p}{2}} M^{\frac{p}{2}} L^{ 2 - \frac{p}{2} } \min(1, M\delta^{-1/2} \widetilde{\alpha}^{-1} L^{-1 + \beta} )^{\frac{p}{2}}  \nonumber
				\\
				&\quad
				+ L^{-1} \left[ \varepsilon_3^{- \frac{4p - (1-\beta)(p-2)}{(1-\beta)(p-2)}} + \varepsilon_4^{-\frac{2-\beta}{\beta}} \right], \nonumber
			\end{align*}
			where $\gamma = \frac{1 - \e}{2}$.
		\end{proposition}
		We first collect auxiliary estimates needed in the proof of \Cref{PROP:part3}. Throughout \Cref{lem:propW,LEM:Uprops} we work on the event $D_L \cap E_{L,M}$.
		On this event, by the fact that $W_{L, \delta} (0) = 0$ and Jensen's inequality, we have for any $t \in [0,1]$,
		\begin{equation}\label{WL2bd}
			\smallnorm{W_{L, \delta}(t)}_{L^2}^2
			\leq 
			\int_0^1 \smallnorm{\dot{W}_{L, \delta}(s)}_{L^2}^2 \, \de s
			\leq  
			\int_0^1 \smallnorm{\dot{V}_{L}(s)}_{L^2}^2 \, \de s
			\leq
			\frac{ML}{\widetilde{\alpha}}.
		\end{equation}
		\begin{lemma}[Properties of $W_{L, \delta}$]\label{lem:propW}
			Let $0 < \beta < 1$, let $\kappa \coloneqq L^{-\beta}$ and let
			\[
				\mathcal{E}_\delta \coloneqq \{ x \in [-L/2,L/2] : V_L(1,x) = W_{L, \delta} (1,x) \}.
 			\]
			Then,
			\begin{equation}\label{EdlMeas}
				| \mathcal{E}_\delta^{\mathsf{c}} + B(0, \kappa^{-1}) | \leq \min(L, CM\delta^{-1} \widetilde{\alpha}^{-1} \kappa^{-1} ).
			\end{equation}
			Here, $|\cdot|$ denotes the Lebesgue measure and we view $	\mathcal{E}_\delta^{\mathsf{c}} + B(0, \kappa^{-1})$ modulo $L$. Furthermore, we have
			\begin{align}
				\abs{\langle X_L , V_L(1) - W_{L, \delta}(1) \rangle_{L^2(L\T)}} 
				& \lesssim 
				\widetilde{K}^{\frac{1}{p}} M^{\frac{1}{2}} \widetilde{\alpha}^{-\frac{1}{2}} L \min \mleft( 1,M\delta^{-1} \widetilde{\alpha}^{-1} \kappa^{-1} L^{-1} \mright)^{\frac{p-2}{2p}},
				\label{Wfact1}
				\\
				\big| \langle X_L , W_{L, \delta}(1) - W_{L, \delta^{1/2}}(1) \rangle_{L^2(L\T)} \big|
				& \lesssim
				\widetilde{K}^{\frac{1}{p}} M^{\frac{1}{2}} \widetilde{\alpha}^{-\frac{1}{2}} L \min \mleft( 1,M\delta^{-1} \widetilde{\alpha}^{-1} \kappa^{-1} L^{-1} \mright)^{\frac{p-2}{2p}},
				\label{Wfact2}
				\\
				\sup_{x \in \R} \int_0^1 \smallnorm{\dot{W}_{L, \delta}(t)}_{L^2(B(x, \kappa^{-1}))}^2 \, \de t 
				&\lesssim 
				\delta L. \label{Wfact3}
			\end{align}
		\end{lemma}
		\begin{remark}
			Using the fact that $W_{L, \delta} (0) = 0$ and Jensen's inequality, \eqref{Wfact3} implies
			\begin{equation}\label{Wfact31}
				\sup_{x \in \R} \sup_{t \in [0,1]} \smallnorm{W_{L, \delta}(t)}_{L^2(B(x, \kappa^{-1}))}^2 
				\leq 
				\sup_{x \in \R} \sup_{t \in [0,1]} \int_0^t \smallnorm{\dot{W}_{L, \delta}(s)}_{L^2(B(x, \kappa^{-1}))}^2 \, \de s \lesssim 
				\delta L.
			\end{equation}
		\end{remark}
		\begin{proof}
			We begin with the Lebesgue measure estimate \eqref{EdlMeas}. Using the $L$-periodic extension of $\dot{V}_{L}(t,\cdot)$, Fubini's theorem gives
			\begin{align*}
				&\int_{ -L/2 }^{L/2} \int_0^1 \int_\R e^{-\kappa |x-y|} | \dot{V}_L(t,y) |^2 \, \de y \, \de t \, \de x
				\\
				&\quad=
				\int_0^1 \int_{-L/2}^{L/2} | \dot{V}_L(t,y) |^2 \int_{ - L/2 }^{L/2} \sum_{\ell \in \Z} e^{-\kappa |x - y - \ell L |} \, \de x \, \de y \, \de t
				\\
				&\quad=
				\frac{2}{\kappa} \int_0^1 \smallnorm{\dot{V}_L(t)}_{L^2(L \T)}^2 \, \de t
				\\
				&\quad\leq
				2 \widetilde{\alpha}^{-1} M L \kappa^{-1},
 			\end{align*}
			where the last inequality follows from the definition of $E_{L,M}$.
			Using \eqref{exp} we obtain
			\begin{align*}
				&\mathcal{E}_\delta^{\mathsf{c}} + B(0, \kappa^{-1})
				\\
				&=
				\left\{ x+y :  x \in [-L/2,L/2],  \, y \in B(0, \kappa^{-1}), \, V_L(1,x) \neq W_{L,\delta}(1,x) \right\}
				\\
				&\subseteq
				\left\{ x+y :  x \in [-L/2,L/2], \, y \in B(0, \kappa^{-1}), \, \int_0^1 \int_\R e^{-\kappa |x-z|} | \dot{V}_L(t,z) |^2 \, \de z \, \de t > \delta L \right\}
				\\
				&\subseteq
				\left\{ x+y :  x \in [-L/2,L/2], \, y \in B(0, \kappa^{-1}), \, \int_0^1 \int_\R e^{-\kappa |x+y-z|} | \dot{V}_L(t,z) |^2 \, \de z \, \de t > e^{-1}\delta L \right\}
				\\
				&=
				\left\{ x \in [-L/2,L/2] : \int_0^1 \int_\R e^{-\kappa |x-z|} | \dot{V}_L(t,z) |^2 \, \de z \, \de t > e^{-1}\delta L \right\}
			\end{align*}
			and thus, by Markov's inequality, 
			\begin{align*}
				| \mathcal{E}_\delta^{\mathsf{c}} + B(0, \kappa^{-1}) | 
				&\leq
				\frac{e}{\delta L}\int_{ - L/2 }^{L/2} \int_0^1 \int_\R e^{-\kappa |x-y|} | \dot{V}_L(t,y) |^2 \, \de y \, \de t \, \de x
				\\
				&\leq
				CM\delta^{-1} \kappa^{-1} \widetilde{\alpha}^{-1}.
			\end{align*}
			This proves \eqref{EdlMeas}. Next, by H\"older's inequality, \eqref{WL2bd}, \eqref{EdlMeas} and the restriction to $D_L \cap E_{L,M}$, we get
			\begin{align*}
				\abs{\langle X_L , V_L(1) - W_{L, \delta}(1) \rangle_{L^2(L\T)}} 
				&=
				\abs{ \Re \int_{-L/2}^{L/2} X_L \overline{(V_L(1) - W_{L, \delta}(1) )} \mathbbm{1}_{\mathcal{E}_\delta^{\mathsf{c}} } \, \de x }
				\\
				&\leq
				\smallnorm{X_L\mathbbm{1}_{\mathcal{E}_\delta^{\mathsf{c}}}}_{L^2} 
				\norm{V_L(1) - W_{L, \delta}(1)}_{L^2} 				
				\\
				&\leq 
				\smallnorm{X_L}_{L^p} | \mathcal{E}_\delta^{\mathsf{c}} |^{\frac{p-2}{2p}} \left( \norm{V_L(1)}_{L^2} + \norm{W_{L, \delta}(1)}_{L^2}   \right)
				\\
				&\leq
				2(\widetilde{K}L)^{\frac{1}{p}} \min \mleft( L,CM\delta^{-1} \kappa^{-1} \widetilde{\alpha}^{-1} \mright)^{\frac{p-2}{2p}} (ML\widetilde{\alpha}^{-1})^{\frac{1}{2}}
				\\
				&\leq
				C \widetilde{K}^{\frac{1}{p}} M^{\frac{1}{2}} \widetilde{\alpha}^{-\frac{1}{2}} L \min \mleft( 1,M\delta^{-1} \widetilde{\alpha}^{-1} \kappa^{-1} L^{-1} \mright)^{\frac{p-2}{2p}}.
			\end{align*}
			This shows \eqref{Wfact1}.
			Applying \eqref{Wfact1} at the two cutoff scales $\delta$ and $\delta^{1/2}$, and using $\delta^{ -1/2}  \leq \delta^{- 1}$, we obtain
			\begin{align*}
				\big| &\langle X_L , W_{L, \delta}(1) - W_{L, \delta^{1/2}}(1) \rangle_{L^2(L\T)} \big|
				\\
				&\leq
				\big| \langle X_L , V_L(1) - W_{L, \delta}(1) \rangle_{L^2(L\T)} \big|
				+
				\big| \langle X_L , V_{L}(1) - W_{L, \delta^{1/2}}(1) \rangle_{L^2(L\T)} \big|
				\\
				&\lesssim
				\widetilde{K}^{\frac{1}{p}} M^{\frac{1}{2}} \widetilde{\alpha}^{-\frac{1}{2}} L \min \mleft( 1,M\delta^{-1} \widetilde{\alpha}^{-1} \kappa^{-1} L^{-1} \mright)^{\frac{p-2}{2p}},
			\end{align*}
			which proves \eqref{Wfact2}. It remains to prove \eqref{Wfact3}. From the definition of $F$ in \eqref{F}, and using support properties of $\chi_{L, \delta}$, we obtain for $x \in \R$
			\begin{align*}
				\int_0^1 | \dot{W}_{L, \delta}(t,x) |^2 \, \de t 
				&=
				\int_0^1 | \chi_{L, \delta } \circ F |^2 |\dot{V}_L(t,x)|^2\, \de t
				\\
				&\leq
				\int_0^1 \mathbbm{1}_{\{ (t,x) : F(t,x) < 2\delta L \}} |\dot{V}_L(t,x)|^2\, \de t.
			\end{align*}
			Using Fubini, \eqref{locale1} and the fact that for $x_0, y \in \R$
			\[
				e^{- \kappa |x_0-y|} \geq e^{-1}  \mathbbm{1}_{B(x_0, \kappa^{-1})}(y)
			\]
			and hence
			\[
				F(t,x_0) 
				= 
				\int_0^t \int_{\R} e^{- \kappa \abs{x_0-y}} | \dot{V}_L(s,y) |^2 \, \de y \, \de s 
				\geq 
				e^{-1} \int_0^t \smallnorm{\dot{V}_L(s)}_{L^2\mleft( B(x_0, \kappa^{-1}) \mright)}^2\, \de s,
			\]
			we obtain for fixed $x_0 \in \R$
			\begin{align*}
				&\int_{ B(x_0, \kappa^{-1}) } \int_0^1 | \dot{W}_{L, \delta}(t,x) |^2 \, \de t \, \de x
				\\
				&\qquad\leq
				\int_{ B(x_0, \kappa^{-1}) } \int_0^1 \mathbbm{1}_{\{ (t,x) : F(t,x) < 2\delta L \}} |\dot{V}_L(t,x)|^2 \, \de t \, \de x
				\\
				&\qquad=
				\int_0^1 \int_{ B(x_0, \kappa^{-1}) } \mathbbm{1}_{\{ (t,x) : F(t,x) < 2\delta L \}} |\dot{V}_L(t,x)|^2 \, \de x \, \de t
				\\
				&\qquad\leq
				\int_0^1 \int_{ B(x_0, \kappa^{-1}) } \mathbbm{1}_{\{ t : F(t,x_0) < 2 e \delta L \}}  |\dot{V}_L(t,x)|^2 \, \de x \, \de t
				\\
				&\qquad=
				\int_0^1 \mathbbm{1}_{\{ t : F(t,x_0) < 2 e \delta L \}}  \smallnorm{\dot{V}_L(t)}_{L^2\mleft( B(x_0, \kappa^{-1}) \mright)}^2\, \de t
				\\
				&\qquad\leq 
				\int_0^1 \mathbbm{1}_{ \big\{ t : \int_0^t \smallnorm{\dot{V}_L(s)}_{L^2\mleft( B(x_0, \kappa^{-1}) \mright)}^2  \, \de s < 2 e^2 \delta L  \big\}}  \smallnorm{\dot{V}_L(t)}_{L^2\mleft( B(x_0, \kappa^{-1}) \mright)}^2\, \de t
				\\
				&\qquad\leq 2e^2 \delta L,
			\end{align*}
			which finishes the proof of \eqref{Wfact3}.
		\end{proof}
		Define
		\begin{equation}\label{U}
			U_{L, \delta} (t,x) \coloneqq V_L(t,x) - W_{L, \delta^{1/2}}(t,x).
		\end{equation}
		\begin{lemma}[Properties of $U_{L,\delta}$]\label{LEM:Uprops}
			Let $\kappa = L^{-\beta}$. We have the following bounds
			\begin{align}
				\abs{\langle U_{L, \delta}(1), X_L  \rangle_{L^2(L\T)}} 
				&\lesssim 
				\widetilde{K}^{\frac{1}{p}} M^{\frac{1}{2}} \widetilde{\alpha}^{-\frac{1}{2}} L \min \mleft( 1,M\delta^{-\frac{1}{2}} \widetilde{\alpha}^{-1} \kappa^{-1} L^{-1} \mright)^{\frac{p-2}{2p}}, \label{Ufact1}
				\\
				\abs{\langle U_{L, \delta}(1) , W_{L, \delta}(1)  \rangle_{L^2(L\T)}} 
				&\lesssim
				M \delta^{\frac{1}{4}} \widetilde{\alpha}^{-1}L. \label{Ufact2}
			\end{align}
			Furthermore, there exists $\delta_0 > 0$ such that for all $0 < \delta < \delta_0$,
			\begin{equation}\label{Uorthog}
				\int_0^1 \langle \dot{U}_{L, \delta}(t) , \dot{W}_{L, \delta}(t)  \rangle_{H^1_{\widetilde{\alpha}}(L\T)} \, \de t = 0.
			\end{equation}
			Finally, we have
			\begin{equation}\label{ULp}
				\norm{U_{L,\delta}(1) - V_L(1)}_{L^p(L\T)}^p \lesssim M \delta^{\frac{p-2}{4}} \widetilde{\alpha}^{-1} \kappa^{\frac{p-2}{2}} L^{\frac{p}{2}} 
				+ 
				M\delta^{\frac{p-2}{4}}\widetilde{\alpha}^{-\frac{6-p}{4}} L^{\frac{p}{2}}.
			\end{equation}
		\end{lemma}
		\begin{proof}
			Since $U_{L, \delta} = V_L - W_{L, \delta^{1/2}}$, \eqref{Ufact1} follows immediately from \eqref{Wfact1} applied with the cutoff scale $\delta^{1/2}$.
			
			To prove \eqref{Ufact2}, we cover $L\T$ by disjoint intervals $\{ I_j \}_{j = 1}^J$ of length comparable to $\kappa^{-1}$, with $J \sim \kappa L$. Using \eqref{EdlMeas}, we get
			\[
				| \mathcal{E}_{\delta^{1/2}}^{\mathsf{c}} + B(0, \kappa^{-1}) | \leq \min(L, CM\delta^{-\frac{1}{2}} \widetilde{\alpha}^{-1} \kappa^{-1} )
			\]
			and thus
			\begin{equation}\label{jcount}
				\big | \big\{ j \in \N : I_j \cap \mathcal{E}_{\delta^{1/2}}^{\mathsf{c}} \neq \emptyset \big \}  \big|
				\lesssim M \delta^{- \frac{1}{2}} \widetilde{\alpha}^{-1}.
			\end{equation}
			Hence, by \eqref{Wfact31} and \eqref{jcount}
			\begin{align}
				\int_{ \mathcal{E}_{\delta^{1/2}}^{\mathsf{c}} } \abs{W_{L, \delta} (1)}^2 \, \de x
				&=
				\sum_{j=1}^{J} \int_{ I_j \cap  \mathcal{E}_{\delta^{1/2}}^{\mathsf{c}} }  \abs{W_{L, \delta} (1)}^2 \, \de x \nonumber
				\\
				&\leq
				\sum_{j \in \{ k : I_k \cap  \mathcal{E}_{\delta^{1/2}}^{\mathsf{c}} \neq \emptyset \}} \int_{ I_j }  \abs{W_{L, \delta} (1)}^2 \, \de x \nonumber
				\\
				&\leq
				C M \delta^{\frac{1}{2}}\widetilde{\alpha}^{-1}L. \label{WonEdl}
			\end{align}
			By Cauchy-Schwarz, \eqref{VL2bd}, \eqref{WL2bd}, the fact that we are on the event $E_{L,M}$, and \eqref{WonEdl}, we obtain
			\begin{align*}
				\abs{\langle U_{L, \delta}(1) , W_{L, \delta}(1)  \rangle_{L^2(L\T)}} 
				&=
				\big| \langle \mathbbm{1}_{ \mathcal{E}_{\delta^{1/2}}^{\mathsf{c}}} U_{L, \delta}(1) , W_{L, \delta}(1)  \rangle_{L^2(L\T)} \big|
				\\
				&\leq
				\norm{U_{L, \delta}(1)}_{L^2(L\T)} \smallnorm{\mathbbm{1}_{ \mathcal{E}_{\delta^{1/2}}^{\mathsf{c}}} W_{L, \delta}(1)}_{L^2(L\T)}
				\\
				&\leq\Big( \norm{V_L(1)}_{L^2(L\T)} + \smallnorm{W_{L, \delta^{1/2}}(1)}_{L^2(L\T)} \Big)\smallnorm{\mathbbm{1}_{ \mathcal{E}_{\delta^{1/2}}^{\mathsf{c}}} W_{L, \delta}(1)}_{L^2(L\T)}
				\\
				&\lesssim
				M \delta^{\frac{1}{4}} \widetilde{\alpha}^{-1}L,
			\end{align*}
			which proves \eqref{Ufact2}.
			
			Let us now turn to the proof of \eqref{Uorthog}. For fixed $t \in [0,1]$, expanding the $H^1_{\widetilde{\alpha}}$-inner product gives
			\begin{align}
				\langle \dot{U}_{L, \delta}(t) , \dot{W}_{L, \delta}(t)  \rangle_{H^1_{\widetilde{\alpha}}}
				&=
				\widetilde{\alpha} \big \langle \big ( 1 - \chi_{L, \delta^{1/2}}(F(t,\cdot)) \big) \dot{V}_{L}(t) , \chi_{L, \delta}(F(t,\cdot)) \dot{V}_{L}(t) \big \rangle_{L^2} \label{orthog1}
				\\
				& +
				\big \langle \partial_x \big[ \big( 1 - \chi_{L, \delta^{1/2}}(F(t,\cdot)) \big) \dot{V}_{L}(t) \big], \partial_x \big [ \chi_{L, \delta}(F(t,\cdot)) \dot{V}_{L}(t) \big ] \big \rangle_{L^2}. \label{orthog2}
			\end{align}
			If $\delta > 0$ is small enough such that $\delta^{1/2} > 2 \delta$, the relevant cutoff supports are disjoint. In particular,
			\begin{equation}\label{orthogdisjoint}
				\big( 1 - \chi (\delta^{-\frac12}y) \big) \chi(\delta^{-1} y) = 0 \qquad \text{for all } y \geq 0,
			\end{equation}
			and hence \eqref{orthog1} is equal to zero. By the product rule, the second summand equals
			\begin{align}
				\eqref{orthog2}
				&=
				\big \langle \big( \partial_x \dot{V}_{L}(t) \big) \big( 1 - \chi_{L, \delta^{1/2}}(F(t,\cdot)) \big) ,  \big( \partial_x \big[ \chi_{L, \delta}(F(t,\cdot)) \big] \big) \dot{V}_{L}(t)  \big \rangle_{L^2} \label{orthog3}
				\\
				&\quad - 
				\big \langle \big( \partial_x \big[ \chi_{L, \delta^{1/2}}(F(t,\cdot)) \big] \big) \dot{V}_{L}(t), \big( \partial_x \big[ \chi_{L, \delta}(F(t,\cdot)) \big] \big) \dot{V}_{L}(t)  \big \rangle_{L^2}
				\label{orthog4}
				\\
				&\quad +
				\big \langle \big( \partial_x \dot{V}_{L}(t) \big) \big( 1 - \chi_{L, \delta^{1/2}}(F(t,\cdot)) \big), \chi_{L, \delta}(F(t,\cdot)) \big( \partial_x \dot{V}_{L}(t) \big) \big \rangle_{L^2}
				\label{orthog5}
				\\
				&\quad - 
				\big \langle \big( \partial_x \big[ \chi_{L, \delta^{1/2}}(F(t,\cdot)) \big] \big) \dot{V}_{L}(t), \chi_{L, \delta}(F(t,\cdot)) \big( \partial_x \dot{V}_{L}(t) \big) \big \rangle_{L^2}.
				\label{orthog6}
			\end{align}
			As before, by \eqref{orthogdisjoint} the term \eqref{orthog5} vanishes. Since
			\[
				\big( 1 - \chi (\delta^{-\frac12}y) \big) \chi'(\delta^{-1} y) = 0 \qquad \text{for all } y \geq 0,
			\]
			\eqref{orthog3} vanishes. Similarly, \eqref{orthog4} vanishes since
			\[
				\chi'(\delta^{-\frac12}y)  \chi'(\delta^{-1} y) = 0 \qquad \text{for all } y \geq 0,
			\]
			and \eqref{orthog6} vanishes since
			\[
			\chi'(\delta^{-\frac12}y) \chi(\delta^{-1} y) = 0 \qquad \text{for all } y \geq 0.
			\]
			This concludes the proof of \eqref{Uorthog}.
			
			To prove \eqref{ULp}, we first note that $U_{L, \delta} (1) - V_L(1) = - W_{L, \delta^{1/2}}(1)$. Hence, it suffices to estimate $W_{L, \delta^{1/2}}(1)$ in $L^p$. We first estimate $W_{L, \delta}(1)$ and then substitute $\delta \mapsto \delta^{1/2}$. Summing over the same partition of $L\T$ as above, and using the triangle inequality and \Cref{lem:elementary_ineq}, we get
			\begin{align}
				\norm{W_{L, \delta} (1)}_{L^p}^p
				&\lesssim
				\sum_{j=1}^J \norm{W_{L, \delta}(1) - \frac{1}{|I_j|} \int_{I_j} W_{L, \delta} (1) \, \de x }_{L^p(I_j)}^p \label{WLp1}
				\\
				&\quad
				+
				\sum_{j=1}^J |I_j| \left| \frac{1}{|I_j|}\int_{I_j} W_{L, \delta} (1) \, \de x\right|^p. \label{WLp2}
			\end{align}
			For the second summand \eqref{WLp2}, we use Jensen's inequality, \eqref{Wfact31} and \eqref{WL2bd} to obtain
			\begin{align*}
				\eqref{WLp2} 
				&\lesssim
				\sum_{j=1}^J |I_j| \left( \frac{1}{|I_j|}\int_{I_j} \abs{W_{L, \delta} (1)}^2 \, \de x\right)^\frac{p}{2}
				\\
				&\lesssim
				\sum_{j=1}^J |I_j|^{1- \frac{p}{2}} \left( \int_{I_j} \abs{W_{L, \delta} (1)}^2 \, \de x\right) (\delta L)^{\frac{p}{2} - 1}
				\\
				&\lesssim
				\kappa^{\frac{p}{2} - 1} (\delta L)^{\frac{p}{2} - 1} \norm{W_{L, \delta}(1)}^2_{L^2}
				\\
				&\lesssim
				M \delta^{\frac{p}{2} - 1} \widetilde{\alpha}^{-1} \kappa^{\frac{p}{2} - 1}  L^{\frac{p}{2}}.
			\end{align*}
			For \eqref{WLp1}, we apply the mean-zero Gagliardo-Nirenberg-Sobolev inequality from \Cref{lem:SobMor} on each $I_j$ and obtain
			\begin{align}
				\eqref{WLp1}
				&\lesssim
				\sum_{j=1}^J \norm{W_{L, \delta}(1) - \frac{1}{|I_j|} \int_{I_j} W_{L, \delta} (1) \, \de x }_{L^2(I_j)}^{\frac{p+2}{2}} \norm{\partial_x W_{L, \delta} (1)}_{L^2(I_j)}^{\frac{p-2}{2}} \nonumber
				\\
				&\lesssim
				\sum_{j=1}^J \norm{W_{L, \delta}(1)}_{L^2(I_j)}^{\frac{p+2}{2}} \norm{\partial_x W_{L, \delta} (1)}_{L^2(I_j)}^{\frac{p-2}{2}},  \label{WLpGNS}
			\end{align}
			where we used that
			\begin{equation*}
				\norm{f - \frac{1}{|I_j|} \int_{I_j} f \, \de x }_{L^2(I_j)}^{2} 
				= 
				\norm{f}_{L^2(I_j)}^2 - \frac{1}{|I_j|} \left| \int_{I_j} f \, \de x \right|^2
				\leq
				\norm{f}_{L^2(I_j)}^2.
			\end{equation*}
			Next, by \eqref{dxW} and the triangle inequality, we have
			\[
				\norm{\partial_x W_{L, \delta}(1)}_{L^2(I_j)} \leq \int_0^1 \norm{w_1(t)}_{L^2(I_j)} \, \de t + \int_0^1 \norm{w_2(t)}_{L^2(I_j)} \, \de t,
			\]
			where
			\begin{align*}
				w_1(t,x) &\coloneqq \chi_{L, \delta} (F(t,x)) \partial_x \dot{V}_L(t,x),
				\\
				w_2(t,x) &\coloneqq \delta^{-1} L^{-1} (\partial_x F(t,x)) \chi_{L, \delta}' (F(t,x)) \dot{V}_L(t,x).
			\end{align*}
			The part in \eqref{WLpGNS} coming from $w_1$ is bounded by
			\begin{align*}
				&\sum_{j=1}^J \norm{W_{L, \delta}(1)}_{L^2(I_j)}^{\frac{p+2}{2}} \left( \int_0^1 \norm{w_1(t)}_{L^2(I_j)} \, \de t \right)^{\frac{p-2}{2}}
				\\
				&\qquad
				\lesssim
				(\delta L)^{\frac{p-2}{2}} \sum_{j=1}^J \norm{W_{L, \delta}(1)}_{L^2(I_j)}^{\frac{6-p}{2}} \left( \int_0^1 \smallnorm{\partial_x \dot{V}_L(t)}_{L^2(I_j)}^2 \, \de t \right)^{\frac{p-2}{4}}
				\\
				&\qquad\lesssim
				(\delta L)^{\frac{p-2}{2}}\norm{W_{L, \delta}(1)}_{L^2(L\T)}^{\frac{6-p}{2}} \left( \int_0^1 \smallnorm{\partial_x \dot{V}_L(t)}_{L^2(L\T)}^2 \, \de t \right)^{\frac{p-2}{4}}
				\\
				&\qquad\lesssim
				(\delta L)^{\frac{p-2}{2}}(ML)^{\frac{6-p}{4}}\widetilde{\alpha}^{-\frac{6-p}{4}} \smallnorm{\partial_x \dot{V}_L}_{L^2_{t,x}}^{\frac{p-2}{2}}
				\\
				&\qquad\lesssim
				M\delta^{\frac{p-2}{2}}\widetilde{\alpha}^{-\frac{6-p}{4}} L^{\frac{p}{2}},
			\end{align*}
			where we used \eqref{Wfact31}, Jensen's inequality, that $0 \leq \chi \leq 1$, H\"older's inequality, and the restriction to the event $E_{L,M}$.
			
			To estimate the contribution coming from $w_2$, we note that by \eqref{dxWdot1}, we have
			\[
				\norm{w_2(t)}_{L^2(I_j)}^2 \lesssim \kappa^2 \smallnorm{\dot{V}_L(t)}_{L^2(I_j)}^2
			\]
			and hence by \eqref{Wfact31}, H\"older's inequality, Jensen's inequality, \eqref{WL2bd} and the restriction to $E_{L,M}$, the part in \eqref{WLpGNS} coming from $w_2$ is bounded by
			\begin{align*}
				&\sum_{j=1}^J \norm{W_{L, \delta}(1)}_{L^2(I_j)}^{\frac{p+2}{2}} \left( \int_0^1 \norm{w_2(t)}_{L^2(I_j)} \, \de t \right)^{\frac{p-2}{2}}
				\\
				&\qquad\lesssim
				(\delta L)^{\frac{p-2}{2}} \sum_{j=1}^J \norm{W_{L, \delta}(1)}_{L^2(I_j)}^{\frac{6-p}{2}} \left( \int_0^1 \norm{w_2(t)}_{L^2(I_j)} \, \de t \right)^{\frac{p-2}{2}}
				\\
				&\qquad\lesssim
				(\delta L)^{\frac{p-2}{2}} \norm{W_{L, \delta}(1)}_{L^2(L\mathbb{T})}^{\frac{6-p}{2}} \left( \sum_{j=1}^J \left( \int_0^1 \norm{w_2(t)}_{L^2(I_j)} \, \de t \right)^2 \right)^{\frac{p-2}{4}}
				\\
				&\qquad\lesssim
				(\delta L)^{\frac{p-2}{2}} \norm{W_{L, \delta}(1)}_{L^2(L\mathbb{T})}^{\frac{6-p}{2}} \left( \sum_{j=1}^J \int_0^1 \norm{w_2(t)}_{L^2(I_j)}^2 \, \de t  \right)^{\frac{p-2}{4}}
				\\
				&\qquad\lesssim (\delta L)^{\frac{p-2}{2}} \norm{W_{L, \delta}(1)}_{L^2(L\mathbb{T})}^{\frac{6-p}{2}} \left( \sum_{j=1}^J \int_0^1 \kappa^2 \smallnorm{\dot{V}_L(t)}_{L^2(I_j)}^2 \, \de t  \right)^{\frac{p-2}{4}}
				\\
				&\qquad\lesssim
				(\delta L)^{\frac{p-2}{2}} \norm{W_{L, \delta}(1)}_{L^2(L\mathbb{T})}^{\frac{6-p}{2}} \kappa^{\frac{p-2}{2}}\smallnorm{\dot{V}_L}_{L^2_{t,x}}^{\frac{p-2}{2}}
				\\
				&\qquad\lesssim
				M \delta^{\frac{p-2}{2}}  \widetilde{\alpha}^{-1} \kappa^{\frac{p-2}{2}} L^{\frac{p}{2}}.
			\end{align*}
			Substituting $\delta \mapsto \delta^{\frac{1}{2}}$, this concludes the proof of \eqref{ULp}.
		\end{proof}	
		\begin{proof}[Proof of \Cref{PROP:part3}]
			Fix $0 < \delta < \delta_0$ as in  \Cref{LEM:Uprops} and $ M \geq M_0$ as in \Cref{LEM:part2}. We decompose $I(X_L,V_L)$ by adding and subtracting the $L^p$ contribution of $U_{L,\delta}$,
			\begin{align}
				I(X_L, V_L) &\leq \!\Big( \!(1 + \overline{\delta}) \frac{\sigma}{p L^{\frac{p}{2}-1}} \left\{ \norm{V_L(1)}_{L^p}^p - \norm{U_{L, \delta}(1)}_{L^p}^p \right\} +(1-4\e) \frac{\widetilde{\alpha} - \alpha}{2} \norm{X_L + V_L(1)}_{L^2}^2 \nonumber
				\\
				& \qquad+ (1+ \overline{\delta}) \frac{\sigma}{p L^{\frac{p}{2}-1}} \norm{U_{L, \delta}(1)}_{L^p}^p \Big) \mathbbm{1}_{\{ \norm{X_L + V_L(1)}_{L^2}^2 \leq KL\}} 
				\nonumber
				\\
				&\qquad+ 4 \eps \frac{\widetilde{\alpha} - \alpha}{2} K L- \frac{1}{2} \smallnorm{\dot{V}_L}_{L_t^2([0,1]; H^1_{\widetilde{\alpha}})}^2. \label{Idiff1}
			\end{align}
			We estimate each of the three summands separately.
			
			Let $m_{\widetilde{\alpha}} \coloneqq \max(1, \widetilde{\alpha}^{-1})$. Then, by \Cref{lem:SobMor}, \eqref{L2control}, and \eqref{VL2bd}, we obtain on the event $\{ \norm{X_L + V_L(1)}_{L^2}^2 \leq KL \} \cap D_L \cap E_{L,M}$
			\begin{align}
				\frac{1}{L^{\frac{p}{2}-1}} \norm{V_L(1)}_{L^p}^p
				&\lesssim
				\frac{m_{\widetilde{\alpha}} ^{\frac{p-2}{4}}}{L^{\frac{p}{2}-1}} \norm{V_L(1)}_{L^2}^\frac{p+2}{2}  \norm{V_L(1)}_{H_{\widetilde{\alpha}}^1}^\frac{p-2}{2}  \nonumber
				\\
				&\lesssim
				\frac{m_{\widetilde{\alpha}}^{\frac{p-2}{4}}}{L^{\frac{p}{2}-1}} (KL)^\frac{p+2}{4} (ML)^{\frac{p-2}{4}} \nonumber
				\\
				&=
				K^\frac{p+2}{4} M^{\frac{p-2}{4}} m_{\widetilde{\alpha}}^{\frac{p-2}{4}} L, \label{VLpbd}
			\end{align}
			and hence, using \Cref{lem:elementary_ineq}, \eqref{VLpbd}, \eqref{ULp}, and recalling that $\kappa = L^{- \beta}$,  we  obtain for $L \geq L_0 = L_0(p, \widetilde{\alpha}, \beta)$
			\begin{align}
				&(1 + \overline{\delta}) \frac{\sigma}{pL^{\frac{p}{2}-1}} 
				\left\{ \norm{V_L(1)}_{L^p}^p - \norm{U_{L, \delta}(1)}_{L^p}^p \right\} \nonumber
				\\
				& \quad \lesssim
				\frac{\sigma}{L^{\frac{p}{2}-1}}
				\left\{ \eta \norm{V_L(1)}_{L^p}^p + \eta^{-(p-1)}  \abs{ \norm{V_L(1)}_{L^p} - \norm{U_{L, \delta}(1)}_{L^p} }^p \right\} \nonumber
				\\
				& \quad \lesssim
				\frac{\sigma}{L^{\frac{p}{2}-1}}
				\left\{ \eta \norm{V_L(1)}_{L^p}^p + \eta^{-(p-1)} \norm{V_L(1) - U_{L, \delta}(1)}_{L^p}^p \right\} \nonumber
				\\
				& \quad \lesssim
				\sigma \eta K^\frac{p+2}{4} M^{\frac{p-2}{4}}m_{\widetilde{\alpha}}^{ \frac{p-2}{4}} L
				+ 
				\sigma \eta^{-(p-1)}
				\left( 
				M \delta^{\frac{p-2}{4}} \widetilde{\alpha}^{-1} \kappa^{\frac{p-2}{2}} L
				+ 
				M\delta^{\frac{p-2}{4}}\widetilde{\alpha}^{-\frac{6-p}{4}} L
				\right) \nonumber
				\\
				& \quad \lesssim
				\sigma L 
				\left( 
				\eta K^\frac{p+2}{4} M^{\frac{p-2}{4}} m_{\widetilde{\alpha}}^{ \frac{p-2}{4}}
				+ 
				\eta^{-(p-1)}
				M\delta^{\frac{p-2}{4}}m_{\widetilde{\alpha}}^{\frac{6-p}{4}}
				\right)		\nonumber
				\\
				& \quad \lesssim
				\sigma \delta^{\frac{p-2}{4p}} m_{\widetilde{\alpha}}^{(p^2 - 4p + 8)/(4p)} K^{\frac{p^2 + p -2}{4p}} M^{\frac{p^2 - 3p + 6}{4p}} L, \label{Lpdiffs}
			\end{align}
			where in the last step we chose $\eta > 0$ optimally.
			
			On the event $\{ \norm{X_L + V_L(1)}_{L^2}^2 \leq KL \}$, we have
			\begin{align}
				KL
				&\geq
				\norm{X_L + V_L(1)}_{L^2}^2
				\nonumber
				\\
				&= 
				\smallnorm{X_L + U_{L, \delta} (1) + (W_{L, \delta^{1/2}} (1)- W_{L, \delta}(1) ) + W_{L, \delta}(1)}_{L^2}^2 \nonumber
				\\
				&= 
				\smallnorm{X_L + W_{L, \delta}(1)}_{L^2}^2 
				+ \norm{U_{L, \delta}(1)}_{L^2}^2
				+ 2 \{ \langle X_L , U_{L,\delta}(1) \rangle_{L^2} + \langle U_{L,\delta}(1) , W_{L,\delta}(1) \rangle_{L^2} \} \nonumber
				\\
				&\qquad 
				+ 2 \langle X_L + V_L(1)  , W_{L, \delta^{1/2}}(1) - W_{L,\delta}(1) \rangle_{L^2}  - \smallnorm{W_{L, \delta^{1/2}}(1) - W_{L, \delta}(1)}_{L^2}^2, \label{massdecomp}
			\end{align}
			and hence, using \eqref{Ufact1}, \eqref{Ufact2} and Cauchy-Schwarz, we obtain
			\begin{align}
				\norm{U_{L, \delta}(1)}_{L^2}^2
				\leq
				\Lambda_L
				&\coloneqq 
				KL 
				- \smallnorm{X_L + W_{L, \delta}(1)}_{L^2}^2 \nonumber
				\\
				& \quad
				+ CL 
				\Big\{ 
				\widetilde{K}^{\frac{1}{p}} M^{\frac{1}{2}} \widetilde{\alpha}^{-\frac{1}{2}} \min \mleft( 1,M\delta^{-\frac{1}{2}} \widetilde{\alpha}^{-1} \kappa^{-1} L^{-1} \mright)^{\frac{p-2}{2p}}
				+ 
				M \delta^{\frac{1}{4}} \widetilde{\alpha}^{-1}
				\Big \} \nonumber
				\\
				& \quad
				+ 2(KL)^{\frac{1}{2}}   \smallnorm{W_{L, \delta^{1/2}} (1) - W_{L, \delta}(1)}_{L^2} 
				+
				\smallnorm{W_{L, \delta^{1/2}} (1) - W_{L, \delta}(1)}_{L^2}^2. \label{UL2bd}
			\end{align}
			Letting 
			\[
				[U_{L, \delta}(1)] \coloneqq \frac{1}{L} \int_{L \T} U_{L, \delta}(1) \, \de x
			\]
			denote the mean, we obtain
			\begin{equation}\label{eq:boundLbar}
				\norm{U_{L, \delta}(1) - [U_{L, \delta}(1)]}_{L^2}^2
				=
				\norm{U_{L, \delta}(1)}_{L^2}^2 - L |[U_{L, \delta}(1)]|^2 \leq \Lambda_L.
			\end{equation}
			Next, by Cauchy-Schwarz, \eqref{EdlMeas}, \eqref{VL2bd} and \eqref{WL2bd}, we have
			\begin{align}
				| [U_{L, \delta}(1)] | 
				&\leq
				\frac{1}{L}  | \mathcal{E}_{\delta^{1/2}}^{\mathsf{c}}  |^{\frac{1}{2}} \norm{U_{L, \delta} (1)}_{L^2} \nonumber
				\\
				&\lesssim
				\frac{1}{L} \min(L, M\delta^{-1/2} \widetilde{\alpha}^{-1} \kappa^{-1} )^{\frac{1}{2}} (\widetilde{\alpha}^{- 1}ML)^{\frac{1}{2}} \nonumber
				\\
				&= 
				M^{\frac{1}{2}} \widetilde{\alpha}^{- \frac{1}{2}} \min(1, M\delta^{-1/2} \widetilde{\alpha}^{-1} \kappa^{-1}L^{-1} )^{\frac{1}{2}}. \label{Umean}
			\end{align}
			Hence, by \Cref{lem:elementary_ineq}, we get for any $0 < \varepsilon_1 < 1$
			\begin{align}
				&\frac{(1 + \overline{\delta}) \sigma}{pL^{\frac{p}{2}-1}}  \norm{U_{L, \delta} (1)}_{L^p}^p \mathbbm{1}_{\{ \norm{X_L + V_L(1)}_{L^2}^2 \leq KL\}} \nonumber
				\\
				&\qquad \leq
				\frac{(1+ \overline{\delta})(1 + \varepsilon_1)\sigma}{pL^{\frac{p}{2}-1}}  \norm{U_{L, \delta} (1) - [U_{L, \delta}(1)]}_{L^p}^p \mathbbm{1}_{\{ \smallnorm{U_{L, \delta}(1) - [U_{L, \delta}(1)]}_{L^2}^2 \leq \Lambda_L\}} 
				\nonumber
				\\ 
				&\qquad\qquad+  \frac{C \varepsilon_1^{- (p-1)} \sigma L}{L^{\frac{p}{2}-1}}|[U_{L, \delta}(1)]|^p \nonumber
				\\
				& \qquad\leq
				\frac{(1+ \overline{\delta})(1 + \varepsilon_1)\sigma}{pL^{\frac{p}{2}-1}}  \norm{U_{L, \delta} (1) - [U_{L, \delta}(1)]}_{L^p}^p \mathbbm{1}_{\{ \smallnorm{U_{L, \delta}(1) - [U_{L, \delta}(1)]}_{L^2}^2 \leq \Lambda_L\}}  \nonumber
				\\
				&\qquad\qquad+  \frac{C \varepsilon_1^{- (p-1)} \sigma}{L^{\frac{p}{2}-2}} M^{\frac{p}{2}} \widetilde{\alpha}^{- \frac{p}{2}} \min(1, M\delta^{-1/2} \widetilde{\alpha}^{-1} \kappa^{-1}L^{-1} )^{\frac{p}{2}}. \label{ULp2}
			\end{align}

			Repeating the calculations in \eqref{massdecomp} and \eqref{UL2bd}, we obtain
			\begin{align}
				\norm{X_L + V_L(1)}_{L^2}^2
				&=
				\smallnorm{X_L + W_{L, \delta}(1)}_{L^2}^2 
				+ \norm{U_{L, \delta}(1)}_{L^2}^2 \nonumber
				\\
				&
				+ 2 \{ \langle X_L , U_{L,\delta}(1) \rangle_{L^2} + \langle U_{L,\delta}(1) , W_{L,\delta}(1) \rangle_{L^2} \} \nonumber
				\\
				& 
				+ 2  \langle X_L + V_L(1)  , W_{L, \delta^{1/2}}(1) - W_{L,\delta}(1) \rangle_{L^2} - \smallnorm{W_{L, \delta^{1/2}} (1) - W_{L, \delta}(1)}_{L^2}^2 \nonumber
				\\
				&\leq
				\smallnorm{X_L + W_{L, \delta}(1)}_{L^2}^2 
				+ \norm{U_{L, \delta}(1) - [U_{L, \delta}(1)]}_{L^2}^2 + L|[U_{L, \delta}(1)]|^2 \nonumber
				\\
				& 
				+ CL 
				\Big\{ 
				\widetilde{K}^{\frac{1}{p}} M^{\frac{1}{2}} \widetilde{\alpha}^{-\frac{1}{2}} \min \mleft( 1,M\delta^{-\frac{1}{2}} \widetilde{\alpha}^{-1} \kappa^{-1} L^{-1} \mright)^{\frac{p-2}{2p}}
				+ 
				M \delta^{\frac{1}{4}} \widetilde{\alpha}^{-1}
				\Big \} \nonumber
				\\
				& 
				+ 2(KL)^{\frac{1}{2}}   \smallnorm{W_{L, \delta^{1/2}} (1) - W_{L, \delta}(1)}_{L^2} - \smallnorm{W_{L, \delta^{1/2}} (1) - W_{L, \delta}(1)}_{L^2}^2. \label{massterm}
			\end{align}

			Combining \eqref{Idiff1}, \eqref{Lpdiffs}, and \eqref{ULp2}, together with \eqref{massterm}, discarding the negative term $- \smallnorm{W_{L, \delta^{1/2}} (1) - W_{L, \delta}(1)}_{L^2}^2$, dropping the indicator for the positive term $2(KL)^{\frac{1}{2}} \smallnorm{W_{L, \delta^{1/2}} (1) - W_{L, \delta}(1)}_{L^2} $, and using $1 - 4\eps \leq 1$ for some of the positive terms, we have shown so far that
			\begin{align}
				&I(X_L, V_L)  \nonumber
				\\
				&\leq
				\mleft(
				\frac{(1+ \overline{\delta})(1 + \varepsilon_1)\sigma}{pL^{\frac{p}{2}-1}}  \norm{U_{L, \delta} (1) - [U_{L, \delta}(1)]}_{L^p}^p  
				+ \frac{\widetilde{\alpha} - \alpha}{2} \norm{U_{L, \delta}(1) - [U_{L, \delta}(1)]}_{L^2}^2
				\mright)
				\times
				\nonumber
				\\
				&\quad \times
				\mathbbm{1}_{\{ \smallnorm{U_{L, \delta}(1) - [U_{L, \delta}(1)]}_{L^2}^2 \leq \Lambda_L\}} 
				+ (1-4\e) \frac{\widetilde{\alpha} - \alpha}{2}  \smallnorm{X_L + W_{L, \delta}(1)}_{L^2}^2 
				- \frac{1}{2} \smallnorm{\dot{V}_L}_{L_t^2([0,1]; H^1_{\widetilde{\alpha}})}^2 
				\nonumber
				\\
				&\quad
				+ (1-4\e) \frac{\widetilde{\alpha} - \alpha}{2} L|[U_{L, \delta}(1)]|^2  \nonumber
				\\
				& \quad
				+ C(\widetilde{\alpha} - \alpha) L 
				\Big\{ 
				\widetilde{K}^{\frac{1}{p}} M^{\frac{1}{2}} \widetilde{\alpha}^{-\frac{1}{2}} \min \mleft( 1,M\delta^{-\frac{1}{2}} \widetilde{\alpha}^{-1} \kappa^{-1} L^{-1} \mright)^{\frac{p-2}{2p}}
				\! + 
				M \delta^{\frac{1}{4}} \widetilde{\alpha}^{-1}
				\Big \} 
				+ 4 \e \frac{\widetilde{\alpha} - \alpha}{2} KL
				\nonumber
				\\
				& \quad
				+ (\widetilde{\alpha} - \alpha) (KL)^{\frac{1}{2}}  \smallnorm{W_{L, \delta^{1/2}} (1) - W_{L, \delta}(1)}_{L^2}  \nonumber
				\\
				&\quad
				+ 
				C \sigma \delta^{\frac{p-2}{4p}} m_{\widetilde{\alpha}}^{(p^2 - 4p + 8)/(4p)} K^{\frac{p^2 + p -2}{4p}} M^{\frac{p^2 - 3p + 6}{4p}} L \nonumber
				\\
				&\quad 
				+ 
				C \varepsilon_1^{- (p-1)} \sigma \widetilde{\alpha}^{- \frac{p}{2}} M^{\frac{p}{2}} L^{ 2 - \frac{p}{2} } \min(1, M\delta^{-1/2} \widetilde{\alpha}^{-1} \kappa^{-1}L^{-1} )^{\frac{p}{2}}.  \label{Imidterm}			
			\end{align}
			Next, we reorganise the term $\smallnorm{\dot{V}_L}_{L_t^2([0,1]; H^1_{\widetilde{\alpha}})}^2$.
			\begin{align}
				- \frac{1}{2} \smallnorm{\dot{V}_L}_{L_t^2([0,1]; H^1_{\widetilde{\alpha}})}^2
				&=
				- \frac{1 - \varepsilon}{2} \smallnorm{\dot{V}_L}_{L_t^2([0,1]; H^1_{\widetilde{\alpha}})}^2
				- \frac{\e}{2} \smallnorm{\dot{V}_L}_{L_t^2([0,1]; H^1_{\widetilde{\alpha}})}^2  \nonumber
				\\
				&=
				- \frac{1 - \varepsilon}{2} 
				\left\{
				\smallnorm{\dot{V}_L}_{L_t^2([0,1]; H^1_{\widetilde{\alpha}})}^2 
				- \smallnorm{\dot{U}_{L, \delta}}_{L_t^2([0,1]; H^1_{\widetilde{\alpha}})}^2 
				- \smallnorm{\dot{W}_{L, \delta}}_{L_t^2([0,1]; H^1_{\widetilde{\alpha}})}^2
				\right\}  \nonumber
				\\
				&\phantom{ {}.... }
				- \frac{1 - \varepsilon}{2} \smallnorm{\dot{U}_{L, \delta}}_{L_t^2([0,1]; H^1_{\widetilde{\alpha}})}^2 
				- \frac{1 - \varepsilon}{2} \smallnorm{\dot{W}_{L, \delta}}_{L_t^2([0,1]; H^1_{\widetilde{\alpha}})}^2
				\nonumber
				\\
				&\phantom{ {}.... }- \frac{\e}{2} \smallnorm{\dot{V}_L}_{L_t^2([0,1]; H^1_{\widetilde{\alpha}})}^2. \label{VL2H1}
			\end{align}
			Using the fact that $U_{L, \delta}(0) = 0$ together with Jensen's inequality, we obtain
			\begin{align}
				- \frac{1 - \varepsilon}{2} \smallnorm{\dot{U}_{L, \delta}}_{L_t^2([0,1]; H^1_{\widetilde{\alpha}})}^2  
				& \leq
				- \frac{1 - \varepsilon}{2} \smallnorm{U_{L, \delta} (1)}_{H^1_{\widetilde{\alpha}}}^2  \nonumber
				\\
				&=
				- \frac{1 - \varepsilon}{2} \smallnorm{U_{L, \delta} (1) - [U_{L, \delta} (1)]}_{H^1_{\widetilde{\alpha}}}^2  - \frac{1 - \varepsilon}{2} \widetilde{\alpha} L |[U_{L, \delta} (1)]|^2.\label{UL2H1bd}
			\end{align}
			Now, using the orthogonality \eqref{Uorthog}, we have
			\begin{align}
				&\int_0^1 \smallnorm{\dot{V}_L(t)}_{H^1_{\widetilde{\alpha}}}^2 \, \de t - \int_0^1 \smallnorm{\dot{U}_{L, \delta}(t)}_{H^1_{\widetilde{\alpha}}}^2 \, \de t - \int_0^1 \smallnorm{\dot{W}_{L, \delta}(t)}_{H^1_{\widetilde{\alpha}}}^2 \, \de t \nonumber
				\\
				&\quad=
				\int_0^1 \smallnorm{\dot{V}_L(t)}_{H^1_{\widetilde{\alpha}}}^2 \, \de t - \int_0^1 \smallnorm{\dot{U}_{L, \delta}(t) + \dot{W}_{L, \delta}(t)}_{H^1_{\widetilde{\alpha}}}^2 \, \de t \nonumber
				\\
				&\quad=
				- 2 \int_0^1  \langle \dot{V}_L(t)  , \dot{W}_{L,\delta}(t) - \dot{W}_{L, \delta^{1/2}}(t) \rangle_{H^1_{\widetilde{\alpha}}} \, \de t - \smallnorm{\dot{W}_{L, \delta} - \dot{W}_{L, \delta^{1/2}}}_{L_t^2([0,1]; H^1_{\widetilde{\alpha}})}^2. \label{L2H1beterms}
			\end{align}
			Using \eqref{defdotW}, the cross term in \eqref{L2H1beterms} can be written as
			\begin{align}
				&\int_0^1 \langle \dot{V}_L(t)  , \dot{W}_{L,\delta}(t) - \dot{W}_{L, \delta^{1/2}}(t) \rangle_{H^1_{\widetilde{\alpha}}} \, \de t \nonumber
				\\
				&\quad= 
				\widetilde{\alpha} \int_0^1 \langle \dot{V}_L(t)  , ( \chi_{L, \delta} \circ F - \chi_{L, \delta^{1/2}} \circ F)\dot{V}_L \rangle_{L^2} \, \de t \nonumber
				\\
				&\qquad +
				\int_0^1 \langle \partial_x \dot{V}_L(t)  , ( \chi_{L, \delta} \circ F - \chi_{L, \delta^{1/2}} \circ F) \partial_x\dot{V}_L \rangle_{L^2} \, \de t \nonumber
				\\
				&\qquad +
				L^{-1} \int_0^1 \langle \partial_x \dot{V}_L(t)  , ( \partial_x F)( \delta^{-1 }\chi'_{L, \delta} \circ F - \delta^{- \frac{1}{2}}\chi'_{L, \delta^{1/2}} \circ F) \dot{V}_L \rangle_{L^2} \, \de t \nonumber
				\\
				&\quad \leq
				L^{-1} \int_0^1 \langle \partial_x \dot{V}_L(t)  , ( \partial_x F)( \delta^{-1 }\chi'_{L, \delta} \circ F - \delta^{- \frac{1}{2}}\chi'_{L, \delta^{1/2}} \circ F) \dot{V}_L \rangle_{L^2} \, \de t, \label{crosstermL2H1}
			\end{align}
			where the inequality follows from the fact that
			\[
				\chi(\delta^{-1} y) - \chi(\delta^{- \frac{1}{2}}y) \leq 0 \quad \text{for all } y \geq 0.
			\] 
			Next, by Cauchy-Schwarz, the triangle inequality, \eqref{dxWdot2}, and the restriction to the event $E_{L,M}$, we have
			\begin{align*}
				&\eqref{crosstermL2H1} 
				\\
				 &\leq
				L^{-1} \int_0^1 \smallnorm{\dot{V}_{L}(t)}_{H^1_{\widetilde{\alpha}}} \Big( \delta^{-1} \smallnorm{( \partial_x F) \chi'_{L, \delta}(F(t, \cdot)) \dot{V}_L(t)}_{L^2} \\
				&\qquad \qquad \qquad \qquad \qquad + \delta^{-\frac{1}{2}} \smallnorm{( \partial_x F) \chi'_{L, \delta^{1/2}}(F(t, \cdot)) \dot{V}_L(t)}_{L^2} \Big) \de t 
				\\
				&\leq
				L^{-1} \left(\int_0^1 \smallnorm{\dot{V}_{L}(t)}_{H^1_{\widetilde{\alpha}}}^2 \, \de t \right)^{\frac{1}{2}} \sum_{\eta \in \{ \delta, \delta^{\frac{1}{2}}\}} \eta^{-1} \left( \int_0^1 \smallnorm{( \partial_x F) \chi'_{L, \eta}(F(t, \cdot)) \dot{V}_L(t)}_{L^2}^2 \, \de t \right)^{\frac{1}{2}} 
				\\
				&\leq
				C L^{-1} \left(\int_0^1 \smallnorm{\dot{V}_{L}(t)}_{H^1_{\widetilde{\alpha}}}^2 \, \de t \right)^{\frac{1}{2}} \sum_{\eta \in \{ \delta, \delta^{\frac{1}{2}}\}} \eta^{-1} \left( \eta^{2}  L^2 \kappa^2 \int_0^1 \int_{ L\T } | \dot{V}_L(t,x) | ^2\, \de x \, \de t \right)^{\frac{1}{2}} 
				\\
				&\leq
				C  M \widetilde{\alpha}^{-\frac12} \kappa L.
			\end{align*}		
			Hence,
			\begin{align}
					&- \frac{1 - \varepsilon}{2} 
					\left\{
					\smallnorm{\dot{V}_L}_{L_t^2([0,1]; H^1_{\widetilde{\alpha}})}^2 
					- \smallnorm{\dot{U}_{L, \delta}}_{L_t^2([0,1]; H^1_{\widetilde{\alpha}})}^2 
					- \smallnorm{\dot{W}_{L, \delta}}_{L_t^2([0,1]; H^1_{\widetilde{\alpha}})}^2
					\right\} \nonumber
					\\
					&\qquad \leq
					C  M \widetilde{\alpha}^{-\frac12} \kappa L + \frac{1}{2} \smallnorm{\dot{W}_{L, \delta} - \dot{W}_{L, \delta^{1/2}}}_{L_t^2([0,1]; H^1_{\widetilde{\alpha}})}^2. \label{diffL2H1bd}
			\end{align}
			Combining \eqref{Imidterm}, \eqref{VL2H1}, \eqref{UL2H1bd}, and \eqref{diffL2H1bd} with \eqref{AA0}, and using that $(1-4\e) (\widetilde{\alpha} - \alpha) \leq (1-\eps) \widetilde{\alpha}$, we obtain
			\begin{align}
				&I(X_L, V_L)  \nonumber
				\\
				&\leq
				\mleft(
				\frac{(1+ \overline{\delta})(1 + \varepsilon_1)\sigma}{pL^{\frac{p}{2}-1}}  \norm{U_{L, \delta} (1) - [U_{L, \delta}(1)]}_{L^p}^p  
				+ \frac{\widetilde{\alpha} - \alpha}{2} \norm{U_{L, \delta}(1) - [U_{L, \delta}(1)]}_{L^2}^2
				\mright)
				\times 
				\nonumber
				\\
				&\qquad \times
				\mathbbm{1}_{\{ \smallnorm{U_{L, \delta}(1) - [U_{L, \delta}(1)]}_{L^2}^2 \leq \Lambda_L\}} 
				\nonumber
				\\
				&\quad
				+ (1-4\e) \frac{\widetilde{\alpha} - \alpha}{2}  \smallnorm{X_L + W_{L, \delta}(1)}_{L^2}^2 
				+ C  M \widetilde{\alpha}^{-\frac12} \kappa L 
				+ \frac{1}{2} \smallnorm{\dot{W}_{L, \delta} - \dot{W}_{L, \delta^{1/2}}}_{L_t^2([0,1]; H^1_{\widetilde{\alpha}})}^2  \nonumber
				\\
				&\quad
				- \frac{1 - \varepsilon}{2} \smallnorm{U_{L, \delta} (1) - [U_{L, \delta} (1)]}_{H^1_{\widetilde{\alpha}}}^2
				- \frac{1 - \varepsilon}{2} \smallnorm{\dot{W}_{L, \delta}}_{L_t^2([0,1]; H^1_{\widetilde{\alpha}})}^2
				- \frac{\e}{2} \smallnorm{\dot{V}_L}_{L_t^2([0,1]; H^1_{\widetilde{\alpha}})}^2
				\nonumber
				\\
				& \quad
				+ C(\widetilde{\alpha} - \alpha) L 
				\Big\{ 
				\widetilde{K}^{\frac{1}{p}} M^{\frac{1}{2}} \widetilde{\alpha}^{-\frac{1}{2}} \min \mleft( 1,M\delta^{-\frac{1}{2}} \widetilde{\alpha}^{-1} \kappa^{-1} L^{-1} \mright)^{\frac{p-2}{2p}}
				\!+ 
				M \delta^{\frac{1}{4}} \widetilde{\alpha}^{-1}
				\Big \} 
				+ 4 \e \frac{\widetilde{\alpha} - \alpha}{2} KL
				\nonumber
				\\
				& \quad
				+ (\widetilde{\alpha} - \alpha) (KL)^{\frac{1}{2}}  \smallnorm{W_{L, \delta^{1/2}} (1) - W_{L, \delta}(1)}_{L^2}  \nonumber
				\\
				&\quad
				+ 
				C \sigma \delta^{\frac{p-2}{4p}} m_{\widetilde{\alpha}}^{(p^2 - 4p + 8)/(4p)} K^{\frac{p^2 + p -2}{4p}} M^{\frac{p^2 - 3p + 6}{4p}} L \nonumber
				\\
				&\quad 
				+ 
				C \varepsilon_1^{- (p-1)} \sigma \widetilde{\alpha}^{- \frac{p}{2}} M^{\frac{p}{2}} L^{ 2 - \frac{p}{2} } \min(1, M\delta^{-1/2} \widetilde{\alpha}^{-1} \kappa^{-1}L^{-1} )^{\frac{p}{2}} \nonumber
				\\
				&\leq
				\bigg(
				\frac{(1+ \overline{\delta})(1 + \varepsilon_1)\sigma}{pL^{\frac{p}{2}-1}}  \norm{U_{L, \delta} (1) - [U_{L, \delta}(1)]}_{L^p}^p  
				- \frac{1 - \varepsilon}{2} \smallnorm{U_{L, \delta} (1) - [U_{L, \delta} (1)]}_{H^1_{\alpha}}^2 \nonumber
				\\
				&\quad
				+ \varepsilon \frac{\widetilde{\alpha} - \alpha}{2} \norm{U_{L, \delta} (1) - [U_{L, \delta}(1)]}_{L^2}^2
				\bigg)
				\mathbbm{1}_{\{ \smallnorm{U_{L, \delta}(1) - [U_{L, \delta}(1)]}_{L^2}^2 \leq \Lambda_L\}} 
				\nonumber
				\\
				&\quad
				+ 
				(1-4\e)
				\frac{\widetilde{\alpha} - \alpha}{2}  \smallnorm{X_L + W_{L, \delta}(1)}_{L^2}^2 
				- \frac{1 - \varepsilon}{2} \smallnorm{\dot{W}_{L, \delta}}_{L_t^2([0,1]; H^1_{\widetilde{\alpha}})}^2
				- \frac{\e}{2} \smallnorm{\dot{V}_L}_{L_t^2([0,1]; H^1_{\widetilde{\alpha}})}^2
				\nonumber
				\\
				&\quad
				+ C  M \widetilde{\alpha}^{-\frac12} \kappa L 
				+ \frac{1}{2} \smallnorm{\dot{W}_{L, \delta} - \dot{W}_{L, \delta^{1/2}}}_{L_t^2([0,1]; H^1_{\widetilde{\alpha}})}^2  
                \nonumber
				\\
				& \quad
				+ C(\widetilde{\alpha} - \alpha) L 
				\Big\{ 
				\widetilde{K}^{\frac{1}{p}} M^{\frac{1}{2}} \widetilde{\alpha}^{-\frac{1}{2}} \min \mleft( 1,M\delta^{-\frac{1}{2}} \widetilde{\alpha}^{-1} \kappa^{-1} L^{-1} \mright)^{\frac{p-2}{2p}}
				\!+ 
				M \delta^{\frac{1}{4}} \widetilde{\alpha}^{-1}
				\Big \}
				+ 4 \e \frac{\widetilde{\alpha} - \alpha}{2} KL
				\nonumber
				\\
				& \quad
				+ (\widetilde{\alpha} - \alpha) (KL)^{\frac{1}{2}}  \smallnorm{W_{L, \delta^{1/2}} (1) - W_{L, \delta}(1)}_{L^2}  \nonumber
				\\
				&\quad
				+ 
				C \sigma \delta^{\frac{p-2}{4p}} m_{\widetilde{\alpha}}^{(p^2 - 4p + 8)/(4p)} K^{\frac{p^2 + p -2}{4p}} M^{\frac{p^2 - 3p + 6}{4p}} L \nonumber
				\\
				&\quad
				+ 
				C \varepsilon_1^{- (p-1)} \sigma \widetilde{\alpha}^{- \frac{p}{2}} M^{\frac{p}{2}} L^{ 2 - \frac{p}{2} } \min(1, M\delta^{-1/2} \widetilde{\alpha}^{-1} \kappa^{-1}L^{-1} )^{\frac{p}{2}}. \nonumber
				\\
				&\leq
				A_{\gamma, \alpha} \mleft(\Lambda_L, L , p, (1 + \overline{\delta})(1 + \varepsilon_1) \sigma \mright)_+
				+ (1-4\e)\frac{\widetilde{\alpha} - \alpha}{2}  \smallnorm{X_L + W_{L, \delta}(1)}_{L^2}^2 
				\nonumber
				\\
				&\quad
				- \frac{1 - \varepsilon}{2} \smallnorm{\dot{W}_{L, \delta}}_{L_t^2([0,1]; H^1_{\widetilde{\alpha}})}^2
				- \frac{\e}{2} \smallnorm{\dot{V}_L}_{L_t^2([0,1]; H^1_{\widetilde{\alpha}})}^2
				\nonumber
				\\
				&\quad
				+ \varepsilon \frac{\widetilde{\alpha} - \alpha}{2} (\Lambda_L)_+
				+ C  M \widetilde{\alpha}^{-\frac12} \kappa L 
				+ \frac{1}{2} \smallnorm{\dot{W}_{L, \delta} - \dot{W}_{L, \delta^{1/2}}}_{L_t^2([0,1]; H^1_{\widetilde{\alpha}})}^2  
				\nonumber
				\\
				& \quad
				+ C(\widetilde{\alpha} - \alpha) L 
				\Big\{ 
				\widetilde{K}^{\frac{1}{p}} M^{\frac{1}{2}} \widetilde{\alpha}^{-\frac{1}{2}} \min \mleft( 1,M\delta^{-\frac{1}{2}} \widetilde{\alpha}^{-1} \kappa^{-1} L^{-1} \mright)^{\frac{p-2}{2p}}
				\!+ 
				M \delta^{\frac{1}{4}} \widetilde{\alpha}^{-1}
				\Big \} 
				+ 4 \e \frac{\widetilde{\alpha} - \alpha}{2} KL
				\nonumber
				\\
				& \quad
				+ (\widetilde{\alpha} - \alpha) (KL)^{\frac{1}{2}}  \smallnorm{W_{L, \delta^{1/2}} (1) - W_{L, \delta}(1)}_{L^2}  \nonumber
				\\
				&\quad
				+ 
				C \sigma \delta^{\frac{p-2}{4p}} m_{\widetilde{\alpha}}^{(p^2 - 4p + 8)/(4p)} K^{\frac{p^2 + p -2}{4p}} M^{\frac{p^2 - 3p + 6}{4p}} L 
				\nonumber
				\\
				&\quad
				+
				C \varepsilon_1^{- (p-1)} \sigma \widetilde{\alpha}^{- \frac{p}{2}} M^{\frac{p}{2}} L^{ 2 - \frac{p}{2} } \min(1, M\delta^{-1/2} \widetilde{\alpha}^{-1} \kappa^{-1}L^{-1} )^{\frac{p}{2}},
				\label{Imidterm2}
			\end{align}
			where $\gamma = \frac{1-\e}{2}$. By \eqref{ALip}, we have
			\begin{align*}
				&\big| 
				A_{\gamma, \alpha} \mleft(\Lambda_L, L , p, (1 + \overline{\delta})(1 + \varepsilon_1) \sigma \mright)_+
				\\
				&\qquad \qquad \qquad \qquad \qquad \qquad-
				A_{\gamma, \alpha} \big( KL - \norm{X_L + W_{L, \delta}(1)}_{L^2}^2, L , p, (1 + \overline{\delta})(1 + \varepsilon_1) \sigma \big)_+
				\big| \nonumber
				\\
				&\quad\leq
				\frac{p+2}{6-p} \left(\frac{(1 + \overline{\delta})(1 + \varepsilon_1) \sigma}{L^{\frac{p}{2}-1}}\right)^{\frac{4}{6-p}} A_0^\gamma\, (\Lambda_L)_+^{\frac{2p-4}{6-p}} \,\big| (\Lambda_L)_+- \big(KL - \norm{X_L + W_{L, \delta}(1)}_{L^2}^2 \big)_+ \big|
                \\
                &\quad\lesssim_p
                \left(\frac{\sigma}{L^{\frac{p}{2}-1}}\right)^{\frac{4}{6-p}} A_0^\gamma\, (\Lambda_L)_+^{\frac{2p-4}{6-p}} \,\big| \Lambda_L - \big(KL - \norm{X_L + W_{L, \delta}(1)}_{L^2}^2 \big) \big|,
			\end{align*}
            where we used that $A_{\gamma,\alpha}\big(s,L,p,(1 + \overline{\delta})(1 + \varepsilon_1)\sigma\big)_+ = A_{\gamma,\alpha}\big(s_+,L,p,(1 + \overline{\delta})(1 + \varepsilon_1)\sigma\big)_+$, $0 < \overline{\delta}, \eps_1 < 1$, and $|a_+-b_+| \leq |a-b|$.
			Furthermore, by \eqref{WL2bd}, we get
			\[
				\smallnorm{W_{L, \delta^{1/2}} (1)- W_{L, \delta}(1)}_{L^2} 
				\leq \smallnorm{W_{L, \delta^{1/2}}(1)}_{L^2} + \smallnorm{W_{L, \delta}(1)}_{L^2} 
				\leq
				2 \left(\frac{ML}{\widetilde{\alpha}}\right)^{\frac{1}{2}}
			\]
			and hence, using Young's inequality, throwing away the negative term, estimating the minimum by 1, and using that $(a_1 + a_2 + a_3)^r \lesssim_r a_1^r + a_2^r + a_3^r$ for any $r > 0$, we obtain
			\begin{align*}
				(\Lambda_L)_+^{\frac{2p-4}{6-p}}
				&\lesssim
				\left(
				K 
				+ 
				\Big\{ 
				\widetilde{K}^{\frac{1}{p}} M^{\frac{1}{2}} \widetilde{\alpha}^{-\frac{1}{2}} 
				+ 
				M \delta^{\frac{1}{4}} \widetilde{\alpha}^{-1}
				\Big \}
				+ 
				K^{\frac{1}{2}} M^{\frac{1}{2}} \widetilde{\alpha}^{-\frac{1}{2}}
				+
				M \widetilde{\alpha}^{-1}
				\right)^{\frac{2p-4}{6-p}}L^{\frac{2p-4}{6-p}}
				\\
				&\lesssim 
				\left( K + M \widetilde{\alpha}^{-1} + \widetilde{K}^{\frac{2}{p}} \right)^{\frac{2p-4}{6-p}} L^{\frac{2p-4}{6-p}}
				\\
				&\lesssim_p
				\left( K^{\frac{2p-4}{6-p}} + M^{\frac{2p-4}{6-p}} \widetilde{\alpha}^{-\frac{2p-4}{6-p}} + \widetilde{K}^{\frac{2(2p-4)}{p(6-p)}} \right) L^{\frac{2p-4}{6-p}}.
			\end{align*}
			Thus, we obtain
			\begin{align}
				&\big| 
				A_{\gamma, \alpha} \mleft(\Lambda_L, L , p, (1 + \overline{\delta})(1 + \varepsilon_1) \sigma \mright)_+
				\nonumber
				\\
				&\qquad \qquad \qquad \qquad \qquad \qquad \quad
				-
				A_{\gamma, \alpha} \big( KL - \norm{X_L + W_{L, \delta}(1)}_{L^2}^2, L , p, (1 + \overline{\delta})(1 + \varepsilon_1) \sigma \big)_+
				\big| \nonumber
				\\
				&\lesssim_p
				 \sigma^{\frac{4}{6-p}} \left( K^{\frac{2p-4}{6-p}} + M^{\frac{2p-4}{6-p}} \widetilde{\alpha}^{-\frac{2p-4}{6-p}} + \widetilde{K}^{\frac{2(2p-4)}{p(6-p)}} \right)
				 \times
				 \nonumber
				 \\
				 &\qquad\times
				 \bigg\{ 
				 L 
				 \Big[
				 \widetilde{K}^{\frac{1}{p}} M^{\frac{1}{2}} \widetilde{\alpha}^{-\frac{1}{2}} \min \mleft( 1,M\delta^{-\frac{1}{2}} \widetilde{\alpha}^{-1} \kappa^{-1} L^{-1} \mright)^{\frac{p-2}{2p}} 
				 + 
				 M \delta^{\frac{1}{4}} \widetilde{\alpha}^{-1}
				 \Big]
				 \nonumber
				 \\
				 & \qquad \qquad \quad
				 + (KL)^{\frac{1}{2}}   \smallnorm{W_{L, \delta^{1/2}} (1) - W_{L, \delta}(1)}_{L^2} 
				 +
				 \smallnorm{W_{L, \delta^{1/2}}(1) - W_{L, \delta}(1)}_{L^2}^2 
				 \bigg\} \nonumber
				 \\
				 &\lesssim_p
				 \sigma^{\frac{4}{6-p}} \left( K^{\frac{2p-4}{6-p}} + M^{\frac{2p-4}{6-p}} \widetilde{\alpha}^{-\frac{2p-4}{6-p}} + \widetilde{K}^{\frac{2(2p-4)}{p(6-p)}} \right)
				 \times
				 \nonumber
				 \\
				 & \qquad
				 \times
				 \bigg\{ 
				 L 
				 \Big[
				 \widetilde{K}^{\frac{1}{p}} M^{\frac{1}{2}} \widetilde{\alpha}^{-\frac{1}{2}} \min \mleft( 1,M\delta^{-\frac{1}{2}} \widetilde{\alpha}^{-1} \kappa^{-1} L^{-1} \mright)^{\frac{p-2}{2p}} 
				 + 
				 M \delta^{\frac{1}{4}} \widetilde{\alpha}^{-1}
				 \Big]
				 \nonumber
				 \\
				 & \qquad \qquad \quad
				 + KL \varepsilon_2 + \varepsilon_2^{-1}  \smallnorm{W_{L, \delta^{1/2}}(1) - W_{L, \delta}(1)}_{L^2}^2
				 \bigg\}, \label{Adiff}
			\end{align}
			where we used Young's inequality in the second to last step for any $0 < \varepsilon_2 < 1$. Combining \eqref{Imidterm2} with \eqref{Adiff}, and using Young's inequality with the same $\varepsilon_2$, we get
			\begin{align}
				&I(X_L, V_L)  \nonumber
				\\
				&\leq
				A_{\gamma, \alpha} \big( KL - \norm{X_L + W_{L, \delta}(1)}_{L^2}^2, L , p, (1 + \overline{\delta})(1 + \varepsilon_1) \sigma \big)_+
				\nonumber
				\\
				&\qquad 
				+ (1-4\e) \frac{\widetilde{\alpha} - \alpha}{2}  \smallnorm{X_L + W_{L, \delta}(1)}_{L^2}^2 
				- \frac{1 - \varepsilon}{2} \smallnorm{\dot{W}_{L, \delta}}_{L_t^2([0,1]; H^1_{\widetilde{\alpha}})}^2
				- \frac{\e}{2} \smallnorm{\dot{V}_L}_{L_t^2([0,1]; H^1_{\widetilde{\alpha}})}^2
				\nonumber
				\\
				&\qquad
				+
				C_p \sigma^{\frac{4}{6-p}} \left( K^{\frac{2p-4}{6-p}} + M^{\frac{2p-4}{6-p}} \widetilde{\alpha}^{-\frac{2p-4}{6-p}} + \widetilde{K}^{\frac{2(2p-4)}{p(6-p)}} \right)
				\times \nonumber
				\\
				&\qquad \quad
				\times
				\bigg\{ 
				L 
				\Big[
				\widetilde{K}^{\frac{1}{p}} M^{\frac{1}{2}} \widetilde{\alpha}^{-\frac{1}{2}} \min \mleft( 1,M\delta^{-\frac{1}{2}} \widetilde{\alpha}^{-1} \kappa^{-1} L^{-1} \mright)^{\frac{p-2}{2p}}
				+ 
				M \delta^{\frac{1}{4}} \widetilde{\alpha}^{-1}
				\Big]
				\nonumber
				\\
				& \qquad \qquad \quad\quad
				+ KL \varepsilon_2 + \varepsilon_2^{-1}  \smallnorm{W_{L, \delta^{1/2}} (1) - W_{L, \delta}(1)}_{L^2}^2
				\bigg\} \nonumber
				\\
				&\qquad
				+ \varepsilon \frac{\widetilde{\alpha} - \alpha}{2} 
				\Big(
				5KL 
				+ CL 
				\Big\{ 
				\widetilde{K}^{\frac{1}{p}} M^{\frac{1}{2}} \widetilde{\alpha}^{-\frac{1}{2}} \min \mleft( 1,M\delta^{-\frac{1}{2}} \widetilde{\alpha}^{-1} \kappa^{-1} L^{-1} \mright)^{\frac{p-2}{2p}}
				+ 
				M \delta^{\frac{1}{4}} \widetilde{\alpha}^{-1}
				\Big \} \nonumber
				\\
				& \qquad
				+ K L \varepsilon_2  + C\varepsilon_{2}^{-1}  \smallnorm{W_{L, \delta^{1/2}} (1) - W_{L, \delta}(1)}_{L^2}^2
				\Big)\nonumber
				\\
				& \qquad
				+ C  M \widetilde{\alpha}^{-\frac12} \kappa L 
				+ \frac{1}{2} \smallnorm{\dot{W}_{L, \delta} - \dot{W}_{L, \delta^{1/2}}}_{L_t^2([0,1]; H^1_{\widetilde{\alpha}})}^2  
				\nonumber
				\\
				& \qquad
				+ C(\widetilde{\alpha} - \alpha) L 
				\Big\{ 
				\widetilde{K}^{\frac{1}{p}} M^{\frac{1}{2}} \widetilde{\alpha}^{-\frac{1}{2}} \min \mleft( 1,M\delta^{-\frac{1}{2}} \widetilde{\alpha}^{-1} \kappa^{-1} L^{-1} \mright)^{\frac{p-2}{2p}}
				+ 
				M \delta^{\frac{1}{4}} \widetilde{\alpha}^{-1}
				\Big \} \nonumber
				\\
				& \qquad
				+ 
				C (\widetilde{\alpha} - \alpha)
				\mleft(
				K L \varepsilon_2  + \varepsilon_{2}^{-1}  \smallnorm{W_{L, \delta^{1/2}} (1)- W_{L, \delta}(1)}_{L^2}^2 \mright) \nonumber
				\\
				&\qquad
				+ 
				C \sigma \delta^{\frac{p-2}{4p}} m_{\widetilde{\alpha}}^{(p^2 - 4p + 8)/(4p)} K^{\frac{p^2 + p -2}{4p}} M^{\frac{p^2 - 3p + 6}{4p}} L \nonumber
				\\
				& \qquad
				+
				C \varepsilon_1^{- (p-1)} \sigma \widetilde{\alpha}^{- \frac{p}{2}} M^{\frac{p}{2}} L^{ 2 - \frac{p}{2} } \min(1, M\delta^{-1/2} \widetilde{\alpha}^{-1} \kappa^{-1}L^{-1} )^{\frac{p}{2}}
				\nonumber
				\\
				&\leq
				A_{\gamma, \alpha} \big( KL - \norm{X_L + W_{L, \delta}(1)}_{L^2}^2, L , p, (1 + \overline{\delta})(1 + \varepsilon_1) \sigma \big)_+
				\nonumber
				\\
				& \qquad
				+ (1-4\e) \frac{\widetilde{\alpha} - \alpha}{2}  \smallnorm{X_L + W_{L, \delta}(1)}_{L^2}^2 
				- \frac{1 - \varepsilon}{2} \smallnorm{\dot{W}_{L, \delta}}_{L_t^2([0,1]; H^1_{\widetilde{\alpha}})}^2
				- \frac{\e}{2} \smallnorm{\dot{V}_L}_{L_t^2([0,1]; H^1_{\widetilde{\alpha}})}^2
				\nonumber
				\\
				&\qquad
				+
				C_p
				\left(
				\sigma^{\frac{4}{6-p}} 
				\Big(
				K^{\frac{2p-4}{6-p}} + M^{\frac{2p-4}{6-p}} \widetilde{\alpha}^{-\frac{2p-4}{6-p}} + \widetilde{K}^{\frac{2(2p-4)}{p(6-p)}} 
				\Big) + \widetilde{\alpha} - \alpha
				\right) \times \nonumber
				\\
				&\qquad \quad
				\times
				\bigg\{ 
				L 
				\Big[
				\widetilde{K}^{\frac{1}{p}} M^{\frac{1}{2}} \widetilde{\alpha}^{-\frac{1}{2}} \min \mleft( 1,M\delta^{-\frac{1}{2}} \widetilde{\alpha}^{-1} \kappa^{-1} L^{-1} \mright)^{\frac{p-2}{2p}}
				+ 
				M \delta^{\frac{1}{4}} \widetilde{\alpha}^{-1}
				+ K \varepsilon_2 \Big]
				\nonumber
				\\
				& \qquad \qquad \qquad
				+\varepsilon_2^{-1}  \smallnorm{W_{L, \delta^{1/2}} (1)- W_{L, \delta}(1)}_{L^2}^2
				\bigg\} \nonumber
				\\
				&\qquad
				+ 5 \varepsilon \frac{\widetilde{\alpha} - \alpha}{2} 
				KL
				+ C  M \widetilde{\alpha}^{-\frac12} \kappa L 
				+ \frac{1}{2} \smallnorm{\dot{W}_{L, \delta} - \dot{W}_{L, \delta^{1/2}}}_{L_t^2([0,1]; H^1_{\widetilde{\alpha}})}^2  
				\nonumber
				\\
				&\qquad
				+ 
				C \sigma \delta^{\frac{p-2}{4p}} m_{\widetilde{\alpha}}^{(p^2 - 4p + 8)/(4p)} K^{\frac{p^2 + p -2}{4p}} M^{\frac{p^2 - 3p + 6}{4p}} L
				\nonumber
				\\
				& \qquad
				+
				C \varepsilon_1^{- (p-1)} \sigma \widetilde{\alpha}^{- \frac{p}{2}} M^{\frac{p}{2}} L^{ 2 - \frac{p}{2} } \min(1, M\delta^{-1/2} \widetilde{\alpha}^{-1} \kappa^{-1}L^{-1} )^{\frac{p}{2}}
				\nonumber
				\\
				&\leq
				A_{\gamma, \alpha} \big( KL - \norm{X_L + W_{L, \delta}(1)}_{L^2}^2, L , p, (1 + \overline{\delta})(1 + \varepsilon_1) \sigma \big)_+
				\nonumber
				\\
				& \qquad
				+ (1-4\e) \frac{\widetilde{\alpha} - \alpha}{2}  \smallnorm{X_L + W_{L, \delta}(1)}_{L^2}^2 
				- \frac{1 - \varepsilon}{2} \smallnorm{\dot{W}_{L, \delta}}_{L_t^2([0,1]; H^1_{\widetilde{\alpha}})}^2
				- \frac{\e}{2} \smallnorm{\dot{V}_L}_{L_t^2([0,1]; H^1_{\widetilde{\alpha}})}^2
				\nonumber
				\\
				&\qquad
				+
				C_p L
				\left(
				\sigma^{\frac{4}{6-p}} 
				\Big(
				K^{\frac{2p-4}{6-p}} + M^{\frac{2p-4}{6-p}} \widetilde{\alpha}^{-\frac{2p-4}{6-p}} + \widetilde{K}^{\frac{2(2p-4)}{p(6-p)}} 
				\Big) + \widetilde{\alpha}
				\right) \times \nonumber
				\\
				&\qquad \quad
				\times
				\Big[
				\widetilde{K}^{\frac{1}{p}} M^{\frac{1}{2}} \widetilde{\alpha}^{-\frac{1}{2}} \min \mleft( 1,M\delta^{-\frac{1}{2}} \widetilde{\alpha}^{-1} \kappa^{-1} L^{-1} \mright)^{\frac{p-2}{2p}}
				+ 
				M \delta^{\frac{1}{4}} \widetilde{\alpha}^{-1}
				+ K \varepsilon_2 \Big]
				\nonumber
				\\
				&\qquad
				+ 
				C_p \varepsilon_2^{-1} \widetilde{\alpha}^{-1} 
				\left(
				\sigma^{\frac{4}{6-p}} A_0
				\Big(
				K^{\frac{2p-4}{6-p}} + M^{\frac{2p-4}{6-p}} \widetilde{\alpha}^{-\frac{2p-4}{6-p}} + \widetilde{K}^{\frac{2(2p-4)}{p(6-p)}} 
				\Big) + \widetilde{\alpha}
				\right) 
				\times
				\nonumber
				\\
				& \qquad \quad
				\times
				\smallnorm{\dot{W}_{L, \delta} - \dot{W}_{L, \delta^{1/2}}}_{L_t^2([0,1]; H^1_{\widetilde{\alpha}})}^2  
				\nonumber
				\\
				&\qquad
				+L 
				\left\{
				5 \varepsilon \frac{\widetilde{\alpha} - \alpha}{2} K
				+
				C  M \widetilde{\alpha}^{-\frac12} \kappa
				+
				C \sigma \delta^{\frac{p-2}{4p}} m_{\widetilde{\alpha}}^{(p^2 - 4p + 8)/(4p)} K^{\frac{p^2 + p -2}{4p}} M^{\frac{p^2 - 3p + 6}{4p}} \right\}
				\nonumber
				\\
				&\qquad
				+
				C \varepsilon_1^{- (p-1)} \sigma \widetilde{\alpha}^{- \frac{p}{2}} M^{\frac{p}{2}} L^{ 2 - \frac{p}{2} } \min(1, M\delta^{-1/2} \widetilde{\alpha}^{-1} \kappa^{-1}L^{-1} )^{\frac{p}{2}},
				\label{Imidterm3}
			\end{align}
			where the last inequality uses
			\[
				\smallnorm{W_{L, \delta^{1/2}} (1)- W_{L, \delta}(1)}_{L^2}^2 \leq \widetilde{\alpha}^{-1} \smallnorm{\dot{W}_{L, \delta} - \dot{W}_{L, \delta^{1/2}}}_{L_t^2([0,1]; H^1_{\widetilde{\alpha}})}^2  
			\]
			by the fact that $W_{L, \delta^{1/2}} (0) = W_{L, \delta}(0)=0$ and Jensen's inequality.
			
			Next, fix $0 < \beta < 1$ and recall that $\kappa = L^{- \beta}$. By Young's inequality, we get for any $\varepsilon_3 > 0$,
			\begin{align*}
				&C_p L
				\left(
				\sigma^{\frac{4}{6-p}} 
				\Big(
				K^{\frac{2p-4}{6-p}} + M^{\frac{2p-4}{6-p}} \widetilde{\alpha}^{-\frac{2p-4}{6-p}} + \widetilde{K}^{\frac{2(2p-4)}{p(6-p)}} 
				\Big) + \widetilde{\alpha}
				\right)
				\widetilde{K}^{\frac{1}{p}} M^{\frac{1}{2}} \widetilde{\alpha}^{-\frac{1}{2}}
				\times
				\\
				& \qquad
				\times
				\min \mleft( 1,M\delta^{-\frac{1}{2}} \widetilde{\alpha}^{-1} L^{-1 + \beta} \mright)^{\frac{p-2}{2p}}
				\\
				&\quad
				\leq
				C(K, \widetilde{K}, M , p , \sigma, \widetilde{\alpha})\delta^{- \frac{p-2}{4p}} L^{1 - \frac{(1 - \beta)(p-2)}{2p}}
				\\
				&\quad\leq
				C(K, \widetilde{K}, M , p , \sigma, \widetilde{\alpha}, \beta)
				\varepsilon_3 \delta^{- \frac{p-2}{4p -(1- \beta)(p-2) }} L 
				+ \varepsilon_3^{- \frac{4p - (1-\beta)(p-2)}{(1-\beta)(p-2)}}L^{-1}.
			\end{align*}
			Again, by Young's inequality, we have
			\begin{equation*}
				CM \widetilde{\alpha}^{-\frac{1}{2}} \kappa L
				\leq
				C(M, \widetilde{\alpha})L^{1 - \beta}
				\leq C(M, \widetilde{\alpha}, \beta) \varepsilon_4 L + \varepsilon_4^{-\frac{2-\beta}{\beta}}L^{-1},
			\end{equation*}
			for any $\varepsilon_4 >0$. Combining this with \eqref{Imidterm3} we obtain
			\begin{align*}
				&I(X_L, V_L)  \nonumber
				\\
				&\leq
				A_{\gamma, \alpha} \big( KL - \norm{X_L + W_{L, \delta}(1)}_{L^2}^2, L , p, (1 + \overline{\delta})(1 + \varepsilon_1) \sigma \big)_+
				\nonumber
				\\
				&\qquad+ (1-4\e) \frac{\widetilde{\alpha} - \alpha}{2}  \smallnorm{X_L + W_{L, \delta}(1)}_{L^2}^2 
				+ 5 \varepsilon \frac{\widetilde{\alpha} - \alpha}{2} K L
				\nonumber
				\\
				&\qquad 
				- \frac{1 - \varepsilon}{2} \smallnorm{\dot{W}_{L, \delta}}_{L_t^2([0,1]; H^1_{\widetilde{\alpha}})}^2
				- \frac{\e}{4} \smallnorm{\dot{V}_L}_{L_t^2([0,1]; H^1_{\widetilde{\alpha}})}^2
				\nonumber
				\\
				&\qquad
				+ 
				C_p \varepsilon_2^{-1} \widetilde{\alpha}^{-1} 
				\left(
				\sigma^{\frac{4}{6-p}} A_0
				\Big(
				K^{\frac{2p-4}{6-p}} + M^{\frac{2p-4}{6-p}} \widetilde{\alpha}^{-\frac{2p-4}{6-p}} + \widetilde{K}^{\frac{2(2p-4)}{p(6-p)}} 
				\Big) 
				+ \widetilde{\alpha}
				\right) \times
				\nonumber
				\\
				&\qquad \quad
				\times
				\smallnorm{\dot{W}_{L, \delta} - \dot{W}_{L, \delta^{1/2}}}_{L_t^2([0,1]; H^1_{\widetilde{\alpha}})}^2  
				\nonumber
				\\
				&\qquad
				+
				C \varepsilon_1^{- (p-1)} \sigma \widetilde{\alpha}^{- \frac{p}{2}} M^{\frac{p}{2}} L^{ 2 - \frac{p}{2} } \min(1, M\delta^{-1/2} \widetilde{\alpha}^{-1} \kappa^{-1}L^{-1} )^{\frac{p}{2}} 
				\nonumber
				\\
				&\qquad
				+ L^{-1} \left[ \varepsilon_3^{- \frac{4p - (1-\beta)(p-2)}{(1-\beta)(p-2)}} + \varepsilon_4^{-\frac{2-\beta}{\beta}}\right] \nonumber
				\\
				&\qquad
				+
				C_p L
				\left(
				\sigma^{\frac{4}{6-p}} 
				\Big(
				K^{\frac{2p-4}{6-p}} + M^{\frac{2p-4}{6-p}} \widetilde{\alpha}^{-\frac{2p-4}{6-p}} + \widetilde{K}^{\frac{2(2p-4)}{p(6-p)}} 
				\Big) + \widetilde{\alpha}
				\right)
				\Big[
				M \delta^{\frac{1}{4}} \widetilde{\alpha}^{-1}
				+ K \varepsilon_2 \Big]
				\nonumber
				\\
				&\qquad
				+L 
				\left\{
				C \sigma \delta^{\frac{p-2}{4p}} m_{\widetilde{\alpha}}^{(p^2 - 4p + 8)/(4p)} K^{\frac{p^2 + p -2}{4p}} M^{\frac{p^2 - 3p + 6}{4p}}
				\right\}
				\nonumber
				\\
				&\qquad
				+ C(K, \widetilde{K}, M , p , \sigma, \widetilde{\alpha}, \beta)
				\varepsilon_3 \delta^{- \frac{p-2}{4p -(1- \beta)(p-2) }} L 
				+ C(M, \widetilde{\alpha}, \beta) \varepsilon_4 L
				\nonumber
				\\
				& \qquad
				- \frac{\e}{4} \smallnorm{\dot{V}_L}_{L_t^2([0,1]; H^1_{\widetilde{\alpha}})}^2.
				\nonumber
			\end{align*}
			Since we are on the event $E_{L,M}$, most error terms of size $L$ can be absorbed into the $- \frac{\e}{4} \smallnorm{\dot{V}_L}_{L_t^2([0,1]; H^1_{\widetilde{\alpha}})}^2$ term, after choosing the parameters
			\begin{align*}
				0 < \delta_* &= \delta_*(K, \widetilde{K}, M, p, \sigma, \e, \widetilde{\alpha}) \leq \delta_0, \\
				0 < \e_2 &= \e_2(K, \widetilde{K}, M, p, \sigma, \e, \widetilde{\alpha}) < 1, \\
				0 < \e_3 &= \e_3(K, \widetilde{K}, M, p, \delta, \sigma, \e, \widetilde{\alpha}, \beta) < 1, \\
				0 < \e_4 &= \e_4(M, \e, \widetilde{\alpha}, \beta) < 1,
			\end{align*}
			in the following order. First we choose $\delta_*$, $\eps_2$, and $\e_4$, and finally, for fixed $0 < \delta < \delta_*$, we choose $\e_3$. We also decrease and relabel $\e_2$ to absorb the coefficient in front of the $\smallnorm{\dot{W}_{L, \delta} - \dot{W}_{L, \delta^{1/2}}}_{L_t^2([0,1]; H^1_{\widetilde{\alpha}})}^2$ term. Then, we obtain for all $0 < \delta < \delta_*$ with these choices of parameters
			\begin{align*}
				I(X_L, V_L)  
				&\leq
				A_{\gamma, \alpha} \big( KL - \norm{X_L + W_{L, \delta}(1)}_{L^2}^2, L , p, (1 + \overline{\delta})(1 + \varepsilon_1) \sigma \big)_+
				\nonumber
				\\
				&\quad
				+ (1-4\e) \frac{\widetilde{\alpha} - \alpha}{2}  \smallnorm{X_L + W_{L, \delta}(1)}_{L^2}^2 
				+ 5 \varepsilon \frac{\widetilde{\alpha} - \alpha}{2} K L
				\nonumber
				\\
				&\quad 
				- \frac{1 - \varepsilon}{2} \smallnorm{\dot{W}_{L, \delta}}_{L_t^2([0,1]; H^1_{\widetilde{\alpha}})}^2
				- \frac{\e}{4} \smallnorm{\dot{V}_L}_{L_t^2([0,1]; H^1_{\widetilde{\alpha}})}^2
				\nonumber
				\\
				&\quad
				+ 
				\varepsilon_2^{-1} 
				\smallnorm{\dot{W}_{L, \delta} - \dot{W}_{L, \delta^{1/2}}}_{L_t^2([0,1]; H^1_{\widetilde{\alpha}})}^2  
				\nonumber
				\\
				&\quad
				+
				C \varepsilon_1^{- (p-1)} \sigma \widetilde{\alpha}^{- \frac{p}{2}} M^{\frac{p}{2}} L^{ 2 - \frac{p}{2} } \min(1, M\delta^{-1/2} \widetilde{\alpha}^{-1} L^{-1 + \beta} )^{\frac{p}{2}}  \nonumber
				\\
				&\quad
				+ L^{-1} \left[ \varepsilon_3^{- \frac{4p - (1-\beta)(p-2)}{(1-\beta)(p-2)}} + \varepsilon_4^{-\frac{2-\beta}{\beta}}\right]. \nonumber
			\end{align*}
			This completes the proof of \Cref{PROP:part3}.
		\end{proof}

		\subsection{The partition function bound}
		\begin{proposition}\label{PROP:UPPER}
			Let $\beta \in (0,1)$, $\eps \in (0, 1/8)$, and define
			\begin{equation*}
				q(\e,L) \coloneqq \frac{1 + \e + C \widetilde{\alpha}^{-1} \e^{-1} L^{-2 \beta}}{1 - 2\varepsilon},
			\end{equation*}
			where $C>0$ is the constant from \eqref{WbyV}. Then, there exists $M_0 = M_0(K, p, \sigma, \varepsilon, \widetilde{\alpha})>1$, such that the following holds. For every $M \geq M_0$, there exists an integer $N = N(K , \widetilde{K}, M , p ,\sigma, \e , \widetilde{\alpha}) > 1$ such that for every $0 < \overline{\delta} < 1$, and every $0 < \eps_1 < 1$ we have
			\begin{align}
				\log \widetilde{Z}_{L,\sigma,\alpha,\widetilde{\alpha}}
				&
				\leq
				\frac{1}{q(\e,L)}
				\log
				\mathbb{E}\bigg[\exp\bigg(q(\e,L) A_{\gamma, \alpha} \big( KL - \norm{X_L}_{L^2}^2, L , p, (1 + \overline{\delta})(1 + \varepsilon_1) \sigma \big)_+ 
				\nonumber
				\\
				&\qquad\qquad\qquad \qquad \qquad+ \frac{\widetilde{\alpha} - \alpha}{2} \norm{X_L}_{L^2}^2 \bigg)\bigg] \nonumber
				\\
				&\quad 
				+ 5 \varepsilon \frac{\widetilde{\alpha} - \alpha}{2} K L
				+
				C(K,p,\sigma,\alpha, \widetilde{\alpha}) (\widetilde{\alpha} - \alpha) \eps L
				\nonumber
				\\
				&\quad
				+ 
				C\varepsilon_2^{-1} 
				\widetilde{\alpha}^{-1}
				MN L^{1-2 \beta}
				+ L^{-1} \left[ \varepsilon_3^{- \frac{4p - (1-\beta)(p-2)}{(1-\beta)(p-2)}} + \varepsilon_4^{-\frac{2-\beta}{\beta}} \right] 
				\nonumber
				\\
				&\quad
				+
				L^{2 - \frac{p}{2}} 
				\left\{
				C_{p, \overline{\delta}}\sigma K^{\frac{p}{2}}
				+
				C(p, \overline{\delta}, \widetilde{\alpha}) \sigma 
				\right\}
				\nonumber
				\\
				&\quad
				+
				C \varepsilon_1^{- (p-1)} \sigma \delta_{*}^{-(p/4)4^N} \widetilde{\alpha}^{- p} M^{p}   L^{2 - p (1 - \frac{\beta}{2})} 
				+
				o_{K, \widetilde{K}, p, \overline{\delta},\sigma, \e, \alpha, \widetilde{\alpha}}(1),
				\label{Zupperbd}
			\end{align}	
			as $L \to \infty$, where $\gamma = \frac{1 - \e}{2} $. Here, $\delta_*,\eps_2, \e_3,\e_4$ are the auxiliary parameters from \Cref{PROP:part3}.
		\end{proposition}
		\begin{proof}
			We start by selecting the cutoff scale $\delta$ used in \Cref{PROP:part3}. Let $N \in \N$ be fixed later, and let $\delta_*$ be as in \Cref{PROP:part3}. For $k \in \{1 , \ldots, N\}$, set $\delta_k = \delta_*^{4^k}$. Then,
			\begin{equation}\label{dlbd}
				\delta_*^{4^N} \leq \delta_k \leq \delta_*^4
			\end{equation}
			for all $k \in \{1 , \ldots, N\}$. Let
			\[
				\mathcal{W}_L \coloneqq \sum_{k=1}^{N} \big( W_{L, \delta_k^{1/2}} - W_{L, \delta_k} \big).
			\]
			Since
			\[
				\supp(\chi(\delta_k^{-\frac 12}y) - \chi(\delta_k^{-1}y)) \cap [0, \infty) \subseteq [\delta_k, 2 \delta_k^{1/2}],
			\]
			and $2 \delta_{k+1}^{1/2} \leq \delta_k$, by possibly decreasing $\delta_*$, we obtain the orthogonality
			\[
				\langle 
				\dot{W}_{L, \delta_k^{1/2}} - \dot{W}_{L, \delta_k}, 
				\dot{W}_{L, \delta_j^{1/2}} - \dot{W}_{L, \delta_j}
				\rangle_{L^2([0,1]; H^1_{\widetilde{\alpha}})}
				= 
				0
			\]
			for $k, j \in \{1 , \ldots, N\}$ with $k \neq j$. Hence,
			\begin{equation}\label{WWorthog}
				\smallnorm{\dot{\mathcal{W}}_L}_{L^2([0,1]; H^1_{\widetilde{\alpha}})}^2
				=
				\sum_{k=1}^N 	\smallnorm{\dot{W}_{L, \delta_k^{1/2}} - \dot{W}_{L, \delta_k}}_{L^2([0,1]; H^1_{\widetilde{\alpha}})}^2.
			\end{equation}
			Furthermore, by \eqref{defdotW} we have that
			\begin{equation}\label{WWeq}
				\dot{\mathcal{W}}_L = \dot{V}_L \sum_{k=1}^N \big( \chi_{L, \delta_k^{1/2}} \circ F - \chi_{L, \delta_k} \circ F \big).
			\end{equation}
			By the disjoint supports, at each point, at most one summand is non-zero. Thus,
			\begin{equation}\label{WWptwise}
				| \dot{\mathcal{W}}_L | \leq 2 | \dot{V}_L |.
			\end{equation}
			Moreover, applying \eqref{dxWdot2} at the scales $\delta_k$ and $\delta_k^{1/2}$, and summing over $k$, we obtain
			\begin{align}\label{WWdxbd}
				&\norm{\partial_x \left(\sum_{k=1}^N \big( \chi_{L, \delta_k^{1/2}} \circ F - \chi_{L, \delta_k} \circ F \big) \right) \dot{V}_L }_{L^2_{t,x}}^2
				\nonumber
				\\
				&\qquad\leq C
				\sum_{j\in\{\frac{1}{2},1\}} \left( \sum_{k=1}^N L^{-1} \delta_k^{-j} \smallnorm{ (\partial_x F)(\chi'_{L, \delta_k^j} \circ F) \dot{V}_L }_{L^2_{t,x}} \right)^2\nonumber
				\\
				&\qquad\leq
				C N^2 \kappa^2 \smallnorm{\dot{V}_L}_{L^2_{t,x}}^2.
			\end{align}
			Now, \eqref{WWeq}, \eqref{WWptwise} and \eqref{WWdxbd} imply
			\begin{equation}\label{WWbd}
				\smallnorm{\dot{\mathcal{W}}_L}_{L^2([0,1]; H^1_{\widetilde{\alpha}})}^2
				\leq
				C(1 + N^2 \kappa^2 \widetilde{\alpha}^{-1}) \smallnorm{\dot{V}_L}_{L^2([0,1]; H^1_{\widetilde{\alpha}})}^2.
			\end{equation}
			Combining \eqref{WWorthog} and \eqref{WWbd}, we obtain
			\begin{align*}
				&\sum_{k=1}^N \E{\mathbbm{1}_{D_L \cap E_{L,M}}
				\smallnorm{\dot{W}_{L, \delta_k^{1/2}} - \dot{W}_{L, \delta_k}}_{L^2([0,1]; H^1_{\widetilde{\alpha}})}^2 }
				\\
				&\qquad=
				\mathbb{E} \bigg[ \mathbbm{1}_{D_L \cap E_{L,M}}
				\sum_{k=1}^N 
				\smallnorm{\dot{W}_{L, \delta_k^{1/2}} - \dot{W}_{L, \delta_k}}_{L^2([0,1]; H^1_{\widetilde{\alpha}})}^2 \bigg]
				\\
				&\qquad\leq
				C(1 + N^2 \kappa^2 \widetilde{\alpha}^{-1})
				\E{
				\mathbbm{1}_{D_L \cap E_{L,M}}
				\smallnorm{\dot{V}_L}_{L^2([0,1]; H^1_{\widetilde{\alpha}})}^2
				}
				\\
				&\qquad\leq 
				C(1 + N^2 \kappa^2 \widetilde{\alpha}^{-1})
				ML
				\,\mathbb{P}(D_L \cap E_{L,M}).
			\end{align*}
			Hence, there exists $k_* \in \{1, \ldots, N\}$ such that
			\begin{equation}\label{WWbdfinal}
				\E{\mathbbm{1}_{D_L \cap E_{L,M}}
				\smallnorm{\dot{W}_{L, \delta_{k_*}^{1/2}} - \dot{W}_{L, \delta_{k_*}}}_{L^2([0,1]; H^1_{\widetilde{\alpha}})}^2}
				\leq
				C(N^{-1} + N \kappa^2 \widetilde{\alpha}^{-1})
				ML
				\,\mathbb{P}(D_L \cap E_{L,M}).
			\end{equation}
			The index $k_*$ chosen above may depend on $L$, but $\delta_{k_*}$ always belongs to the fixed finite set $\{\delta_1, \ldots , \delta_N\}$, whose elements satisfy \eqref{dlbd}. Hence, when applying \Cref{PROP:part3} with $\delta = \delta_{k_*}$, $\e_3$ can be chosen uniformly over these finitely many cutoff scales, independently of $L$.			
			Using \eqref{almostopt} and \eqref{Gbd}, we have 
			\begin{equation} \label{logZbd1}
				\log \widetilde{Z}_{L,\sigma,\alpha,\widetilde{\alpha}}
				\leq
				\E{I(X_L,V_L)} + C(p, \overline{\delta}, \widetilde{\alpha}) \sigma L^{2 - \frac{p}{2}} + e^{-L}.
			\end{equation}
			Next, we decompose
			\begin{equation*}
						\E{I(X_L,V_L)}
						= 
						\E
						{
						I(X_L,V_L) \mathbbm{1}_{\{\norm{X_L}_{L^2}^2 < KL\}} 
						}
						+ 
						\E{
						I(X_L,V_L) \mathbbm{1}_{\{\norm{X_L}_{L^2}^2 \geq KL\}}
						}.
			\end{equation*}
			By \Cref{LEM:part0} we have
			\begin{equation}\label{Ibd>}
				\E
				{
				I(X_L,V_L) \mathbbm{1}_{\{\norm{X_L}_{L^2}^2 \geq KL\}}
				}
				\leq
				- \frac{1- \e}{2} 
				\E
				{
				\smallnorm{\dot{V}_L}_{L_t^2([0,1]; H^1_{\widetilde{\alpha}})}^2
				\mathbbm{1}_{\{\norm{X_L}_{L^2}^2 \geq KL\}}
				}
				+
				o_{K,p, \overline{\delta},\sigma, \e, \alpha, \widetilde{\alpha}}(1).
			\end{equation}
			We perform another decomposition
			\begin{equation*}
				\E
				{
				I(X_L,V_L) \mathbbm{1}_{\{\norm{X_L}_{L^2}^2 < KL\}} 
				}
				\!=
				\E
				{
				I(X_L,V_L) \mathbbm{1}_{D_L} 
				}
				+
				\E
				{
				I(X_L,V_L) \mathbbm{1}_{\{\norm{X_L}_{L^2}^2 < KL,\, \norm{X_L}_{L^p}^p \geq \widetilde{K}L \}} 
				}.
			\end{equation*}
			Then, by \Cref{LEM:part1} we have
			\begin{align}\label{Ibd<1}
				&\E
				{
				I(X_L,V_L) \mathbbm{1}_{\{\norm{X_L}_{L^2}^2 < KL,\, \norm{X_L}_{L^p}^p \geq \widetilde{K}L\}} 
				} \nonumber
				\\
				&\quad
				\leq
				- \frac{1- \e}{2}
				\E
				{
				\smallnorm{\dot{V}_L}_{L_t^2([0,1]; H^1_{\widetilde{\alpha}})}^2
				\mathbbm{1}_{\{\norm{X_L}_{L^2}^2 < KL, \,\norm{X_L}_{L^p}^p \geq \widetilde{K}L\}}  
				}
				+ 
				o_{K, \widetilde{K}, p, \overline{\delta},\sigma, \e, \alpha, \widetilde{\alpha}}(1).
			\end{align}
			We perform one last decomposition
			\begin{equation*}
				\E{
				I(X_L,V_L) \mathbbm{1}_{D_L} 
				}
				=
				\E
				{
				I(X_L,V_L) \mathbbm{1}_{D_L \cap E^\mathsf{c}_{L,M}} 
				}	
				+
				\E{
				I(X_L,V_L)  \mathbbm{1}_{D_L \cap E_{L,M}}
				}.
			\end{equation*}
			By \Cref{LEM:part2} we have for $0 < \e < 1/8$, $M \geq M_0(p, \sigma, \e, \widetilde{\alpha})$ and $L \geq L_0(K, p, \overline{\delta}, \sigma, \widetilde{\alpha})$
			\begin{align}
				\E
				{
					I(X_L,V_L) \mathbbm{1}_{D_L \cap E^\mathsf{c}_{L,M}} 
				}
				&\leq 
				- 
				\frac{1- \frac{\e}{2}}{2}
				\E
				{
					\smallnorm{\dot{V}_L}_{L_t^2([0,1]; H^1_{\widetilde{\alpha}})}^2\mathbbm{1}_{D_L \cap E_{L,M}^{\mathsf{c}}} 
				}
				\nonumber
				\\
				&
				+
				\frac{\widetilde{\alpha} - \alpha}{2} 
				\E
				{
				\norm{X_L + V_L(1)}_{L^2}^2  \mathbbm{1}_{\{ \norm{X_L+V_L(1)}_{L^2}^2 \leq KL \} \cap D_L \cap E_{L,M}^{\mathsf{c}}}
				}
				\nonumber
				\\
				&
				+
				\left( C_p \sigma^{\frac{4}{6-p}} \e^{-\frac{p-2}{6-p}} K^{\frac{p+2}{6-p}} L
				+
				C_{p, \overline{\delta}}\sigma K^{\frac{p}{2}} L^{2-\frac{p}{2}} \right) \mathbb{P}(E_{L,M, >}). \label{Ibd<2}
			\end{align}
			Finally, we have by \Cref{PROP:part3} for all $L \geq L_0(p, \widetilde{\alpha}, \beta)$, for all $M > M_0(p,\sigma, \e, \widetilde{\alpha})$, and all $0 < \e_1 < 1$,
			\begin{align}
				&\E{
				I(X_L,V_L) \mathbbm{1}_{D_L \cap E_{L,M}} 
				}
				\nonumber
				\\
				&\quad\leq
				\mathbb{E}
				\bigg[
				\bigg\{
				A_{\gamma, \alpha} \big( KL - \norm{X_L + W_{L, \delta_{k_*}}(1)}_{L^2}^2, L , p, (1 + \overline{\delta})(1 + \varepsilon_1) \sigma \big)_+
				\nonumber
				\\
				&\qquad \qquad \qquad
				+ (1-4\e) \frac{\widetilde{\alpha} - \alpha}{2}  \smallnorm{X_L + W_{L, \delta_{k_*}}(1)}_{L^2}^2 
				+ 5 \varepsilon \frac{\widetilde{\alpha} - \alpha}{2} K L
				\nonumber
				\\
				&\qquad \qquad \qquad
				- \frac{1 - \varepsilon}{2} \smallnorm{\dot{W}_{L, \delta_{k_*}}}_{L_t^2([0,1]; H^1_{\widetilde{\alpha}})}^2
				- \frac{\e}{4} \smallnorm{\dot{V}_L}_{L_t^2([0,1]; H^1_{\widetilde{\alpha}})}^2
				\nonumber
				\\
				&\qquad \qquad \qquad
				+ 
				\varepsilon_2^{-1} 
				\smallnorm{\dot{W}_{L, \delta_{k_*}} - \dot{W}_{L, \delta_{k_*}^{1/2}}}_{L_t^2([0,1]; H^1_{\widetilde{\alpha}})}^2  
				\nonumber
				\\
				&\qquad \qquad \qquad
				+
				C \varepsilon_1^{- (p-1)} \sigma \widetilde{\alpha}^{- \frac{p}{2}} M^{\frac{p}{2}} L^{ 2 - \frac{p}{2} } \min(1, M\delta_{k_*}^{-1/2} \widetilde{\alpha}^{-1} L^{-1 + \beta} )^{\frac{p}{2}} 
				\nonumber
				\\
				&\qquad \qquad \qquad
				+ L^{-1} \left[ \varepsilon_3^{- \frac{4p - (1-\beta)(p-2)}{(1-\beta)(p-2)}} + \varepsilon_4^{-\frac{2-\beta}{\beta}} \right]
				\bigg\}
				\mathbbm{1}_{D_L \cap E_{L,M}} 
				\bigg], \label{Ibd<3}
			\end{align}
			where $\gamma = \frac{1 - \e}{2}$.
			Combining \eqref{logZbd1}, \eqref{Ibd>}, \eqref{Ibd<1}, \eqref{Ibd<2}, and \eqref{Ibd<3}, we obtain
			\begin{align}
				&\log \widetilde{Z}_{L,\sigma,\alpha,\widetilde{\alpha}}
				\nonumber
				\\
				&\leq
				\mathbb{E}
				\bigg[
				A_{\gamma, \alpha} \big( KL - \norm{X_L + W_{L, \delta_{k_*}}(1)}_{L^2}^2, L , p, (1 + \overline{\delta})(1 + \varepsilon_1) \sigma \big)_+
				\nonumber
				\\
				& \quad
				+ (1-4\e) \frac{\widetilde{\alpha} - \alpha}{2}  \smallnorm{X_L + W_{L, \delta_{k_*}}(1)}_{L^2}^2 \mathbbm{1}_{D_L \cap E_{L,M}} 
				- \frac{1 - \varepsilon}{2} \smallnorm{\dot{W}_{L, \delta_{k_*} }}_{L_t^2([0,1]; H^1_{\widetilde{\alpha}})}^2 \mathbbm{1}_{D_L \cap E_{L,M}} 
				\bigg]
				\nonumber
				\\
				&\quad
				-
				\frac{\e}{4}
				\mathbb{E}
				\mleft[
				\smallnorm{\dot{V}_L}_{L_t^2([0,1]; H^1_{\widetilde{\alpha}})}^2
				\mathbbm{1}_{D_L \cap E_{L,M}} 
				\mright]
				\nonumber
				\\
				&\quad
				+ 5 \varepsilon \frac{\widetilde{\alpha} - \alpha}{2} K L \, \mathbb{P}(D_L \cap E_{L,M})
				+ 
				\varepsilon_2^{-1} 
				\mathbb{E}
				\mleft[
				\smallnorm{\dot{W}_{L, \delta_{k_*}} - \dot{W}_{L, \delta_{k_*}^{1/2}}}_{L_t^2([0,1]; H^1_{\widetilde{\alpha}})}^2  
				\mathbbm{1}_{D_L \cap E_{L,M}} 
				\mright]
				\nonumber
				\\
				&\quad
				+
				C \varepsilon_1^{- (p-1)} \sigma \widetilde{\alpha}^{- \frac{p}{2}} M^{\frac{p}{2}} L^{ 2 - \frac{p}{2} } \min(1, M\delta_{k_*}^{-1/2} \widetilde{\alpha}^{-1} L^{-1 + \beta} )^{\frac{p}{2}} 
				\nonumber
				\\
				&\quad
				+ L^{-1} \left[ \varepsilon_3^{- \frac{4p - (1-\beta)(p-2)}{(1-\beta)(p-2)}} + \varepsilon_4^{-\frac{2-\beta}{\beta}} \right] 
				+
				C(p, \overline{\delta}, \widetilde{\alpha}) \sigma L^{2 - \frac{p}{2}}
				\nonumber
				\\
				&\quad
				- \frac{1- \e}{2} 
				\mathbb{E}
				\mleft[
				\smallnorm{\dot{V}_L}_{L_t^2([0,1]; H^1_{\widetilde{\alpha}})}^2
				\mathbbm{1}_{\{\norm{X_L}_{L^2}^2 \geq KL\} \cup \{\norm{X_L}_{L^2}^2 < KL, \,\norm{X_L}_{L^p}^p \geq \widetilde{K}L\}}
				\mright]
				\nonumber \\
				&\quad
				- 
				\frac{1- \frac{\e}{2}}{2}
				\mathbb{E}
				\mleft[
				\smallnorm{\dot{V}_L}_{L_t^2([0,1]; H^1_{\widetilde{\alpha}})}^2\mathbbm{1}_{D_L \cap E_{L,M}^{\mathsf{c}}} 
				\mright]
				\nonumber
				\\
				&\quad
				+
				\frac{\widetilde{\alpha} - \alpha}{2} 
				\mathbb{E}
				\big[
				\norm{X_L + V_L(1)}_{L^2}^2  \mathbbm{1}_{\{ \norm{X_L+V_L(1)}_{L^2}^2 \leq KL \} \cap D_L \cap E_{L,M}^{\mathsf{c}}}
				\big]
				\nonumber
				\\*
				&\quad
				+
				\left( C_p \sigma^{\frac{4}{6-p}} \e^{-\frac{p-2}{6-p}} K^{\frac{p+2}{6-p}} L
				+
				C_{p, \overline{\delta}}\sigma K^{\frac{p}{2}} L^{2-\frac{p}{2}} \right) \mathbb{P}(E_{L,M, >})
				+ 
				o_{K, \widetilde{K}, p, \overline{\delta},\sigma, \e, \alpha, \widetilde{\alpha}}(1),
				\label{logZbd2}
			\end{align}
			as $L \to \infty$. 
			
			Next, we split $E_{L,M}^{\mathsf{c}} = E_{L,M,<} \cup E_{L,M,>}$. On $E_{L,M,>}$, we obtain by \eqref{boundELM>}
			\begin{align}\label{eq:bdMass>}
				&\frac{\widetilde{\alpha} - \alpha}{2} \mathbb{E}
				\Big[\norm{X_L + V_L(1)}_{L^2}^2  \mathbbm{1}_{\{ \norm{X_L+V_L(1)}_{L^2}^2 \leq KL \} \cap D_L \cap E_{L,M,>}}\Big]
				\nonumber
				\\
				&\qquad \leq
				(\widetilde{\alpha} - \alpha) C(K,p,\sigma,\alpha, \widetilde{\alpha}) M^{-1}L
				\nonumber
				\\
				&\qquad\leq
				(\widetilde{\alpha} - \alpha) C(K,p,\sigma,\alpha, \widetilde{\alpha}) M^{-\frac{1}{2}}L.
			\end{align}
			Now, we treat the term on $E_{L,M,<}$. By \eqref{WbyV}, we obtain for $L \geq L_0(\widetilde{\alpha},\beta, \eps)$
			\begin{align*}
				\int_0^1 \smallnorm{\dot{W}_{L,\delta_{k_*}}(t)}_{H^1_{\widetilde{\alpha}}}^2 \, \de t &\leq \left( 1 + \e + C \widetilde{\alpha}^{-1} \e^{-1} L^{-2\beta} \right) \int_0^1 \smallnorm{\dot{V}_{L}(t)}_{H^1_{\widetilde{\alpha}}}^2 \, \de t
				\\
				&\leq \left( 1 + 2\e \right) \int_0^1 \smallnorm{\dot{V}_{L}(t)}_{H^1_{\widetilde{\alpha}}}^2 \, \de t.
			\end{align*}
			Hence, recalling that $0 < \eps < 1/8$ and $V_L(0)=0$, we have by Jensen's inequality on $E_{L,M,<}$,
			\begin{equation}\label{eq:bdV<}
				\norm{V_L(1)}_{L^2}^2 \leq \widetilde{\alpha}^{-1} M^{-1} L,
			\end{equation}
			and
			\begin{equation}\label{eq:bdW<}
				\norm{W_{L,\delta_{k_*}}(1)}_{L^2}^2 \leq 2 \widetilde{\alpha}^{-1} M^{-1} L.
			\end{equation}
			Furthermore, we have on $D_L$
			\begin{equation}\label{eq:bdX_D}
				\norm{X_L}_{L^2} < (KL)^{\frac{1}{2}}.
			\end{equation}
			Hence, by the triangle inequality, we have on $D_L \cap E_{L,M,<}$
			\begin{align}\label{eq:MassVtoW<}
				&\abs{M(X_L+ V_L(1)) - M(X_L + W_{L,\delta_{k_*}}(1))} \nonumber
				\\
				&= \left( \norm{X_L + V_L(1)}_{L^2}  + \norm{X_L + W_{L,\delta_{k_*}}(1)}_{L^2} \right)\abs{ \norm{X_L + V_L(1)}_{L^2}  - \norm{X_L + W_{L,\delta_{k_*}}(1)}_{L^2}} \nonumber
				\\
				&\leq
				\left(2  \norm{X_L}_{L^2} + \norm{V_L(1)}_{L^2} + \norm{W_{L,\delta_{k_*}}(1)}_{L^2}\right)
				\norm{V_L(1) - W_{L,\delta_{k_*}}(1)}_{L^2} \nonumber
				\\
				&\leq
				C(K, \widetilde{\alpha}) M^{-\frac{1}{2}}L.
			\end{align}
			Thus,
			\begin{align*}
				&\frac{\widetilde{\alpha} - \alpha}{2}  M(X_L+ V_L(1)) \mathbbm{1}_{\{ \norm{X_L+V_L(1)}_{L^2}^2 \leq KL \} \cap D_L \cap E_{L,M,<}}
				\\
				&\quad \leq
				(1-4\e) \frac{\widetilde{\alpha} - \alpha}{2}  M(X_L+ V_L(1)) \mathbbm{1}_{\{ \norm{X_L+V_L(1)}_{L^2}^2 \leq KL \} \cap D_L \cap E_{L,M,<}}
				+ 
				2 (\widetilde{\alpha} - \alpha) \eps KL
				\\
				&\quad\leq
				(1-4\e) \frac{\widetilde{\alpha} - \alpha}{2} M(X_L+ W_{L,\delta_{k_*}}(1)) \mathbbm{1}_{D_L \cap E_{L,M,<}}
				+
				2 (\widetilde{\alpha} - \alpha) \eps K L
				\\
				&\qquad+
				(\widetilde{\alpha} - \alpha) C(K, \widetilde{\alpha}) M^{-\frac{1}{2}}L,
			\end{align*}
			and hence
			\begin{align}\label{eq:bdMass<}
				&\frac{\widetilde{\alpha} - \alpha}{2} \mathbb{E}
				\Big[\norm{X_L + V_L(1)}_{L^2}^2  \mathbbm{1}_{\{ \norm{X_L+V_L(1)}_{L^2}^2 \leq KL \} \cap D_L \cap E_{L,M,<}}\Big]
				\nonumber
				\\
				&\quad\leq
				(1-4\e) \frac{\widetilde{\alpha} - \alpha}{2} 
				\E
				{
				\norm{X_L + W_{L,\delta_{k_*}}(1)}_{L^2}^2 \mathbbm{1}_{D_L \cap E_{L,M,<}}
				}
				+
				(\widetilde{\alpha} - \alpha) C(K, \widetilde{\alpha}) (\eps + M^{-\frac{1}{2}}) L.
			\end{align}
			Combining \eqref{eq:bdMass>} with \eqref{eq:bdMass<}, we obtain
			\begin{align}\label{eq:bdMass}
				&\frac{\widetilde{\alpha} - \alpha}{2} \mathbb{E}
				\Big[\norm{X_L + V_L(1)}_{L^2}^2  \mathbbm{1}_{\{ \norm{X_L+V_L(1)}_{L^2}^2 \leq KL \} \cap D_L \cap E_{L,M}^{\mathsf{c}}}\Big]
				\nonumber
				\\
				&\quad\leq
				(1-4\e) \frac{\widetilde{\alpha} - \alpha}{2} 
				\mathbb{E}
				\Big[
				\norm{X_L + W_{L,\delta_{k_*}}(1)}_{L^2}^2 \mathbbm{1}_{D_L \cap E_{L,M,<}}
				\Big]
				\nonumber
				\\
				&\qquad+
				C(K,p,\sigma,\alpha, \widetilde{\alpha}) (\widetilde{\alpha} - \alpha)  (\eps + M^{-\frac{1}{2}} ) L.
			\end{align}		
			Next, using that 
			\begin{align*}
				E_{L,M,>} \subseteq E_{L,M}^{\mathsf{c}} 
				&\subseteq (D_L \cap E_{L,M})^{\mathsf{c}} 
				\\
				&=
				\{\norm{X_L}_{L^2}^2 \geq KL\} \cup \{\norm{X_L}_{L^2}^2 < KL, \,\norm{X_L}_{L^p}^p \geq \widetilde{K}L\} \cup (D_L \cap E_{L,M}^{\mathsf{c}})
			\end{align*}
			and using \eqref{WbyV}, we get that
			\begin{align}
				-& \frac{1 - \varepsilon}{2} 
				\mathbb{E}
				\mleft[
					\smallnorm{\dot{W}_{L, \delta_{k_*} }}_{L_t^2([0,1]; H^1_{\widetilde{\alpha}})}^2 \mathbbm{1}_{D_L \cap E_{L,M}} 
				\mright]
				- 
				\frac{1- \frac{\e}{2}}{2}
				\mathbb{E}
				\mleft[
					\smallnorm{\dot{V}_L}_{L_t^2([0,1]; H^1_{\widetilde{\alpha}})}^2\mathbbm{1}_{D_L \cap E_{L,M}^{\mathsf{c}}} 
				\mright]
				\nonumber \\
				&
				- \frac{1- \e}{2} 
				\mathbb{E}
				\mleft[
					\smallnorm{\dot{V}_L}_{L_t^2([0,1]; H^1_{\widetilde{\alpha}})}^2
					\mathbbm{1}_{\{\norm{X_L}_{L^2}^2 \geq KL\} \cup \{\norm{X_L}_{L^2}^2 < KL, \,\norm{X_L}_{L^p}^p \geq \widetilde{K}L\}}
				\mright]
				\nonumber
				\\
				\leq 
				&
				-
				\frac{1 - 2\varepsilon}{2(1 + \e + C \widetilde{\alpha}^{-1} \e^{-1} L^{-2\beta})} 
				\mathbb{E}
				\mleft[
					\smallnorm{\dot{W}_{L, \delta_{k_*} }}_{L_t^2([0,1]; H^1_{\widetilde{\alpha}})}^2 \mathbbm{1}_{D_L \cap E_{L,M}} 
				\mright] \nonumber
				\\
				&
				- 
				\frac{1- 2\e}{2}
				\mathbb{E}
				\mleft[
					\smallnorm{\dot{V}_L}_{L_t^2([0,1]; H^1_{\widetilde{\alpha}})}^2\mathbbm{1}_{D_L \cap E_{L,M}^{\mathsf{c}}} 
				\mright]
				- \frac{\e}{2}
				\mathbb{E}
				\mleft[
					\smallnorm{\dot{V}_L}_{L_t^2([0,1]; H^1_{\widetilde{\alpha}})}^2\mathbbm{1}_{E_{L,M, >}} 
				\mright]
				\nonumber
				\\
				&
				- \frac{1- 2\e}{2} 
				\mathbb{E}
				\mleft[
					\smallnorm{\dot{V}_L}_{L_t^2([0,1]; H^1_{\widetilde{\alpha}})}^2
					\mathbbm{1}_{\{\norm{X_L}_{L^2}^2 \geq KL\} \cup \{\norm{X_L}_{L^2}^2 < KL, \,\norm{X_L}_{L^p}^p \geq \widetilde{K}L\}}
				\mright]
				\nonumber
				\\
				\leq 
				&
				-
				\frac{1 - 2\varepsilon}{2(1 + \e + C \widetilde{\alpha}^{-1} \e^{-1} L^{-2\beta})} 
				\mathbb{E}
				\mleft[
				\smallnorm{\dot{W}_{L, \delta_{k_*} }}_{L_t^2([0,1]; H^1_{\widetilde{\alpha}})}^2
				\mright] 
				- \frac{\e}{2}
				\mathbb{E}
				\mleft[
				\smallnorm{\dot{V}_L}_{L_t^2([0,1]; H^1_{\widetilde{\alpha}})}^2\mathbbm{1}_{E_{L,M, >}} 
				\mright]. \label{1-eps/2terms}
			\end{align}
			Combining \eqref{logZbd2} with \eqref{WWbdfinal}, \eqref{eq:bdMass}, and \eqref{1-eps/2terms}, we obtain
			\begin{align}
				\log \widetilde{Z}_{L,\sigma,\alpha,\widetilde{\alpha}}
				&\leq
				\mathbb{E}
				\bigg[
				A_{\gamma, \alpha} \big( KL - \norm{X_L + W_{L, \delta_{k_*}}(1)}_{L^2}^2, L , p, (1 + \overline{\delta})(1 + \varepsilon_1) \sigma \big)_+
				\nonumber
				\\
				&\qquad \qquad
				+ (1-4\e) \frac{\widetilde{\alpha} - \alpha}{2}  \smallnorm{X_L + W_{L, \delta_{k_*}}(1)}_{L^2}^2 \mathbbm{1}_{D_L} 
				\nonumber
				\\
				&\qquad \qquad
				-
				\frac{1 - 2\varepsilon}{2(1 + \e + C \widetilde{\alpha}^{-1} \e^{-1} L^{-2 \beta})} 
				\smallnorm{\dot{W}_{L, \delta_{k_*} }}_{L_t^2([0,1]; H^1_{\widetilde{\alpha}})}^2
				\bigg]
				\nonumber
				\\
				&\quad
				-
				\frac{\e}{4}
				\mathbb{E}
				\mleft[
				\smallnorm{\dot{V}_L}_{L_t^2([0,1]; H^1_{\widetilde{\alpha}})}^2
				\mathbbm{1}_{D_L \cap E_{L,M}} 
				\mright]
				- \frac{\e}{2}
				\mathbb{E}
				\mleft[
				\smallnorm{\dot{V}_L}_{L_t^2([0,1]; H^1_{\widetilde{\alpha}})}^2\mathbbm{1}_{E_{L,M, >}} 
				\mright]
				\nonumber
				\\
				&\quad
				+ 5 \varepsilon \frac{\widetilde{\alpha} - \alpha}{2} K L \, \mathbb{P}(D_L \cap E_{L,M})
				+
				C(K,p,\sigma,\alpha, \widetilde{\alpha}) (\widetilde{\alpha} - \alpha)  (\eps + M^{-\frac{1}{2}} ) L
				\nonumber
				\\
				&\quad
				+ 
				C\varepsilon_2^{-1} 
				(N^{-1} + N \widetilde{\alpha}^{-1} L^{-2 \beta} )
				ML
				\,\mathbb{P}(D_L \cap E_{L,M})
				\nonumber
				\\
				&\quad
				+
				C \varepsilon_1^{- (p-1)} \sigma \widetilde{\alpha}^{- \frac{p}{2}} M^{\frac{p}{2}} L^{ 2 - \frac{p}{2} } \min(1, M\delta_{k_*}^{-1/2} \widetilde{\alpha}^{-1} L^{-1 + \beta} )^{\frac{p}{2}} 
				\nonumber
				\\
				&\quad
				+ L^{-1} \left[ \varepsilon_3^{- \frac{4p - (1-\beta)(p-2)}{(1-\beta)(p-2)}} + \varepsilon_4^{-\frac{2-\beta}{\beta}} \right] 
				+
				C(p, \overline{\delta}, \widetilde{\alpha}) \sigma L^{2 - \frac{p}{2}}
				\nonumber
				\\
				&\quad
				+
				\left( 
					C_p \sigma^{\frac{4}{6-p}} \e^{-\frac{p-2}{6-p}} K^{\frac{p+2}{6-p}} L
					+
					C_{p, \overline{\delta}}\sigma K^{\frac{p}{2}} L^{2-\frac{p}{2}} 
				\right) 
				\mathbb{P}(E_{L,M, >})
				+ 
				o_{K, \widetilde{K}, p, \overline{\delta},\sigma, \e, \alpha, \widetilde{\alpha}}(1)
				\label{logZbd3}
			\end{align}
			as $L \to \infty$. Now, by the definitions of $E_{L,M}$ and $E_{L,M,>}$ we have
			\[
				-
				\frac{\e}{4}
				\mathbb{E}
				\mleft[
				\smallnorm{\dot{V}_L}_{L_t^2([0,1]; H^1_{\widetilde{\alpha}})}^2
				\mathbbm{1}_{D_L \cap E_{L,M}} 
				\mright]
				\leq
				-
				\frac{\e}{4}M^{-1}L\, \mathbb{P}(D_L \cap E_{L,M})
			\]
			and
			\[
				- \frac{\e}{2}
				\mathbb{E}
				\mleft[
				\smallnorm{\dot{V}_L}_{L_t^2([0,1]; H^1_{\widetilde{\alpha}})}^2\mathbbm{1}_{E_{L,M, >}} 
				\mright]
				\leq
				- \frac{\e}{2}
				ML \,
				\mathbb{P}(E_{L,M, >}).
			\]
			Choosing $M \geq M_0(K, p, \sigma, \varepsilon, \widetilde{\alpha})$ and $N = N(M, \sigma, \varepsilon, \varepsilon_2) = N(K , \widetilde{K}, M , p ,\sigma, \e , \widetilde{\alpha})$ sufficiently large, we can ensure that
			\begin{equation} \label{ineqELM}
				M^{-\frac{1}{2}} \leq \eps,
				\qquad \qquad
				C\varepsilon_2^{-1} 
				N^{-1}
				M
				-
				\frac{\e}{4}M^{-1}
				\leq 0,
			\end{equation}
			and
			\begin{equation}\label{ineqELM>}
				C_p \sigma^{\frac{4}{6-p}} \e^{-\frac{p-2}{6-p}} K^{\frac{p+2}{6-p}}
				- \frac{\e}{2}
				M
				\leq 0.
			\end{equation}
			Combining \eqref{logZbd3} with \eqref{ineqELM}, \eqref{ineqELM>}, and \eqref{dlbd}, we obtain
			\begin{align}
				\log \widetilde{Z}_{L,\sigma,\alpha,\widetilde{\alpha}}
				&\leq
				\mathbb{E}
				\bigg[
				A_{\gamma, \alpha} \big( KL - \norm{X_L + W_{L, \delta_{k_*}}(1)}_{L^2}^2, L , p, (1 + \overline{\delta})(1 + \varepsilon_1) \sigma \big)_+
				\nonumber
				\\
				&\qquad \qquad
				+ (1-4\e) \frac{\widetilde{\alpha} - \alpha}{2}  \smallnorm{X_L + W_{L, \delta_{k_*}}(1)}_{L^2}^2 \mathbbm{1}_{D_L} 
				\nonumber
				\\
				&\qquad \qquad
				-
				\frac{1 - 2\varepsilon}{2(1 + \e + C \widetilde{\alpha}^{-1} \e^{-1} L^{-2 \beta})} 
				\smallnorm{\dot{W}_{L, \delta_{k_*} }}_{L_t^2([0,1]; H^1_{\widetilde{\alpha}})}^2
				\bigg]
				\nonumber
				\\
				&\quad
				+ 5 \varepsilon \frac{\widetilde{\alpha} - \alpha}{2} K L
				+
				C(K,p,\sigma,\alpha, \widetilde{\alpha}) (\widetilde{\alpha} - \alpha) \eps L
				\nonumber
				\\
				&\quad
				+ 
				C\varepsilon_2^{-1} 
				\widetilde{\alpha}^{-1}
				MN L^{1-2 \beta}
				+ L^{-1} \left[ \varepsilon_3^{- \frac{4p - (1-\beta)(p-2)}{(1-\beta)(p-2)}} + \varepsilon_4^{-\frac{2-\beta}{\beta}} \right] 
				\nonumber
				\\
				&\quad
				+
				L^{2 - \frac{p}{2}} 
				\left\{
				C_{p, \overline{\delta}}\sigma K^{\frac{p}{2}}
				+
				C(p, \overline{\delta}, \widetilde{\alpha}) \sigma 
				\right\}
				\nonumber
				\\
				&\quad
				+
				C \varepsilon_1^{- (p-1)} \sigma \delta_{*}^{-(p/4)4^N} \widetilde{\alpha}^{- p} M^{p}   L^{2 - p (1 - \frac{\beta}{2})} 
				+
				o_{K, \widetilde{K}, p, \overline{\delta},\sigma, \e, \alpha, \widetilde{\alpha}}(1),
				\label{logZbd4}
			\end{align}
			as $L \to \infty$. Since $\widetilde{\alpha} \geq \alpha$ and the mass term is nonnegative, removing $\mathbbm{1}_{D_L}$ only increases the value. Letting
			\[
				q(\e,L) \coloneqq \frac{1 + \e + C \widetilde{\alpha}^{-1} \e^{-1} L^{-2 \beta}}{1 - 2\varepsilon},
			\]
			we have that
			\begin{equation}\label{q(1-4eps)}
				q(\eps,L)(1-4\eps) = 1 - \frac{\eps + 4\eps^2}{1-2\eps} + C \widetilde{\alpha}^{-1} \eps^{-1}L^{-2\beta} \frac{1-4\eps}{1-2\eps} < 1
			\end{equation}
			for $0 < \e < 1/8$ and $L \geq L_0(\eps)$. Thus, by \Cref{lem:BD-applicability} we can apply \Cref{prop:BD}, and obtain
			\begin{align}
				&\mathbb{E}
				\bigg[
				A_{\gamma, \alpha} \big( KL - \norm{X_L + W_{L, \delta_{k_*}}(1)}_{L^2}^2, L , p, (1 + \overline{\delta})(1 + \varepsilon_1) \sigma \big)_+
				\nonumber
				\\
				&\qquad \quad
				+ (1-4\e) \frac{\widetilde{\alpha} - \alpha}{2}  \smallnorm{X_L + W_{L, \delta_{k_*}}(1)}_{L^2}^2 \mathbbm{1}_{D_L} 
				\nonumber
				\\
				&\qquad \quad
				-
				\frac{1 - 2\varepsilon}{2(1 + \e + C \widetilde{\alpha}^{-1} \e^{-1} L^{-2 \beta})} 
				\smallnorm{\dot{W}_{L, \delta_{k_*} }}_{L_t^2([0,1]; H^1_{\widetilde{\alpha}})}^2
				\bigg]
				\nonumber
				\\
				&\leq
				\frac{1}{q(\e,L)} \mathbb{E}
				\bigg[ q(\e,L)
				A_{\gamma, \alpha} \big( KL - \norm{X_L + W_{L, \delta_{k_*}}(1)}_{L^2}^2, L , p, (1 + \overline{\delta})(1 + \varepsilon_1) \sigma \big)_+
				\nonumber
				\\
				&\phantom{ab..}\qquad \qquad \quad 
				+ q(\e,L) (1-4\e) \frac{\widetilde{\alpha} - \alpha}{2}  \smallnorm{X_L + W_{L, \delta_{k_*}}(1)}_{L^2}^2 
				-
				\frac{1}{2}
				\smallnorm{\dot{W}_{L, \delta_{k_*} }}_{L_t^2([0,1]; H^1_{\widetilde{\alpha}})}^2
				\bigg]
				\nonumber
				\\
				&\leq
				\frac{1}{q(\e,L)}
				\log
				\mathbb{E}
				\bigg[ \exp \bigg( q(\e,L)
				A_{\gamma, \alpha} \big( KL - \norm{X_L}_{L^2}^2, L , p, (1 + \overline{\delta})(1 + \varepsilon_1) \sigma \big)_+
				\nonumber
				\\
				&\phantom{ab..}\qquad \qquad \qquad\qquad\qquad
				+ q(\e,L) (1-4\e) \frac{\widetilde{\alpha} - \alpha}{2}  \smallnorm{X_L}_{L^2}^2
				\bigg)
				\bigg]. \label{ApplBD2}
			\end{align}
			Combining \eqref{logZbd4} with \eqref{ApplBD2} and \eqref{q(1-4eps)}, we finally obtain the desired bound
			\begin{align*}
				&\log \widetilde{Z}_{L,\sigma,\alpha,\widetilde{\alpha}}
				\leq \frac{1}{q(\e,L)} \times
				\\
				&\quad\times
				\log
				\E{
				\exp(
				q(\e,L)
				A_{\gamma, \alpha} \big( KL - \norm{X_L}_{L^2}^2, L , p, (1 + \overline{\delta})(1 + \varepsilon_1) \sigma \big)_+
				+ \frac{\widetilde{\alpha} - \alpha}{2}  \smallnorm{X_L}_{L^2}^2
				)
				}
				\\
				&\quad
				+ 5 \varepsilon \frac{\widetilde{\alpha} - \alpha}{2} K L
				+
				C(K,p,\sigma,\alpha, \widetilde{\alpha}) (\widetilde{\alpha} - \alpha) \eps L
				\nonumber
				\\
				&\quad
				+ 
				C\varepsilon_2^{-1} 
				\widetilde{\alpha}^{-1}
				MN L^{1-2 \beta}
				+ L^{-1} \left[ \varepsilon_3^{- \frac{4p - (1-\beta)(p-2)}{(1-\beta)(p-2)}} + \varepsilon_4^{-\frac{2-\beta}{\beta}}\right] 
				\nonumber
				\\
				&\quad
				+
				L^{2 - \frac{p}{2}} 
				\left\{
				C_{p, \overline{\delta}}\sigma K^{\frac{p}{2}}
				+
				C(p, \overline{\delta}, \widetilde{\alpha}) \sigma 
				\right\}
				\nonumber
				\\
				&\quad
				+
				C \varepsilon_1^{- (p-1)} \sigma \delta_{*}^{-(p/4)4^N} \widetilde{\alpha}^{- p} M^{p}   L^{2 - p (1 - \frac{\beta}{2})} 
				+
				o_{K, \widetilde{K}, p, \overline{\delta},\sigma, \e, \alpha, \widetilde{\alpha}}(1),
			\end{align*}
			as $L \to \infty$. This concludes the proof of \Cref{PROP:UPPER}.
		\end{proof}
		\begin{remark}\label{rem:dec_ELM<}
			After the choice $\delta = \delta_{k_*}$ in the proof of \Cref{PROP:UPPER}, we use the decomposition
			\[
				V_L = W_{L,\delta} + U_{L, \delta} + (W_{L, \delta^{1/2}} - W_{L, \delta}).
			\]
			The orthogonality relation \eqref{Uorthog} holds between $W_{L,\delta}$ and $U_{L, \delta}$. The remaining difference $W_{L, \delta^{1/2}} - W_{L, \delta}$ is controlled by \eqref{WWbdfinal} on $D_L \cap E_{L,M}$. On $E_{L,M,<}$, the same difference is small by \eqref{WbyV} for sufficiently large $M$ and $L$. In the deterministic variational estimate, $U_{L, \delta}(1)$ is replaced by its mean-zero part $U_{L, \delta}(1) - [U_{L, \delta}(1)]$, and the mean $[U_{L, \delta}(1)]$ is controlled by \eqref{Umean}.
		\end{remark}

	\subsection{Large deviation analysis}\label{SUBSEC:Fubini-LDP}
	
	We now analyse the partition function bound obtained in \Cref{PROP:UPPER}.
	The large-deviation estimate, \Cref{lem:bdmeas}, is used both in the supercritical upper
	bound and in the subcritical estimates. We first treat the supercritical
	case, and then cover the subcritical regime.
	
	In \Cref{PROP:UPPER} we showed that for $\beta \in (0,1)$, $\gamma = \frac{1 - \e}{2}$, $\widetilde{\sigma} = (1 + \overline{\delta})(1 + \varepsilon_1) \sigma$ and $q(\e,L) = \frac{1 + \e + C \widetilde{\alpha}^{-1}\e^{-1} L^{- 2 \beta}}{1 - 2 \e}$ we have
	\begin{align}\label{eq:upper_bound_intermediate}
		\log \widetilde{Z}_{L,\sigma,\alpha,\widetilde{\alpha}}
		&
		\leq
		\!
		\frac{1}{q(\e,L)}
		\log
		\E{\exp(q(\e,L) A_{\gamma, \alpha} \big( KL - \norm{X_L}_{L^2}^2, L , p, \widetilde{\sigma} \big)_+ + \frac{\widetilde{\alpha} - \alpha}{2} \norm{X_L}_{L^2}^2 )} \nonumber 
		\\
		&\quad 
		+
		O_{K,p,\alpha,\widetilde{\alpha},\sigma}(\varepsilon L)
		+
		o_{K, \widetilde{K}, M, N, p, \alpha, \widetilde{\alpha}, \overline{\delta},\sigma, \e, \e_1, \beta}(L)
	\end{align}	
	as $L \to \infty$. Here $0 < \overline{\delta}, \e_1, \beta < 1$, $0 < \eps < 1/8$ are fixed. Furthermore, we choose $M \geq M_0$ and $N$ as in \Cref{PROP:UPPER}. We use the following large deviation estimate for the mass of the Gaussian.
	\begin{lemma}[Large deviation estimate]\label{lem:bdmeas}
		We have for every $L \geq 1$ and $x \geq 0$,
		\begin{equation}\label{muUpper}
			\mu_L^{\alpha}( M(u) \leq L x) 
			\leq
			e^{L R(x)},
		\end{equation}
		where 
		\[
			R(x) \coloneqq 
			\begin{cases}
				\sqrt{\alpha} - \frac{1}{2x} - \frac{\alpha}{2}x
				= - \frac{(x \sqrt{\alpha} - 1)^2}{2x}, & \text{if}\ 0 < x \leq \frac{1}{\sqrt{\alpha}}, \\
				0 & \text{if}\ x > \frac{1}{\sqrt{\alpha}},
			\end{cases}
		\]
		with the conventions that $R(0) \coloneqq - \infty$ and $e^{-\infty} = 0$.
	\end{lemma}
	\begin{proof}
		We begin with the case $0 < x < \frac{1}{\sqrt{\alpha}}$. By \Cref{lem:ChangeOfMeasures} we have with $\beta_x = \frac{1}{x^2} > \alpha$
		\begin{align*}
			\mu_L^{\alpha}( M(u) \leq L x)
			&=
			\int \mathbbm{1}_{\{ M(u) \leq Lx\}} \,\de \mu_L^{\alpha}(u)
			\\
			&=
			c(\alpha, \beta_x) 	\int \mathbbm{1}_{\{ M(u) \leq Lx\}} \exp( \frac{\beta_x - \alpha}{2} M(u) ) \, \de \mu_L^{\beta_x}(u)
			\\
			&\leq
			c(\alpha, \beta_x)  \exp( \frac{\beta_x - \alpha}{2}Lx).
		\end{align*}
		Using the exact formula from \Cref{lem:ChangeOfMeasures}, we have
		\[
			c(\alpha, \beta_x)
			=
			\left(
			\frac{\sinh(\frac{L\sqrt{\alpha}}{2})}{\sinh(\frac{L\sqrt{\beta_x}}{2})}
			\right)^2
			=
			e^{L(\sqrt{\alpha} - \sqrt{\beta_x})} \left(
			\frac{1-e^{-L\sqrt{\alpha}}}{1-e^{-L\sqrt{\beta_x}}}
			\right)^2.
		\]
		Since $\beta_x > \alpha$, we get
		\[
			c(\alpha, \beta_x)
			\leq
			e^{L(\sqrt{\alpha} - \sqrt{\beta_x})}.
		\]
		Consequently,
		\[
			\mu_L^{\alpha}( M(u) \leq L x)
			\leq
			\exp(L(\sqrt{\alpha} - \sqrt{\beta_x}) + \frac{\beta_x - \alpha}{2}Lx)
			=
			e^{LR(x)}.
		\]
		If $x \geq \frac{1}{\sqrt{\alpha}}$, we estimate $\mu_L^{\alpha}( M(u) \leq L x)  \leq 1$. For $x=0$, both sides are zero.
	\end{proof}
	Next, we proceed with an upper bound for \eqref{eq:upper_bound_intermediate} in the supercritical regime. Recall the definition of $H$ from \eqref{def:H}.
	\begin{proposition}[Upper bound in the supercritical case]\label{prop:upper2}
		Assume that $\sigma > \sigma_0$ and let
		\[
			\widetilde{\alpha} \coloneqq \frac{1}{x_{\max}(\sigma)^2} > \alpha,
		\]
		where $x_{\max}(\sigma)$ is given by \Cref{prop:Maximiser}. Then, we have
		\begin{align*}
			&\frac{1}{q(\e,L)}
			\log
			\E{\exp(q(\e,L) A_{\gamma, \alpha} \big( KL - \norm{X_L}_{L^2}^2, L , p, \widetilde{\sigma} \big)_+ + \frac{\widetilde{\alpha} - \alpha}{2} \norm{X_L}_{L^2}^2 )}
			\\
			&\leq
			L 
			\left\{
			H\mleft(K - \frac{1}{\sqrt{\widetilde{\alpha}}}\mright)
			+
			\frac{\sqrt{\widetilde{\alpha}}}{2} - \frac{\alpha}{2\sqrt{\widetilde{\alpha}}}
			\right\}
			+
			O_{K,p,\alpha,\sigma}((\e + \e_1 + \overline{\delta})L)
		\end{align*}
		as $L \to \infty$. In particular,
		\begin{align}\label{upper}
			\log \widetilde{Z}_{L,\sigma,\alpha,\widetilde{\alpha}}
			\leq
			L 
			\left\{
			H\mleft(K - \frac{1}{\sqrt{\widetilde{\alpha}}}\mright)
			+
			\frac{\sqrt{\widetilde{\alpha}}}{2} - \frac{\alpha}{2\sqrt{\widetilde{\alpha}}}
			\right\}
			&+
			O_{K,p,\alpha,\sigma}((\e + \e_1 + \overline{\delta})L)
			\nonumber
			\\
			&+
			o_{K, \widetilde{K}, M, N, p, \alpha, \overline{\delta},\sigma, \e, \e_1, \beta}(L)
		\end{align}	
		as $L \to \infty$.
	\end{proposition}
	\begin{proof}
		First, we note that $1 \leq q \coloneqq q(\e,L)  \leq 1 + 6\eps$ for sufficiently large $L \geq L_0(\e)$ and $0 < \e < 1/8$, and hence by \Cref{lem:ChangeOfMeasures}
		\begin{align}\label{eq:upper_bound1}
			&\frac{1}{q}
			\log
			\E{\exp(q A_{\gamma, \alpha} \big( KL - \norm{X_L}_{L^2}^2, L , p, \widetilde{\sigma} \big)_+ + \frac{\widetilde{\alpha} - \alpha}{2} \norm{X_L}_{L^2}^2 )} \nonumber
			\\
			&\quad\leq
			\log
			\E{\exp(q A_{\gamma, \alpha} \big( KL - \norm{X_L}_{L^2}^2, L , p, \widetilde{\sigma} \big)_+ + \frac{\widetilde{\alpha} - \alpha}{2} \norm{X_L}_{L^2}^2 )} \nonumber
			\\
			&\quad=
			\log( c(\widetilde{\alpha}, \alpha)
			\mathbb{E}_{\mu_L^{\alpha}}\mleft[\exp(q A_{\gamma, \alpha} \big( KL - M(u), L , p, \widetilde{\sigma} \big)_+ )\mright]
			) \nonumber
			\\
			&\quad
			=
			L \left(\sqrt{\widetilde{\alpha}} - \sqrt{\alpha} \right) 
			+
			\log
			\mathbb{E}_{\mu_L^{\alpha}}\mleft[\exp(q A_{\gamma, \alpha} \big( KL - M(u), L , p, \widetilde{\sigma} \big)_+ )\mright]
			+ o_{\alpha}(1)
		\end{align}
		as $L \to \infty$.
		Next, let
		\[
			H_{\overline{\delta}, \e, \e_1} (x) \coloneqq \frac{1}{L} A_{\gamma, \alpha} \big( Lx, L , p, \widetilde{\sigma} \big)_+
			=
			\left(
			A_0^\gamma \widetilde{\sigma}^{\frac{4}{6-p}}x_+^{\frac{p+2}{6-p}}
			-
			\gamma \alpha x_+
			\right)_+,
		\]
		where we used \eqref{Arescale}. Let
		\begin{equation}\label{def:x_0}
			x_0(\sigma) = \left( \frac{\alpha}{2 A_0 \sigma^{\frac{4}{6-p}}}\right)^{\frac{6-p}{2(p-2)}} \qquad \text{and} \qquad x_0(\sigma; \overline{\delta}, \e, \e_1) = \left( \frac{\alpha (1-\e)}{2 A_0^{\gamma} \widetilde{\sigma}^{\frac{4}{6-p}}} \right)^{\frac{6-p}{2(p-2)}},
		\end{equation}
		so that with $H$ defined by \eqref{def:H}, we have
		\[
			H(x) \leq 0  \iff  x \leq x_0(\sigma) \qquad \text{and} \qquad H_{\overline{\delta}, \e, \e_1}  (x) \leq 0  \iff  x \leq x_0(\sigma; \overline{\delta}, \e, \e_1).
		\]
		Then, for any $y \geq 0$
		\begin{align*}
			e^{q L H_{\overline{\delta}, \e, \e_1} (K - y)} - 1 
			&=
			-
			\mathbbm{1}_{\{ y \leq K - x_0(\sigma; \overline{\delta}, \e, \e_1)\}}
			\int_{y}^{K - x_0(\sigma; \overline{\delta}, \e, \e_1)} \frac{\de}{\de x} \left( e^{LqH_{\overline{\delta}, \e, \e_1}(K-x)}\right) \de x
			\\
			&=
			\mathbbm{1}_{\{ y \leq K - x_0(\sigma; \overline{\delta}, \e, \e_1)\}} 
			\int_{y}^{K - x_0(\sigma; \overline{\delta}, \e, \e_1)} \!\!\!\!\! L q H_{\overline{\delta}, \e, \e_1}'(K-x) e^{Lq H_{\overline{\delta}, \e, \e_1}(K-x)} \, \de x.
		\end{align*}
		Hence, by Fubini's theorem and \Cref{lem:bdmeas}
		\begin{align}\label{eq:upperFubini}
			&\mathbb{E}_{\mu_L^{\alpha}}\mleft[e^{q A_{\gamma, \alpha} \big( KL - M(u) , L , p, \widetilde{\sigma} \big)_+ }\mright]
			\nonumber
			\\
			&\qquad=
			\mathbb{E}_{\mu_L^{\alpha}}\mleft[ e^{L q H_{\overline{\delta}, \e, \e_1} \left(K - \frac{M(u)}{L} \right)}\mright] 
			\nonumber
			\\
			&\qquad=
			1 
			+
			\mathbb{E}_{\mu_L^{\alpha}}\mleft[ \int_{\frac{M(u)}{L}}^{K - x_0(\sigma; \overline{\delta}, \e, \e_1)} L q H_{\overline{\delta}, \e, \e_1}'(K-x) e^{L q H_{\overline{\delta}, \e, \e_1}(K-x)} \mathbbm{1}_{\{ M(u) \leq Lx\}} \, \de x \mright]
			\nonumber
			\\
			&\qquad=
			1 + \int_0^{K - x_0(\sigma; \overline{\delta}, \e, \e_1)} L q H_{\overline{\delta}, \e, \e_1}'(K-x) e^{L q H_{\overline{\delta}, \e, \e_1}(K-x)} \mu_{L}^{\alpha}(M(u) \leq Lx) \, \de x
			\nonumber
			\\
			&\qquad\leq
			1 + \int_0^{K - x_0(\sigma; \overline{\delta}, \e, \e_1)} L q H_{\overline{\delta}, \e, \e_1}'(K-x) e^{L \{ q H_{\overline{\delta}, \e, \e_1}(K-x)+ R(x)\}} \, \de x,
		\end{align}
		where
		\[
			R(x) =
			\begin{cases}
				- \frac{(x \sqrt{\alpha} - 1)^2}{2x} & \text{if}\ 0 < x \leq \frac{1}{\sqrt{\alpha}}, \\
				0 & \text{if}\ x > \frac{1}{\sqrt{\alpha}}.
			\end{cases}
		\]
		Next, we split the integration into the two disjoint regions $(0, K - x_0(\sigma))$ and $(K - x_0(\sigma), K - x_0(\sigma; \overline{\delta}, \e, \e_1))$, where we note that $x_0(\sigma; \overline{\delta}, \e, \e_1) < x_0(\sigma)$. The second term is bounded by 
		\begin{align}\label{eq:small_int}
			&\int_{K-x_0(\sigma)}^{K - x_0(\sigma; \overline{\delta}, \e, \e_1)} L q H_{\overline{\delta}, \e, \e_1}'(K-x) e^{L \{ q H_{\overline{\delta}, \e, \e_1}(K-x)+ R(x)\}} \, \de x
			\nonumber
			\\
			&\quad
			\leq
			\int_{K-x_0(\sigma)}^{K - x_0(\sigma; \overline{\delta}, \e, \e_1)} L q H_{\overline{\delta}, \e, \e_1}'(K-x) e^{L q H_{\overline{\delta}, \e, \e_1}(K-x)} \, \de x
			\nonumber
			\\
			&\quad
			=
			e^{L q H_{\overline{\delta}, \e, \e_1}(x_0(\sigma))} - 1
			\nonumber
			\\
			&\quad
			\leq
			e^{L q H_{\overline{\delta}, \e, \e_1}(x_0(\sigma))}.
		\end{align}
		Furthermore, using \eqref{eq:A_0^gamma}, and recalling that $q \leq 1 + 6 \e$ for sufficiently large $L \geq L_0(\e)$ and $0 < \e < 1/8$, we get 
		\begin{align}\label{eq:Hofx0}
			q H_{\overline{\delta}, \e, \e_1}(x_0(\sigma)) 
			&=
			q\left(
			A_0^\gamma \widetilde{\sigma}^{\frac{4}{6-p}}x_0(\sigma)^{\frac{p+2}{6-p}}
			-
			\gamma \alpha x_0(\sigma)
			\right)_+
			\nonumber
			\\
			&= q\frac{\alpha x_0(\sigma)}{2}
			\left(
			(1-\e)^{-\frac{p-2}{6-p}}
			\left((1 + \overline{\delta}) (1 + \e_1)\right)^{\frac{4}{6-p}}
			-
			(1-\eps) 
			\right)_+
			\nonumber
			\\
			&\leq
			C(p, \alpha, \sigma) (\e + \e_1 + \overline{\delta}).
		\end{align}
		For the first term, we bound $q H_{\overline{\delta}, \e, \e_1} (y) - H(y)$ and $qH_{\overline{\delta}, \e, \e_1}'(y) - H'(y)$ for $y \in (x_0(\sigma), K)$. Using \eqref{eq:A_0^gamma}, we have
		\begin{align}\label{eq:diffH}
			&qH_{\overline{\delta}, \e, \e_1} (y) - H(y)
			\nonumber
			\\
			&\qquad\leq
			A_0 \sigma^{\frac{4}{6-p}}y^{\frac{p+2}{6-p}} \left( (1 + 6\e)	(1-\e)^{-\frac{p-2}{6-p}}\left( (1 + \overline{\delta})(1 + \e_1)\right)^{\frac{4}{6-p}} - 1 \right) + (1 + 6\e)  \frac{\e}{2} \alpha y
			\nonumber
			\\
			&\qquad\leq
			C(K, p, \alpha, \sigma) ( \e + \e_1 + \overline{\delta}).
		\end{align}
		and
		\begin{align}\label{eq:diffH'}
			&qH_{\overline{\delta}, \e, \e_1}' (y) - H'(y)
			\nonumber
			\\
			&\quad\leq
			\frac{p+2}{6-p} A_0 \sigma^{\frac{4}{6-p}}y^{\frac{2(p-2)}{6-p}} \left( (1 + 6\e) (1-\e)^{-\frac{p-2}{6-p}} \left( (1 + \overline{\delta})(1 + \e_1)\right)^{\frac{4}{6-p}} - 1 \right) + (1 + 6\e)  \frac{\e}{2} \alpha 
			\nonumber
			\\
			&\quad\leq
			C(K, p, \alpha, \sigma) ( \e + \e_1 + \overline{\delta}).
		\end{align}
		Combining \eqref{eq:diffH} and \eqref{eq:diffH'}, we obtain for $L \geq L_0(\e)$
		\begin{align}\label{eq:intermediate_int}
			&\int_{0}^{K-x_0(\sigma)} L q H_{\overline{\delta}, \e, \e_1}'(K-x) e^{L \{ q H_{\overline{\delta}, \e, \e_1}(K-x)+ R(x)\}} \, \de x
			\nonumber
			\\
			&
			\leq
			\int_{0}^{K-x_0(\sigma)} L \left( H'(K-x) + O_{\sigma,\alpha, p ,K}(\e + \e_1 + \overline{\delta}) \right) e^{L \{ H(K-x) + O_{K,p,\alpha,\sigma}(\e + \e_1 + \overline{\delta}) + R(x)\}} \, \de x.
		\end{align}
		Next, letting 
		\[
			\widetilde{\mathscr{F}}(x) \coloneqq H(K-x) + R(x),
		\]
		we obtain from \Cref{prop:Maximiser} that
		\[
			\argmax_{x \in (0,K]} \widetilde{\mathscr{F}}(x)
			=
			\left\{x_{\max}(\sigma) \right\}.
		\]
		By the definition of $\widetilde{\alpha}$ we thus obtain
		\[
			\widetilde{\mathscr{F}}(x) \leq \widetilde{\mathscr{F}}\mleft( \frac{1}{\sqrt{\widetilde{\alpha}}} \mright) \qquad \text{for all } x \in (0,K],
		\]
		and hence
		\begin{equation}\label{eq:intermediate_int_2}
			\eqref{eq:intermediate_int}
			\leq
			L\left( H(K) + O_{K,p,\alpha,\sigma}(\e + \e_1 + \overline{\delta}) \right)  e^{L \widetilde{\mathscr{F}}(\frac{1}{\sqrt{\widetilde{\alpha}}}) + O_{\sigma,\alpha, p ,K}((\e + \e_1 + \overline{\delta})L) }.
		\end{equation}
		Combining \eqref{eq:upperFubini} with \eqref{eq:small_int}, \eqref{eq:Hofx0}, \eqref{eq:intermediate_int} and \eqref{eq:intermediate_int_2}, we obtain
		\begin{align}\label{eq:upper_bound2}
			&\mathbb{E}_{\mu_L^{\alpha}}\mleft[e^{q A_{\gamma, \alpha} \big( KL - M(u) , L , p, \widetilde{\sigma} \big)_+ }\mright]
			\nonumber
			\\
			&\leq
			1 + 
			e^{O_{p, \alpha, \sigma}((\e + \e_1 + \overline{\delta})L)}
			+
			L\left( H(K) + O_{K,p,\alpha,\sigma}(\e + \e_1 + \overline{\delta}) \right)  e^{L \widetilde{\mathscr{F}}(\frac{1}{\sqrt{\widetilde{\alpha}}}) + O_{K,p,\alpha,\sigma}((\e + \e_1 + \overline{\delta})L) }
			\nonumber
			\\
			&\leq
			e^{O_{K,p,\alpha,\sigma}((\e + \e_1 + \overline{\delta})L)}
			\left(
			1
			+  e^{L \widetilde{\mathscr{F}}(\frac{1}{\sqrt{\widetilde{\alpha}}}) }
			\right)
		\end{align}
		as $L \to\infty$. Combining \eqref{eq:upper_bound1} with \eqref{eq:upper_bound2}, we obtain the desired upper bound
		\begin{align*}
			&\frac{1}{q}
			\log
			\E{\exp(q A_{\gamma, \alpha} \big( KL - \norm{X_L}_{L^2}^2, L , p, \widetilde{\sigma} \big)_+ + \frac{\widetilde{\alpha} - \alpha}{2} \norm{X_L}_{L^2}^2 )} \nonumber
			\\
			&\quad
			\leq
			L \left(\sqrt{\widetilde{\alpha}} - \sqrt{\alpha} \right) 
			+
			\log(1
			+  e^{L \widetilde{\mathscr{F}}(\frac{1}{\sqrt{\widetilde{\alpha}}}) }
			)
			+
			O_{K,p,\alpha,\sigma}((\e + \e_1 + \overline{\delta})L)
			\\
			&\quad
			=
			L \left(\sqrt{\widetilde{\alpha}} - \sqrt{\alpha} \right) 
			+
			L \widetilde{\mathscr{F}}\mleft(\frac{1}{\sqrt{\widetilde{\alpha}}}\mright)
			+
			O_{K,p,\alpha,\sigma}((\e + \e_1 + \overline{\delta})L),
		\end{align*}
		as $L \to \infty$, where we used that $\log(1 + e^x) \leq x + e^{-x}$ for any $x \geq 0$ and that $\widetilde{\mathscr{F}}(1/\sqrt{\widetilde{\alpha}})>0$. To conclude the proof we note that $\widetilde{\alpha} \geq \alpha$ and write
		\begin{equation}\label{eq:Endform}
			L \left(\sqrt{\widetilde{\alpha}} - \sqrt{\alpha} \right) 
			+
			L \widetilde{\mathscr{F}}\mleft(\frac{1}{\sqrt{\widetilde{\alpha}}}\mright)
			=
			L 
			\left\{
			H\mleft(K - \frac{1}{\sqrt{\widetilde{\alpha}}}\mright)
			+
			\frac{\sqrt{\widetilde{\alpha}}}{2} - \frac{\alpha}{2\sqrt{\widetilde{\alpha}}}
			\right\}.  \qedhere
		\end{equation}
	\end{proof}
	Next, we prove a corresponding estimate in the subcritical regime.
	\begin{proposition}\label{prop:upper_admissible}
		In the subcritical case $\sigma < \sigma_0$, there exist $\e, \e_1$, and $\overline{\delta}$ sufficiently small, depending only on $K,p,\alpha, \sigma$, such that the following statements hold with $x_0(\sigma)$ defined in \eqref{def:x_0}.
		\begin{enumerate}[\normalfont(i)]
			\item If $K < x_0(\sigma)$, then for all $L \geq 1$
			\[
				\mathbb{E}_{\mu_L^{\alpha}}\mleft[\exp(q A_{\gamma, \alpha} \big( KL - M(u) , L , p, \widetilde{\sigma} \big)_+) \mright] = 1.
			\]
			\item If $K \geq x_0(\sigma)$, then
			\[
				\lim_{L \to \infty} \mathbb{E}_{\mu_L^{\alpha}}\mleft[\exp(q A_{\gamma, \alpha} \big( KL - M(u) , L , p, \widetilde{\sigma} \big)_+) \mright] = 1.
			\]
		\end{enumerate}
	\end{proposition}
	\begin{proof}
		Recall that $ x_0(\sigma)$ and $x_0(\sigma; \overline{\delta}, \e, \e_1)$ are chosen such that
		\[
			H(x) = 0  \iff  x \leq x_0(\sigma) \qquad \text{and} \qquad H_{\overline{\delta}, \e, \e_1}  (x) = 0  \iff  x \leq x_0(\sigma; \overline{\delta}, \e, \e_1),
		\]
		where
		\[
			H_{\overline{\delta}, \e, \e_1} (x) 
			=
			\frac{1}{L} A_{\gamma, \alpha} \big( Lx, L , p, \widetilde{\sigma} \big)_+
			=
			\left(
			A_0^\gamma \widetilde{\sigma}^{\frac{4}{6-p}}x_+^{\frac{p+2}{6-p}}
			-
			\gamma \alpha x_+
			\right)_+.
		\]
		Now, if $K < x_0(\sigma)$, then for $\e,\e_1$ and $\overline{\delta}$ sufficiently small, depending on $\alpha, \sigma, K$ and $p$, we can enforce $K \leq  x_0(\sigma; \overline{\delta}, \e, \e_1)$. Then, 
		\[
			\left\{ u :  K - x_0(\sigma; \overline{\delta}, \e, \e_1) \leq \frac{M(u)}{L} \right\} = \{ u : 0 \leq M(u)\}.
		\]
		Hence, for every $u$
		\[
			H_{\overline{\delta}, \e, \e_1} (K - M(u)/L) = 0,
		\]
		and thus also
		\[
			A_{\gamma, \alpha} \big( KL - M(u) , L , p, \widetilde{\sigma} \big)_+ = 0.
		\]
		This proves the first part.
		
		For the second part, let $K \geq x_0(\sigma)$. We claim that $K - x_0(\sigma) < \frac{1}{\sqrt{\alpha}}$. Indeed, assume first that $K - x_0(\sigma) > \frac{1}{\sqrt{\alpha}}$. Then, choose $ \frac{1}{\sqrt{\alpha}} < y < K - x_0(\sigma)$. For this choice of $y$ we have $R(y) = 0$ and $K - y > x_0(\sigma)$. Since $H(K-\cdot)$ is strictly decreasing on $(0,K-x_0(\sigma)]$, we hence have
		\[
			\widetilde{\mathscr{F}}(y) \coloneqq H(K-y) + R(y) > H(K-(K-x_0(\sigma))) = H(x_0(\sigma)) = 0,
		\]
		contradicting that $\sigma < \sigma_0$. Assume now that $K - x_0(\sigma) = \frac{1}{\sqrt{\alpha}}$. For $0 < y < \frac{1}{\sqrt{\alpha}}$ we have
		\[
			\widetilde{\mathscr{F}}(y) = G(K-y) + R(y),
		\]
		where $G$ is defined in \eqref{def:G} so that $H(x) = (G(x_+))_+$. Moreover, $R'(\frac{1}{\sqrt{\alpha}}) = 0$, while $G'(x_0(\sigma)) = \frac{\alpha}{2}( \frac{p+2}{6-p} - 1) >0$. Hence
		\[
			\widetilde{\mathscr{F}}'_{-}\mleft(\frac{1}{\sqrt{\alpha}} \mright) = - G'(x_0(\sigma)) + R'\mleft(\frac{1}{\sqrt{\alpha}}\mright) < 0.
		\]
		Since $\widetilde{\mathscr{F}}(\frac{1}{\sqrt{\alpha}}) = 0$, this implies that $\widetilde{\mathscr{F}}(y) > 0$ for $0 < y < \frac{1}{\sqrt{\alpha}}$ sufficiently close to $\frac{1}{\sqrt{\alpha}}$, contradicting again the definition of $\sigma_0$.
		Thus, we have $K - x_0(\sigma) < \frac{1}{\sqrt{\alpha}}$. By \Cref{prop:Maximiser} we have in the subcritical regime
		\[
			\widetilde{\mathscr{F}}(x) < 0 \qquad \text{for all } x \in \mleft( 0, \frac{1}{\sqrt{\alpha}} \mright).
		\]
		If $K > x_0(\sigma)$, then $K - x_0(\sigma) > 0$, and since $\widetilde{\mathscr{F}}(x) \to - \infty$ as $x \downarrow 0$, we obtain 
		\[
			- f_0 \coloneqq \sup_{x \in (0,K-x_0(\sigma)]} \widetilde{\mathscr{F}}(x) < 0,
		\]
		for some $f_0>0$.
		By \eqref{eq:upperFubini}, we have
		\begin{align}\label{eq:bdEqA1}
			&\mathbb{E}_{\mu_L^{\alpha}}\mleft[e^{q A_{\gamma, \alpha} \big( KL - M(u) , L , p, \widetilde{\sigma} \big)_+ }\mright]
			\nonumber
			\\
			&\qquad\leq
			1 + \int_0^{K - x_0(\sigma; \overline{\delta}, \e, \e_1)} L q H_{\overline{\delta}, \e, \e_1}'(K-x) e^{L \{ q H_{\overline{\delta}, \e, \e_1}(K-x)+ R(x)\}} \, \de x.
		\end{align}
		Next, we split the integral at $K - x_0(\sigma)$, namely into the two regions $(0, K - x_0(\sigma))$ and $(K - x_0(\sigma) , K - x_0(\sigma; \overline{\delta}, \e, \e_1))$. If $K = x_0(\sigma)$, the first region is empty. Otherwise, using \eqref{eq:intermediate_int} we bound 
		\begin{align}\label{eq:bdEqA2}
			&\int_0^{K - x_0(\sigma)} L q H_{\overline{\delta}, \e, \e_1}'(K-x) e^{L \{ q H_{\overline{\delta}, \e, \e_1}(K-x)+ R(x)\}} \, \de x
			\nonumber
			\\
			&\quad\leq
			\int_{0}^{K-x_0(\sigma)} \! \! L \left( H'(K-x) + O_{\sigma,\alpha, p ,K}(\e + \e_1 + \overline{\delta}) \right) e^{L \{ H(K-x) + O_{\sigma,\alpha, p ,K}(\e + \e_1 + \overline{\delta}) + R(x)\}} \, \de x
			\nonumber
			\\
			&\quad\leq
			L (H(K) + O_{\sigma,\alpha, p ,K}(\e + \e_1 + \overline{\delta})) e^{L \left\{O_{\sigma,\alpha, p ,K}(\e + \e_1 + \overline{\delta}) - f_0 \right\}}
			\nonumber
			\\
			&\quad
			\leq
			C_{\sigma,\alpha, p ,K} L e^{-\frac{1}{2}f_0L}
			\nonumber
			\\
			&\quad
			= o_{\sigma,\alpha, p ,K}(1),
		\end{align}
		as $L \to \infty$ for $\e, \e_1$ and $\overline{\delta}$ sufficiently small depending on $\sigma,\alpha, p ,K$. In the second region, we use that $K-x_0(\sigma) < \frac{1}{\sqrt{\alpha}}$ and hence, for sufficiently small $\e, \e_1$ and $\overline{\delta}$ depending on $\sigma,\alpha, p ,K$ so that
		\[
			x_0(\sigma) - x_0(\sigma; \overline{\delta}, \e, \e_1) < \frac{1}{2} \left(x_0(\sigma) - K  + \frac{1}{\sqrt{\alpha}} \right)
		\]
		we have 
		\[
			K- x_0(\sigma; \overline{\delta}, \e, \e_1) < \overline{x} \coloneqq \frac{1}{2} \left( K - x_0(\sigma) + \frac{1}{\sqrt{\alpha}} \right) < \frac{1}{\sqrt{\alpha}},
		\]
		and thus, by the monotonicity of $R$ on $(0,1/\sqrt{\alpha})$,
		\begin{equation*}
			\sup_{x \in (K- x_0(\sigma), K - x_0(\sigma; \overline{\delta}, \e, \e_1))} R(x) 
			\leq R(K - x_0(\sigma; \overline{\delta}, \e, \e_1))
			\leq R(\overline{x})
			\eqqcolon - r
			< 0.
		\end{equation*}
		Next, by \eqref{eq:Hofx0} we have
		\[
			\sup_{x \in (K- x_0(\sigma), K - x_0(\sigma; \overline{\delta}, \e, \e_1))} q H_{\overline{\delta}, \e, \e_1}(K-x) \leq q H_{\overline{\delta}, \e, \e_1}(x_0(\sigma)) 
			\leq
			C(\sigma, \alpha, p) (\e + \e_1 + \overline{\delta}).
		\]
		Hence, choosing $\e, \e_1$ and $\overline{\delta}$ sufficiently small depending on $\sigma,\alpha, p ,K$ so that
		\[
			C(\sigma, \alpha, p) (\e + \e_1 + \overline{\delta}) - r \leq - r/2
		\]
		we obtain
		\begin{align}\label{eq:bdEqA3}
			&\int_{K - x_0(\sigma)}^{K - x_0(\sigma; \overline{\delta}, \e, \e_1)} L q H_{\overline{\delta}, \e, \e_1}'(K-x) e^{L \{ q H_{\overline{\delta}, \e, \e_1}(K-x)+ R(x)\}} \, \de x
			\nonumber
			\\
			&\qquad\leq
			L q H_{\overline{\delta}, \e, \e_1}(x_0(\sigma))
			e^{-\frac{Lr}{2}}
			\nonumber
			\\
			&\qquad
			\leq
			\frac{Lr}{2}e^{-\frac{Lr}{2}}
			\nonumber
			\\
			&\qquad
			= o_{\sigma,\alpha, p ,K}(1),
		\end{align}
		as $L \to \infty$.
		Combining \eqref{eq:bdEqA1}, \eqref{eq:bdEqA2}, \eqref{eq:bdEqA3}, and the fact that $q A_{\gamma, \alpha} \big( KL - M(u) , L , p, \widetilde{\sigma} \big)_+ \geq 0$, we obtain
		\[
		 \limsup_{L \to \infty}\mathbb{E}_{\mu_L^{\alpha}}\mleft[e^{q A_{\gamma, \alpha} \big( KL - M(u) , L , p, \widetilde{\sigma} \big)_+ }\mright] =1,
		\]
		which concludes the proof.
	\end{proof}
	As a consequence, we obtain the following bounds for the partition function in the subcritical regime. Here,
	\[
		Z_L \coloneqq Z_{L, \sigma, \alpha}
		\coloneqq
		\mathbb{E}_{\mu_L^{\alpha}}
		\mleft[
			\exp(\frac{\sigma}{pL^{\frac{p}{2}-1}}\int_{L\T} |u|^p \, \de x) 
			\mathbbm{1}_{\{M(u) \leq KL\}}
		\mright]
	\]
	and
	\[
		\widetilde{Z}_{L} \coloneqq \widetilde{Z}_{L, \sigma, \alpha}
		\coloneqq
		\mathbb{E}_{\mu_L^{\alpha}}
		\mleft[
			\exp(\left(\frac{\sigma}{pL^{\frac{p}{2}-1}}\int_{L\T} |u|^p \, \de x \right) \mathbbm{1}_{\{M(u) \leq KL\}})
		\mright].
	\]
	\begin{corollary}\label{cor:logZ}
		Let $\sigma < \sigma_0$. Then, there exist constants $0<c<C<\infty$ and $L_0 \geq 1$, depending on $K,p, \alpha,\sigma$, such that for all $L \geq L_0$,
		\begin{enumerate}[\normalfont(i)]
			\item If $2 < p < 4$, then
			\[
				c L^{2 - \frac{p}{2}} \leq \log Z_L \leq \log \widetilde{Z}_L \leq C L^{2 - \frac{p}{2}}.
			\]
			\item If $ 4 \leq p < 6$, then
			\[
				c L^{2 - \frac{p}{2}} \leq \log Z_L \leq \log \widetilde{Z}_L \leq C.
			\]
		\end{enumerate}
	\end{corollary}
	\begin{proof}
		We first choose $\widetilde{K} = \widetilde{K}(p,\alpha)$ sufficiently large. Then, we fix the parameters $\e,\e_1,\overline{\delta}$ as in \Cref{prop:upper_admissible} and choose $\beta = \frac{3}{4}$. Finally, $M,N$ and the remaining auxiliary parameters are chosen as in \Cref{PROP:UPPER}. Hence all constants and lower thresholds depend only on $K,p,\alpha,\sigma$. Combining \Cref{PROP:UPPER} for $\widetilde{\alpha} = \alpha$ with \Cref{prop:upper_admissible}, we obtain for $L \geq L_0(K, p, \alpha, \sigma)$
		\[
			 \log \widetilde{Z}_L \leq C(K, p,\alpha, \sigma) L^{2- \frac{p}{2}} 
		\]
		when $2 < p < 4$ and 
		\[
			\log \widetilde{Z}_L \leq C(K, p, \alpha, \sigma),
		\]
		when $4 \leq p < 6$. To conclude, we note that by Jensen's inequality and Cauchy-Schwarz we have for any $2<p<6$ the lower bound
		\begin{align*}
			\log \widetilde{Z}_L 
			&\geq 
			\mathbb{E}_{\mu_L^{\alpha}} \mleft[ \frac{\sigma}{pL^{\frac{p}{2} - 1}} \int_{L \T} |u|^p \, \de x\, \mathbbm{1}_{\{ M(u) \leq KL \}}\mright]
			\\
			&=
			\mathbb{E}_{\mu_L^{\alpha}} \mleft[ \frac{\sigma}{pL^{\frac{p}{2} - 1}} \int_{L \T} |u|^p \, \de x\,\mright]
			-
			\mathbb{E}_{\mu_L^{\alpha}} \mleft[ \frac{\sigma}{pL^{\frac{p}{2} - 1}} \int_{L \T} |u|^p \, \de x\, \mathbbm{1}_{\{ M(u) > KL \}}\mright]
			\\
			&\geq
			\frac{\sigma}{p L^{\frac{p}{2}-2}}	\mathbb{E}_{\mu_L^{\alpha}} |u(0)|^p 
			-
			\mathbb{E}_{\mu_L^{\alpha}} \mleft[\left( \frac{\sigma}{pL^{\frac{p}{2} - 1}} \int_{L \T} |u|^p \, \de x\right)^2\mright]^{1/2}\mu_L^{\alpha}(M(u) > KL)^{\frac{1}{2}}
			\\
			&\geq
			c(p, \alpha,\sigma)L^{2-\frac{p}{2}}
			-
			\frac{\sigma}{pL^{\frac{p}{2}-1}}  \mathbb{E}_{\mu_L^{\alpha}} \mleft[ L \int_{L \T} |u|^{2p} \, \de x\mright]^{1/2} \mu_L^{\alpha}(M(u) > KL)^{\frac{1}{2}}
			\\
			&\geq
			c(p, \alpha,\sigma)L^{2-\frac{p}{2}}
			-
			C(p, \alpha,\sigma)L^{2-\frac{p}{2}} \mu_L^{\alpha}(M(u) > KL)^{\frac{1}{2}}
			\\
			&\geq
			\widetilde{c}(p, \alpha,\sigma)L^{2-\frac{p}{2}}
		\end{align*}
		for $L \geq L_0(K, p, \alpha,\sigma)$ where, in the last step, we used that $\mu_L^{\alpha}(M(u) > KL) \leq e^{-c(K,p,\alpha)L}$ by \Cref{lem:MassGauss}, \Cref{lem:LargeDeviationEstimate}, and the fact that $K > 1/\sqrt{\alpha}$. Since 
		\[
			0 \leq \widetilde{Z_L} - Z_L = \mu_L^{\alpha}(M(u) > KL) \leq e^{-c(K,p,\alpha)L},
		\]
		we obtain
		\[
			Z_L \geq e^{\widetilde{c}(p, \alpha,\sigma)L^{2-\frac{p}{2}}} - e^{-c(K,p,\alpha)L}.
		\]
		Next, we write
		\[
			e^{\widetilde{c}(p, \alpha,\sigma)L^{2-\frac{p}{2}}} - e^{-c(K,p,\alpha)L} = e^{\widetilde{c}(p, \alpha,\sigma)L^{2-\frac{p}{2}}} ( 1 - \e_L ) \qquad \text{with }  \e_L \coloneqq e^{-c(K,p,\alpha) L - \widetilde{c}(p, \alpha,\sigma) L^{2-\frac{p}{2}}}.
		\]
		Then, enlarging $L_0$ if necessary, we may assume that
		\[
			\e_L \leq 1/2 \qquad \text{and} \qquad 2 \eps_L \leq \frac{\widetilde{c}(p, \alpha,\sigma)}{2}L^{2-\frac{p}{2}},
		\]
		and thus using $\log(1-x) \geq - 2x$ for $0 \leq x \leq 1/2$, we get for $L \geq L_0(K, p, \alpha,\sigma)$
		\[
			\log Z_L \geq \widetilde{c}(p, \alpha,\sigma)L^{2-\frac{p}{2}}  + \log(1-\eps_L)
			\geq
			\widetilde{c}(p, \alpha,\sigma)L^{2-\frac{p}{2}}  - 2 \eps_L
			\geq 
			\frac{\widetilde{c}(p, \alpha,\sigma)}{2}L^{2-\frac{p}{2}}.
		\]
		This concludes the proof of the lower bound.
	\end{proof}
	We will also need the following uniform exponential moment bound in the subcritical regime.
	\begin{corollary}\label{cor:logZunif}
		Assume that we are in the case $\sigma < \sigma_0$. Let $\theta \coloneqq \frac{\sigma_0 - \sigma}{2\sigma}$ so that $(1+ \theta) \sigma < \sigma_0$. Then, there exist $C= C(K,p,\alpha, \sigma)> 0$ and $L_0 = L_0(K,p,\alpha, \sigma) > 0$ so that for all $L \geq L_0$
		\begin{enumerate}[\normalfont(i)]
			\item If $2 < p < 4$, then
			\[
				\sup_{t \in [1, 1 + \theta]} \log \mathbb{E}_{\mu_L^{\alpha}} \big[ e^{t f_{L, \sigma}}\big] \leq C L^{2 - \frac{p}{2}}.
			\]
			\item If $ 4 \leq p < 6$, then
			\[
				\sup_{t \in [1, 1 + \theta]} \log \mathbb{E}_{\mu_L^{\alpha}} \big[ e^{t f_{L, \sigma}}\big] \leq C.
			\]
		\end{enumerate}
		Here $f_{L, \sigma}(u) \coloneqq \frac{\sigma}{pL^{\frac{p}{2}-1}}\int_{L\T} |u|^p \, \de x \, \mathbbm{1}_{\{M(u) \leq KL\}}$.
	\end{corollary}
	\begin{proof}
		Since $f_{L ,\sigma} \geq 0$, we have
		\[
			\sup_{t \in [1, 1 + \theta]} \log \mathbb{E}_{\mu_L^{\alpha}} \big[ e^{t f_{L ,\sigma}}\big] 
			=
			\log \mathbb{E}_{\mu_L^{\alpha}} \big[ e^{(1 + \theta) f_{L ,\sigma}}\big] 
			=
			\log \mathbb{E}_{\mu_L^{\alpha}} \big[ e^{ f_{L ,(1 + \theta)\sigma}}\big] 
			=
			\log \widetilde{Z}_{L, (1 + \theta)\sigma, \alpha}.
		\]
		Since $(1+ \theta) \sigma < \sigma_0$, the claim follows from \Cref{cor:logZ}.
	\end{proof}
	\newpage

	\section{Lower bound for the partition function in the supercritical regime}
	\label{SEC:lower} 
	Throughout this section we assume that we are in the supercritical regime $\sigma > \sigma_0$ and we set
	\[
		\widetilde{\alpha} \coloneqq (x_{\max}(\sigma))^{-2},
	\]
	where $x_{\max}(\sigma) = x_{\max}(K, p, \sigma)$ is defined in \Cref{prop:Maximiser}.
	Let
	\begin{align*}
		&\de \widetilde{\rho}_{L,\sigma,\alpha, \widetilde{\alpha}}(u) 
		\\
		&
		\quad
		\coloneqq
		\widetilde{Z}_{L,\sigma,\alpha,\widetilde{\alpha}}^{-1} \exp(\left(\frac{\sigma}{pL^{\frac{p}{2}-1}}\int_{L\T} |u|^p \, \de x + \frac{\widetilde{\alpha} - \alpha}{2} \int_{ L\T } |u|^2 \, \de x\right) \mathbbm{1}_{\{M(u) \leq KL\}}) \, \de \mu_L^{\widetilde{\alpha}}(u).
	\end{align*}
	We prove a lower bound for the partition function
	\[
		\widetilde{Z}_{L,\sigma,\alpha,\widetilde{\alpha}}
		= \E{\exp(\left( \frac{\sigma}{p L^{\frac{p}{2} - 1}} \int_{L \T} \normalabs{X_L}^p \, \de x + \frac{\widetilde{\alpha} - \alpha}{2} \int_{L \T} \normalabs{X_L}^2 \, \de x \right) 	\mathbbm{1}_{\{M(X_L) \leq KL\}} )},
	\]
	where $X_L=X_L^{\widetilde\alpha}(1)$ denotes the Gaussian free field on $L\T$ with law $\mu_L^{\widetilde\alpha}$, as in \eqref{def:X_L(t)}.
	The supercritical regime $\sigma > \sigma_0$ is the only regime in which such a lower bound is used later in the proof of the main convergence theorem. In the subcritical regime $\sigma<\sigma_0$, the convergence result does not rely on any lower bound. Nevertheless, the corresponding partition function asymptotics were already obtained in \Cref{cor:logZ} by choosing the trivial drift $V=0$ in the lower bound of the Bou\'e-Dupuis variational formulation of the partition function.
	\begin{proposition}\label{prop:lower}
		Let $\sigma > \sigma_0$. Then,
		\begin{equation}\label{lower}
			\log \widetilde{Z}_{L,\sigma,\alpha,\widetilde{\alpha}}
			\geq
			L 
			\left\{
			H\mleft(K - \frac{1}{\sqrt{\widetilde{\alpha}}}\mright)
			+
			\frac{\sqrt{\widetilde{\alpha}}}{2} - \frac{\alpha}{2\sqrt{\widetilde{\alpha}}}
			\right\}
			-
			o_{K,p, \alpha, \sigma}(L),
		\end{equation}
		as $L \to \infty$.
	\end{proposition}
	In the proof of \Cref{prop:lower}, we apply the Bou\'e-Dupuis variational formula to $\log \widetilde{Z}_{L,\sigma,\alpha,\widetilde{\alpha}}$ with a deterministic soliton drift. Set
	\[
		m_* \coloneqq K-\frac{1}{\sqrt{\widetilde{\alpha}}} .
	\]
	In the supercritical regime $\sigma > \sigma_0$, we have $\widetilde{\mathscr{F}}(x_{\max}(\sigma)) > 0$. Since $R(x_{\max}(\sigma)) \leq 0$ and $\widetilde{\alpha} = (x_{\max}(\sigma))^{-2}$, this implies $H(m_*) > 0$, and hence
	\begin{equation}\label{eq:KTildeAlphaX0}
		m_* > x_0(\sigma).
	\end{equation}
	Let 
	\begin{equation}\label{def:N_L}
		r_L \coloneqq L^{3/4} \qquad \text{and} \qquad N_L \coloneqq KL - \E{M(X_L)} - r_L.
	\end{equation}
	By \Cref{lem:MassGauss}, we have
	\begin{equation*}
		N_L = L m_* - r_L + O(Le^{-\sqrt{\widetilde{\alpha}}L}),
	\end{equation*}
	as $L \to \infty$. Thus,
	\[
		\frac{N_L}{L} = m_* - L^{-1/4} + O(e^{-\sqrt{\widetilde{\alpha}}L}) \to m_* > x_0(\sigma),
	\]
	as $L \to \infty$.
	Hence, by the definition and the continuity of $H$, for sufficiently large $L$,
	\[
		A_{\frac{1}{2}, \alpha}(N_L,L,p,\sigma) >0.
	\]
	By \Cref{prop:GroundStateApprox}, applied with $N = N_L / L$, we can choose $Q_L \in H^1(\R)$ to be the unique positive, even, and exponentially decaying maximiser of
	\[
		A_{\frac{1}{2}, \alpha}(N_L,L,p,\sigma).
	\]
	We define
	\begin{equation}\label{def:V}
		V_L(t) \coloneqq t Q_{L}
	\end{equation}
	for $0 \leq t \leq 1$, where we view the restriction of $Q_{L}$ to $[-L/2, L/2]$ as a function on $L\T$. Since $Q_L$ is even, this restriction belongs to $H^1(L\T)$, and hence $V_L \in \mathbb{H}^1_a$. Moreover
	\begin{equation}\label{eq:massQ_L}
		\norm{Q_L}_{L^2(\R)}^2 = N_L.
	\end{equation}
	Since $N_L / L \to m_* > x_0(\sigma)$, the sequence $(N_L/L)_L$ remains in a compact subset of $(x_0(\sigma), \infty)$ for all sufficiently large $L$. Hence, by \Cref{prop:GroundStateApprox}, for any $1 \leq q < \infty$ there exist positive constants $c=c(K, p,q, \widetilde{\alpha}, \sigma)$, $c' = c'(K, p, \widetilde{\alpha}, \sigma)$, $C=C(K, p,q, \widetilde{\alpha}, \sigma)$, and $C' =C(K, p,\widetilde{\alpha}, \sigma)$ such that, for all sufficiently large $L$
	\begin{align}
		0 \leq \norm{Q_L}_{L^q(\R)}^q - \norm{Q_{L}}_{L^q(L\T)}^{q}
		&\leq 
		C \exp(-c L) \label{eq:diffQ_L_Lq}
		\shortintertext{and}
		0 \leq \norm{\partial_x Q_L}_{L^2(\R)}^2 - \norm{\partial_x Q_{L}}_{L^2(L\T)}^2
		&\leq 
		C' \exp(- c' L). \label{eq:diffQ_L_H1}
	\end{align}
	\begin{lemma}\label{lem:lowerboundF}
		Assume that $\sigma > \sigma_0$ and let
		\begin{equation}\label{def:F_L}
			F_L \coloneqq \{ M(X_L + Q_{L} ) \leq KL \}.
		\end{equation}
		Then there exist $C = C(K, \widetilde{\alpha})>0$ and $L_0 = L_0(K,p, \alpha,\widetilde{\alpha},\sigma) > 0$ such that for all $L \geq L_0$
		\begin{equation}\label{eq:lowerboundF}
			\mathbb{P}(F_L) \geq 1 - e^{- C L^{\frac{1}{2}}}.
		\end{equation}
	\end{lemma}
	\begin{proof}
		Expanding the square and using \eqref{def:N_L} and \eqref{eq:massQ_L}, we obtain
		\begin{align}\label{eq:boundFc1}
			\mathbb{P}(F_L^\mathsf{c})
			&=
			\mathbb{P}( M(X_L + Q_{L} ) > KL)
			\nonumber
			\\
			&=
			\mathbb{P}\mleft( M(X_L) + 2 \Re \int_{ L\T } X_L Q_{L} \, \de x > KL - \norm{Q_L}_{L^2(L\T)}^2 \mright)
			\nonumber
			\\
			&\leq
			\mathbb{P}\mleft( M(X_L) + 2 \Re \int_{ L\T } X_L Q_{L} \, \de x > KL - N_L \mright)
			\nonumber
			\\
			&=
			\mathbb{P}\mleft( M(X_L)- \mathbb{E}[M(X_L)] + 2 \Re \int_{ L\T } X_L Q_{L} \, \de x > r_L \mright)
			\nonumber
			\\
			&\leq
			\mathbb{P}\mleft( M(X_L)- \mathbb{E}[M(X_L)] > \frac{r_L}{2} \mright)
			+
			\mathbb{P}\mleft( \Re \int_{ L\T } X_L Q_{L} \, \de x > \frac{r_L}{4} \mright).
		\end{align}
		By \Cref{lem:LargeDeviationEstimate}, applied with exponent $2$ and $M = r_L/(2L)$, we have
		\begin{align}\label{eq:boundMassX}
			\mathbb{P}\mleft( M(X_L)- \mathbb{E}[M(X_L)] > \frac{r_L}{2} \mright)
			&\leq
			c(\widetilde{\alpha}) \exp( - \widetilde{c}(\widetilde{\alpha}) \frac{r_L^2}{L}) 
			\nonumber
			\\
			&=
			c(\widetilde{\alpha})\exp( - \widetilde{c}(\widetilde{\alpha}) L^{\frac{1}{2}}).
		\end{align}
		To bound the second summand in \eqref{eq:boundFc1}, let
		\[
			Z_L \coloneqq \Re \int_{ L\T } X_L Q_{L} \, \de x.
		\]
		Since $X_L$ is a centred Gaussian field and $Q_L$ is deterministic, $Z_L$ is a centred real-valued Gaussian random variable. Its variance is bounded by
		\begin{align*}
			\mathbb{E}Z_L^2
			&=
			\innerprod{Q_L}{(\widetilde{\alpha} - \Delta)^{-1} Q_L}_{L^2(L\T)}
			\\
			&\leq
			\frac{1}{\widetilde{\alpha}}
			\norm{Q_L}_{L^2(L\T)}^2
			\\
			&\leq
			\frac{N_L}{\widetilde{\alpha}}
			\leq 
			\frac{K}{\widetilde{\alpha}}L.
		\end{align*}
		Hence, by the standard Gaussian tail estimate,
		\begin{align}\label{eq:bdXQ}
			\mathbb{P}\mleft( \Re \int_{ L\T } X_L Q_{L} \, \de x > \frac{r_L}{4} \mright)
			&\leq
			2 \exp(-\frac{(r_L/4)^2}{2(KL/\widetilde{\alpha})})
			\nonumber
			\\
			&=
			2 \exp( - \frac{\widetilde{\alpha}}{32K}L^{\frac{1}{2}}).
		\end{align}
		Combining \eqref{eq:boundFc1}, \eqref{eq:boundMassX}, and \eqref{eq:bdXQ}, and increasing $L_0$ if necessary, we obtain
		\[
			\mathbb{P}(F_L^\mathsf{c})
			\leq
			\exp(-C(K, \widetilde{\alpha})L^{\frac{1}{2}}).
		\]
		This concludes the proof.
	\end{proof}
	\begin{proof}[Proof of \Cref{prop:lower}]
		By \Cref{lem:BD-applicability}, we can apply \Cref{prop:BD} to $ \log \widetilde{Z}_{L,\sigma,\alpha,\widetilde{\alpha}}$. Using the deterministic drift $V_L(t) = t Q_{L}$ from \eqref{def:V}, we obtain the lower bound
		\begin{align}\label{eq:lower_bound1}
			&\log \widetilde{Z}_{L,\sigma,\alpha,\widetilde{\alpha}}
			\nonumber
			\\
			&\geq
			\mathbb{E}\bigg[\mleft( \frac{\sigma}{p L^{\frac{p}{2} - 1}} \int_{L \T} \normalabs{X_L + V_L(1)}^p \, \de x + \frac{\widetilde{\alpha} - \alpha}{2} \int_{L \T} \normalabs{X_L + V_L(1) }^2 \, \de x \mright) 	\mathbbm{1}_{\{M(X_L + V_L(1) ) \leq KL\}}  
			\nonumber
			\\
			&\qquad
			- \frac{1}{2} \int_0^1  \smallnorm{\dot{V_L}(t)}^2_{H_{\widetilde{\alpha}}^1(L\T)} \, \de t\bigg]
			\nonumber
			\\
			&=
			\E{\left( \frac{\sigma}{p L^{\frac{p}{2} - 1}} \int_{L \T} \normalabs{X_L + Q_L}^p \, \de x + \frac{\widetilde{\alpha} - \alpha}{2} \int_{L \T} \normalabs{X_L + Q_L }^2 \, \de x \right) 	\mathbbm{1}_{F_L}  - \frac{1}{2} \smallnorm{Q_L}^2_{H_{\widetilde{\alpha}}^1(L\T)}},
		\end{align}
		where $F_L$ was defined in \eqref{def:F_L}. Set	$\eps_L \coloneqq L^{-\frac{p-2}{4(p-1)}}$. Since $2 < p <6$, we have
		\[
			\eps_L = o(1)
		\]
		and
		\[
			\eps_L^{-(p-1)}L^{2 - \frac{p}{2}} = L^{\frac{6-p}{4}} = o(L),
		\]
		as $L \to \infty$.
		Using \Cref{lem:elementary_ineq} with $\eta = \eps_L$, we obtain
		\begin{align}\label{eq:lower_bound2}
			\eqref{eq:lower_bound1}
			&\geq
			\mathbb{E} \bigg[ \frac{\sigma}{p L^{\frac{p}{2} - 1}}
			\left(
			\int_{L \T} (1-\e_L) \normalabs{Q_L}^p - C \eps_L^{-(p-1)} \normalabs{X_L}^p \, \de x 
			\right)\mathbbm{1}_{F_L} 
			\nonumber
			\\
			&\quad	
			+ \frac{\widetilde{\alpha} - \alpha}{2} 
			\left( 
			\int_{L \T}
			\normalabs{X_L}^2  + 2 \Re X_L Q_L +\normalabs{Q_L}^2 \, \de x 
			\right) \mathbbm{1}_{F_L}  - \frac{1}{2} \smallnorm{Q_L}^2_{H_{\widetilde{\alpha}}^1(L\T)}
			\bigg].
		\end{align}
		Since
		\[
			\E{\smallnorm{X_L}_{L^p(L\T)}^p} \leq C(p,\widetilde{\alpha})L,
		\]
		we have
		\begin{equation}\label{eq:LpX_L}
			\E{\frac{\sigma\eps_L^{-(p-1)}}{p L^{\frac{p}{2} - 1}}
			\int_{L \T} \normalabs{X_L}^p \, \de x }
			\leq
			C(p,\widetilde{\alpha}, \sigma) \eps_L^{-(p-1)} L^{ 2 - \frac{p}{2}}
			= 
			o_{p,\widetilde{\alpha}, \sigma}(L),
		\end{equation}
		as $L \to \infty$. Furthermore,
		\begin{align}\label{eq:L2X_L1}
			\E{ \frac{\widetilde{\alpha} - \alpha}{2} 
				\int_{L \T}
				\normalabs{X_L}^2  \, \de x 
				\,\mathbbm{1}_{F_L }  }
			&=
			\E{ \frac{\widetilde{\alpha} - \alpha}{2}  \int_{L \T}
				\normalabs{X_L}^2  \, \de x }
			-
			\E{ \frac{\widetilde{\alpha} - \alpha}{2} 
			\int_{L \T}
			\normalabs{X_L}^2  \, \de x 
			\,\mathbbm{1}_{ F_L^\mathsf{c} }}.
		\end{align}
		By Cauchy-Schwarz, Minkowski's inequality, and \eqref{eq:lowerboundF}, for sufficiently large $L$ we can bound
		\begin{align}\label{eq:L2X_L2}
			\E{ \frac{\widetilde{\alpha} - \alpha}{2} \int_{L \T}
				\normalabs{X_L}^2  \, \de x  \,\mathbbm{1}_{ F_L^\mathsf{c} }}
			&\leq
			\frac{\widetilde{\alpha} - \alpha}{2} \E{ \left(\int_{L \T}
				\normalabs{X_L}^2  \, \de x \right)^2 }^{\frac{1}{2}} \mathbb{P}(F_L^\mathsf{c})^{\frac12}
			\nonumber
			\\
			&\leq
			\frac{\widetilde{\alpha} - \alpha}{2} \int_{ L\T } \E{\normalabs{X_L}^4}^{\frac{1}{2}} \, \de x \, \mathbb{P}(F_L^\mathsf{c})^{\frac12}
			\nonumber
			\\
			&\leq
			C(\alpha, \widetilde{\alpha})L
			\exp(-\frac{C(K,\widetilde{\alpha})}{2} L^{\frac{1}{2}})
			\nonumber
			\\
			&\leq
			e^{-cL^{\frac{1}{2}}},
		\end{align}
		for all sufficiently large $L$, where $c = c(K, \alpha, \widetilde{\alpha}) >0$. Here we absorbed polynomial powers of $L$ into the exponential. Next, let
		\[
			Z_L \coloneqq \Re \int_{ L\T } X_L Q_{L} \, \de x.
		\]
		Since $\E{Z_L} = 0$, the variance estimate from the proof of \Cref{lem:lowerboundF} and Cauchy-Schwarz give
		\begin{equation}\label{eq:crossXQ}
			\abs{\E{Z_L \, \mathbbm{1}_{ F_L }}}
			=
			\abs{\E{Z_L \, \mathbbm{1}_{ F_L^\mathsf{c} }}}
			\leq
			\E{Z_L^2}^{\frac12} \mathbb{P}(F_L^\mathsf{c})^{\frac12}
			\leq
			e^{-cL^{\frac12}}
		\end{equation}
		for all sufficiently large $L$.
		
		Combining \eqref{eq:LpX_L}, \eqref{eq:L2X_L1}, \eqref{eq:L2X_L2}, \eqref{eq:crossXQ} with \eqref{eq:lowerboundF}, we deduce that
		\begin{align}
			&\eqref{eq:lower_bound2}
			\nonumber
			\\
			&\geq
			\E{ \frac{\sigma}{p L^{\frac{p}{2} - 1}}
			\left(
			\int_{L \T} (1-\e_L) \normalabs{Q_L}^p \, \de x 
			\right)\mathbbm{1}_{F_L} 
			+ \frac{\widetilde{\alpha} - \alpha}{2} 
			\left( 
			\int_{L \T}
			\normalabs{Q_L}^2 \, \de x 
			\right) \mathbbm{1}_{F_L}  - \frac{1}{2} \smallnorm{Q_L}^2_{H_{\widetilde{\alpha}}^1(L\T)}
			}
			\nonumber
			\\
			&\quad+
			\E{ \frac{\widetilde{\alpha} - \alpha}{2}  \int_{L \T}
				\normalabs{X_L}^2  \, \de x }
			-
			o_{p,\widetilde{\alpha}, \sigma}(L)
			-
			o_{K,p,\alpha,\widetilde{\alpha},\sigma}(1)
			\nonumber
			\\
			&=
			\left( \frac{\sigma}{p L^{\frac{p}{2} - 1}}(1-\e_L)
				\int_{L \T}  \normalabs{Q_L}^p \, \de x 
				- \frac{\alpha}{2}  
				\int_{L \T}
				\normalabs{Q_L}^2 \, \de x  - \frac{1}{2}
				\int_{L \T}
				\normalabs{ \partial_x Q_L}^2 \, \de x
			\right)
			\mathbb{P}(F_L)
			\nonumber
			\\
			&\quad+
			\frac{\widetilde{\alpha} - \alpha}{2}  \E{ M(X_L)}
			-
			\frac{1}{2}
			\smallnorm{Q_L}^2_{H_{\widetilde{\alpha}}^1(L\T)}
			\mathbb{P}(F_L^{\mathsf{c}})
			-
			o_{p, \widetilde{\alpha}, \sigma}(L)
			-
			o_{K,p,\alpha,\widetilde{\alpha},\sigma}(1)
			\label{eq:lower_bound3}
		\end{align}
		as $L \to \infty$. By \eqref{def:Q_L} and \eqref{eq:massQ_L}, we have
		\[
			\smallnorm{Q_L}^2_{H_{\widetilde{\alpha}}^1(L\T)}
			\leq
			C(K,p,\widetilde{\alpha}, \sigma)L.
		\]
		Hence, by \eqref{eq:lowerboundF},
		\begin{equation}\label{eq:QonFLc}
			\frac{1}{2}
			\smallnorm{Q_L}^2_{H_{\widetilde{\alpha}}^1(L\T)}
			\mathbb{P}(F_L^{\mathsf{c}})
			=
			o_{K, p, \widetilde{\alpha}, \sigma}(1),
		\end{equation}
		as $L \to \infty$. Since $Q_L$ is a maximiser of $A_{\frac{1}{2}, \alpha}(N_L,L,p,\sigma)$, we have
		\begin{align}\label{eq:energyLower}
			&\frac{\sigma}{p L^{\frac{p}{2} - 1}}(1-\e_L)
			\int_{L \T}  \normalabs{Q_L}^p \, \de x 
			- \frac{\alpha}{2}  
			\int_{L \T}
			\normalabs{Q_L}^2 \, \de x  - \frac{1}{2}
			\int_{L \T}
			\normalabs{ \partial_x Q_L}^2 \, \de x
			\nonumber
			\\
			&\quad\geq
			A_{\frac{1}{2}, \alpha}(N_L,L,p,\sigma)
			-
			\frac{\sigma}{p L^{\frac{p}{2} - 1}} \left( \norm{Q_L}_{L^p(\R)}^p - \norm{Q_L}_{L^p(L\T)}^p \right) 
			-
			\eps_L \frac{\sigma}{p L^{\frac{p}{2} - 1}} \norm{Q_L}_{L^p(L\T)}^p
			\nonumber
			\\
			&\quad\geq
			A_{\frac{1}{2}, \alpha}(N_L,L,p,\sigma)
			-
			C(K,p,\widetilde{\alpha},\sigma) \exp(-c(K,p,\widetilde{\alpha},\sigma)L)
			-
			C(K,p,\widetilde{\alpha},\sigma) \eps_L L
			\nonumber
			\\
			&\quad \geq
			A_{\frac{1}{2}, \alpha}(N_L,L,p,\sigma) 
			-
			o_{K,p,\widetilde\alpha,\sigma}(L),
		\end{align}
		as $L \to \infty$. By \eqref{eq:lowerboundF} and \eqref{eq:A}, we have
		\begin{equation}\label{eq:AonFc}
			A_{\frac{1}{2}, \alpha}(N_L,L,p,\sigma)  \mathbb{P}(F_L^{\mathsf{c}})
			=
			o_{K,p,\alpha, \widetilde{\alpha}, \sigma}(1).
		\end{equation}
		Furthermore, by \Cref{lem:MassGauss}
		\begin{equation}\label{eq:masstermX}
			\E{ \frac{\widetilde{\alpha} - \alpha}{2}  \int_{L \T}
				\normalabs{X_L}^2  \, \de x }
			=
			\frac{\widetilde{\alpha}- \alpha}{2\sqrt{\widetilde{\alpha}}}L + o_{\alpha,\widetilde{\alpha}}(1).
		\end{equation}
		Combining \eqref{eq:QonFLc} with \eqref{eq:energyLower}, \eqref{eq:AonFc}, and \eqref{eq:masstermX}, we obtain
		\begin{equation}\label{eq:lower_bound4}
			\eqref{eq:lower_bound3}
			\geq
			A_{\frac{1}{2}, \alpha}(N_L,L,p,\sigma) 
			+
			\frac{\widetilde{\alpha}- \alpha}{2\sqrt{\widetilde{\alpha}}}L
			-
			o_{K,p,\alpha, \sigma}(L),
		\end{equation}
		as $L \to \infty$. Here we suppressed the dependence of $\widetilde{\alpha}$ in the error terms since it can be viewed as a function of $K, p, \sigma$. Now, by \eqref{ALip} and \eqref{def:N_L},
		\begin{align}\label{eq:diffAlower}
			\abs{A_{\frac{1}{2}, \alpha}(N_L,L,p,\sigma) 
			-
			A_{\frac{1}{2}, \alpha}(Lm_*,L,p,\sigma) 
		}
		&\leq
		C(K,p,\alpha,\widetilde\alpha,\sigma) |N_L - Lm_*|
		\nonumber
		\\
		&\leq
		C(K,p,\alpha,\widetilde\alpha,\sigma) \left( r_L + Le^{-\sqrt{\widetilde\alpha}L}\right)
		\nonumber
		\\
		&=
		o_{K,p,\alpha,\sigma}(L),
		\end{align}
		as $L \to \infty$. Since by the definition \eqref{def:H}
		\[
			A_{\frac{1}{2}, \alpha}(Lm_*,L,p,\sigma) 
			=
			L 
			H(m_*),
		\]
		combining \eqref{eq:lower_bound4} with \eqref{eq:diffAlower} completes the proof.
	\end{proof}

	\newpage	
	
	\section{Almost optimisers in the supercritical regime, log-partition function asymptotics, and relative entropy bounds}
	\label{SEC:AlmostOptimiser}
	In this section, we first combine the upper and lower bounds for the partition function to prove the log-partition function asymptotics and the relative entropy statements. We then analyse almost optimisers in the supercritical regime.
	
	Throughout this section, we regard $K, \widetilde{K}, p, \alpha$ as fixed.
	In the supercritical regime $\sigma > \sigma_0$, we let 
	\[
		\widetilde{\alpha} \coloneqq \frac{1}{x_{\max}(\sigma)^2 } > \alpha,
	\]
	where $x_{\max}(\sigma)$ is given by \Cref{prop:Maximiser}, and we let $X_L=X_L^{\widetilde\alpha}(1)$ denote the Gaussian free field on $L\T$ with law $\mu_L^{\widetilde\alpha}$. Constants implicit in $O(\cdot), o(\cdot)$, and in the choices of auxiliary parameters and thresholds such as $L_0, M_0, M, N, m, \tau_0, \eps_0$ may depend on $K,\widetilde{K}, p,\alpha, \widetilde{\alpha}$. All other dependencies are indicated explicitly. Furthermore, unless stated otherwise, in the following we choose $\e_1 = \overline{\delta} = \e$ in the upper bound from \Cref{SEC:upper}, and keep $0 < \beta < 1$ fixed. 
	
	As observed in \eqref{eq:KTildeAlphaX0}, we have
	\begin{equation*}
		 m_* \coloneqq K-\frac{1}{\sqrt{\widetilde{\alpha}}} > x_0(\sigma).
	\end{equation*}
	Thus $H(m_*)>0$. We choose $0 < m(\sigma) < 1$ such that $m_* - 2 m(\sigma) > x_0(\sigma)$, and set
	\begin{equation*}
		H_\gamma(m) \coloneqq  \frac{1}{L} A_{\gamma, \alpha}(Lm,L,p,\sigma).
	\end{equation*}
	By \eqref{Arescale} and \eqref{eq:A_0^gamma}, and since $H$ is smooth on $(x_0(\sigma), \infty)$, we have that $H_{\gamma}$ converges to $H$ in $C^1([m_* - 2m(\sigma), m_*])$ as $\gamma \to 1/2$. Since $H$ and $H'$ are bounded from below by positive constants on $[m_* - 2m(\sigma), m_*]$, the $C^1$ convergence implies that there exist $c_{\sigma} > 0$ and $0 < \eps_0(\sigma) < 1/8$ such that for all $ 0 < \eps < \eps_0(\sigma)$, all $L \geq 1$, and for $\gamma = \frac{1-\eps}{2}$,
	\begin{equation}\label{eq:lowerbdA}
		A_{\gamma, \alpha}(Lm_*,L,p,\sigma) \geq c_{\sigma}L.
	\end{equation}
	Moreover, after possibly decreasing $c_\sigma$ and $\e_0(\sigma)$, we have 
	\[
		H_{\gamma}'(m) \geq c_\sigma \qquad \text{for all } m \in [m_* - m(\sigma), m_*],
	\]
	and hence, for every $0 < \zeta_0 < m(\sigma)$,
	\begin{equation}\label{eq:lowerbdDiffA}
		A_{\gamma, \alpha}(Lm_*,L,p,\sigma)
		-
		A_{\gamma, \alpha}(L(m_* - \zeta_0) ,L,p,\sigma)
		\geq
		c_\sigma \zeta_0 L.
	\end{equation}
	The analysis of almost optimisers for the partition function $\widetilde{Z}_{L,\sigma,\alpha,\widetilde{\alpha}}$ later in this section is only needed for the convergence proof in the supercritical regime. In the subcritical regime, smallness of almost optimisers follows from \Cref{cor:logZunif}, see \Cref{prop:adm_small}.
	
	In applying the upper bound from \Cref{SEC:upper}, after fixing $\eps$ and $\beta$, we fix $M \geq M_0$. All remaining auxiliary parameters are then kept fixed as $L \to \infty$. We suppress their dependence in the $o_{\sigma, \eps, \beta}(L)$-term. Together with the lower bound from \Cref{SEC:lower}, we have shown the following.
	\begin{proposition}\label{prop:Ztilde}
		Assume that $\sigma > \sigma_0$. Then, for all $0 < \e < 1/8$, it holds that
		\begin{align}\label{Ztilde}
			&\log \widetilde{Z}_{L,\sigma,\alpha,\widetilde{\alpha}}
			\nonumber
			\\
			&=
			\log
			\E{\exp(A_{\gamma, \alpha} \big( KL - \norm{X_L}_{L^2}^2, L , p, \widetilde{\sigma} \big)_+ + \frac{\widetilde{\alpha} - \alpha}{2} \norm{X_L}_{L^2}^2 )} 
			+
			O_{\sigma}(\e L)
			+
			o_{\sigma, \e, \beta}(L)
			\nonumber
			\\
			&=
			L 
			\left\{
			H\mleft(K - \frac{1}{\sqrt{\widetilde{\alpha}}}\mright)
			+
			\frac{\sqrt{\widetilde{\alpha}}}{2} - \frac{\alpha}{2\sqrt{\widetilde{\alpha}}}
			\right\}
			+
			O_{\sigma}(\e L)
			+
			o_{\sigma, \e, \beta}(L)
		\end{align}
		as $L \to \infty$, where $\widetilde{\sigma} = (1+\e_1)(1+\overline{\delta})\sigma = (1+\eps)^2 \sigma$, $\gamma = \frac{1-\e}{2}$ and $H$ was defined in \eqref{def:H}. In particular 
		\begin{equation}\label{eq:asymptoticZtilde}
			\lim_{L \to \infty} \frac{\log \widetilde{Z}_{L,\sigma,\alpha,\widetilde{\alpha}}}{L} 
			=
			H\mleft(K - \frac{1}{\sqrt{\widetilde{\alpha}}}\mright)
			+
			\frac{\sqrt{\widetilde{\alpha}}}{2} - \frac{\alpha}{2\sqrt{\widetilde{\alpha}}}.
		\end{equation}
	\end{proposition}
	\begin{proof}
		First, we note that
		\begin{align}\label{eq:errorq}
			&\log
			\E{\exp(q(\e,L) A_{\gamma, \alpha} \big( KL - \norm{X_L}_{L^2}^2, L , p, \widetilde{\sigma} \big)_+ + \frac{\widetilde{\alpha} - \alpha}{2} \norm{X_L}_{L^2}^2 )}
			\nonumber
			\\
			&\quad
			=
			\log
			\E{\exp(A_{\gamma, \alpha} \big( KL - \norm{X_L}_{L^2}^2, L , p, \widetilde{\sigma} \big)_+ + \frac{\widetilde{\alpha} - \alpha}{2} \norm{X_L}_{L^2}^2 )} +
			O_{\sigma}(\e L)
		\end{align}
		as $L \to \infty$. This follows from the two facts that 
		\[
			A_{\gamma, \alpha} \big( KL - \norm{X_L}_{L^2}^2, L , p, \widetilde{\sigma} \big)_+ 
			\leq
			C_{\sigma}L
		\]
		by \eqref{Arescale},
		and that for $L \geq L_0 (\eps)$
		\[
			1 \leq q(\e,L) \leq 1 + 6 \eps.
		\]
		Then, the upper bound follows from \eqref{eq:upper_bound_intermediate} and \eqref{eq:upper_bound1} together with \Cref{prop:upper2}, and for the lower bound we use \eqref{lower}. 
		
		To prove \eqref{eq:asymptoticZtilde}, we divide \eqref{Ztilde} by $L$, take $\limsup$ and $\liminf$ as $L \to \infty$ and then let $\eps \downarrow 0$.
	\end{proof}
	\begin{proof}[Proof of \Cref{thm:logpartfct}]
		Moving the mass cutoff inside the exponential gives
		\[
			0 \leq \widetilde{Z}_{L,\sigma,\alpha} - Z_{L,\sigma,\alpha} = \mu_L^{\alpha}(M(u) > KL) \leq e^{-cL},
		\]
		where we used that $K > 1 / \sqrt{\alpha}$ together with \Cref{lem:MassGauss,lem:LargeDeviationEstimate}. Since $Z_{L,\sigma,\alpha} \geq \mu_L^{\alpha}(M(u) \leq KL) \geq 1 - e^{-cL}$ is bounded away from zero, we thus have
		\begin{equation}\label{eq:logZclose}
			\log\widetilde{Z}_{L,\sigma,\alpha} = \log Z_{L,\sigma,\alpha} + o(1),
		\end{equation}
		as $L \to \infty$. Thus it suffices to determine the asymptotics of $\log Z_{L,\sigma,\alpha}$.
		
		For $\sigma < \sigma_0$, the result follows immediately from \Cref{cor:logZ}. 
		For $\sigma > \sigma_0$, we have by \Cref{lem:ChangeOfMeasures}
		\[
			Z_{L,\sigma,\alpha}  = c(\alpha, \widetilde{\alpha}) \left( \widetilde{Z}_{L,\sigma,\alpha,\widetilde{\alpha}} - \mu_L^{\widetilde{\alpha}}(M(u) > KL)\right).
		\]
		As above, since $K > 1/\sqrt{\alpha} \geq 1/\sqrt{\widetilde{\alpha}}$, the Gaussian tail is exponentially small, while $\widetilde{Z}_{L,\sigma,\alpha,\widetilde{\alpha}} \geq 1$. Hence
		\begin{equation}\label{eq:logChange}
			\log Z_{L,\sigma,\alpha}  = \log c(\alpha, \widetilde{\alpha}) + \log \widetilde{Z}_{L,\sigma,\alpha,\widetilde{\alpha}} + o(1).
		\end{equation}
		Combining \Cref{lem:ChangeOfMeasures} with \eqref{eq:asymptoticZtilde}, we obtain
		\begin{align*}
			\lim_{L \to \infty} \frac{1}{L} \log Z_{L,\sigma,\alpha}
			&=
			\sqrt{\alpha} - \sqrt{\widetilde\alpha} 
			+
			H\mleft(K - \frac{1}{\sqrt{\widetilde{\alpha}}}\mright)
			+
			\frac{\sqrt{\widetilde{\alpha}}}{2} - \frac{\alpha}{2\sqrt{\widetilde{\alpha}}}
			\\
			&=
			H(K-x_{\max}(\sigma)) + R(x_{\max}(\sigma))
			\\
			&=
			\widetilde{\mathscr{F}}_{\sigma}(x_{\max}(\sigma)).
		\end{align*}
		Finally, when $\sigma  = \sigma_0$, monotonicity of the partition function in $\sigma$ gives for any $\sigma' > \sigma_0$,
		\[
			0 
			\leq 
			\liminf_{L \to \infty} \frac{1}{L} \log Z_{L, \sigma_0,\alpha}
			\leq
			\limsup_{L\to \infty} \frac{1}{L} \log Z_{L, \sigma_0,\alpha}
			\leq \sup_{x \in (0,K]} \widetilde{\mathscr{F}}_{\sigma'}(x).
		\]
		Moreover, for all $x \in (0,K]$
		\[
			0
			\leq 
			\widetilde{\mathscr{F}}_{\sigma'}(x) - \widetilde{\mathscr{F}}_{\sigma_0}(x) 
			\leq 
			A_0\Big( (\sigma')^{\frac{4}{6-p}} - \sigma_0^{\frac{4}{6-p}}\Big) (K-x)^{\frac{p+2}{6-p}}
			\leq
			A_0 K^{\frac{p+2}{6-p}} \Big( (\sigma')^{\frac{4}{6-p}} - \sigma_0^{\frac{4}{6-p}}\Big).
		\]
		Therefore,
		\[
			\sup_{x \in (0,K]} \widetilde{\mathscr{F}}_{\sigma'}(x) \to \sup_{x \in (0,K]} \widetilde{\mathscr{F}}_{\sigma_0}(x)=0
		\]
		as $\sigma' \downarrow \sigma_0$. This completes the proof.
	\end{proof}
	\begin{proof}[Proof of \Cref{thm:statSolRes} \normalfont{(i)}] 
		Recall that
		\[
			f_{L, \sigma}(u) 
			\coloneqq 
			\frac{\sigma}{pL^{\frac{p}{2}-1}}\int_{L\T} |u|^p \, \de x \, \mathbbm{1}_{\{M(u) \leq KL\}}.
		\]
		Since 
		\[
			\de \widetilde{\rho}_{L, \sigma, \alpha} 
			=
			\widetilde{Z}_{L, \sigma, \alpha}^{-1} e^{f_{L,\sigma}} \, \de \mu_L^{\alpha},
		\]
		we have
		\[
			0 \leq \Ent( \mu_L^{\alpha} \mid \widetilde{\rho}_{L, \sigma, \alpha})
			=
			\log \widetilde{Z}_{L, \sigma, \alpha} - \mathbb{E}_{\mu_L^{\alpha}}[f_{L,\sigma}]
			\leq
			\log \widetilde{Z}_{L, \sigma, \alpha} 
			= o(L),
		\]
		as $L \to \infty$, where the final equality uses \Cref{thm:logpartfct}. This proves \eqref{eq:EntWeakNonl}.
	\end{proof}
	We now return to the supercritical regime and prove the corresponding relative entropy statement.
	\begin{proof}[Proof of \eqref{eq:EntStrongNonl}]
		Let $Q_L \in H^1(\R)$ be the even soliton constructed in \Cref{SEC:lower}. As before, we use $Q_L$ for its restriction to $[-L/2, L/2]$, viewed as a function on $L\T$. By \eqref{def:N_L}, \eqref{eq:massQ_L}, and \eqref{eq:diffQ_L_Lq} with $q=2$, we have
		\begin{equation}\label{eq:massQL}
			\frac{1}{L} M(Q_L)
			=
			\frac{N_L}{L} + o(1) \to K - \frac{1}{\sqrt{\widetilde{\alpha}}} = K - x_{\max}(\sigma),
		\end{equation}
		as $L \to \infty$. The proof of \Cref{prop:lower} shows that the deterministic drift
		\[
			V_L(t) = t Q_L
		\]
		is an $o(L)$-almost optimiser for the Bou\'e-Dupuis variational formula associated with $\log \widetilde{Z}_{L,\sigma,\alpha,\widetilde{\alpha}}$. Indeed, after inserting $V_L$ into the variational formula, the proof gives the lower bound
		\[
			L 
			\left\{
			H\mleft(K - \frac{1}{\sqrt{\widetilde{\alpha}}}\mright)
			+
			\frac{\sqrt{\widetilde{\alpha}}}{2} - \frac{\alpha}{2\sqrt{\widetilde{\alpha}}}
			\right\}
			-
			o(L),
		\]
		while \eqref{eq:asymptoticZtilde} gives the same leading-order asymptotics for $\log \widetilde{Z}_{L,\sigma,\alpha,\widetilde{\alpha}}$. Therefore, for
		\[
			\nu_L \coloneqq \Law(X_L + Q_L)
		\]
		with $X_L \sim \mu_L^{\widetilde{\alpha}}$, \Cref{prop:QuantBD} gives
		\begin{equation}\label{eq:Ent1}
			\Ent( \nu_L \mid \widetilde{\rho}_{L,\sigma,\alpha,\widetilde{\alpha}}) = o(L).
		\end{equation}
		It remains to compare $\widetilde{\rho}_{L,\sigma,\alpha,\widetilde{\alpha}}$ with $\widetilde{\rho}_{L,\sigma,\alpha}$. By \Cref{lem:ChangeOfMeasures},
		\[
			\log( \frac{\de \widetilde{\rho}_{L,\sigma,\alpha,\widetilde{\alpha}}}{\de \widetilde{\rho}_{L,\sigma,\alpha}} )
			=
			\log \widetilde{Z}_{L,\sigma,\alpha}
			-
			\log \widetilde{Z}_{L,\sigma,\alpha,\widetilde{\alpha}}
			-
			\log c(\alpha,\widetilde{\alpha})
			-
			\frac{\widetilde{\alpha}-\alpha}{2} M(u) \, \mathbbm{1}_{\{M(u) > KL\}}.
		\]
		By \eqref{eq:logZclose} and \eqref{eq:logChange}, we have
		\[
			\log\widetilde{Z}_{L,\sigma,\alpha}  = \log c(\alpha, \widetilde{\alpha}) + \log \widetilde{Z}_{L,\sigma,\alpha,\widetilde{\alpha}} + o(1),
		\]
		as $L \to \infty$. Thus,
		\[
			\Ent( \nu_L \mid \widetilde{\rho}_{L,\sigma,\alpha}) 
			=
			\Ent( \nu_L \mid \widetilde{\rho}_{L,\sigma,\alpha,\widetilde{\alpha}}) 
			+
			\mathbb{E}_{\nu_L} \mleft[ \log( \frac{\de \widetilde{\rho}_{L,\sigma,\alpha,\widetilde{\alpha}}}{\de \widetilde{\rho}_{L,\sigma,\alpha}} ) \mright]
			\leq
			o(L) + o(1)
			=
			o(L),
		\]
		as $L \to \infty$, where we used \eqref{eq:Ent1} and that $\mathbb{E}_{\nu_L} \mleft[ -
		\frac{\widetilde{\alpha}-\alpha}{2} M(u) \, \mathbbm{1}_{\{M(u) > KL\}} \mright] \leq 0$. This completes the proof of \eqref{eq:EntStrongNonl}.
	\end{proof}
	We continue in the supercritical regime and now analyse almost optimisers.
	\begin{lemma}\label{lem:ZLA}
		Assume that $\sigma > \sigma_0$. Let $0<\e<1/8$, and define the probability measure
		\[
			\de \nu_{L,A}(u)
			=
			Z^{-1}_{L,A}
			\exp(A_{\gamma, \alpha} (KL - M(u), L, p, \widetilde{\sigma})_+ + \frac{\widetilde{\alpha} - \alpha}{2}M(u)) \, \de \mu_L^{\widetilde{\alpha}}(u).
		\]
        Let $W \in \mathbb{H}^1_a$ be an $O_{\sigma}(\e L)
		+
		o_{\sigma, \e, \beta, \mathcal{A}}(L)$ almost optimiser for the Bou\'e-Dupuis variational formula for $\log Z_{L,A}$, i.e.
		\begin{align*}
			&\log Z_{L,A}
			\\
			&=
			\E{
				A_{\gamma, \alpha} (KL - M(X_L + W(1)), L, p, \widetilde{\sigma})_+ + \frac{\widetilde{\alpha} - \alpha}{2}M(X_L + W(1)) 
				- 
				\frac{1}{2} \smallnorm{\dot{W}}_{L^2_t([0,1], H^1_{\widetilde{\alpha}})}^2}
			\\*
			&\quad+O_{\sigma}(\e L)
			+
			o_{\sigma, \e, \beta, \mathcal{A}}(L)
		\end{align*}
		as $L \to \infty$, where $\mathcal{A}$ denotes an arbitrary finite collection of auxiliary parameters that do not depend on $L$. Then, there exists $\tau_0 = \tau_0(\sigma) \in (0,1)$ such that for all $0 < \tau < \tau_0$ there exists $0 < \eta_{\sigma}(\tau)<1$ with
		\[
			\mathbb{P} \mleft( \abs{M(X_L + W(1)) - \frac{L}{\sqrt{\widetilde{\alpha}}}} > \tau L\mright)
			\leq O_{\sigma}(\e\eta_{\sigma}(\tau)^{-1})
			+
			o_{\sigma, \e, \beta,\eta_{\sigma}(\tau),\mathcal{A}}(1)
		\]
		as $L \to \infty$.
	\end{lemma}
	\begin{proof}
		By \eqref{Ztilde} and \eqref{eq:Endform}, we have that
		\begin{equation}\label{eq:ZLA}
			\log Z_{L,A} =
			L \left(\sqrt{\widetilde{\alpha}} - \sqrt{\alpha} \right) 
			+
			L 
			\widetilde{\mathscr{F}}(x_{\max})
			+
			O_{\sigma}(\e L)
			+
			o_{\sigma, \e, \beta}(L),
		\end{equation}
		as $L \to \infty$. Here $\widetilde{\mathscr{F}}$ is defined in \eqref{eq:def-F}, and $x_{\max} = \frac{1}{\sqrt{\widetilde{\alpha}}}$ is the unique maximiser of $\widetilde{\mathscr{F}}$ in $(0,K)$. Now, let us define for $\tau > 0$
		\begin{equation}\label{def:Btau}
			\mathfrak{B}_\tau
			\coloneqq
			\left\{
			u \in L^2(L\T)
			:
			\abs{M(u) - \frac{L}{\sqrt{\widetilde{\alpha}}} } > \tau L
			\right\}
		\end{equation}
		Let $\Lambda = \Lambda(\tau,L)> 0$ be chosen later in \eqref{eq:choiceLambda}. Let
		\[
			\mathcal{R}(u) \coloneqq A_{\gamma, \alpha} (KL - M(u), L, p, \widetilde{\sigma})_+ + \frac{\widetilde{\alpha} - \alpha}{2} M(u).
		\]
		Then, by \Cref{lem:ChangeOfMeasures}
		\begin{align}\label{eq:boundexpLambda}
			&\mathbb{E}_{\nu_{L,A}}\mleft[ e^{\Lambda \mathbbm{1}_{\mathfrak{B}_\tau}} 
			\mright]
			\nonumber
			\\
			&=
			Z^{-1}_{L,A}
			\int
			e^{\Lambda \mathbbm{1}_{\mathfrak{B}_\tau}}
			e^{\mathcal{R}(u)}
			\, \de \mu_L^{\widetilde{\alpha}}
			\nonumber
			\\
			&=
			e^{\Lambda}	Z^{-1}_{L,A} \int_{\mathfrak{B}_\tau}
			e^{\mathcal{R}(u)}
			\, \de \mu_L^{\widetilde{\alpha}}
			+
			Z^{-1}_{L,A} \int_{\mathfrak{B}_\tau^{\mathsf{c}}}
			e^{\mathcal{R}(u)}
			\, \de \mu_L^{\widetilde{\alpha}}
			\nonumber
			\\
			&=
			e^{L(\sqrt{\widetilde{\alpha}} - \sqrt{\alpha}) + O(e^{-L \sqrt{\alpha}})}
			Z^{-1}_{L,A}
			\times
			\nonumber
			\\
			&\qquad \times
			\left\{
			e^{\Lambda} \int_{\mathfrak{B}_\tau}
			e^{A_{\gamma, \alpha} (KL - M(u), L, p, \widetilde{\sigma})_+}
			\, \de \mu_L^{\alpha}
			+
			\int_{\mathfrak{B}_\tau^{\mathsf{c}}}
			e^{A_{\gamma, \alpha} (KL - M(u), L, p, \widetilde{\sigma})_+}
			\, \de \mu_L^{\alpha}
			\right\},
		\end{align}
		as $L \to \infty$. The argument used in the proof of \Cref{prop:upper2} can be repeated with an additional restriction to $\mathfrak{B}_{\tau}$. Together with \eqref{eq:small_int}, \eqref{eq:Hofx0}, \eqref{eq:diffH}, and \eqref{eq:diffH'}, we then obtain
		\begin{align}\label{eq:intBtau}
			&\int_{\mathfrak{B}_\tau} e^{A_{\gamma, \alpha} (KL - M(u), L, p, \widetilde{\sigma})_+}
			\, \de \mu_L^{\alpha}
			\nonumber
			\\
			&\quad\leq
			e^{O_{\sigma}(\e L)}
			\left(
			1
			+  	\int_{0}^{K-x_0(\sigma)} L H'(K-x) e^{L H(K-x) }  \mu_{L}^{\alpha}( \{ M(u) \leq Lx \} \cap \mathfrak{B}_\tau ) \, \de x
			\right)
		\end{align}
		as $L \to \infty$. Next, we decompose 
		\begin{align}\label{eq:decompBtau}
			&\mu_{L}^{\alpha}( \{ M(u) \leq Lx \} \cap \mathfrak{B}_\tau )
			\nonumber
			\\
			&\quad\leq
			\mu_{L}^{\alpha}
			\mleft( 
			M(u) \leq \min\mleft( Lx , \frac{L}{\sqrt{\widetilde{\alpha}}} - \tau L \mright) \mright)
			+
			\mu_{L}^{\alpha}
			\mleft( 
			\frac{L}{\sqrt{\widetilde{\alpha}}} + \tau L \leq M(u) \leq Lx  \mright).
		\end{align}
		First, we bound the term in the integral in \eqref{eq:intBtau} coming from the second summand in \eqref{eq:decompBtau}. We choose $\tau_0 = \tau_0(\sigma) < \frac{1}{2} \min\mleft(1, \frac{1}{\sqrt{\widetilde{\alpha}}}, K - \frac{1}{\sqrt{\widetilde{\alpha}}} - x_0(\sigma)\mright)$, where $x_0(\sigma)$ was defined in \eqref{def:x_0}. Next, using
		\begin{equation*}
			\mu_{L}^{\alpha}
			\mleft( 
			\frac{L}{\sqrt{\widetilde{\alpha}}} + \tau L \leq M(u) \leq Lx  \mright)
			\leq
			\mu_{L}^{\alpha}
			( 
			M(u) \leq Lx  ),
		\end{equation*}
		and \eqref{muUpper}, following the proof of \Cref{prop:upper2}, we can bound this term by
		\begin{equation}\label{eq:intBtau2}
			e^{O_{\sigma}(\e L)}
			\left(
			1
			+  	\int_{\frac{1}{\sqrt{\widetilde{\alpha}}} + \tau}^{K-x_0(\sigma)} L H'(K-x) e^{L \widetilde{\mathscr{F}}(x) }  \, \de x
			\right).
		\end{equation}
		Since we are in the supercritical regime, $\widetilde{\mathscr{F}}$ has a unique global positive maximum in $(0,K)$ at $x_{\max} = \frac{1}{\sqrt{\widetilde{\alpha}}}$. By the choice of $\tau_0$, for every $0 < \tau < \tau_0$ we have $x_{\max} - \tau > 0$ and $x_{\max} + \tau < K - x_0(\sigma)$. Hence, there exists $0 < \eta_{\sigma}(\tau) < \min(1,\widetilde{\mathscr{F}}(x_{\max})/2)$ such that
		\begin{equation}\label{eq:awaymaxF}
			\widetilde{\mathscr{F}}(x) \leq \widetilde{\mathscr{F}}(x_{\max}) - \eta_{\sigma}(\tau) \qquad \text{for all } x \in \left( 0,K-x_0(\sigma) \right) \text{ with } |x - x_{\max}| \geq \tau.
		\end{equation}
		Hence, 
		\begin{equation}\label{eq:intBtau21}
			\eqref{eq:intBtau2}
			\leq
			e^{O_{\sigma}(\e L)}
			\left(
			1
			+   
			e^{L \{ \widetilde{\mathscr{F}}(x_{\max}) - \eta_{\sigma}(\tau) \}}
			\right).
		\end{equation}
		Now, we bound the term in the integral in \eqref{eq:intBtau} coming from the first summand in \eqref{eq:decompBtau}.
		On the region $ x \leq \frac{1}{\sqrt{\widetilde{\alpha}}} - \tau $, we have $x \leq x_{\max} - \tau$, so \eqref{eq:awaymaxF} gives the same bound as in \eqref{eq:intBtau21}. It remains to consider the region $\frac{1}{\sqrt{\widetilde{\alpha}}} - \tau < x$. On this region $\min\mleft( Lx , \frac{L}{\sqrt{\widetilde{\alpha}}} - \tau L \mright) = \frac{L}{\sqrt{\widetilde{\alpha}}} - \tau L$, and hence this part of the integral can be written as
		\begin{align}\label{eq:intBtau11}
			&\int_{\frac{1}{\sqrt{\widetilde{\alpha}}} - 
			\tau}^{K-x_0(\sigma)} L H'(K-x) e^{L H(K-x) }  \mu_{L}^{\alpha}
			\mleft( 
			M(u) \leq \frac{L}{\sqrt{\widetilde{\alpha}}} - \tau L \mright) \, \de x
			\nonumber
			\\
			&\quad
			=
			\mu_{L}^{\alpha}
			\mleft( 
			M(u) \leq \frac{L}{\sqrt{\widetilde{\alpha}}} - \tau L \mright)
			\int_{\frac{1}{\sqrt{\widetilde{\alpha}}} - \tau}^{K-x_0(\sigma)} L H'(K-x) e^{L H(K-x) }  \, \de x
			\nonumber
			\\
			&\quad\leq
			\mu_{L}^{\alpha}
			\mleft( 
			M(u) \leq \frac{L}{\sqrt{\widetilde{\alpha}}} - \tau L \mright) 
			e^{LH \mleft(K -  \left(\frac{1}{\sqrt{\widetilde{\alpha}}} - \tau \right)  \mright)}.
		\end{align}
		By \eqref{muUpper}
		\begin{equation}\label{eq:mu_tau_upper}
			\mu_{L}^{\alpha}
			\mleft( 
			M(u) \leq \frac{L}{\sqrt{\widetilde{\alpha}}} - \tau L \mright) 
			\leq
			e^{L R\left(\frac{1}{\sqrt{\widetilde{\alpha}}} - \tau \right) },
		\end{equation}
		for all $L \geq 1$. Combining \eqref{eq:intBtau11} with \eqref{eq:mu_tau_upper}, the remaining part of the first term in \eqref{eq:decompBtau} is bounded by
		\begin{equation}\label{eq:intBtau12}
			e^{L \widetilde{\mathscr{F}}\left(\frac{1}{\sqrt{\widetilde{\alpha}}} - \tau \right)}
			\leq
			e^{L \{ \widetilde{\mathscr{F}}(x_{\max}) - \eta_{\sigma}(\tau) \}},
		\end{equation}
		where we used \eqref{eq:awaymaxF} at $x = x_{\max} - \tau$ and that $x_{\max} = \frac{1}{\sqrt{\widetilde{\alpha}}}$. Combining \eqref{eq:intBtau} with \eqref{eq:intBtau21} and \eqref{eq:intBtau12}, and using \eqref{eq:ZLA} and that $\eta_{\sigma}(\tau) < \widetilde{\mathscr{F}}(x_{\max})/2$, we obtain
		\begin{align}\label{eq:contrBtau}
			&e^{L(\sqrt{\widetilde{\alpha}} - \sqrt{\alpha}) + O(e^{-L \sqrt{\alpha}})}
			Z^{-1}_{L,A}
			e^{\Lambda} 
			\int_{\mathfrak{B}_\tau}
			e^{A_{\gamma, \alpha} (KL - M(u), L, p, \widetilde{\sigma})_+}
			\, \de \mu_L^{\alpha}
			\nonumber
			\\
			&\leq
			e^{L(\sqrt{\widetilde{\alpha}} - \sqrt{\alpha}) + O(e^{-L \sqrt{\alpha}})}
			Z^{-1}_{L,A}
			e^{\Lambda}
			e^{O_{\sigma}(\e L)}
			\left(
			1
			+   
			e^{L \{ \widetilde{\mathscr{F}}(x_{\max}) - \eta_{\sigma}(\tau) \}}
			\right)
			\nonumber
			\\
			&\leq
			e^{
				O_{\sigma}(\e L)
				+
				o_{\sigma, \e,  \beta}(L)
			}
			e^{\Lambda}
			\left(
			e^{-L \widetilde{\mathscr{F}}(x_{\max})}
			+   
			e^{-L  \eta_{\sigma}(\tau)}
			\right)
			\nonumber
			\\
			&\leq
			e^{
				O_{\sigma}(\e L)
				+
				o_{\sigma, \e,  \beta}(L)
			}
			e^{
				\Lambda 
				- L\eta_{\sigma}(\tau)
			},
		\end{align}
		as $L \to \infty$.
		
		On $\mathfrak{B}_\tau^{\mathsf{c}}$, we obtain as in \eqref{eq:intBtau}
		\begin{align}\label{eq:intBtauc}
			&\int_{\mathfrak{B}_\tau^{\mathsf{c}}} e^{A_{\gamma, \alpha} (KL - M(u), L, p, \widetilde{\sigma})_+}
			\, \de \mu_L^{\alpha}
			\nonumber
			\\
			&\leq
			e^{O_{\sigma}(\e L)}
			\left(
			1
			+  	\int_{0}^{K-x_0(\sigma)} L H'(K-x) e^{L H(K-x) }  \mu_{L}^{\alpha}( \{ M(u) \leq Lx \} \cap \mathfrak{B}_\tau^{\mathsf{c}} ) \, \de x
			\right),
		\end{align}
		as $L \to \infty$. Next, we write
		\[
			\{ M(u) \leq Lx \} \cap \mathfrak{B}_\tau^{\mathsf{c}} 
			=
			\left\{ \frac{L}{\sqrt{\widetilde{\alpha}}} - \tau L \leq M(u) \leq \min\mleft(Lx, \frac{L}{\sqrt{\widetilde{\alpha}}} + \tau L \mright) \right\}.
		\]
		If $x \geq \frac{1}{\sqrt{\widetilde{\alpha}}} + \tau$, then \eqref{eq:awaymaxF} holds and the contribution can be bounded by \eqref{eq:intBtau21}. If $x < \frac{1}{\sqrt{\widetilde{\alpha}}} + \tau$, we integrate from $\frac{1}{\sqrt{\widetilde{\alpha}}} - \tau$ to $\frac{1}{\sqrt{\widetilde{\alpha}}} + \tau$, so that, using \eqref{muUpper}, the contribution can be bounded by
		\begin{equation*}
			e^{O_{\sigma}(\e L)}
			\tau 
			e^{L \widetilde{\mathscr{F}}(x_{\max})},
		\end{equation*}
		as $L \to \infty$. Combined, we obtain
		\begin{align}\label{eq:intBtauc1}
			\eqref{eq:intBtauc}
			&\leq
			e^{L \widetilde{\mathscr{F}}(x_{\max}) + O_{\sigma}( \e L)}
			\left(
			1+
			\tau 
			+
			e^{- L \eta_{\sigma}(\tau)}
			\right)
			\nonumber
			\\
			&=
			e^{L \widetilde{\mathscr{F}}(x_{\max}) + O_{\sigma}(\e L)},
		\end{align}
		as $L \to \infty$. Combining \eqref{eq:intBtauc1} with \eqref{eq:ZLA}, we obtain
		\begin{align}\label{eq:contrBtauc}
			&e^{L(\sqrt{\widetilde{\alpha}} - \sqrt{\alpha}) + O(e^{-L \sqrt{\alpha}})}
			Z^{-1}_{L,A}
			\int_{\mathfrak{B}_\tau^{\mathsf{c}}}
			e^{A_{\gamma, \alpha} (KL - M(u), L, p, \widetilde{\sigma})_+}
			\, \de \mu_L^{\alpha}
			\nonumber
			\\
			&\leq
			e^{L(\sqrt{\widetilde{\alpha}} - \sqrt{\alpha}) + O(e^{-L \sqrt{\alpha}})}
			Z^{-1}_{L,A}
			e^{L \widetilde{\mathscr{F}}(x_{\max}) + O_{\sigma}(\e L)}
			\nonumber
			\\
			&\leq
			 e^{ O_{\sigma}(\e L) + o_{\sigma, \e,  \beta}(L)},
		\end{align}
		as $L\to \infty$. Finally, combining \eqref{eq:boundexpLambda}, \eqref{eq:contrBtau}, and \eqref{eq:contrBtauc}, we conclude
		\begin{align}\label{eq:boundexpLambda2}
			\mathbb{E}_{\nu_{L,A}}\mleft[ e^{\Lambda \mathbbm{1}_{\mathfrak{B}_\tau}} 
			\mright]
			&\leq
			e^{
				O_{\sigma}(\e L)
				+
				o_{\sigma, \e, \beta}(L)
			}
			\left( 
			1
			+
			e^{
				\Lambda 
				- L \eta_{\sigma}(\tau)
			}
			\right),
		\end{align}
		as $L \to \infty$. Next, let $W$ be an $O_{\sigma}(\e L)
		+
		o_{\sigma, \e, \beta, \mathcal{A}}(L)$ almost optimiser for the variational problem associated with $\log Z_{L,A}$. Then, since $A_{\gamma, \alpha} \big( KL - M(\cdot), L , p, \widetilde{\sigma} \big)_+ \leq A_{\gamma, \alpha} \big( KL, L , p, \widetilde{\sigma} \big)_+ < \infty$, we can apply \Cref{lem:BD-applicability} and, by the Bou\'e-Dupuis variational formula, \Cref{prop:BD}, obtain
		\begin{align}\label{eq:lowerboundexpLambda}
			\log \mathbb{E}_{\nu_{L,A}}\mleft[ e^{\Lambda \mathbbm{1}_{\mathfrak{B}_\tau}} 
			\mright]
			&=
			\log \E{e^{\Lambda \mathbbm{1}_{\mathfrak{B}_\tau} + \mathcal{R}(X_L)}}
			-
			\log \E{e^{\mathcal{R}(X_L)}}
			\nonumber
			\\
			&=
			\sup_{V \in \mathbb{H}^1_a} \E{\Lambda \mathbbm{1}_{\mathfrak{B}_\tau}(X_L + V(1)) + \mathcal{R}(X_L + V(1)) - \frac{1}{2} \int_0^1  \smallnorm{\dot{V}(t)}^2_{H^1_{\widetilde{\alpha}}(L\T)} \, \de t}
			\nonumber
			\\
			&\quad
			-
			\sup_{V \in \mathbb{H}^1_a} \E{\mathcal{R}(X_L + V(1)) - \frac{1}{2} \int_0^1  \smallnorm{\dot{V}(t)}^2_{H^1_{\widetilde{\alpha}}(L\T)} \, \de t}
			\nonumber
			\\
			&\geq
			\E{\Lambda \mathbbm{1}_{\mathfrak{B}_\tau}(X_L + W(1)) + \mathcal{R}(X_L + W(1)) - \frac{1}{2} \int_0^1  \smallnorm{\dot{W}(t)}^2_{H^1_{\widetilde{\alpha}}(L\T)} \, \de t}
			\nonumber
			\\
			&\quad
			-
			\E{\mathcal{R}(X_L + W(1)) - \frac{1}{2} \int_0^1  \smallnorm{\dot{W}(t)}^2_{H^1_{\widetilde{\alpha}}(L\T)} \, \de t}
			\!-
			O_{\sigma}(\e L)
			-
			o_{\sigma, \e, \beta,\mathcal{A}}(L)
			\nonumber
			\\
			&=
			\Lambda
			\mathbb{P}( X_L + W(1) \in \mathfrak{B}_\tau )
			-
			O_{\sigma}(\e L)
			-
			o_{\sigma, \e, \beta,\mathcal{A}}(L),
		\end{align}
		as $L \to \infty$. Combining \eqref{eq:boundexpLambda2} and \eqref{eq:lowerboundexpLambda}, and dividing by $\Lambda$, we have
		\begin{equation*}
			\mathbb{P}( X_L + W(1) \in \mathfrak{B}_\tau )
			\leq
			\frac{1}{\Lambda}
			\left\{
			O_{\sigma}(\e L)
			+
			o_{\sigma, \e, \beta,\mathcal{A}}(L)
			+
			\log( 
			1
			+
			e^{
				\Lambda 
				- L \eta_{\sigma}(\tau)
			}
			) 
			\right\},
		\end{equation*}
		as $L \to \infty$. Choosing
		\begin{equation}\label{eq:choiceLambda}
			\Lambda = \frac{1}{2}\eta_{\sigma}(\tau)L,
		\end{equation}
		we thus obtain
		\[
			\mathbb{P}( X_L + W(1) \in \mathfrak{B}_\tau )
			\leq
			O_{\sigma}(\e \eta_{\sigma}(\tau)^{-1})
			+
			o_{\sigma, \e, \beta,\eta_{\sigma}(\tau),\mathcal{A}}(1),
		\]
		as $L \to \infty$.
	\end{proof}	
	%
	%
	\begin{proposition}\label{prop:Wsmall}
		Let $\sigma > \sigma_0$, let $\tau_0 = \tau_0(\sigma) \in (0,1)$ as in \Cref{lem:ZLA}, let $0 < \tau < \tau_0$, and let $\eta_\sigma(\tau)\in (0,1)$ be as in \Cref{lem:ZLA}. Then, there exists $0 <\eps_0 = \e_0(\sigma, \tau) < 1/8$, such that for all $0 < \eps< \eps_0$ there exists $M_0 = M_0(\sigma, \e, \tau)>0$ so that for all $M\geq M_0$ and a sufficiently large integer $N = N(M, \sigma, \eps, \tau)>0$, the following holds. Let $V_L$ be an $e^{-L}$-almost optimiser satisfying \eqref{almostopt}, choose $k_* \in \{1, \ldots, N\}$ so that \eqref{WWbdfinal} holds, and set $\overline{\delta}_* \coloneqq \delta_{k_*}$. Decompose $V_L$ as
		\begin{equation}\label{eq:decV}
			V_L = W_L + U_L,
		\end{equation}
        where
        \[
            W_L=W_{L, \overline{\delta}_* ^{1/2}} \qquad \text{and} \qquad U_L = U_{L, \overline{\delta}_*}. 
        \]
		Here $W_{L, \overline{\delta}_* ^{1/2}}$ is defined in \eqref{Wdef}, and $U_{L, \overline{\delta}_*}$ is defined in \eqref{U}. Then, as $L \to \infty$,
		\begin{align}
			\E{\int_0^1 \smallnorm{\dot{W}_{L,\overline{\delta}_*}}_{H^1_{\widetilde{\alpha}}}^2 \, \de t } 
			&= O_{\sigma}(\tau L)
			+
			o_{\sigma, \e, \beta, \eta_{\sigma}(\tau),M,N}(L),
			\label{eq:smallWdel}
			\\
			\E{\mathbbm{1}_{D_L \cap E_{L,M,>}^\mathsf{c}} \int_0^1 \smallnorm{\dot{W}_{L,\overline{\delta}_*^{1/2}}}_{H^1_{\widetilde{\alpha}}}^2 \, \de t } 
			&= O_{\sigma}(\tau L)
			+
			o_{\sigma, \e, \beta, \eta_{\sigma}(\tau),M,N}(L).
			\label{eq:smallWdel12}
		\end{align}
	\end{proposition}
	\begin{proof}
		We choose $M_0 = M_0(\sigma, \e, \tau)$ and, depending on $M \geq M_0$, $N = N(M, \sigma, \eps, \tau)$ sufficiently large so that all constraints imposed below are satisfied. Furthermore, we note that, by \eqref{dlbd}, $\overline{\delta}_{*}$ has upper and lower bounds independent of $L$. Following the steps leading to \eqref{Imidterm2}, \eqref{logZbd4}, and \eqref{ApplBD2}, but leaving the mass term $M(X_L + V_L(1))$ undecomposed, and using \eqref{eq:bdMass>} and \eqref{eq:errorq}, we obtain
		\begin{align}\label{eq:ZtildeU}
			\log \widetilde{Z}_{L,\sigma,\alpha,\widetilde{\alpha}}
			&\leq
			\mathbb{E}\bigg[
			\left(
			\frac{\widetilde{\sigma}}{pL^{\frac{p}{2}-1}}  \smallnorm{U_{L, \overline{\delta}_{*}} (1) - [U_{L, \overline{\delta}_{*}}(1)]}_{L^p}^p  
			- \frac{1 - \varepsilon}{2} \smallnorm{\dot{U}_{L, \overline{\delta}_{*}}}_{L_t^2([0,1]; H^1_{\widetilde{\alpha}})}^2  
			\right)
			\times
			\nonumber
			\\
			&\qquad\quad
			\times
			\mathbbm{1}_{\{ \smallnorm{U_{L, \overline{\delta}_{*}}(1) - [U_{L, \overline{\delta}_{*}}(1)]}_{L^2}^2 \leq \Lambda_L\} \cap D_L \cap E_{L,M}} 
			\nonumber
			\\
			&\qquad\quad
            +
			(1-\e)\frac{\widetilde{\alpha} - \alpha}{2} M(X_L + V_L(1)) \mathbbm{1}_{\{ M(X_L + V_L(1)) \leq KL \} \cap D_L \cap E_{L,M,>}^{\mathsf{c}}}
            \nonumber
			\\
			&\qquad\quad
            -
			\frac{1-\e}{2} \smallnorm{\dot{W}_{L,\overline{\delta}_{*}}}_{L^2_t([0,1];H^1_{\widetilde{\alpha}})}^2\bigg]
			+
			O_{\sigma}(\e L)
			+
			o_{\sigma, \e, \beta, M, N}(L),
		\end{align}
		as $L \to \infty$, where $M_0$ has been chosen at least as large as the threshold from \Cref{PROP:UPPER}. Let
		\begin{equation}\label{def:Btau2}
			\mathfrak{B}_{\tau} \coloneqq \left\{ \abs{ M(X_L + W_{L, \overline{\delta}_*}(1)) - \frac{L}{\sqrt{\widetilde{\alpha}}} } > \tau L \right\}.
		\end{equation}
		For $q >0$ and $W \in \mathbb{H}^1_a$ let
		\[
			Z_{L,q} \coloneqq \E{\exp(qA_{\gamma, \alpha} \big( KL - M(X_L), L , p, \widetilde{\sigma} \big)_+ + \frac{\widetilde{\alpha} - \alpha}{2} \norm{X_L}_{L^2}^2 )}
		\]
		and
		\begin{align*}
			\Psi_{L,q}(W) 
			&\coloneqq 
			\mathbb{E} \bigg[qA_{\gamma, \alpha} \big( KL - M(X_L + W(1)), L , p, \widetilde{\sigma} \big)_+ 
			\\
			&\qquad \qquad
			+ \frac{\widetilde{\alpha} - \alpha}{2} M(X_L + W(1))  - \frac{1}{2} \int_0^1 \smallnorm{\dot{W}(t)}_{H^1_{\widetilde{\alpha}}}^2 \de t\bigg].
		\end{align*}
		We claim that $W_{L, \overline{\delta}_*}$ is an $O_{\sigma}(\e L) + o_{\sigma, \e, \beta, M, N}(L)$ almost optimiser for the variational problem defining $Z_{L,q}$. Indeed, combining \eqref{logZbd4}, the first inequality in \eqref{ApplBD2}, and \eqref{q(1-4eps)}, we obtain with $q = q(\eps,L)$ from \Cref{PROP:UPPER}
		\begin{equation}\label{eq:bdZW}
			\log \widetilde{Z}_{L,\sigma,\alpha,\widetilde{\alpha}} \leq \frac{1}{q} \Psi_{L,q}(W_{L, \overline{\delta}_*}) + O_{\sigma}(\eps L) + o_{\sigma, \eps, \beta, M, N}(L),
		\end{equation}
		as $L \to \infty$. 
		Moreover, \Cref{prop:Ztilde} and \eqref{eq:errorq} give
		\begin{equation*}
			\log \widetilde{Z}_{L,\sigma,\alpha,\widetilde{\alpha}}
			=
			\log 
			Z_{L,q}
			+
			O_{\sigma}(\eps L)
			+
			o_{\sigma,\eps,\beta}(L),
		\end{equation*}
		and
		\begin{equation*}
			\log 
			Z_{L,q}
			=
			O_{\sigma}(L)
			+
			o_{\sigma,\eps,\beta}(L),
		\end{equation*}
		as $L \to \infty$. Since $q(\eps,L)^{-1} = 1 + O(\eps) + o_{\eps,\beta}(1)$, we hence obtain
		\begin{equation}\label{eq:eqZA}
			\log \widetilde{Z}_{L,\sigma,\alpha,\widetilde{\alpha}}
			=
			\frac{1}{q}
			\log 
			Z_{L,q}
			+
			O_{\sigma}(\eps L)
			+
			o_{\sigma,\eps,\beta}(L),
		\end{equation}
		as $L \to \infty$. 
		On the other hand, since $A_{\gamma, \alpha} \big( KL - M(\cdot), L , p, \widetilde{\sigma} \big)_+ \leq A_{\gamma, \alpha} \big( KL, L , p, \widetilde{\sigma} \big)_+ < \infty$, we can apply \Cref{lem:BD-applicability} and get by the Bou\'e-Dupuis variational formula, \Cref{prop:BD},
		\begin{equation}\label{eq:LbdPsiW}
			\Psi_{L,q}(W_{L, \overline{\delta}_*})
			\leq
			\log
			Z_{L,q}.
		\end{equation}
		Combining \eqref{eq:bdZW}, \eqref{eq:eqZA}, and \eqref{eq:LbdPsiW}, we obtain
		\begin{equation*}
			0
			\leq
			\log
			Z_{L,q}
			-
			\Psi_{L,q}(W_{L, \overline{\delta}_*})
			\leq
			O_{\sigma}(\eps L) + o_{\sigma, \eps, \beta, M, N}(L),
		\end{equation*}
		as $L \to \infty$. Thus, using that $Z_{L,1} = Z_{L,A}$, $q(\eps,L) = 1 + O(\eps) + o_{\eps,\beta}(1)$ as $L \to \infty$, and that $A_{\gamma, \alpha} \big( KL - M(\cdot), L , p, \widetilde{\sigma} \big)_+ \leq	C_{\sigma}L$ by \eqref{Arescale}, we obtain that $W_{L, \overline{\delta}_*}$ is an $O_{\sigma}(\e L) + o_{\sigma, \e, \beta, M, N}(L)$ almost optimiser for the reduced variational problem defining $Z_{L,A}$, and we can apply \Cref{lem:ZLA} with $W_{L, \overline{\delta}_*}$ and $\mathcal{A} = (M,N)$. Hence, using \eqref{UL2H1bd} and that $\widetilde{\alpha} \geq \alpha$, the definition of $A_{\gamma, \alpha}$, \eqref{Adiff} and \eqref{WWbdfinal} as in \Cref{PROP:part3}, \Cref{PROP:UPPER} with sufficiently large $N$ depending on $M, \eps$ and $\sigma$, the monotonicity of $(A_{\gamma, \alpha})_+$ in the mass parameter, \eqref{Arescale}, and finally \Cref{lem:ZLA}, we have on $\mathfrak{B}_{\tau}$
		\begin{align}
			&\mathbb{E}
			\bigg[
			\left(
			\frac{\widetilde{\sigma}}{pL^{\frac{p}{2}-1}}  \smallnorm{U_{L, \overline{\delta}_{*}} (1) - [U_{L, \overline{\delta}_{*}}(1)]}_{L^p}^p  
			- \frac{1 - \varepsilon}{2} \smallnorm{\dot{U}_{L, \overline{\delta}_{*}}}_{L_t^2([0,1]; H^1_{\widetilde{\alpha}})}^2  
			\right)
			\times
			\nonumber
			\\
			&\qquad \qquad \quad
			\times
			\mathbbm{1}_{\{ \smallnorm{U_{L, \overline{\delta}_{*}}(1) - [U_{L, \overline{\delta}_{*}}(1)]}_{L^2}^2 \leq \Lambda_L\} \cap D_L \cap E_{L,M} \cap \mathfrak{B}_\tau} 
			\bigg]
			\nonumber
			\\
			&\quad\leq
			\mathbb{E}
			\bigg[
				\left(
				\frac{\widetilde{\sigma}}{pL^{\frac{p}{2}-1}}  \smallnorm{U_{L, \overline{\delta}_{*}} (1) - [U_{L, \overline{\delta}_{*}}(1)]}_{L^p}^p  
				-\frac{1 - \varepsilon}{2} \smallnorm{U_{L, \overline{\delta}_{*}} (1) - [U_{L, \overline{\delta}_{*}} (1)]}_{H^1_{\alpha}}^2
				\right)
				\times
			\nonumber
			\\
			&\qquad \qquad \quad
			\times
			\mathbbm{1}_{\{ \smallnorm{U_{L, \overline{\delta}_{*}}(1) - [U_{L, \overline{\delta}_{*}}(1)]}_{L^2}^2 \leq \Lambda_L\} \cap D_L \cap E_{L,M} \cap \mathfrak{B}_\tau} 
			\bigg]
			\nonumber
			\\
			&\quad\leq
			\E{
				A_{\gamma, \alpha} \big( KL - M(X_L + W_{L, \overline{\delta}_*}(1)), L , p, \widetilde{\sigma} \big)_+
				\mathbbm{1}_{ \mathfrak{B}_\tau}
			} 
			+
			O_{\sigma}(\e L)
			+
			o_{\sigma, \e, \beta, M,N}(L)
			\nonumber
			\\
			&\quad\leq
			A_{\gamma, \alpha} \big( KL, L , p, \widetilde{\sigma}\big)_+
			\mathbb{P}(\mathfrak{B}_\tau)
			+
			O_{\sigma}(\e L)
			+
			o_{\sigma, \e, \beta,M,N}(L)
			\nonumber
			\\
			&\quad\leq
			O_{\sigma}(\e\eta_{\sigma}(\tau)^{-1}L)
			+
			o_{\sigma, \e, \beta,\eta_{\sigma}(\tau), M,N}( L),
			\label{eq:bdEonB}
		\end{align}
		as $L \to \infty$. Using \Cref{lem:ZLA}, we obtain
		\begin{align}\label{eq:bdMonB}
			&\E{
			\frac{\widetilde{\alpha} - \alpha}{2} M(X_L + V_L(1)) \mathbbm{1}_{\{ M(X_L + V_L(1)) \leq KL \} \cap D_L \cap E_{L,M,>}^{\mathsf{c}} \cap \mathfrak{B}_{\tau}}
			}
			\nonumber
			\\
			&\quad\leq
			\frac{\widetilde{\alpha} - \alpha}{2} 
			KL \,
			\mathbb{P}(\mathfrak{B}_\tau)
			\nonumber
			\\
			&\quad\leq
			O_{\sigma}(\e\eta_{\sigma}(\tau)^{-1}L)
			+
			o_{\sigma, \e, \beta, \eta_{\sigma}(\tau),M, N}(L),
		\end{align}
		as $L \to \infty$. 
		
		On $\mathfrak{B}_{\tau}^{\mathsf{c}}$, using as before the definition of $A_{\gamma,\alpha}$, using \eqref{Adiff} and \eqref{WWbdfinal} as in \Cref{PROP:part3} and \Cref{PROP:UPPER}, using that
		\[
			-
			\frac{1 - \varepsilon}{2} \smallnorm{\dot{U}_{L, \overline{\delta}_{*}}}_{L_t^2([0,1]; H^1_{\widetilde{\alpha}})}^2  
			\leq
			-
			\frac{1 - \varepsilon}{2} \smallnorm{\dot{U}_{L, \overline{\delta}_{*}}}_{L_t^2([0,1]; H^1_{\alpha})}^2  
			-
			(1 - \varepsilon)\frac{\widetilde{\alpha} - \alpha}{2} \smallnorm{
			U_{L, \overline{\delta}_{*}}(1)}_{L^2}^2,
		\]
		using \eqref{ALip} together with the fact that we are on $\mathfrak{B}_{\tau}^{\mathsf{c}}$, and finally using \eqref{eq:boundLbar}, we obtain
		\begin{align}\label{eq:bdEonBc}
			&\mathbb{E}\bigg[
				\left(
				\frac{\widetilde{\sigma}}{pL^{\frac{p}{2}-1}}  \smallnorm{U_{L, \overline{\delta}_{*}} (1) - [U_{L, \overline{\delta}_{*}}(1)]}_{L^p}^p  
				- \frac{1 - \varepsilon}{2} \smallnorm{\dot{U}_{L, \overline{\delta}_{*}}}_{L_t^2([0,1]; H^1_{\widetilde{\alpha}})}^2  
				\right)
				\times
				\nonumber
				\\
				&\qquad \qquad
				\times
				\mathbbm{1}_{\{ \smallnorm{U_{L, \overline{\delta}_{*}}(1) - [U_{L, \overline{\delta}_{*}}(1)]}_{L^2}^2 \leq \Lambda_L\} \cap D_L \cap E_{L,M} \cap \mathfrak{B}_\tau^{\mathsf{c}}} \bigg]
			\nonumber
			\\
			&\leq
			\E{
				A_{\gamma, \alpha} \big( KL - M(X_L + W_{L, \overline{\delta}_*}(1)), L , p, \widetilde{\sigma} \big)_+
				\mathbbm{1}_{\{ \smallnorm{U_{L, \overline{\delta}_{*}}(1) - [U_{L, \overline{\delta}_{*}}(1)]}_{L^2}^2 \leq \Lambda_L\} \cap D_L \cap E_{L,M} \cap \mathfrak{B}_\tau^{\mathsf{c}}}
			} 
			\nonumber
			\\
			&\qquad
			-
			\E{
				(1 - \varepsilon)\frac{\widetilde{\alpha} - \alpha}{2} \smallnorm{
					U_{L, \overline{\delta}_{*}}(1)}_{L^2}^2
				\mathbbm{1}_{\{ \smallnorm{U_{L, \overline{\delta}_{*}}(1) - [U_{L, \overline{\delta}_{*}}(1)]}_{L^2}^2 \leq \Lambda_L\} \cap D_L \cap E_{L,M} \cap \mathfrak{B}_\tau^{\mathsf{c}}}
			} 
			\nonumber
			\\
			&\qquad
			+
			O_{\sigma}(\e L)
			+
			o_{\sigma, \e, \beta, M, N}(L)
			\nonumber
			\\
			&\leq
				A_{\gamma, \alpha} \bigg( KL - \frac{L}{\sqrt{\widetilde{\alpha}}}, L , p, \widetilde{\sigma} \bigg)_+
				\mathbb{P}(\{\smallnorm{U_{L, \overline{\delta}_{*}}(1) - [U_{L, \overline{\delta}_{*}}(1)]}_{L^2}^2 \leq \Lambda_L\} \cap D_L \cap E_{L,M} \cap \mathfrak{B}_\tau^{\mathsf{c}})
			\nonumber
			\\
			&\qquad-
			\E{
				(1 - \varepsilon)\frac{\widetilde{\alpha} - \alpha}{2} \smallnorm{
					U_{L, \overline{\delta}_{*}}(1)}_{L^2}^2
				\mathbbm{1}_{\{ \smallnorm{U_{L, \overline{\delta}_{*}}(1) - [U_{L, \overline{\delta}_{*}}(1)]}_{L^2}^2 \leq \Lambda_L\} \cap D_L \cap E_{L,M} \cap \mathfrak{B}_\tau^{\mathsf{c}}}
			} 
			\nonumber
			\\
			&\qquad
			+
			O_{\sigma}((\tau + \eps) L)
			+
			o_{\sigma, \e, \beta, M, N}(L)
			\nonumber
			\\
			&\leq
			A_{\gamma, \alpha} \bigg( KL - \frac{L}{\sqrt{\widetilde{\alpha}}}, L , p, \widetilde{\sigma} \bigg)_+
			+
			O_{\sigma}((\tau + \eps) L)
			+
			o_{\sigma, \e, \beta, M, N}(L)
			\nonumber
			\\
			&\qquad-
			\E{
				(1 - \varepsilon)\frac{\widetilde{\alpha} - \alpha}{2} \smallnorm{
					U_{L, \overline{\delta}_{*}}(1)}_{L^2}^2
				\mathbbm{1}_{\{ M(X_L + V_L(1)) \leq KL  \} \cap D_L \cap E_{L,M} \cap \mathfrak{B}_\tau^{\mathsf{c}}}
			},
		\end{align}
		as $L \to \infty$. Furthermore, using \eqref{massdecomp}, \eqref{Ufact1} and \eqref{Ufact2} as in \eqref{UL2bd}, and \eqref{WWbdfinal} on $D_L \cap E_{L,M}$, as well as \eqref{eq:MassVtoW<} on $D_L \cap E_{L,M,<}$, and using the definition of $\mathfrak{B}_{\tau}^{\mathsf{c}}$, we have
		\begin{align}\label{eq:bdMonBc}
			&\E{
			(1-\e)\frac{\widetilde{\alpha} - \alpha}{2} M(X_L + V_L(1)) \mathbbm{1}_{\{ M(X_L + V_L(1)) \leq KL \} \cap D_L \cap E_{L,M,>}^{\mathsf{c}}      \cap \mathfrak{B}_{\tau}^{\mathsf{c}}}
			}
			\nonumber
			\\
			&\quad\leq
			(1-\e) \frac{\widetilde{\alpha} - \alpha}{2\sqrt{\widetilde{\alpha}}}L 
			+
			(1-\e)\frac{\widetilde{\alpha} - \alpha}{2}
			\E{\smallnorm{
					U_{L, \overline{\delta}_{*}}(1)}_{L^2}^2 \mathbbm{1}_{\{ M(X_L + V_L(1)) \leq KL \} \cap D_L \cap E_{L,M} \cap \mathfrak{B}_{\tau}^{\mathsf{c}}}}
			\nonumber
			\\
			&\qquad 
			+ O_{\sigma}(\tau L)
			+ o_{\sigma, \e, \beta, M, N}(L),
		\end{align}
		as $L \to \infty$. The $\smallnorm{U_{L, \overline{\delta}_{*}}(1)}_{L^2}^2$-terms in \eqref{eq:bdEonBc} and \eqref{eq:bdMonBc} cancel. Hence, combining \eqref{eq:ZtildeU} with \eqref{eq:bdEonB}, \eqref{eq:bdMonB}, \eqref{eq:bdEonBc}, and \eqref{eq:bdMonBc}, and choosing $\eps_0$ sufficiently small so that $C_{\sigma} \e_0(1+\eta_{\sigma}(\tau)^{-1}) \leq  \tau$, all $O_{\sigma}(\eps L)$ and $O_{\sigma}(\eps \eta_{\sigma}(\tau)^{-1}L)$ terms are $O_{\sigma}(\tau L)$, and we obtain
		\begin{align}\label{eq:smallWdel1}
			\log \widetilde{Z}_{L,\sigma,\alpha,\widetilde{\alpha}}
			&\leq
			A_{\gamma, \alpha} \bigg( KL - \frac{L}{\sqrt{\widetilde{\alpha}}}, L , p, \widetilde{\sigma} \bigg)_+
			+
			\frac{\widetilde{\alpha} - \alpha}{2\sqrt{\widetilde{\alpha}}}L 
			-
			\E{
			\frac{1-\e}{2} \smallnorm{\dot{W}_{L,\overline{\delta}_{*}}}_{L^2_t([0,1];H^1_{\widetilde{\alpha}})}^2
			}
			\nonumber
			\\
			&\quad
			+
			O_{\sigma}(\tau L)
			+
			o_{\sigma, \e, \beta, \eta_{\sigma}(\tau), M, N}(L),
		\end{align}
		as $L \to \infty$. Since by \eqref{eq:diffH} and \eqref{Ztilde},
		\[
			\log \widetilde{Z}_{L,\sigma,\alpha,\widetilde{\alpha}}
			=
			A_{\gamma, \alpha} \bigg( KL - \frac{L}{\sqrt{\widetilde{\alpha}}}, L , p, \widetilde{\sigma} \bigg)_+
			+
			\frac{\widetilde{\alpha} - \alpha}{2\sqrt{\widetilde{\alpha}}}L 
			+
			O_{\sigma}(\e L)
			+
			o_{\sigma, \e, \beta}(L),
		\]
		we obtain from \eqref{eq:smallWdel1} the desired bound
		\[
			\E{ \smallnorm{\dot{W}_{L,\overline{\delta}_{*}}}_{L^2_t([0,1];H^1_{\widetilde{\alpha}})}^2}
			=
			O_{\sigma}(\tau L)
			+
			o_{\sigma, \e, \beta, \eta_{\sigma}(\tau),M,N}(L),
		\]
		as $L \to \infty$. This proves \eqref{eq:smallWdel}.
		
		To prove \eqref{eq:smallWdel12}, we write
		\begin{equation}\label{eq:Wd12alphatilde_to_alpha}
			\int_0^1 \smallnorm{\dot{W}_{L,\overline{\delta}_*^{1/2}}}_{H^1_{\widetilde{\alpha}}}^2 \, \de t 
			=
			\int_0^1 \smallnorm{\dot{W}_{L,\overline{\delta}_*}}_{H^1_{\widetilde{\alpha}}}^2 \, \de t 
			+
			\int_0^1
			\left( \smallnorm{\dot{W}_{L,\overline{\delta}_*^{1/2}}}_{H^1_{\widetilde{\alpha}}}^2 -
			\smallnorm{\dot{W}_{L,\overline{\delta}_*}}_{H^1_{\widetilde{\alpha}}}^2
			\right)
			\, \de t .
		\end{equation}
		The expectation of the first summand is bounded by \eqref{eq:smallWdel}. Using Cauchy-Schwarz and Young's inequality, the second summand is bounded by
		\begin{equation}\label{eq:CSYoungnorm}
			\frac{1}{2}
			\int_0^1
			\smallnorm{\dot{W}_{L,\overline{\delta}_*^{1/2}}}_{H^1_{\widetilde{\alpha}}}^2
			\, \de t 
			+
			\int_0^1
			\smallnorm{\dot{W}_{L,\overline{\delta}_*^{1/2}} - \dot{W}_{L,\overline{\delta}_*}}_{H^1_{\widetilde{\alpha}}}^2
			\, \de t. 
		\end{equation}
		For any event $E$, after multiplying \eqref{eq:Wd12alphatilde_to_alpha} by $\mathbbm{1}_E$ and taking expectations, the first summand in \eqref{eq:CSYoungnorm} can be absorbed into the left hand side, and we obtain
		\begin{align*}
			\frac{1}{2}\E{\int_0^1 \smallnorm{\dot{W}_{L,\overline{\delta}_*^{1/2}}}_{H^1_{\widetilde{\alpha}}}^2 \, \de t  \, \mathbbm{1}_E}
			&\leq
			\E{
			\int_0^1
			\smallnorm{\dot{W}_{L,\overline{\delta}_*^{1/2}} - \dot{W}_{L,\overline{\delta}_*}}_{H^1_{\widetilde{\alpha}}}^2
			\, \de t
			\,
			\mathbbm{1}_E
			}
			+
			O_{\sigma}(\tau L)
			\\
			&\qquad+
			o_{\sigma, \e, \beta, \eta_{\sigma}(\tau),M,N}(L),
		\end{align*}
		as $L \to \infty$. We apply this estimate with 
		\[
			E=D_L \cap E_{L,M,>}^{\mathsf{c}} = (D_L \cap E_{L,M}) \cup (D_L \cap E_{L,M,<}).
		\]
		On $D_L \cap E_{L,M}$, \eqref{WWbdfinal} gives 
		\[
			\E{
				\int_0^1
				\smallnorm{\dot{W}_{L,\overline{\delta}_*^{1/2}} - \dot{W}_{L,\overline{\delta}_*}}_{H^1_{\widetilde{\alpha}}}^2
				\, \de t
				\,
				\mathbbm{1}_{D_L \cap E_{L,M}}
			}
			\leq
			C(N^{-1} + N \widetilde{\alpha}^{-1} L^{-2\beta})
			ML
		\]
		which, by the choice of $N$ depending on $M$ and $\tau$ from above, is of size $O_{\sigma}(\tau L) + o_{\e, \beta, M,N}(L)$ as $L \to \infty$.
		On $E =  D_L \cap E_{L,M,<}$, using \eqref{WbyV} and the definition of $E_{L,M,<}$ we obtain
		\[
			\E{
				\int_0^1
				\smallnorm{\dot{W}_{L,\overline{\delta}_*^{1/2}} - \dot{W}_{L,\overline{\delta}_*}}_{H^1_{\widetilde{\alpha}}}^2
				\, \de t
				\,
				\mathbbm{1}_{D_L \cap E_{L,M,<}}
			}
			\leq
			C (1 + \widetilde{\alpha}^{-1} \eps^{-1} L^{-2\beta}) M^{-1}L,
		\]
		which, by the choice of $M_0$ depending on $\tau$, is of size $O_\sigma(\tau L) + o_{\e, \beta, M}(L)$. Inserting these two bounds into the above inequality gives \eqref{eq:smallWdel12}.
	\end{proof}
	\begin{proposition}\label{prop:energyU}
		Let $\sigma > \sigma_0$ and define $\widetilde{U}_L(t) \coloneqq U_{L, \overline{\delta}_*}(t) - [U_{L, \overline{\delta}_*}(t)]$ and
		\[
			E_{\gamma}(\widetilde{U}_L) \coloneqq \frac{\sigma}{pL^{\frac{p}{2}-1}} \smallnorm{\widetilde{U}_L(1)}_{L^p(L\T)}^p
			-
			\gamma \smallnorm{\widetilde{U}_L(1)}_{H^1_{\alpha}(L\T)}^2.
		\]
		Then, under the same assumptions as in \Cref{prop:Wsmall}, after possibly decreasing $\e_0(\sigma, \tau)$ and increasing $N = N(M,\sigma,\eps,\tau)$, for every $\zeta_0 \in (0, m(\sigma))$ we have
		\begin{align}
			\mathbb{P} 
			\mleft(
			A_{\gamma, \alpha}(Lm_*,L,p,\sigma)
			-
			E_{\gamma}(\widetilde{U}_L)
			>
			\zeta_0 L
			\mright)
			&=
			O_{\sigma}\mleft(\frac{\tau}{\zeta_0}\mright)
			+
			o_{\sigma, \e, \beta, \eta_{\sigma}(\tau), M, N, \zeta_0}(1),
			\label{eq:E(U)closeA}
			\\
			\mathbb{P} 
			\mleft(
			Lm_*
			-
			M(\widetilde{U}_L(1))
			>
			\zeta_0 L
			\mright)
			&=
			O_{\sigma}\mleft(\frac{\tau}{\zeta_0}\mright)
			+
			o_{\sigma, \e, \beta, \eta_{\sigma}(\tau), M, N, \zeta_0}(1),
			\label{eq:M(U)close1}
			\\
			\mathbb{P} 
			\mleft(
			M(\widetilde{U}_L(1))
			>
			Lm_*
			+
			2\tau L
			\mright)
			&=
			O_{\sigma}(\tau)
			+
			o_{\sigma, \e, \beta, \eta_{\sigma}(\tau), M, N}(1),
		\label{eq:M(U)close2}
		\end{align}
		as $L \to \infty$. In particular, there exists an event $\Sigma_{L, \eps, \tau, \zeta_0}$ such that
		\[
			\mathbb{P}(\Sigma_{L, \eps, \tau, \zeta_0}^{\mathsf{c}}) 
			=
			O_{\sigma}\mleft(\frac{\tau}{\zeta_0}\mright)
			+
			o_{\sigma, \e, \beta, \eta_{\sigma}(\tau), M, N, \zeta_0}(1),
		\]
		as $L \to \infty$, and such that on $\Sigma_{L, \eps, \tau, \zeta_0}$
		\begin{align*}
			A_{\gamma, \alpha}(Lm_*,L,p,\sigma)
			-
			E_{\gamma}(\widetilde{U}_L)
			&\leq
			\zeta_0 L,
			\\
			\abs{Lm_* - M(\widetilde{U}_L(1))}
			&\leq
			(\zeta_0 + 2 \tau)L.
		\end{align*}
	\end{proposition}	
	\begin{proof}
		We first decrease $\eps_0(\sigma, \tau)$ if necessary, so that $\eps_0 = \eps_0(\sigma, \tau) \leq \eps_0(\sigma)$ and $\eps_0(\sigma, \tau) \leq \tau$. Then, \eqref{eq:lowerbdA} and \eqref{eq:lowerbdDiffA} hold for every $0 < \eps < \eps_0$, and in particular
		\[
			A_{\gamma, \alpha}(Lm_*,L,p,\sigma)_+ = A_{\gamma, \alpha}(Lm_*,L,p,\sigma) \geq c_{\sigma}L.
		\]
		After decreasing $c_{\sigma}$ if necessary, we may assume that $0 <c_{\sigma} <1$.
		We start with \eqref{eq:E(U)closeA}. By \eqref{Ztilde} and the 
		definition of $H$, we have
		\begin{equation}\label{eq:Ztilde2}
			A_{\frac{1}{2}, \alpha}(Lm_*,L,p,\sigma)
			=
			\log \widetilde{Z}_{L,\sigma,\alpha,\widetilde{\alpha}} -  \frac{\widetilde{\alpha} - \alpha}{2 \sqrt{\widetilde{\alpha}}} L
			+
			O_{\sigma}(\e L)
			+
			o_{\sigma, \e, \beta}(L),
		\end{equation}
		as $L \to \infty$. On the other hand, by \eqref{Arescale} and \eqref{eq:A_0^gamma}, we have
		\begin{equation}\label{eq:Agam-to-A1/2}
			A_{\gamma, \alpha}(Lm_*,L,p,\sigma)
			=
			A_{\frac{1}{2}, \alpha}(Lm_*,L,p,\sigma)
			+
			O_{\sigma}(\eps L),		
		\end{equation}
		as $L \to \infty$.
		Combining \eqref{eq:Ztilde2} and \eqref{eq:Agam-to-A1/2} gives
		\begin{equation}\label{eq:equalityA}
			A_{\gamma, \alpha}(Lm_*,L,p,\sigma)
			=
			\log \widetilde{Z}_{L,\sigma,\alpha,\widetilde{\alpha}} -  \frac{\widetilde{\alpha} - \alpha}{2 \sqrt{\widetilde{\alpha}}} L
			+
			O_{\sigma}(\e L)
			+
			o_{\sigma, \e, \beta}(L),
		\end{equation}
		as $L \to \infty$.
		Let $\mathfrak{B}_\tau$ be as in \eqref{def:Btau2}. For the following application of \Cref{PROP:part3}, after fixing $M \geq M_0$, we choose $0 < \vartheta \leq \e$ sufficiently small such that $C_{\sigma} \vartheta M^{\frac{p}{2}} \leq \tau$, where $C_{\sigma}$ comes from the bound below, and take $\overline{\delta} = \e_1 = \vartheta$, while keeping $\e$, and hence $\gamma$, fixed. This does not affect the cutoff scales, the selected index $k_*$, or $N$, since these choices are independent of $\overline{\delta}$ and $\e_1$.
		
		On $E_{L,M}$, \eqref{U}, \eqref{WbyV}, and Jensen's inequality give
		\[
			\smallnorm{\widetilde{U}_L(1)}_{H^1_{\widetilde{\alpha}}}^2 
			\lesssim ML.
		\]
		Hence, by \eqref{GNSMZ},
		\[
			L^{1 - \frac{p}{2}} \smallnorm{\widetilde{U}_L(1)}_{L^p}^p
			\lesssim_{\sigma}
			M^{\frac{p}{2}}L.
		\]
		Letting $\sigma' \coloneqq (1 + \vartheta)^2 \sigma$, we obtain
		\[
			0
			\leq
			\frac{\sigma' - \sigma}{pL^{\frac{p}{2}-1}} \smallnorm{\widetilde{U}_L(1)}_{L^p}^p
			\leq
			C_{\sigma} \vartheta M^{\frac{p}{2}}L
			\leq
			\tau L
		\]
		Since $\vartheta \leq \e$, we have $\sigma' \leq (1 + \e)^2 \sigma$. In \eqref{eq:bdEonB}, the choice $\overline{\delta} = \eps_1 = \eps$ gives $\widetilde{\sigma} = (1 + \eps)^2 \sigma$. Hence, \eqref{eq:bdEonB} also holds with $\sigma'$ replacing $\widetilde{\sigma}$, while \eqref{eq:bdMonB} is unchanged. We fix this $\vartheta$ from now on and absorb its dependence into the fixed-parameter notation in the $o(L)$-terms below. Thus, following the estimates leading to \eqref{eq:smallWdel1}, using \eqref{UL2H1bd}, but not \eqref{eq:boundLbar}, and absorbing the additional $\tau L$ term, we obtain
		\begin{align}
			\log \widetilde{Z}_{L,\sigma,\alpha,\widetilde{\alpha}}
			&\leq
			\E{
				E_{\gamma}(\widetilde{U}_L) \mathbbm{1}_{\{ M(X_L + V_L(1)) \leq KL \} \cap D_L \cap E_{L,M} \cap \mathfrak{B}_{\tau}^{\mathsf{c}}}
			}
			+
			\frac{\widetilde{\alpha} - \alpha}{2 \sqrt{\widetilde{\alpha}}} L
			\nonumber
			\\
			&\qquad
			-
			\E{
				\frac{1-\e}{2} \smallnorm{\dot{W}_{L,\overline{\delta}_{*}}}_{L^2_t([0,1];H^1_{\widetilde{\alpha}})}^2
			}
			+
			O_{\sigma}(\tau L)
			+
			o_{\sigma, \e, \beta, \eta_{\sigma}(\tau), M, N}(L)
			\nonumber
			\\
			&=
			\E{
				E_{\gamma}(\widetilde{U}_L) \mathbbm{1}_{\{ M(X_L + V_L(1)) \leq KL \} \cap D_L \cap E_{L,M} \cap \mathfrak{B}_{\tau}^{\mathsf{c}}}
			}
			+
			\frac{\widetilde{\alpha} - \alpha}{2 \sqrt{\widetilde{\alpha}}} L
			+
			O_{\sigma}(\tau L)
			\nonumber
			\\*
			&\qquad
			+
			o_{\sigma, \e, \beta, \eta_{\sigma}(\tau), M, N}(L),
			\label{eq:lowerbdE(U)}
		\end{align}
		as $L \to \infty$, where we used \eqref{eq:smallWdel} in the last equality. Combining \eqref{eq:equalityA} and \eqref{eq:lowerbdE(U)}, we thus have
		\begin{align}
			A_{\gamma, \alpha}(Lm_*,L,p,\sigma)
			&\leq\E{
				E_{\gamma}(\widetilde{U}_L) \mathbbm{1}_{\{ M(X_L + V_L(1)) \leq KL \} \cap D_L \cap E_{L,M} \cap \mathfrak{B}_{\tau}^{\mathsf{c}}}
			}
			\nonumber
			\\
			&\qquad
			+
			O_{\sigma}(\tau L)
			+
			o_{\sigma, \e, \beta, \eta_{\sigma}(\tau), M, N}(L),
			\label{eq:lowerbdE(U)2}
		\end{align}
		as $L \to \infty$. Let
		\begin{equation}\label{def:LL}
			\mathfrak{L}_{\tau} \coloneqq \{ M(X_L + V_L(1)) \leq KL \} \cap D_L \cap E_{L,M} \cap \mathfrak{B}_{\tau}^{\mathsf{c}},
		\end{equation}
		with $\mathfrak{B}_{\tau}$ defined in \eqref{def:Btau2}, and let
		\begin{equation*}
			\Delta_L \coloneqq \normalabs{A_{\gamma, \alpha} \big( \Lambda_L, L , p, \widetilde{\sigma} \big)_+ - A_{\gamma, \alpha} \big( KL - M(X_L + W_{L, \overline{\delta}_*}(1)), L , p, \widetilde{\sigma} \big)_+}.
		\end{equation*}
		Then, by \eqref{Adiff} and \eqref{WWbdfinal}, we have
		\begin{equation}\label{eq:bdDelta}
			\E{\Delta_L \mathbbm{1}_{\mathfrak{L}_{\tau}}}
			\leq
			O_\sigma(\eps L)
			+
			o_{\sigma, \eps,\beta,N,M}(L),
		\end{equation}
		as $L \to \infty$. Here, and below, the $o_{\sigma, \eps,\beta,N,M}(L)$ terms are uniform in $\overline{\delta}_*$ by \eqref{dlbd}.  On $\mathfrak{L}_{\tau}$, using \eqref{AA0}, \eqref{eq:boundLbar}, \eqref{ALip}, the definition of $\Delta_L$, the fact that $\mathfrak{L}_{\tau} \subseteq \mathfrak{B}_{\tau}^{\mathsf{c}}$, and using \eqref{Arescale} to replace $\widetilde{\sigma}$ by $\sigma$, we have 
		\begin{align}
			E_{\gamma}(\widetilde{U}_L) &\leq A_{\gamma, \alpha} \big( \Lambda_L, L , p, \widetilde{\sigma} \big)_+ 
			\nonumber
			\\
			&
			\leq
			A_{\gamma, \alpha} \big( KL - M(X_L + W_{L, \overline{\delta}_*}(1)), L , p, \widetilde{\sigma} \big)_+
			+
			\Delta_L 
			\nonumber
			\\
			&\leq
			A_{\gamma, \alpha}(Lm_*,L,p,\widetilde{\sigma})_+
			+
			\Delta_L
			+
			O_{\sigma}(\tau L)
			\nonumber
			\\
			&\leq
			A_{\gamma, \alpha}(Lm_*,L,p,\sigma)
			+
			\Delta_L
			+
			O_{\sigma}(\tau L),
			\label{eq:bdEgamAgam}
		\end{align}
		as $L \to \infty$, where we used that $\eps \leq \tau$ and that $A_{\gamma,\alpha}>0$. Taking expectations and using \eqref{eq:bdDelta}, we obtain
		\[
		 	\eqref{eq:lowerbdE(U)2}
		 	\leq
		 	A_{\gamma, \alpha}(Lm_*,L,p,\sigma)
		 	\mathbb{P}(\mathfrak{L}_{\tau})
		 	+
		 	O_{\sigma}(\tau L)
		 	+
		 	o_{\sigma, \e, \beta, \eta_{\sigma}(\tau), M, N}(L),
		\]
		as $L \to \infty$. Hence, by \eqref{eq:lowerbdA} we obtain
		\begin{equation}\label{eq:bdLLc}
			\mathbb{P}(\mathfrak{L}_{\tau}^{\mathsf{c}}) \leq \frac{O_{\sigma}(\tau L)
				+
				o_{\sigma, \e, \beta, \eta_{\sigma}(\tau), M, N}(L)}{A_{\gamma, \alpha}(Lm_*,L,p,\sigma)}
				=
				O_{\sigma}(\tau)
				+
				o_{\sigma, \e, \beta, \eta_{\sigma}(\tau), M, N}(1),
		\end{equation}
		as $L \to \infty$. Next, by \eqref{eq:bdEgamAgam} we have
		\begin{align*}
			\mleft(A_{\gamma, \alpha}(Lm_*,L,p,\sigma) - E_{\gamma}(\widetilde{U}_L)\mright)_+ \mathbbm{1}_{\mathfrak{L}_{\tau}}
			&\leq
			\mleft(A_{\gamma, \alpha}(Lm_*,L,p,\sigma) - E_{\gamma}(\widetilde{U}_L)\mright)
			\mathbbm{1}_{\mathfrak{L}_{\tau}}
			+
			\Delta_L \mathbbm{1}_{\mathfrak{L}_{\tau}}
			\\
			&\qquad
			+
			O_{\sigma}(\tau L),
		\end{align*}
		and thus by Markov's inequality, \eqref{eq:bdLLc}, \eqref{eq:bdDelta}, and \eqref{eq:lowerbdE(U)2}
		\begin{align*}
			&\mathbb{P} 
			\mleft(
			A_{\gamma, \alpha}(Lm_*,L,p,\sigma)
			-
			E_{\gamma}(\widetilde{U}_L)
			>
			\zeta_0 L
			\mright)
			\\
			&\quad
			\leq
			\mathbb{P} 
			\mleft(
			\left\{
			\left(
			A_{\gamma, \alpha}(Lm_*,L,p,\sigma)
			-
			E_{\gamma}(\widetilde{U}_L)
			\right)_+
			>
			\zeta_0 L
			\right\}
			\cap
			\mathfrak{L}_{\tau}
			\mright)
			+
			\mathbb{P}(\mathfrak{L}_{\tau}^\mathsf{c})
			\\
			&\quad\leq
			\frac{1}{\zeta_0 L} \E{\left(
				A_{\gamma, \alpha}(Lm_*,L,p,\sigma)
				-
				E_{\gamma}(\widetilde{U}_L)
				\right)_+ \mathbbm{1}_{\mathfrak{L}_{\tau}}} 
				+ O_{\sigma}(\tau)
				+
				o_{\sigma, \e, \beta, \eta_{\sigma}(\tau), M, N}(1)
			\\
			&\quad\leq
			\frac{1}{\zeta_0 L} \E{\left(A_{\gamma, \alpha}(Lm_*,L,p,\sigma)
				-
				E_{\gamma}(\widetilde{U}_L)
				\right) \mathbbm{1}_{\mathfrak{L}_{\tau}}}
			+
			\frac{1}{\zeta_0 L} \E{\Delta_L \mathbbm{1}_{\mathfrak{L}_{\tau}}} 
			\\
			&\qquad
			+
			O_{\sigma}\mleft(\frac{\tau}{\zeta_0}\mright)
			+
			o_{\sigma, \e, \beta, \eta_{\sigma}(\tau), M, N}(1)
			\\
			&\quad=
			O_{\sigma}\mleft(\frac{\tau}{\zeta_0}\mright)
			+
			o_{\sigma, \e, \beta, \eta_{\sigma}(\tau), M, N, \zeta_0}(1),
		\end{align*}
		as $L \to \infty$, where we used that $\eps \leq \tau$. This proves \eqref{eq:E(U)closeA}.
		
		To prove \eqref{eq:M(U)close1}, we define for $0 < \zeta_0 < m(\sigma)$
		\[
			\mathfrak{D}_{\zeta_0} 
			\coloneqq
			\left\{
			Lm_*
			-
			M(\widetilde{U}_L(1))
			>
			\zeta_0 L
			\right\}.
		\]
		Next, we use \eqref{AA0} and the fact that, by \eqref{Arescale}, $H_{\gamma}(m)$ is negative for small positive $m$ and then becomes positive and strictly increasing after its positive zero $x_{0}(\sigma;\gamma)$ together with the fact that after possibly decreasing $m(\sigma)$ and $\eps_0(\sigma, \tau)$ we have $m_* - m(\sigma) > x_{0}(\sigma;\gamma)$. Combining this with \eqref{eq:lowerbdDiffA}, we obtain on $\mathfrak{D}_{\zeta_0}$
		\begin{align*}
			&A_{\gamma, \alpha}(Lm_*,L,p,\sigma)
			-
			E_{\gamma}(\widetilde{U}_L)
			\\
			&\quad\geq
			A_{\gamma, \alpha}(Lm_*,L,p,\sigma)
			-
			A_{\gamma, \alpha}(M(\widetilde{U}_L(1)),L,p,\sigma)_+
			\\
			&\quad\geq
			A_{\gamma, \alpha}(Lm_*,L,p,\sigma)
			-
			A_{\gamma, \alpha}(Lm_* - \zeta_0 L,L,p,\sigma)
			\\
			&\quad\geq
			c_{\sigma}\zeta_0L,
		\end{align*}
		and so, by \eqref{eq:E(U)closeA}, we obtain that
		\begin{align*}
			\mathbb{P}(\mathfrak{D}_{\zeta_0})
			&\leq 
			\mathbb{P} 
			\mleft(
			A_{\gamma, \alpha}(Lm_*,L,p,\sigma)
			-
			E_{\gamma}(\widetilde{U}_L)
			>
			\frac{c_{\sigma}}{2}\zeta_0 L
			\mright)
			\\
			&=
			O_{\sigma}\mleft(\frac{\tau}{\zeta_0}\mright)
			+
			o_{\sigma, \e, \beta, \eta_{\sigma}(\tau), M, N, \zeta_0}(1),
		\end{align*}
		as $L \to \infty$. This shows \eqref{eq:M(U)close1}.
		
		Finally, we prove \eqref{eq:M(U)close2}. Let
		\[
			\mathfrak{F}_{\tau}
			\coloneqq 
			\left\{
			M(\widetilde{U}_L(1))
			>
			Lm_*
			+
			2 \tau L
			\right\}
		\]
		and write
		\begin{equation}\label{eq:decProbFtau}
			\mathbb{P}(\mathfrak{F}_{\tau})
			\leq
			\mathbb{P}(\mathfrak{F}_{\tau} \cap \mathfrak{L}_{\tau})
			+
			\mathbb{P}(\mathfrak{L}_{\tau}^{\mathsf{c}}).
		\end{equation}
		On $\mathfrak{L}_{\tau}$, using \eqref{UL2bd} and \eqref{eq:boundLbar} with Young's inequality, and using that $\mathfrak{L}_{\tau} \subseteq \mathfrak{B}_{\tau}^{\mathsf{c}}$, we have
		\begin{align*}
			M(\widetilde{U}_L(1))
			&\leq
			\Lambda_L
			\\
			&\leq
			KL - M(X_L + W_{L,\overline{\delta}_*}(1))
			+
			\eps^{-1} \smallnorm{W_{L, \overline{\delta}_{*}^{1/2}} (1) - W_{L, \overline{\delta}_{*}}(1)}_{L^2}^2
			\\
			&\qquad
			+
			O(\eps L)
			+
			o_{\sigma,  \eps, \beta, M, N}(L)
			\\
			&\leq
			KL - \frac{L}{\sqrt{\widetilde{\alpha}}} + \tau L
			+
			\eps^{-1} \smallnorm{W_{L, \overline{\delta}_{*}^{1/2}} (1) - W_{L, \overline{\delta}_{*}}(1)}_{L^2}^2
			+
			O(\eps L)
			+
			o_{\sigma,  \eps, \beta, M, N}(L),
		\end{align*}
		as $L \to \infty$, where the $CM \overline{\delta}_{*}^{1/4}L$ contribution from \eqref{UL2bd} is absorbed into $O(\eps L)$ by the choice of $\delta_*$ and \eqref{dlbd}. Hence, on $\mathfrak{F}_\tau \cap \mathfrak{L}_\tau$, we have
		\begin{align*}
			KL - \frac{L}{\sqrt{\widetilde{\alpha}}}
			+
			2 \tau L
			&\leq
			M(\widetilde{U}_L(1))
			\\
			&\leq
			KL - \frac{L}{\sqrt{\widetilde{\alpha}}} + \tau L
			+
			\eps^{-1} \smallnorm{W_{L, \overline{\delta}_{*}^{1/2}} (1) - W_{L, \overline{\delta}_{*}}(1)}_{L^2}^2
			\\
			&\qquad+
			O(\eps L)
			+
			o_{\sigma,  \eps, \beta, M, N}(L),
		\end{align*}
		and thus, recalling \eqref{dlbd}, there exists $C > 0$ such that for $L \geq L_0(\sigma, \eps, \beta, M, N)$, 
		\[
			(\tau - C \eps)L \leq \eps^{-1} \smallnorm{W_{L, \overline{\delta}_{*}^{1/2}} (1) - W_{L, \overline{\delta}_{*}}(1)}_{L^2}^2.
		\]
		Hence, using Markov's inequality and that $\mathfrak{F}_{\tau} \cap \mathfrak{L}_{\tau} \subseteq D_L \cap E_{L,M}$, we obtain
		\begin{align}\label{eq:bdProbFtau}
			\mathbb{P}(\mathfrak{F}_{\tau} \cap \mathfrak{L}_{\tau})
			&=
			\mathbb{P}\Big(\mathfrak{F}_{\tau} \cap \mathfrak{L}_{\tau} \cap \{ (\tau - C\eps)L \leq \eps^{-1} \smallnorm{W_{L, \overline{\delta}_{*}^{1/2}} (1) - W_{L, \overline{\delta}_{*}}(1)}_{L^2}^2 \} \Big)
			\nonumber
			\\
			&\leq
			\frac{1}{(\tau - C\eps)L}
			\mathbb{E} \mleft[ \eps^{-1} \smallnorm{W_{L, \overline{\delta}_{*}^{1/2}} (1) - W_{L, \overline{\delta}_{*}}(1)}_{L^2}^2\mathbbm{1}_{D_L \cap E_{L,M}} \mright].
		\end{align}
		By \eqref{WWbdfinal}, and by the possibly increased choice of $N(M,\sigma,\eps,\tau)$ we have
		\begin{equation}\label{eq:bdProbFtau2}
			\eqref{eq:bdProbFtau}
			=
			O\mleft( \frac{\e}{\tau - C\eps}\mright)
			+
			o_{\sigma,\varepsilon,\beta,M,N}\mleft(\frac{1}{\tau - C\eps}\mright),
		\end{equation}
		as $L\to \infty$. Decreasing $\e_0(\sigma, \tau)$ once more, we may assume that $C \eps_0 \leq \tau^2$, and hence
		\begin{equation}\label{eq:Oepstau}
			O\mleft( \frac{\e}{\tau - C\eps}\mright) 
			+
			o_{\sigma,\varepsilon,\beta,M,N}\mleft(\frac{1}{\tau - C\eps}\mright)
			=
			O(\tau)
			+
			o_{\sigma,\varepsilon,\beta,M,N}(1),
		\end{equation}
		as $L \to \infty$. Combining \eqref{eq:decProbFtau} with \eqref{eq:bdProbFtau}, \eqref{eq:bdProbFtau2}, \eqref{eq:Oepstau}, and \eqref{eq:bdLLc}, we conclude that
		\[
			\mathbb{P}(\mathfrak{F}_{\tau})
			=
			O_{\sigma}(\tau)
			+
			o_{\sigma, \e, \beta, \eta_{\sigma}(\tau), M, N}(1),
		\]
		as $L \to \infty$. This completes the proof.
	\end{proof}
	We next construct an $H^1(\R)$-valued random variable from $\widetilde{U}_L(1)$ for integer $L$, to which we can apply the deterministic stability lemma, see \Cref{lem:stabE}. By \Cref{prop:energyU} and \eqref{eq:lowerbdA} we have for $\zeta_0 \in (0, m(\sigma))$ on $\Sigma_{L, \eps, \tau, \zeta_0}$,
	\[
		E_{\gamma}(\widetilde{U}_L)
		\geq
		A_{\gamma, \alpha}(Lm_*,L,p,\sigma)
		- \zeta_0L
		\geq
		(c_{\sigma} - \zeta_0) L.
	\]
	After possibly decreasing $m(\sigma)$, we may assume that $m(\sigma) \leq c_\sigma/2$. Hence, after decreasing and relabelling $c_\sigma$,
	\[
		E_{\gamma}(\widetilde{U}_L) = \frac{\sigma}{pL^{\frac{p}{2}-1}} \smallnorm{\widetilde{U}_L(1)}_{L^p(L\T)}^p
		-
		\frac{1-\e}{2} \smallnorm{\widetilde{U}_L(1)}_{H^1_{\alpha}(L\T)}^2
		\geq
		c_{\sigma} L
		\geq 0.
	\]
	Hence, by \eqref{GNSMZ} and \Cref{prop:energyU} we have on $\Sigma_{L, \eps, \tau, \zeta_0}$
	\begin{align*}
		\frac{1-\e}{2} \smallnorm{\widetilde{U}_L(1)}_{H^1_{\alpha}(L\T)}^2
		&\leq
		\frac{\sigma}{pL^{\frac{p}{2}-1}} \smallnorm{\widetilde{U}_L(1)}_{L^p(L\T)}^p
		\nonumber
		\\
		&\leq
		\frac{C_{\mathrm{GNS}}\sigma}{pL^{\frac{p}{2}-1}} \smallnorm{\widetilde{U}_L(1)}_{L^2(L\T)}^{\frac{p+2}{2}}\smallnorm{\partial_x \widetilde{U}_L(1)}_{L^2(L\T)}^{\frac{p-2}{2}}
		\nonumber
		\\
		&\leq
		C \sigma L^{\frac{6-p}{4}} 
		\smallnorm{\widetilde{U}_L(1)}_{H^1_{\alpha}(L\T)}^{\frac{p-2}{2}}.
	\end{align*}
	Let $x = \smallnorm{\widetilde{U}_L(1)}_{H^1_{\alpha}(L\T)}^2$. Then, the previous computations show that for $0 < \eps < \frac{1}{2}$
	\[
	x \leq C_{\sigma} L^{ \frac{6-p}{4}} x^{\frac{p-2}{4}}
	\]
	and hence
	\begin{equation}\label{eq:H1growth}
		\smallnorm{\widetilde{U}_L(1)}_{H^1_{\alpha}(L\T)}^2
		=
		x
		\leq 
		C_{\sigma}L.
	\end{equation}
	Next, we extend $\widetilde{U}_L(1)$ to a random function $\mathcal{U}_L \colon \R \to \CC$ in the following way. For a function $u \colon L \T \to \CC$ and $a \in L\T$ let
	\[
		(\tau_a u)(x) \coloneqq u(x-a),
	\]
	where $x-a \in L\T$. Define the two boundary strips
	\[
		B_{-} \coloneqq [-L/2, - L/2 + 1] \subseteq L\T \quad \text{and} \quad B_{+} \coloneqq [L/2 - 1, L/2] \subseteq L\T.
	\]
	Next, for $i \in \{0,1,\ldots,L-1\}$, define the measurable random variable
	\[
		g(i) \coloneqq \smallnorm{\widetilde{U}_L(1)}_{H^1_{\alpha}(J_i)}^2
	\]
	with $J_i \coloneqq [-L/2 + i - 1, - L/2 + i + 1] \subseteq L\T$. Since the intervals $J_i$, $i = 0, \ldots, L-1$ cover $L\T$ with multiplicity $2$, we obtain
	\[
		\sum_{i=0}^{L-1} g(i) 
		=
		\sum_{i=0}^{L-1} \smallnorm{\widetilde{U}_L(1)}_{H^1_{\alpha}(J_i)}^2
		=
		2
		\smallnorm{\widetilde{U}_L(1)}_{H^1_{\alpha}(L\T)}^2.
	\]
	Hence, we have by \eqref{eq:H1growth} on $\Sigma_{L, \eps, \tau, \zeta_0}$
	\begin{equation}\label{eq:bdming}
		\min_{0 \leq i \leq L-1} g(i) \leq \frac{2}{L} \smallnorm{\widetilde{U}_L(1)}_{H^1_{\alpha}(L\T)}^2
		\leq
		C_{\sigma}.
	\end{equation}
	Let
	\begin{equation}\label{eq:i*}
		i^* \coloneqq \min\{ i \in \{0, \ldots, L-1\} : g(i) =  \min_{0 \leq j \leq L-1} g(j)  \}.
	\end{equation}
	This is again a measurable random variable and hence
	\begin{equation}\label{eq:uL}
			u_L \coloneqq \tau_{- i^*} \widetilde{U}_L(1)
	\end{equation}
	is also a measurable $H^1(L\T)$-valued random variable. Now, let $\chi_L \in C_c^\infty(\R)$ be a smooth cutoff supported on $[-L/2,L/2]$, $0 \leq \chi_L \leq 1$, $\chi_L \equiv 1$ on $[-L/2 +1 , L/2 -1]$, and $|\chi_L'| \leq 2$.
	Then, define the $H^1(\R)$-valued random variable
	\begin{equation}\label{eq:mathcalU}
		\mathcal{U}_L(x) \coloneqq \chi_L(x)  u_L(x) \qquad \text{for } x \in \R,
	\end{equation}
	where we identified $u_L$ with its periodic representative on $L\T$.
	Then, we have by \eqref{eq:bdming} on $\Sigma_{L, \eps, \tau, \zeta_0}$
	\begin{align}\label{eq:diffMass}
		\abs{\int_{\R} \normalabs{\mathcal{U}_L(x)}^2 \, \de x - \int_{L\T} \normalabs{\widetilde{U}_L(1)(x)}^2 \, \de x}
		&=
		\int_{B_- \cup B_+} (1- \chi_L(x)^2)\normalabs{u_L(x)}^2 \, \de x
		\nonumber
		\\
		&\leq
		\int_{B_- \cup B_+} \normalabs{u_L(x)}^2 \, \de x
		\nonumber
		\\
		&\leq
		\frac{1}{\alpha} g(i^*)
		\nonumber
		\\
		&\leq
		C_{\sigma}.
	\end{align}
	Next, since $\chi_L$ is smooth, we have by the weak product rule
	\[
		\partial_x \mathcal{U}_L = (\partial_x\chi_L) u_L + \chi_L (\partial_x u_L).
	\]
	Furthermore,
	\[
		\normalabs{(\partial_x\chi_L) u_L + \chi_L (\partial_x u_L)}^2
		=
		(\partial_x\chi_L)^2 \normalabs{u_L}^2 + \chi_L^2 \normalabs{\partial_x u_L}^2 + 2 \chi_L (\partial_x\chi_L) \Re(u_L \overline{\partial_x u_L}).
	\]
	Hence, using that $\abs{\chi_L} \leq 1 $, $\abs{\chi_L'} \leq 2$ , and \eqref{eq:bdming} we obtain on $\Sigma_{L, \eps, \tau, \zeta_0}$
	\begin{align}\label{eq:diffH1}
		&\abs{\int_{\R} \normalabs{\partial_x \mathcal{U}_L(x)}^2 \, \de x - \int_{L\T} \normalabs{\partial_x \widetilde{U}_L(1)(x)}^2 \, \de x}
		\nonumber
		\\
		&\leq
		\int_{B_- \cup B_+} \!\!\! (1- \chi_L^2) \normalabs{\partial_x u_L}^2 \, \de x
		+
		\int_{B_- \cup B_+} \!\!\! (\partial_x \chi_L)^2 \normalabs{u_L}^2 \, \de x
		+
		2 \int_{B_- \cup B_+} \!\!\! \abs{\chi_L \partial_x\chi_L} \abs{u_L} \abs{\partial_x u_L}  \, \de x
		\nonumber 
		\\
		&\leq
		3\int_{B_- \cup B_+} \normalabs{\partial_x u_L}^2 \, \de x
		+
		6
		\int_{B_- \cup B_+} \normalabs{u_L}^2 \, \de x
		\nonumber
		\\
		&\leq
		C g(i^*)
		\nonumber
		\\
		&\leq
		C_{\sigma}.
	\end{align}
	Finally, by \Cref{lem:SobMor} and \eqref{eq:bdming}, we have on $\Sigma_{L, \eps, \tau, \zeta_0}$
	\begin{align}\label{eq:diffLp}
		\abs{\int_{\R} \normalabs{\mathcal{U}_L(x)}^p \, \de x - \int_{L\T} \normalabs{\widetilde{U}_L(1)(x)}^p \, \de x}
		&=
		\int_{B_- \cup B_+} (1- \chi_L(x)^p)\normalabs{u_L(x)}^p \, \de x
		\nonumber
		\\
		&\leq
		\int_{B_- \cup B_+} \normalabs{u_L(x)}^p \, \de x
		\nonumber
		\\
		&\leq
		C \smallnorm{u_L}_{H^1_{\alpha}(B_- \cup B_+)}^p
		\nonumber
		\\
		&=
		C g(i^*)^{\frac{p}{2}}
		\nonumber
		\\
		&\leq
		C_{\sigma}.
	\end{align}
	\begin{corollary}\label{cor:stabU}
		Under the same assumptions as in \Cref{prop:energyU}, after possibly shrinking $m(\sigma)$ and $\tau_0(\sigma)$, for all $\zeta_0 \in (0, m(\sigma))$ there exists an event $\Sigma_{L, \eps, \tau, \zeta_0}$ such that
		\begin{equation}\label{eq:measSigma}
			\mathbb{P}(\Sigma_{L, \eps, \tau, \zeta_0}^{\mathsf{c}}) 
			=
			O_{\sigma}\mleft(\frac{\tau}{\zeta_0}\mright)
			+
			o_{\sigma, \e, \beta, \eta_{\sigma}(\tau), M, N, \zeta_0}(1),
		\end{equation}
		as $L \to \infty$, and there exist $L_0 = L_0(\sigma,\e,\tau, \zeta_0)>0$ and random variables $x_L \in (-L/2,L/2)$ and $\theta_L \in [0,2\pi)$, such that for $L \in \N$ with $L \geq L_0$ on $\Sigma_{L, \eps, \tau, \zeta_0}$ 
		\begin{equation}\label{eq:UapproxQ}
			\smallnorm{\mathcal{U}_L - \mathcal{Q}_L}_{H^1(\R)}^2 < e(\zeta_0 + \tau) L,
		\end{equation}
		where $\mathcal{Q}_L(x) = e^{i \theta_L} \widetilde{Q}_{L}(x-x_L)$. Here $\widetilde{Q}_L$ denotes the soliton defined in \eqref{def:Q_L}, where the parameter denoted by $N$ in \eqref{def:Q_L} is set equal to $K-1/\sqrt{\widetilde{\alpha}}$, and $e = e_\sigma$ with $e(a) \to 0$ as $a \to 0$.
	\end{corollary}
	\begin{proof}
		Let $\Sigma_{L,\eps, \tau, \zeta_0}$ be as in \Cref{prop:energyU}. Then, by \Cref{prop:energyU} and \eqref{eq:diffMass}, \eqref{eq:diffH1}, and \eqref{eq:diffLp}, we have on $\Sigma_{L,\eps, \tau, \zeta_0}$
		\begin{align}
			A_{\gamma, \alpha}\bigg(KL - \frac{L}{\sqrt{\widetilde{\alpha}}},L,p,\sigma\bigg)
			-
			E_{\gamma}(\mathcal{U}_L)
			&\leq
			\zeta_0 L + C_{\sigma}, \label{eq:energyClose}
			\\
			\abs{KL - \frac{L}{\sqrt{\widetilde{\alpha}}} - M(\mathcal{U}_L)}
			&\leq
			(\zeta_0 + 2 \tau)L + C_{\sigma}. \label{eq:massClose}
		\end{align}
		For $u \in H^1(\R)$, define the distance to the orbit of the ground state soliton
		\[
			D_L(u) \coloneqq \inf_{x \in \R, \theta \in [0,2\pi)} \smallnorm{u - e^{i \theta} Q_{\gamma,L}(\cdot-x)}_{H^1(\R)}^2,
		\]
		where $Q_{\gamma,L}$ denotes the soliton from \Cref{lem:stabE} with mass $L\mleft(K - \frac{1}{\sqrt{\widetilde{\alpha}}}\mright)$.
		Then, by \eqref{eq:energyClose}, \eqref{eq:massClose}, and \Cref{lem:stabE}, after possibly shrinking $\tau_0(\sigma)$ and $m(\sigma)$, we obtain for all sufficiently large $L \geq L_0(\sigma,\e,\tau, \zeta_0)$ that
		\begin{equation}\label{eq:distSol}
			D_L(\mathcal{U}_L) < e(\zeta_0 + \tau)L,
		\end{equation}
		where we used an abuse of notation by absorbing all constants into the function $e$. Next, we let 
		\[
			B \coloneqq \Q \cap [0,2\pi).
		\]
		Then, $\Q \times B$ is countable and dense in $\R \times [0,2\pi)$. We fix any enumeration 
		\[
			\Q \times B = \{(x_n, \theta_n)\}_{n \in \N},
		\]
		and define for $u \in H^1(\R)$ and $n \in \N$
		\[
			F_n(u) \coloneqq \mediumnorm{u - e^{i \theta_n} Q_{\gamma,L}(\cdot-x_n)}_{H^1(\R)}^2.
		\]
		Since for fixed $u \in H^1(\R)$ the map
		\[
			(x, \theta) \mapsto  \smallnorm{u - e^{i \theta} Q_{\gamma,L}(\cdot-x)}_{H^1(\R)}^2 
		\]
		is continuous on $\R\times [0,2\pi)$, we obtain
		\[
			D_L(u) 
			=
			\inf_{x \in \R, \theta \in [0,2\pi)} \smallnorm{u - e^{i \theta} Q_{\gamma,L}(\cdot-x)}_{H^1(\R)}^2
			=
			\inf_{n \in \N} F_n(u).
		\]
		Next, for $u \in H^1(\R)$ define
		\[
			m_L(u) \coloneqq \min \{n \in \N : F_n(u) \leq D_L(u) + L^{-1} \},
		\]
		and define
		\[
			x_L 
			\coloneqq 
			\begin{cases}
				x_{m_L(\mathcal{U}_L)} & \text{on}\ \Sigma_{L, \eps, \tau, \zeta_0}, \\
				0 & \text{on}\ \Sigma_{L, \eps, \tau, \zeta_0}^{\mathsf{c}},
			\end{cases} \qquad
			\theta_L 
			\coloneqq 
			\begin{cases}
				\theta_{m_L(\mathcal{U}_L)} & \text{on}\ \Sigma_{L, \eps, \tau, \zeta_0}, \\
				0 & \text{on}\ \Sigma_{L, \eps, \tau, \zeta_0}^{\mathsf{c}}.
			\end{cases}
		\]
		Since each $F_n$ is continuous, $D_L$ is Borel measurable. Moreover, since
		\[
			\{
				m_L(u) = n
			\}
			=
			\{
				F_n(u) \leq D_L(u) + L^{-1}
			\}
			\cap
			\bigcap_{j<n} \{ F_j(u) > D_L(u) + L^{-1} \},
		\]
		$m_L$ is Borel measurable, and therefore $x_L$ and $\theta_L$ are measurable.
		By \eqref{eq:distSol} we have on $\Sigma_{L, \eps, \tau, \zeta_0}$
		\begin{equation}\label{eq:distSol2}
			\mediumnorm{\mathcal{U}_L - e^{i \theta_L} Q_{\gamma,L}(\cdot-x_L)}_{H^1(\R)}^2
			\leq D_L(\mathcal{U}_L) + L^{-1}
			< e(\zeta_0 + \tau)L + L^{-1}.
		\end{equation}
		Furthermore, letting 
		\[
			T_a u(x) \coloneqq a^{\frac{1}{2}}u(ax),
		\]
		for $a>0$, we obtain by \Cref{prop:GroundStateApprox} and \Cref{cor:Q} that
		\[
			Q_{\gamma,L} = T_{a_\gamma} \widetilde{Q}_L = L^{\frac{1}{2}} T_{a_\gamma} g,
		\]
		where
		\[
			a_\gamma = (2\gamma)^{-\frac{2}{6-p}} \qquad \text{and} \qquad g = (\sigma m_*^2)^{\frac{1}{6-p}} Q_p\mleft( (\sigma m_*^{\frac{p}{2}-1})^{\frac{2}{6-p}} x\mright) \quad \text{with } m_* = K - \frac{1}{\sqrt{\widetilde{\alpha}}}.
		\]
		Since $g$ is smooth and exponentially decaying, the map
		\[
			a \mapsto T_a g
		\]
		is $C^1$ as a map from $[1,2^{2/(6-p)}]$ into $H^1(\R)$. Hence, for $0 < \eps < 1/2$ and $\gamma = \frac{1-\eps}{2}$, the mean value theorem yields
		\[
			\smallnorm{T_{a_\gamma} g - g}_{H^1(\R)} \leq C |a_\gamma - 1| = C \abs{(1-\eps)^{-\frac{2}{6-p}} - 1},
		\]
		where the constant $C$ depends on $g$ and hence on $\sigma$. Hence,
		\begin{equation}\label{eq:diffQ_gamma}
			\smallnorm{Q_{\gamma,L} -  \widetilde{Q}_{L}}_{H^1(\R)}
			=
			L^{\frac{1}{2}}
			\smallnorm{T_{a_\gamma} g - g}_{H^1(\R)}
			\leq
			C L^{\frac{1}{2}} \abs{(1-\eps)^{-\frac{2}{6-p}} - 1}
			\leq
			CL^{\frac{1}{2}} \varepsilon.
		\end{equation}
		Combining \eqref{eq:distSol2} with \eqref{eq:diffQ_gamma}, we obtain
		\begin{align}\label{eq:distSol3}
			\mediumnorm{\mathcal{U}_L - e^{i \theta_L} \widetilde{Q}_{L}(\cdot-x_L)}_{H^1(\R)}^2
			&\leq  
			2\mediumnorm{\mathcal{U}_L - e^{i \theta_L} Q_{\gamma,L}(\cdot-x_L)}_{H^1(\R)}^2
			+
			2\mediumnorm{Q_{\gamma,L} - \widetilde{Q}_{L}}_{H^1(\R)}^2
			\nonumber
			\\
			&< 
			2e(\zeta_0 + \tau)L 
			+ 
			CL \varepsilon^2 
			+
			2L^{-1}
			\nonumber
			\\
			&
			\leq
			e(\zeta_0 + \tau)L
			+
			2L^{-1},
		\end{align}
		where in the last step we used the choice $\e_0 \leq \tau^2$ and absorbed constants into $e(\zeta_0 + \tau)$ by abuse of notation. Increasing $L_0$ if necessary, depending on $\zeta_0$ and $\tau$, we may assume that $2L^{-1} \leq e(\zeta_0 + \tau)L$ for all $L \geq L_0$. Absorbing again a factor $2$ in $e(\zeta_0 + \tau)$ by abuse of notation, we obtain \eqref{eq:UapproxQ}.
		
		To show that $x_L \in (-L/2, L/2)$, we first note that by the construction \eqref{eq:mathcalU}, $\mathcal{U}_L$ is supported on $[-L/2,L/2]$. Hence,
		\begin{equation}\label{eq:xLinTL1}
			\mediumnorm{\mathcal{U}_L - e^{i \theta_L} \widetilde{Q}_{L}(\cdot-x_L)}_{H^1(\R)}^2
			\geq
			\int_{\R \setminus [-L/2,L/2]} |\widetilde{Q}_L(y - x_L)|^2 \, \de y.
		\end{equation}
		For sake of contradiction, we assume now that $x_L \geq L/2$. Then, by \eqref{eq:xLinTL1} we have
		\begin{equation}\label{eq:xLinTL2}
			\mediumnorm{\mathcal{U}_L - e^{i \theta_L} \widetilde{Q}_{L}(\cdot-x_L)}_{H^1(\R)}^2
			\geq
			\int_{L/2}^\infty |\widetilde{Q}_L(y - x_L)|^2 \, \de y
			\geq
			\int_{0}^\infty |\widetilde{Q}_L(x)|^2 \, \de x.
		\end{equation}
		Similarly, if $x_L \leq - L/2$, we obtain
		\begin{equation}\label{eq:xLinTL3}
			\mediumnorm{\mathcal{U}_L - e^{i \theta_L} \widetilde{Q}_{L}(\cdot-x_L)}_{H^1(\R)}^2
			\geq
			\int_{-\infty}^{-L/2} |\widetilde{Q}_L(y - x_L)|^2 \, \de y
			\geq
			\int_{-\infty}^0 |\widetilde{Q}_L(x)|^2 \, \de x.
		\end{equation}
		Since $\widetilde{Q}_L$ is even, we obtain 
		\[
			\int_{0}^\infty |\widetilde{Q}_L(x)|^2 \, \de x
			=
			\int_{-\infty}^0 |\widetilde{Q}_L(x)|^2 \, \de x
			=
			\frac{1}{2} \mediumnorm{\widetilde{Q}_L}_{L^2(\R)}^2
			=
			\frac{1}{2} \left(K - \frac{1}{\sqrt{\widetilde{\alpha}}}\right)L.
		\]
		Hence, whenever $x_L \notin (-L/2,L/2)$, we obtain
		\[
			\frac{1}{2} \left(K - \frac{1}{\sqrt{\widetilde{\alpha}}}\right)L
			\leq
			e(\zeta_0 + \tau) L.
		\]
		Thus, for sufficiently small $\zeta_0(\sigma)$ and $\tau(\sigma)$, we obtain a contradiction, implying that $x_L \in (-L/2,L/2)$. After possibly shrinking $m(\sigma)$ and $\tau_0(\sigma)$ from \Cref{prop:Wsmall}, this concludes the proof.
	\end{proof}
	\begin{lemma}\label{lem:compareSolitons}
		Let $\sigma > \sigma_0$. Let $Q_L$ be the soliton constructed in \Cref{SEC:lower}, and let $\widetilde{Q}_L$ be the soliton from \Cref{cor:stabU}. Then
		\[
			\mediumnorm{Q_L - \widetilde{Q}_L}_{H^1(L\T)}^2 \leq \mediumnorm{Q_L - \widetilde{Q}_L}_{H^1(\R)}^2 = o_{\sigma}(L),
		\]
		as $L \to \infty$.
	\end{lemma}
	\begin{proof}
		Let
		\[
			n_L \coloneqq \frac{N_L}{L}, \qquad m_* \coloneqq K - \frac{1}{\sqrt{\widetilde{\alpha}}},
		\]
		where $N_L$ was defined in \eqref{def:N_L}, and for $m>0$ let
		\[
			q_m(x) \coloneqq (\sigma m^2)^{\frac{1}{6-p}} Q_p\mleft( (\sigma m^{\frac{p}{2}-1})^{\frac{2}{6-p}} x\mright).
		\]
		By \Cref{prop:GroundStateApprox}, we have
		\[
			Q_L = L^{\frac{1}{2}} q_{n_L} \qquad \text{and} \qquad \widetilde{Q}_L = L^{\frac{1}{2}} q_{m_*}.
		\]
		Moreover, by \eqref{def:N_L} and \Cref{lem:MassGauss}, $n_L \to m_*$ as $L \to \infty$. Since
		\[
			m \mapsto q_m
		\]
		is continuous as a map from $(0,\infty) \to H^1(\R)$, we conclude that
		\[
			\mediumnorm{Q_L - \widetilde{Q}_L}_{H^1(L\T)}^2 \leq \mediumnorm{Q_L - \widetilde{Q}_L}_{H^1(\R)}^2 
			=
			L \norm{q_{n_L} - q_{m_*}}_{H^1(\R)}^2 
			= o_{\sigma}(L),
		\]
		as $L \to \infty$. This concludes the proof.
	\end{proof}
	\newpage

	\section{Convergence of the measure}
	\label{SEC:MeasureConvergence}
	
	In this section we prove \Cref{thm:conv}. Recall the measures for $\widetilde{\alpha} \geq \alpha$ 
	\begin{align*}
		\de \rho_{L,\sigma,\alpha}(u) 
		&= 
		Z_{L,\sigma,\alpha}^{-1} \exp(\frac{\sigma}{pL^{\frac{p}{2}-1}}\int_{L\T} |u|^p \, \de x) 
		\mathbbm{1}_{\{M(u) \leq KL\}}
		\, \de \mu_L^{\alpha}(u) 
		\\
		&=
		Z_{L,\sigma,\alpha,\widetilde{\alpha}}^{-1} \exp(\frac{\sigma}{pL^{\frac{p}{2}-1}}\int_{L\T} |u|^p \, \de x + \frac{\widetilde{\alpha} - \alpha}{2} \int_{ L\T } |u|^2 \, \de x) 
		\mathbbm{1}_{\{M(u) \leq KL\}}
		\, \de \mu_L^{\widetilde{\alpha}}(u) 
	\end{align*}
	and
	\begin{align*}
		&\de \widetilde{\rho}_{L,\sigma,\alpha, \widetilde{\alpha}}(u)
		\\
		&\quad= \widetilde{Z}_{L,\sigma,\alpha,\widetilde{\alpha}}^{-1} \exp(\left(\frac{\sigma}{pL^{\frac{p}{2}-1}}\int_{L\T} |u|^p \, \de x + \frac{\widetilde{\alpha} - \alpha}{2} \int_{ L\T } |u|^2 \, \de x\right) \mathbbm{1}_{\{M(u) \leq KL\}}) \, \de \mu_L^{\widetilde{\alpha}}(u).
	\end{align*}
	Throughout the section, dependencies on the fixed parameters $K, \widetilde{K}, p, \alpha$ are suppressed in $O(\cdot)$, $o(\cdot)$, and any auxiliary thresholds. Whenever a value of $\widetilde{\alpha}$ is fixed in a statement or subsection, dependencies on $\widetilde{\alpha}$ are also suppressed. All other dependencies are indicated explicitly.	
	
	After reducing the convergence of $\rho_{L,\sigma,\alpha}$ to the convergence of $\widetilde{\rho}_{L,\sigma,\alpha, \widetilde{\alpha}}$ in \Cref{subsec:reduction}, we are going to treat the supercritical regime $\sigma > \sigma_0$ in \Cref{subsec:supercritical} first, since it contains most of the arguments needed for the subcritical regime $\sigma < \sigma_0$, which in turn is treated in \Cref{subsec:subcritical}.
	
	\subsection{Little H\"older spaces and comparison of $\widetilde{\rho}_{L,\sigma,\alpha, \widetilde{\alpha}}$ and $\rho_{L,\sigma,\alpha}$}\label{subsec:reduction}
	We first define the periodic extension map
	\begin{equation}\label{eq:defiota}
		\iota_L \colon C^{h}(L\T) \to C_{\loc}^{h}(\R), \qquad (\iota_L u)(x) \coloneqq u(x),
	\end{equation}
	where we view $x$ on the right hand side as an element of $L\T$. We denote by $\rho_{L,\sigma,\alpha}^{\R}$, $\widetilde{\rho}_{L,\sigma,\alpha, \widetilde{\alpha}}^{\R}$, and $\mu_L^{\widetilde{\alpha},\R}$ their pushforwards $(\iota_L)_{\#} \rho_{L,\sigma,\alpha}$, $(\iota_L)_{\#} \widetilde{\rho}_{L,\sigma,\alpha, \widetilde{\alpha}}$, and $(\iota_L)_{\#} \mu_L^{\widetilde{\alpha}}$ on $C_{\loc}^{h}(\R)$.
	\begin{lemma}\label{lem:tildeZtoZ}
		Let $0 \leq h < 1/2$, $\widetilde{\alpha} \geq \alpha$, and $K > 1/\sqrt{\widetilde{\alpha}}$. Assume that $\widetilde{\rho}_{L,\sigma,\alpha, \widetilde{\alpha}}^{\R}$ converges weakly, as $L \to \infty$, to a probability measure $\nu$ in $C_{\loc}^{h}(\R)$. Then, $\rho_{L,\sigma,\alpha}^{\R}$ converges weakly to $\nu$ in $C_{\loc}^{h}(\R)$.
	\end{lemma}
	\begin{proof}
		Since $K > \frac{1}{\sqrt{\widetilde{\alpha}}}$, we have by \Cref{lem:MassGauss} and \Cref{lem:LargeDeviationEstimate}
		\begin{equation}\label{eq:diffZtilde}
			\widetilde{Z}_{L,\sigma,\alpha,\widetilde{\alpha}} - Z_{L,\sigma,\alpha,\widetilde{\alpha}}
			=
			\mu_L^{\widetilde{\alpha}}( M(u) > KL)
			\leq
			e^{-c_{\alpha, \widetilde{\alpha}, K} L}.
		\end{equation}
		Let $F \colon C_{\loc}^{h}(\R) \to \R$ be bounded and continuous, and let $F_L \coloneqq F \circ \iota_L \colon C^{h}(L \T) \to \R$. Then,
		\begin{equation}\label{eq:diffZtilde2}
			\mathbb{E}_{\rho_{L,\sigma,\alpha}}[F_L(u)] = \frac{\widetilde{Z}_{L,\sigma,\alpha,\widetilde{\alpha}}}{Z_{L,\sigma,\alpha,\widetilde{\alpha}}} \mathbb{E}_{\widetilde{\rho}_{L,\sigma,\alpha, \widetilde{\alpha}}}[F_L(u)] 
			- 
			\frac{1}{Z_{L,\sigma,\alpha,\widetilde{\alpha}}}
			\mathbb{E}_{\mu_L^{\widetilde{\alpha}}}[F_L(u)\mathbbm{1}_{\{M(u) > KL\}}].
		\end{equation}
		Since $\sigma > 0$ and $\widetilde{\alpha} \geq \alpha$, the exponent in the definition of $\widetilde{Z}_{L,\sigma,\alpha,\widetilde{\alpha}}$ is non-negative, and hence $\widetilde{Z}_{L,\sigma,\alpha,\widetilde{\alpha}} \geq 1$. Together with \eqref{eq:diffZtilde}, this implies that for sufficiently large $L$
		\[
			Z_{L,\sigma,\alpha,\widetilde{\alpha}} \geq 1 - e^{-c_{\alpha, \widetilde{\alpha}, K} L} \geq \frac{1}{2}.
			\]
			Thus, using the boundedness of $F$ and \eqref{eq:diffZtilde}, we obtain
			\[
			\abs{\frac{1}{Z_{L,\sigma,\alpha,\widetilde{\alpha}}}
				\mathbb{E}_{\mu_L^{\widetilde{\alpha}}}[F_L(u)\mathbbm{1}_{\{M(u) > KL\}}] 
			}
			\leq
			2 \norm{F}_{\sup} e^{-c_{\alpha, \widetilde{\alpha}, K} L}
			\to
			0,
		\]
		as $L \to \infty$. Furthermore, by \eqref{eq:diffZtilde}
		\[
			\abs{
				\frac{\widetilde{Z}_{L,\sigma,\alpha,\widetilde{\alpha}}}{Z_{L,\sigma,\alpha,\widetilde{\alpha}}}
				-1
			}
			=
			\abs{\frac{\widetilde{Z}_{L,\sigma,\alpha,\widetilde{\alpha}} - Z_{L,\sigma,\alpha,\widetilde{\alpha}}}{Z_{L,\sigma,\alpha,\widetilde{\alpha}}}
			}
			\leq
			2e^{-c_{\alpha, \widetilde{\alpha}, K} L}
			\to 0,
		\]
		as $L \to \infty$. Combining these observations with \eqref{eq:diffZtilde2} yields
		\begin{align*}
			\lim_{L \to \infty} \mathbb{E}_{\rho_{L,\sigma,\alpha}^{\R}}[F(u)] 
			&=
			\lim_{L \to \infty} \mathbb{E}_{\rho_{L,\sigma,\alpha}}[F_L(u)] 
			\\
			&=
			\lim_{L \to \infty} 
			\left\{
			\frac{\widetilde{Z}_{L,\sigma,\alpha,\widetilde{\alpha}}}{Z_{L,\sigma,\alpha,\widetilde{\alpha}}} \mathbb{E}_{\widetilde{\rho}_{L,\sigma,\alpha, \widetilde{\alpha}}}[F_L(u)] 
			- 
			\frac{1}{Z_{L,\sigma,\alpha,\widetilde{\alpha}}}
			\mathbb{E}_{\mu_L^{\widetilde{\alpha}}}[F_L(u)\mathbbm{1}_{\{M(u) > KL\}}]
			\right\}
			\\
			&=
			\lim_{L \to \infty}  \mathbb{E}_{\widetilde{\rho}_{L,\sigma,\alpha, \widetilde{\alpha}}^{\R}}[F(u)] 
			\\
			&=
			\mathbb{E}_{\nu}[F(u)],
		\end{align*}
		which completes the proof.
	\end{proof}
	By \Cref{lem:tildeZtoZ}, it remains to prove the weak convergence of the auxiliary measures $\widetilde{\rho}_{L,\sigma,\alpha, \widetilde{\alpha}}^{\R}$ in $C^{h}_{\loc}(\R)$.
	\Cref{thm:conv} is stated in the usual H\"older spaces $C^h_{\loc}(\R)$, but in the proof we will work in the little H\"older spaces $C^{0,h}$, which are Polish spaces. Here we adapt the notation from Section 1.4 of \cite{FH20}. Since the inclusion $C^{0,h}_{\loc}(\R) \hookrightarrow C^{h}_{\loc}(\R)$ is continuous, weak convergence in $C^{0,h}_{\loc}(\R)$ implies weak convergence in $C^{h}_{\loc}(\R)$.
	
	Let $I \subset \R$ be a compact interval and let $0 \leq h <1/2$. We define
	\[
		C^{0,h}(I) \coloneqq \overline{C^{\infty}(I)}^{\norm{\cdot}_{C^h(I)}}.
	\]
	Similarly, we define $C^{0,h}(L\T)$ to be the closure of $C^{\infty}(L\T)$ under the $C^h(L\T)$ norm. Next, we define 
	\[
		C^{0,h}_{\loc}(\R) \coloneqq \left\{ u \colon \R \to \CC : \restr{u}{[-k,k]} \in C^{0,h}([-k,k]) \text{ for every } k \geq 1 \right\}.
	\]
	We equip $C^{0,h}_{\loc}(\R)$ with the subspace topology of $C^{h}_{\loc}(\R)$ so that its topology is generated by the metric 
	\[
		d(u,v) \coloneqq \sum_{k=1}^{\infty} 2^{-k} \min\mleft(1, \norm{u-v}_{C^{h}([-k,k])}\mright).
	\]
	With this metric, $C^{0,h}_{\loc}(\R)$ is a Polish space since
	\[
		C^{0,h}_{\loc}(\R) \cong \left\{ (u_k)_{k \geq 1} \in \prod_{k=1}^\infty C^{0,h}([-k,k]) : \restr{u_{k+1}}{[-k,k]} = u_k \text{ for all } k \geq 1 \right\},		
	\]
	via $u \mapsto (u|_{[-k,k]})_{k \geq 1}$,
	and the right hand side is Polish as a closed subspace of $\prod_{k=1}^\infty C^{0,h}([-k,k])$, which itself is a countable product of Polish spaces and hence Polish.\footnote{Equivalently, $C^{0,h}_{\loc}(\R)$ is the projective limit of the spaces $C^{0,h}([-k,k])$ under the restriction maps.}
	
	Finally, let $0 \leq h < h' < 1$, and let $D = L\T$ or $D = I \subset \R$ be a compact interval. Then
	\[
		C^{h'}(D) \subset \subset C^{0,h}(D)
	\]
	is compactly embedded. Indeed, $C^{h'}(D) \hookrightarrow C^{0,h}(D)$, see e.g.~Proposition 0.2.1 in \cite{Lunardi} for the non-periodic case and Proposition 1.2 in \cite{LeCrone} for the periodic case, and $C^{0,h}(D)$ is closed in $C^h(D)$ by definition. Since the classical compact H\"older embedding gives $C^{h'}(D) \subset \subset C^h(D)$, we conclude that $C^{h'}(D) \subset \subset C^{0,h}(D)$. We use this fact in the proof of \Cref{lem:muConv}. Furthermore, the periodic extension map restricts to a continuous map
	\begin{equation}\label{eq:restriota}
		\iota_L \colon C^{0,h}(L\T) \to C_{\loc}^{0,h}(\R), \qquad (\iota_L u)(x) \coloneqq u(x),
	\end{equation}
	and we will use the same notation for the corresponding pushforward measures on $C^{0,h}_{\loc}(\R)$ under the restricted extension map. The Gaussian measures $\mu_L^{\widetilde{\alpha}}$ are supported on $C^{0,h}(L\T)$, and the Ornstein-Uhlenbeck measure $\mu_{\mathrm{OU}}^{\widetilde{\alpha}}$ is supported on $C^{0,h}_{\loc}(\R)$. Indeed, for every $0 \leq h < 1/2$, we can choose $h' \in (h,1/2)$, and the standard Gaussian regularity estimates give local $C^{h'}$ regularity. Since $C^{h'} \subset C^{0,h}$, the claim follows. The measures $\rho_{L,\sigma,\alpha}$ and $\widetilde{\rho}_{L,\sigma,\alpha, \widetilde{\alpha}}$ are absolutely continuous with respect to $\mu_L^{\widetilde{\alpha}}$, and hence share the same support property.
	\subsection{The supercritical case $\sigma > \sigma_0$}\label{subsec:supercritical}
	In the following, we assume that we are in the supercritical case where $\sigma > \sigma_0$, and we set $\widetilde{\alpha} \coloneqq (x_{\max}(\sigma))^{-2}$ with $x_{\max}(\sigma)$ from \Cref{prop:Maximiser}. In this subsection we prove \Cref{thm:conv} (ii).
	\begin{proposition}\label{prop:charactLim}
		Fix $k\in \N \setminus \{0\}$ and $0 \leq h < 1/2$, and let $\widetilde{\alpha} > \alpha$ be given by $\widetilde{\alpha} \coloneqq (x_{\max}(\sigma))^{-2}$ with $x_{\max}(\sigma)$ from \Cref{prop:Maximiser}. Let $F \colon C^{0,h}([-k,k]) \to \R$ be bounded and Lipschitz continuous. Then,
		\[
			\lim_{L \to \infty} \abs{ \int F(u) \, \de\widetilde{\rho}_{L,\sigma,\alpha, \widetilde{\alpha}}(u) - \int F(u) \, \de \mu_{\mathrm{OU}}^{\widetilde{\alpha}}(u)} =0,
		\]
		where we restrict $u$ to $[-k,k]$.
	\end{proposition}

	Let $F \colon C^{0,h}([-k,k]) \to \R$ be bounded and Lipschitz continuous. Throughout the proof of \Cref{prop:charactLim}, whenever $F$ is applied to a function on $L\T$, we implicitly restrict the function to $[-k,k]$. Since $\mu_L^{\widetilde{\alpha}, \R}$ converges weakly to $\mu_{\mathrm{OU}}^{\widetilde{\alpha}}$ in $C^{0,h}_{\loc}(\R)$ by \Cref{lem:muConv}, we have
	\begin{align}
		\ell
		&\coloneqq
		\limsup_{L \to \infty} \abs{ \int F(u) \, \de\widetilde{\rho}_{L,\sigma,\alpha, \widetilde{\alpha}}(u) - \int F(u) \, \de \mu_{\mathrm{OU}}^{\widetilde{\alpha}}(u)}
		\nonumber \\
		&\leq
		\limsup_{L \to \infty} \abs{ \int F(u) \, \de\widetilde{\rho}_{L,\sigma,\alpha, \widetilde{\alpha}}(u) - \int F(u) \, \de \mu_L^{\widetilde{\alpha}}(u)}.\label{eq:subseqlimsup}
	\end{align}
	In order to prove \Cref{prop:charactLim}, it remains to show that $\ell=0$.
	We next record estimates for an almost optimiser that will be used both in the proof of the coupling statement \eqref{eq:Coupling} and in the estimate of $\ell$. We return to the estimate of $\ell$ after the proof of \eqref{eq:Coupling}.
	For $L \in \N$ let $V_L$ be an $e^{-L}$-almost optimiser of the variational problem associated with $\log \widetilde{Z}_{L,\sigma,\alpha,\widetilde{\alpha}}$, let
	\[
		\nu_L \coloneqq \Law_{\mathbb{P}}(X_L + V_L(1)),
	\]
	and let 
	\begin{equation}\label{eq:frakG}
		\mathfrak{G}_L \coloneqq \Sigma_{L, \eps, \tau, \zeta_0} \cap D_L \cap E_{L,M, >}^{\mathsf{c}}.
	\end{equation}
	Then, by \Cref{lem:LargeDeviationEstimate}, \eqref{boundELM>}, \eqref{eq:measSigma}, for $M \geq M_0(\sigma, \eps, \tau, \zeta_0)$ and as $L \to \infty$
	\begin{equation}\label{eq:probG}
		\mathbb{P}(\mathfrak{G}_L) \geq 1 - O_{\sigma}\mleft(\frac{\tau}{\zeta_0}\mright)
		+
		o_{\sigma, \e, \beta, \eta_{\sigma}(\tau), M, N, \zeta_0}(1). 
	\end{equation}
	Furthermore, by \Cref{prop:Wsmall}, \Cref{prop:energyU}, and \Cref{cor:stabU}, we have the decomposition
	\begin{equation}\label{eq:decVL}
		V_L(1) = W_L(1) + \widetilde{U}_L(1) + [U_{L, \overline{\delta}_*}(1)],
	\end{equation}
	with
	\begin{equation}\label{eq:Wsmall}
		\E{\mathbbm{1}_{\mathfrak{G}_L} \int_0^1 \smallnorm{\dot{W}_{L}}_{H^1_{\widetilde{\alpha}}}^2 \, \de t } = O_{\sigma}(\tau L)
		+
		o_{\sigma, \e, \beta, \eta_{\sigma}(\tau), M, N}(L),
	\end{equation}
	as $L \to \infty$,
	\begin{equation}\label{eq:UcloseQ}
		\smallnorm{\mathcal{U}_L - \mathcal{Q}_L}_{H^1(\R)}^2 < e(\zeta_0 + \tau) L
	\end{equation}
	on $\mathfrak{G}_L$, where $\mathcal{U}_L$ denotes the $H^1(\R)$-valued extension from \eqref{eq:mathcalU}, $\mathcal{Q}_L(x) =  e^{i \theta_L} \widetilde{Q}_{L}(x-x_L)$ for some random variables $\theta_L \in [0,2\pi)$ and $x_L \in (-L/2,L/2)$, and where $e(a) \to 0$ as $a \to 0$, and where by \eqref{Umean} and \eqref{dlbd}
	\begin{equation}\label{eq:meanUsmall}
		| [U_{L, \overline{\delta}_*}(1)] | 
		=
		o_{\sigma, \eps, \beta, M, N}(1),
	\end{equation}
	as $L \to \infty$.
	\begin{proof}[Proof of \Cref{thm:statSolRes}]
		In view of the proofs of \Cref{thm:statSolRes} (i) and \eqref{eq:EntStrongNonl}, it suffices to prove \eqref{eq:Coupling}. 
		Let $V_L$ be an $e^{-L}$-almost optimiser of the variational problem associated with $\log \widetilde{Z}_{L,\sigma,\alpha,\widetilde{\alpha}}$ and let $I_L \coloneqq [-L/2, L/2]$. By the construction $\mathcal{U}_L = \chi_L u_L$ and \eqref{eq:bdming}, we have on $\mathfrak{G}_L$
		\begin{equation*}
			\norm{u_L - \mathcal{U}_L}_{H^1(I_L)}^2 
			=
			\norm{(1 - \chi_L)u_L}_{H^1(I_L)}^2 
			\leq
			C \norm{u_L}_{H^1_\alpha(B_- \cup B_+)}^2
			=
			C g(i^*)
			\leq C_{\sigma}.
		\end{equation*}
		Recall that $\mathcal{Q}_L(x) =  e^{i \theta_L} \widetilde{Q}_{L}(x-x_L)$ for $x \in \R$ and some random variables $\theta_L \in [0, 2\pi)$ and $x_L \in(-L/2,L/2)$. In the following, $\tau_{x_L}\widetilde{Q}_L$ denotes the translation on $L\T$ of the restriction of $\widetilde{Q}_L$ to $I_L$. If $x_L \geq 0$, the functions $e^{i \theta_L} \tau_{x_L}\widetilde{Q}_L$ and $\mathcal{Q}_L$ agree on $[-L/2 + x_L, L/2]$. If $x_L <0$, they agree on $[-L/2, L/2 + x_L]$. Thus,
		\[
			\mediumnorm{e^{i \theta_L} \tau_{x_L}\widetilde{Q}_L - \mathcal{Q}_L}_{H^1(I_L)}^2 
			\leq
			2 \smallnorm{\mathcal{Q}_L}_{H^1(\R \setminus I_L)}^2
			+
			2\smallnorm{\widetilde{Q}_L}_{H^1(\R \setminus I_L)}^2.
		\]
		Since $\mathcal{U}_L = 0$ outside $I_L$, \eqref{eq:UcloseQ} gives
		\[
			\smallnorm{\mathcal{Q}_L}_{H^1(\R \setminus I_L)}^2 < e(\zeta_0 + \tau) L.
		\]
		The explicit form and exponential decay of $\widetilde{Q}_L$ give
		\[
			\smallnorm{\widetilde{Q}_L}_{H^1(\R \setminus I_L)}^2
			\leq
			C_{\sigma}L e^{-c_{\sigma}L}.
		\]
		Combining these estimates with \eqref{eq:UcloseQ}, we obtain
		\begin{equation}\label{eq:close_u_tildeQ}
			\mediumnorm{u_L - e^{i \theta_L} \tau_{x_L}\widetilde{Q}_L}_{H^1(L\T)}^2
			\leq
			C e(\zeta_0 + \tau)L + C_{\sigma} + C_{\sigma} L e^{-c_{\sigma}L}.
		\end{equation}
		Finally, from \eqref{eq:uL}, we have $u_L = \tau_{- i^*} \widetilde{U}_L(1)$. Translating the estimate \eqref{eq:close_u_tildeQ} by $i^*$ and using \Cref{lem:compareSolitons}, we obtain on $\mathfrak{G}_L$
		\begin{equation}\label{eq:tildeUcloseQ}
			\inf_{x_0 \in L \T, \theta \in [0,2\pi)} \mediumnorm{\widetilde{U}_L(1) - e^{i \theta} \tau_{x_0} Q_L}_{H^1(L\T)}^2
			\leq 
			e(\zeta_0 + \tau)L
			+
			o_{\sigma}(L),
		\end{equation}
		as $L \to \infty$, where we absorbed again constants into $e$.
		
		Combining \eqref{eq:tildeUcloseQ} with \eqref{eq:decVL} and \eqref{eq:meanUsmall}, we obtain on $\mathfrak{G}_L$,
		\[
			\inf_{x_0 \in L \T, \theta \in [0,2\pi)} \mediumnorm{V_L(1) - e^{i \theta} \tau_{x_0} Q_L}_{H^1(L\T)}^2
			\leq
			C \norm{W_L(1)}_{H^1_{\widetilde{\alpha}}(L\T)}^2 
			+
			e(\zeta_0 + \tau)L
			+
			o_{\sigma,\eps,\beta,M,N}(L),
		\]
		as $L \to \infty$, where we used that by \eqref{eq:meanUsmall}
		\[
			\mediumnorm{[U_{L, \overline{\delta}_*}(1)]}_{H^1(L\T)}^2 
			=
			L
			| [U_{L, \overline{\delta}_*}(1)] |^2
			=
			o_{\sigma, \eps, \beta, M, N}(L),
		\]
		and absorbed constants into $e$. 
		Let $\delta >0$. We choose $\tau>0$ sufficiently small and set $\zeta_0 = \sqrt{\tau}$, so that $e(\zeta_0 + \tau) < \delta/4$. We then choose $\eps$, $M$ and $N$ as required by \Cref{prop:Wsmall,prop:energyU} and \Cref{cor:stabU} and $L$ sufficiently large so that $|o_{\sigma,\eps,\beta,M,N}(L)| \leq \delta L /4$. Then, on $\mathfrak{G}_L$,
		\[
			\inf_{x_0 \in L \T, \theta \in [0,2\pi)} \mediumnorm{V_L(1) - e^{i \theta} \tau_{x_0} Q_L}_{H^1(L\T)}^2
			\leq
			C \norm{W_L(1)}_{H^1_{\widetilde{\alpha}}(L\T)}^2 
			+ 
			\frac{\delta}{2}L.
		\]
		Moreover, since $W_L(0) = 0$, Jensen's inequality gives
		\[
			\norm{W_L(1)}_{H^1_{\widetilde{\alpha}}(L\T)}^2 
			\leq
			\int_0^1 \smallnorm{\dot{W}_L(t)}_{H^1_{\widetilde{\alpha}}(L\T)}^2 \, \de t,
		\]
		and thus, by Markov's inequality, \eqref{eq:probG}, and \eqref{eq:Wsmall},
		\begin{align*}
			&\mathbb{P}
			\mleft(
				\inf_{x_0 \in L \T, \theta \in [0,2\pi)} \mediumnorm{V_L(1) - e^{i \theta} \tau_{x_0} Q_L}_{H^1(L\T)}^2
				>
				\delta L
			\mright)
			\\
			&\qquad \leq
			\mathbb{P}(\mathfrak{G}_L^{\mathsf{c}})
			+
			\mathbb{P}
			\mleft(
			\mathbbm{1}_{\mathfrak{G}_L}\int_0^1 \smallnorm{\dot{W}_L(t)}_{H^1_{\widetilde{\alpha}}(L\T)}^2 \, \de t
			>
			\frac{\delta L}{2C}
			\mright)
			\\
			&\qquad\leq
			O_{\sigma}\mleft(\sqrt{\tau}\mright)
			+
			O_{\sigma}\mleft( \frac{\tau}{\delta} \mright)
			+
			o_{\sigma, \e, \beta, \eta_{\sigma}(\tau), M, N, \zeta_0, \delta}(1).
		\end{align*}
		Thus, 
		\[
			\limsup_{L \to \infty} \mathbb{P}
			\mleft(
			\inf_{x_0 \in L \T, \theta \in [0,2\pi)} \mediumnorm{V_L(1) - e^{i \theta} \tau_{x_0} Q_L}_{H^1(L\T)}^2
			>
			\delta L
			\mright)
			\leq
			C_{\sigma} \sqrt{\tau} + C_{\sigma} \frac{\tau}{\delta},
		\]
		and letting $\tau \downarrow 0$, we obtain
		\begin{equation}\label{eq:VcloseSoliton}
			\lim_{L \to \infty} \mathbb{P}
			\mleft(
			\inf_{x_0 \in L \T, \theta \in [0,2\pi)} \mediumnorm{V_L(1) - e^{i \theta} \tau_{x_0} Q_L}_{H^1(L\T)}^2
			>
			\delta L
			\mright)
			=
			0.
		\end{equation}
		Let $\mathcal{X}_L \coloneqq L^2(L\T)$. This is a separable Hilbert space and in particular a Polish space. Let $Y_L \coloneqq X_L + V_L(1)$ and $\nu_L = \Law_{\PP}(Y_L)$, where $X_L \sim \mu_L^{\widetilde{\alpha}}$ and $\PP$ is the underlying probability measure. Then, we obtain by \Cref{prop:QuantBD} and Pinsker's inequality,
		\[
			d_{\mathrm{TV}}( \nu_L, \widetilde{\rho}_{L,\sigma,\alpha,\widetilde{\alpha}})
			\leq
			\sqrt{\frac{1}{2} \Ent(\nu_L \mid \widetilde{\rho}_{L,\sigma,\alpha,\widetilde{\alpha}})}
			\leq
			\frac{1}{\sqrt{2}} e^{-L/2}.
		\]
		Moreover, a direct calculation using \eqref{eq:diffZtilde} gives
		\[
			d_{\mathrm{TV}}(\widetilde{\rho}_{L,\sigma,\alpha,\widetilde{\alpha}}, \rho_{L,\sigma,\alpha})
			=
			\frac{\mu_L^{\widetilde{\alpha}}(M(u) > KL)}{\widetilde{Z}_{L,\sigma,\alpha,\widetilde{\alpha}}}
			\leq 
			e^{-cL},
		\]
		where we used the fact that $K > \frac{1}{\sqrt{\alpha}} \geq \frac{1}{\sqrt{\widetilde{\alpha}}}$ and \Cref{lem:MassGauss,lem:LargeDeviationEstimate}. Thus
		\[
			d_{\mathrm{TV}}( \nu_L, \rho_{L,\sigma,\alpha}) \to 0,
		\]
		as $L \to \infty$. Let
		\[
			\Pi_L \coloneqq \Law_{\PP}(Y_L,X_L)
		\]
		denote the joint law of $(Y_L,X_L)$, and let
		\begin{equation}\label{eq:TVto0}
			d_L \coloneqq d_{\mathrm{TV}}( \nu_L, \rho_{L,\sigma,\alpha})  \to 0,
		\end{equation}
		as $L \to \infty$. By Theorem 2.12 from \cite{Hollander}, there exists a maximal coupling $\kappa_L$ of $\rho_{L,\sigma,\alpha}$ and $\nu_L$ such that\footnote{His convention of $d_{\mathrm{TV}}$ differs by a factor of $2$.}
		\[
			\kappa_L( (u,y) \in \mathcal{X}_L^2 : u \neq y) = d_L.
		\]
		We note that the second marginal of $\kappa_L$ is $\nu_L$, which equals the first marginal of $\Pi_L$. Furthermore, by the gluing lemma (Lemma 5.3.2 and Remark 5.3.3 from \cite{Ambrosio}), there exists a probability measure $\Xi_L$ on $\mathcal{X}_L^3$, with coordinates denoted by $(u,y,X)$, such that
		\[
			(\pi_{1,2})_{\#} \Xi_L = \kappa_L \qquad \text{and} \qquad (\pi_{2,3})_{\#} \Xi_L = \Pi_L.
		\]
		Here $\pi_{i,j}$ denotes the projection onto the $i$-th and $j$-th coordinates. Let
		\[
			\Gamma_L \coloneqq (\pi_{1,3})_{\#} \Xi_L.
		\]
		Then $\Gamma_L$ is a coupling of $\rho_{L, \sigma, \alpha}$ and $\mu_L^{\widetilde{\alpha}}$.
		In the following, the $H^1(L\T)$ norm is understood to be $+\infty$ whenever its argument does not belong to $H^1(L\T)$.
		For $\delta > 0$, set
		\[
			B_{L,\delta} \coloneqq \left\{ (u,X) \in \mathcal{X}_L^2 : \inf_{x_0 \in L \T, \theta \in [0,2\pi)} \mediumnorm{u - X - e^{i \theta} \tau_{x_0} Q_L}_{H^1(L\T)}^2 > \delta L\right\}.
		\]
		Then, for any $(u,y,X) \in \mathcal{X}_L^3$, we have
		\[
			\mathbbm{1}_{B_{L,\delta}}(u,X) \leq \mathbbm{1}_{\{u \neq y\}} + \mathbbm{1}_{B_{L,\delta}}(y,X),
		\]
		and thus
		\begin{align*}
			\Gamma_L(B_{L,\delta}) 
			&=
			\int \mathbbm{1}_{B_{L,\delta}}(u,X) \, \de \Xi_L(u,y,X)
			\\
			&\leq
			\Xi_L(u \neq y) + \int \mathbbm{1}_{B_{L,\delta}}(y,X) \, \de \Xi_L(u,y,X)
			\\
			&=
			\kappa_L(u \neq y) + \Pi_L(B_{L,\delta})
			\\
			&=
			d_L + \mathbb{P}
			\mleft(
			\inf_{x_0 \in L \T, \theta \in [0,2\pi)} \mediumnorm{V_L(1) - e^{i \theta} \tau_{x_0} Q_L}_{H^1(L\T)}^2
			>
			\delta L
			\mright)
			\\
			&\to 0,
		\end{align*}
		as $L \to \infty$ by \eqref{eq:TVto0} and \eqref{eq:VcloseSoliton}. Since our construction of $\Gamma_L$ does not depend on $\delta$, this concludes the proof of \eqref{eq:Coupling} and thus of \Cref{thm:statSolRes}.
	\end{proof}
	Next, we enlarge the underlying probability space. Let $(\Omega, \mathcal{F}, \mathbb{P})$ be the underlying probability space and define a new probability space $(\widetilde{\Omega}, \widetilde{\mathcal F}, \widetilde{\mathbb{P}})$ with
	\[
		\widetilde{\Omega} \coloneqq \Omega \times L\T, \quad \widetilde{\mathcal{F}} \coloneqq \mathcal{F} \otimes \mathcal{B}(L\T), \quad \widetilde{\mathbb{P}} \coloneqq \mathbb{P} \otimes \frac{\de x}{L}, \quad \text{and} \quad \widetilde{\mathbb{E}} \coloneqq \mathbb{E}_{\widetilde{\mathbb{P}}},
	\]
	where $\de x$ denotes the Lebesgue measure on $L\T$.
	Furthermore, we define for $\omega \in \Omega$ and $x\in L \T$
	\begin{alignat*}{2}
		\widetilde{X}_L(\omega,x)
		&\coloneqq \tau_x X_L(\omega),
		&\qquad
		\widetilde{V}_L(\omega,x)
		&\coloneqq \tau_x V_L(1,\omega),
		\\
		\widetilde{W}_L(\omega,x)
		&\coloneqq \tau_x W_L(1,\omega),
		&\qquad
		\widetilde{\widetilde{U}}_L(\omega,x)
		&\coloneqq \tau_x \widetilde{U}_L(1,\omega).
	\end{alignat*}
	and
	\[
		\widetilde{\mathcal{Q}}_L(\omega,x) \coloneqq  e^{i \theta_L(\omega)} \tau_x \widetilde{Q}_{L}(\cdot - x_L(\omega))
		=
		e^{i \theta_L(\omega)}
		\tau_{x + x_L(\omega)} \widetilde{Q}_L,
	\]
	where $\tau_x$ denotes the spatial translation on $L\T$,
	\[
		(\tau_x u)(y) \coloneqq u(y - x).
	\]
	Note that the translated drifts are always evaluated at time $t=1$.
	\begin{lemma}\label{lem:tildeV}
		Let $\widetilde{Y}_L \coloneqq \widetilde{X}_L + \widetilde{V}_L$ and let $\widetilde{\nu}_L \coloneqq \Law_{\widetilde{\mathbb{P}}}(\widetilde{Y}_L)$. Then
		\[
			\Ent(\widetilde{\nu}_L \mid \widetilde{\rho}_{L, \sigma ,\alpha, \widetilde{\alpha}})
			\leq
			\Ent( \nu_L \mid \widetilde{\rho}_{L,\sigma,\alpha, \widetilde{\alpha}})
			\leq e^{-L}.
		\]
	\end{lemma}
	\begin{proof}
		The bound
		\[
			\Ent( \nu_L \mid \widetilde{\rho}_{L,\sigma,\alpha, \widetilde{\alpha}})
			\leq e^{-L}
		\]
		follows from the choice of $V_L$ to be an $e^{-L}$-almost optimiser for the variational problem associated with $\log \widetilde{Z}_{L,\sigma,\alpha,\widetilde{\alpha}}$, together with the quantitative version of the Bou\'e-Dupuis variational formula, \Cref{prop:QuantBD}, which we can apply by \Cref{lem:BD-applicability}.
		
		\textbf{Step 1:} Let $\mathcal{X}_L \coloneqq  C^{0,h}(L\T)$, let $\Phi \colon \mathcal{X}_L \to \R$ be bounded and measurable, let $Y_L \coloneqq X_L + V_L(1)$, and let $\nu_L \coloneqq \Law_{\mathbb{P}}(Y_L)$. Then
		\[
			\int \Phi \, \de \widetilde{\nu}_L = \widetilde{\mathbb{E}}[\Phi(\widetilde{Y}_L)]
			=
			\int_{L\T} \E{\Phi(\tau_x Y_L)} \, \frac{\de x}{L}
			=
			\int_{L\T} \left(\int \Phi \, \de (\tau_x)_\# \nu_L \right) \frac{\de x}{L}.
		\]
		Hence,
		\[
			\widetilde{\nu}_L = \int_{L\T} (\tau_x)_\# \nu_L \, \frac{\de x}{L}.
		\]

		\textbf{Step 2:} We have $(\tau_x)_\# \mu_L^{\widetilde{\alpha}} = \mu_L^{\widetilde{\alpha}}$, since
		\[
			\tau_x X_L = \sum_{n \in \Z} \frac{e^{-\frac{2 \pi i n x}{L}}g_n}{\sqrt{\widetilde{\alpha} + \lambda_n^2}}e_n
		\]
		and the complex Gaussians $g_n$ are rotationally invariant. Hence, writing $\de \widetilde{\rho}_{L,\sigma,\alpha, \widetilde{\alpha}}(u) = \widetilde{Z}_{L,\sigma,\alpha,\widetilde{\alpha}}^{-1} \exp(G_L(u))  \, \de \mu_L^{\widetilde{\alpha}}(u)$ with
		\[
			G_L(u) =  \left(\frac{\sigma}{pL^{\frac{p}{2}-1}}\int_{L\T} |u|^p \, \de x + \frac{\widetilde{\alpha} - \alpha}{2} \int_{ L\T } |u|^2 \, \de x\right) \mathbbm{1}_{\{M(u) \leq KL\}},
		\]
		we obtain for any measurable set $A \subseteq \mathcal{X}_L$
		\begin{align*}
			(\tau_x)_\# \widetilde{\rho}_{L,\sigma,\alpha, \widetilde{\alpha}}(A)
			&=
			\widetilde{Z}_{L,\sigma,\alpha,\widetilde{\alpha}}^{-1}
			\int_{\tau_x^{-1}A} e^{G_L(u)} \, \de \mu_L^{\widetilde{\alpha}}(u)
			=
			\widetilde{Z}_{L,\sigma,\alpha,\widetilde{\alpha}}^{-1}
			\int_{A} e^{G_L(\tau_x^{-1}u)} \, \de (\tau_x)_\#\mu_L^{\widetilde{\alpha}}(u)
			\\
			&=
			\widetilde{Z}_{L,\sigma,\alpha,\widetilde{\alpha}}^{-1}
			\int_{A} e^{G_L(u)} \, \de \mu_L^{\widetilde{\alpha}}(u)			
			=
			\widetilde{\rho}_{L,\sigma,\alpha, \widetilde{\alpha}}(A),
		\end{align*}
		where we used additionally that $G_L$ is invariant under translations. Hence,
		\[
			(\tau_x)_\# \widetilde{\rho}_{L,\sigma,\alpha, \widetilde{\alpha}}
			=
			\widetilde{\rho}_{L,\sigma,\alpha, \widetilde{\alpha}}.
		\]

		\textbf{Step 3:} Combining Step 1 with the convexity of $\Ent(\cdot \mid \cdot)$ in the first variable, see e.g.~ Lemma 2.4 in \cite{BudDup}, and Jensen's inequality, we obtain
		\[
			\Ent(\widetilde{\nu}_L \mid \widetilde{\rho}_{L, \sigma ,\alpha, \widetilde{\alpha}})
			\leq
			\int_{L\T} \Ent((\tau_x)_\# \nu_L \mid \widetilde{\rho}_{L,\sigma,\alpha, \widetilde{\alpha}}) \, \frac{\de x}{L}.
		\]
		Next, by the Donsker-Varadhan formula, \Cref{lem:DonskerVaradhan}, and Step 2, we have
		\begin{align*}
			\Ent((\tau_x)_\# \nu_L \mid \widetilde{\rho}_{L,\sigma,\alpha, \widetilde{\alpha}})
			&=
			\sup_{g \in \Psi_b(\mathcal{X}_L)}
			\left\{
			\int_{\mathcal{X}_L} g \, \de (\tau_x)_\# \nu_L - \log \int_{\mathcal{X}_L} e^g \, \de  \widetilde{\rho}_{L,\sigma,\alpha, \widetilde{\alpha}}
			\right\}
			\\
			&=
			\sup_{g \in \Psi_b(\mathcal{X}_L)}
			\left\{
			\int_{\mathcal{X}_L} g \, \de (\tau_x)_\# \nu_L - \log \int_{\mathcal{X}_L} e^g \, \de (\tau_x)_\#  \widetilde{\rho}_{L,\sigma,\alpha, \widetilde{\alpha}}
			\right\}
			\\
			&=
			\sup_{g \in \Psi_b(\mathcal{X}_L)}
			\left\{
			\int_{\mathcal{X}_L} g \circ \tau_x \, \de \nu_L - \log \int_{\mathcal{X}_L} e^{g \circ \tau_x} \, \de  \widetilde{\rho}_{L,\sigma,\alpha, \widetilde{\alpha}}
			\right\}
			\\
			&=
			\sup_{g \in \Psi_b(\mathcal{X}_L)}
			\left\{
			\int_{\mathcal{X}_L} g \, \de \nu_L - \log \int_{\mathcal{X}_L} e^{g } \, \de  \widetilde{\rho}_{L,\sigma,\alpha, \widetilde{\alpha}}
			\right\}
			\\*
			&=
			\Ent( \nu_L \mid \widetilde{\rho}_{L,\sigma,\alpha, \widetilde{\alpha}}).
		\end{align*}
		All in all, we obtain
		\[
			\Ent(\widetilde{\nu}_L \mid \widetilde{\rho}_{L, \sigma ,\alpha, \widetilde{\alpha}})
			\leq
			\int_{L\T} \Ent( \nu_L \mid \widetilde{\rho}_{L,\sigma,\alpha, \widetilde{\alpha}}) \, \frac{\de x}{L}
			=
			\Ent( \nu_L \mid \widetilde{\rho}_{L,\sigma,\alpha, \widetilde{\alpha}}).
		\]
		This concludes the proof.
	\end{proof}
	The proof of \Cref{lem:tildeV} shows furthermore that
	\begin{equation}\label{eq:LawtildeX}
		\mu_L^{\widetilde{\alpha}} = \Law(X_L) = \Law_{\widetilde{\mathbb{P}}}(\widetilde{X}_L) \qquad \text{on } C^{0,h}(L\T).
	\end{equation}
	By Pinsker's inequality and \Cref{lem:tildeV},
	\[
		\limsup_{L \to \infty} \abs{ \int F \, \de\widetilde{\rho}_{L,\sigma,\alpha, \widetilde{\alpha}}
		- \int F \, \de \widetilde{\nu}_L
		}
		\leq 
		\limsup_{L \to \infty}
		\norm{F}_{\sup}
		\sqrt{2 \Ent(\widetilde{\nu}_L \mid \widetilde{\rho}_{L, \sigma ,\alpha, \widetilde{\alpha}})}
		=
		0.
	\]
	Hence, using additionally \eqref{eq:subseqlimsup} and \eqref{eq:LawtildeX}, we obtain
	\begin{equation}\label{eq:subseqlimsup2}
		\ell \leq \limsup_{L \to \infty} \big\lvert \widetilde{\mathbb{E}}[F(\widetilde{X}_L + \widetilde{V}_L) - F(\widetilde{X}_L)]\big\rvert.
	\end{equation}
	\begin{proposition}\label{prop:Vto0}
		Fix $k\in \N\setminus\{0\}$ and $0 \leq h < 1/2$. Then, for any $\overline{\eta}>0$, there exist events $\widetilde{\mathfrak{G}}_{L, \overline{\eta}}$ such that
		\[
			\liminf_{L \to \infty} \widetilde{\mathbb{P}}(\widetilde{\mathfrak{G}}_{L, \overline{\eta}}) \geq 1 - \overline{\eta},
		\]
		and such that
		\[
			\limsup_{L\to \infty} \widetilde{\mathbb{E}}\mleft[ \min\mleft(\smallnorm{\widetilde{V}_L}_{C^{h}([-k,k])}^2, 1\mright) \mathbbm{1}_{\widetilde{\mathfrak{G}}_{L, \overline{\eta}}}\mright] \leq \overline{\eta}.
		\]
	\end{proposition}	
	\begin{proof}
		Let $\tau_0 = \tau_0(\sigma) \in (0,1)$ and $m(\sigma) > 0$ be as in \Cref{cor:stabU}. The parameters $\tau$ and $\zeta_0$ will be chosen at the end of the proof. For now, fix $0 < \tau < \tau_0$, $0 < \zeta_0 < m(\sigma)$, and choose $0 < \eps < \e_0(\sigma, \tau) \in (0,1/8)$ sufficiently small and $M \geq M_0 = M_0(\sigma,\eps, \tau,\zeta_0)$, $N = N(M, \sigma, \eps, \tau)$ sufficiently large so that \Cref{cor:stabU} applies. Then, with $\mathfrak{G}_L$ from \eqref{eq:frakG}, we have that for some $C_0(\sigma)>0$,
		\[
			\liminf_{L \to \infty} \mathbb{P}(\mathfrak{G}_L) 
			\geq 
			1 - C_0(\sigma)\frac{\tau}{\zeta_0}.
		\]
		Defining $\widetilde{\mathfrak{G}}_{L} \coloneqq \mathfrak{G}_L \times  L \T$, we also have
		\begin{equation}\label{eq:probTildeG}
			\liminf_{L \to \infty} \widetilde{\mathbb{P}}(\widetilde{\mathfrak{G}}_{L})
			=
			\liminf_{L \to \infty} \mathbb{P}(\mathfrak{G}_L) \geq 1 - C_0(\sigma)\frac{\tau}{\zeta_0}.
		\end{equation}
		Next, recalling the decomposition \eqref{eq:decVL}, we obtain the decomposition
		\begin{equation}\label{eq:dectildeV}
			\widetilde{V}_L = \widetilde{W}_L + \widetilde{\widetilde{U}}_L + [U_{L, \overline{\delta}_*}(1)],
		\end{equation}
		and \eqref{eq:Wsmall}, \eqref{eq:UcloseQ}, and \eqref{eq:meanUsmall} hold. We identify $L\T$ with $[-L/2, L/2)$ and translations and norms below are understood periodically. For $L \geq 2k$, let $I_1, \ldots, I_{\lfloor \frac{L}{2k}\rfloor}$ be disjoint half-open intervals of size $2k$ with 
		\[
			\bigcup_{m=1}^{\lfloor \frac{L}{2k}\rfloor} I_m \subseteq [ - L/2 , L/2).
		\]
		Then, on any $I_m = a + [-k,k)$ we have
		\begin{align*}
			\widetilde{\mathbb{E}}\mleft[ \min\mleft(\smallnorm{\widetilde{V}_L}_{H^1(I_m)}^2, 1\mright) \mathbbm{1}_{\widetilde{\mathfrak{G}}_{L}}\mright]
			&
			=
			\E{ 
				\int_{L \T} \min\mleft(\smallnorm{\tau_x V_L(1)}_{H^1(I_m)}^2, 1\mright) 
				\frac{\de x}{L}
				\mathbbm{1}_{\mathfrak{G}_{L}} 
			} 
			\\
			&=
			\E{
				\int_{L \T} 
				\min\mleft(\smallnorm{V_L(1)}_{H^1(I_m -x)}^2, 1\mright)
				\frac{\de x}{L}
				\mathbbm{1}_{\mathfrak{G}_{L}} 
			} 
			\\
			&=
			\E{ 
				\int_{L \T} \min\mleft(\smallnorm{V_L(1)}_{H^1([-k,k] - (x-a))}^2, 1\mright) 
				\frac{\de x}{L}
				\mathbbm{1}_{\mathfrak{G}_{L}} 
			} 
			\\
			&=
			\widetilde{\mathbb{E}}\mleft[ \min\mleft(\smallnorm{\widetilde{V}_L}_{H^1([-k,k])}^2, 1\mright) \mathbbm{1}_{\widetilde{\mathfrak{G}}_{L}}\mright].
		\end{align*}
		Hence, by \Cref{lem:SobMor} and \eqref{eq:dectildeV}, we obtain
		\begin{align}\label{eq:EdectildeV}
			\widetilde{\mathbb{E}}\mleft[ \min\mleft(\smallnorm{\widetilde{V}_L}_{C^{h}([-k,k])}^2, 1\mright) \mathbbm{1}_{\widetilde{\mathfrak{G}}_{L}}\mright]
			&\lesssim_{k}
			\widetilde{\mathbb{E}}\mleft[ \min\mleft(\smallnorm{\widetilde{V}_L}_{H^1([-k,k])}^2, 1\mright) \mathbbm{1}_{\widetilde{\mathfrak{G}}_{L}}\mright]
			\nonumber
			\\
			&\lesssim
			\frac{2k}{L}
			\sum_{m=1}^{\lfloor \frac{L}{2k}\rfloor}  \widetilde{\mathbb{E}}\mleft[ \min\mleft(\smallnorm{\widetilde{V}_L}_{H^1(I_m)}^2, 1\mright) \mathbbm{1}_{\widetilde{\mathfrak{G}}_{L}}\mright]
			\nonumber
			\\
			&\lesssim
			\frac{2k}{L}
			\sum_{m=1}^{\lfloor \frac{L}{2k}\rfloor}  \widetilde{\mathbb{E}}\mleft[ \min\mleft(\smallnorm{\widetilde{W}_L}_{H^1(I_m)}^2, 1\mright) \mathbbm{1}_{\widetilde{\mathfrak{G}}_{L}}\mright]
			\nonumber
			\\
			&\phantom{\lesssim}+
			\frac{2k}{L}
			\sum_{m=1}^{\lfloor \frac{L}{2k}\rfloor}  \widetilde{\mathbb{E}}\mleft[ \min\mleft(\smallnorm{\widetilde{\widetilde{U}}_L}_{H^1(I_m)}^2, 1\mright) \mathbbm{1}_{\widetilde{\mathfrak{G}}_{L}}\mright]
			\nonumber
			\\
			&\phantom{\lesssim}+
			\frac{2k}{L}
			\sum_{m=1}^{\lfloor \frac{L}{2k}\rfloor}  \widetilde{\mathbb{E}}\mleft[ \min\mleft(|[U_{L, \overline{\delta}_*}(1)]|^2, 1\mright) \mathbbm{1}_{\widetilde{\mathfrak{G}}_{L}}\mright].
		\end{align}
		We estimate each sum separately. First, by \eqref{eq:meanUsmall}, we have
		\begin{equation}\label{eq:EmeanU}
			\frac{2k}{L}
			\sum_{m=1}^{\lfloor \frac{L}{2k}\rfloor}  \widetilde{\mathbb{E}}\mleft[ \min\mleft(|[U_{L, \overline{\delta}_*}(1)]|^2, 1\mright) \mathbbm{1}_{\widetilde{\mathfrak{G}}_{L}}\mright]
			=
			o_{\sigma, \eps, \beta,M, N}(1),
		\end{equation}
		as $L \to \infty$. Next, using that $\smallnorm{\cdot}_{H^1(L\T)}^2$ is translation invariant, and using \eqref{eq:Wsmall} with Jensen's inequality, we have
		\begin{align}\label{eq:EWsmall}
			\frac{2k}{L}
			\sum_{m=1}^{\lfloor \frac{L}{2k}\rfloor}  \widetilde{\mathbb{E}}\mleft[ \min\mleft(\smallnorm{\widetilde{W}_L}_{H^1(I_m)}^2, 1\mright) \mathbbm{1}_{\widetilde{\mathfrak{G}}_{L}}\mright]
			&
			\leq
			\frac{2k}{L} \,
			\widetilde{\mathbb{E}}\mleft[ \smallnorm{\widetilde{W}_L}_{H^1(L\T)}^2 \mathbbm{1}_{\widetilde{\mathfrak{G}}_{L}} \mright]
			\nonumber\\
			&
			=
			\frac{2k}{L} \,
			\E{ \smallnorm{W_L (1)}_{H^1(L\T)}^2 \mathbbm{1}_{\mathfrak{G}_{L}} }
			\nonumber\\
			&\lesssim_{k} O_{\sigma}(\tau)
			+
			o_{\sigma, \e, \beta, \eta_{\sigma}(\tau), M, N}(1),
		\end{align}
		as $L \to \infty$. 
		Now, let $u_L =  \tau_{- i^*} \widetilde{U}_L(1)$ as in \eqref{eq:uL} and define $\widetilde{u}_L(\omega, x) \coloneqq \tau_x u_L(\omega)$. Then, we obtain
		\begin{align}\label{eq:tildeu_tildetildeU}
			\widetilde{\mathbb{E}}\mleft[ \min\mleft(\smallnorm{\widetilde{u}_L}_{H^1(I_m)}^2, 1\mright) \mathbbm{1}_{\widetilde{\mathfrak{G}}_{L}}\mright]
			&=
			\E{ 
				\int_{L \T} \min\mleft(\smallnorm{\tau_{x- i^*} \widetilde{U}_L(1)}_{H^1(I_m)}^2, 1\mright) 
				\frac{\de x}{L}
				\mathbbm{1}_{\mathfrak{G}_{L}} 
			} 
			\nonumber
			\\
			&=
			\E{ 
				\int_{L \T} \min\mleft(\smallnorm{\tau_{x} \widetilde{U}_L(1)}_{H^1(I_m)}^2, 1\mright) 
				\frac{\de x}{L}
				\mathbbm{1}_{\mathfrak{G}_{L}} 
			} 
			\nonumber
			\\
			&=
			\widetilde{\mathbb{E}}\mleft[ \min\mleft(\smallnorm{\widetilde{\widetilde{U}}_L}_{H^1(I_m)}^2, 1\mright) \mathbbm{1}_{\widetilde{\mathfrak{G}}_{L}}\mright].
		\end{align}
		Next, we define
		\[
			R_L \coloneqq u_L - e^{i \theta_L} \tau_{x_L} \widetilde{Q}_L, \qquad \text{and} 
			\qquad 
			\widetilde{R}_L (\omega,x) \coloneqq \tau_x R_L (\omega) = \widetilde{u}_L (\omega,x) - \widetilde{\mathcal{Q}}_L (\omega,x).
		\]
		For every interval $I_m$, we can bound
		\[
			\min\mleft(\smallnorm{\widetilde{u}_L}_{H^1(I_m)}^2, 1\mright)
			\leq
			2
			\min\mleft(\smallnorm{\widetilde{\mathcal{Q}}_L}_{H^1(I_m)}^2, 1\mright)
			+
			2
			\min\mleft(\smallnorm{\widetilde{R}_L}_{H^1(I_m)}^2, 1\mright).
		\]
		Consequently, using additionally \eqref{eq:tildeu_tildetildeU}, we have
		\begin{align}\label{eq:UQR}
			&\frac{2k}{L}
			\sum_{m=1}^{\lfloor \frac{L}{2k}\rfloor}  \widetilde{\mathbb{E}}\mleft[ \min\mleft(\smallnorm{\widetilde{\widetilde{U}}_L}_{H^1(I_m)}^2, 1\mright) \mathbbm{1}_{\widetilde{\mathfrak{G}}_{L}}\mright]
			\nonumber
			\\
			&\leq
			\frac{4k}{L}
			\sum_{m=1}^{\lfloor \frac{L}{2k}\rfloor}  \widetilde{\mathbb{E}}\mleft[
			\min\mleft(\smallnorm{\widetilde{\mathcal{Q}}_L}_{H^1(I_m)}^2, 1\mright) \mathbbm{1}_{\widetilde{\mathfrak{G}}_{L}}\mright]
			+
			\frac{4k}{L}
			\sum_{m=1}^{\lfloor \frac{L}{2k}\rfloor}  \widetilde{\mathbb{E}}\mleft[
			\min\mleft(\smallnorm{\widetilde{R}_L}_{H^1(I_m)}^2, 1\mright) \mathbbm{1}_{\widetilde{\mathfrak{G}}_{L}}\mright].
		\end{align}
		By the disjointness of the intervals $I_m$, the translation invariance of the $H^1(L\T)$-norm, and \eqref{eq:close_u_tildeQ}, we obtain
		\begin{align}\label{eq:bdtildeR}
			\frac{4k}{L}
			\sum_{m=1}^{\lfloor \frac{L}{2k}\rfloor}  \widetilde{\mathbb{E}}\mleft[
			\min\mleft(\smallnorm{\widetilde{R}_L}_{H^1(I_m)}^2, 1\mright) \mathbbm{1}_{\widetilde{\mathfrak{G}}_{L}}\mright]
			&\leq
			\frac{4k}{L}
			\widetilde{\mathbb{E}}\mleft[
			\smallnorm{\widetilde{R}_L}_{H^1(L\T)}^2 \mathbbm{1}_{\widetilde{\mathfrak{G}}_{L}}\mright]
			\nonumber
			\\
			&=
			\frac{4k}{L}
			\mathbb{E}\mleft[
			\smallnorm{R_L}_{H^1(L\T)}^2 \mathbbm{1}_{\mathfrak{G}_{L}}\mright]
			\nonumber
			\\
			&\leq
			C_k e(\zeta_0 + \tau) + o_{\sigma,k}(1).
		\end{align}
		By the exponential decay of $Q_p$ and $\partial_x Q_p$, there exist constants $c = c(\sigma)>0$ and $C=C(\sigma)>0$ such that
		\begin{equation}\label{eq:ExpdecQp}
			\abs{Q_p(x)} + \abs{\partial_x Q_p(x)} \leq Ce^{-c\abs{x}} \qquad \text{for all } x \in \R.
		\end{equation}
		Then, for any $1 \leq m \leq \lfloor \frac{L}{2k}\rfloor$  and $(\omega,x) \in \Omega \times L\T$, let
		\[
			d_m(\omega,x) \coloneqq \dist_{L\T}(I_m, x + x_L(\omega))
			= \inf_{y \in I_m} \min_{n \in \Z} | y - (x + x_L(\omega)) + nL |.
		\]
		For any $y \in I_m$ we have $\dist_{L\T}(y, x + x_L(\omega)) \geq d_m(\omega,x)$. Hence, using the explicit form of $\widetilde{Q}_L$, see \eqref{def:Q_L}, and \eqref{eq:ExpdecQp},
		\begin{equation*}
			\big| \big(\tau_{x + x_L(\omega)}\widetilde{Q}_L\big)(y)\big|^2 + \big|\partial_y \big(\big(\tau_{x + x_L(\omega)}\widetilde{Q}_L \big)(y)\big)\big|^2 \leq LC^2 e^{-2cd_m(\omega,x)}.
		\end{equation*}
		Thus,
		\begin{equation}\label{eq:QH1Im}
			\smallnorm{\widetilde{\mathcal{Q}}_L(\omega,x)}_{H^1(I_m)}^2
			=
			\smallnorm{\tau_{x + x_L(\omega)} \widetilde{Q}_L}_{H^1(I_m)}^2
			\leq
			|I_m| C^2Le^{-2cd_m(\omega,x)}
			\lesssim_{k,\sigma}
			Le^{-2cd_m(\omega,x)}.
		\end{equation}
		Next, let $R \coloneqq \frac{1}{2c} \log(L)$ and for fixed $(\omega,x) \in \widetilde{\mathfrak{G}}_{L}$, let 
		\[
			I_\leq \coloneqq \left\{m \in \left\{1, \ldots, \mleft\lfloor \frac{L}{2k} \mright\rfloor \right\} : d_m(\omega,x) \leq R \right\}
		\]
		and
		\[
			I_> \coloneqq \left\{m \in \left\{1, \ldots, \mleft\lfloor \frac{L}{2k} \mright\rfloor \right\} : d_m(\omega,x) > R \right\}.
		\]
		If $m \in I_\leq$, then every $y \in I_m$ satisfies
		\[
			\dist_{L\T}(y, x + x_L(\omega)) \leq R + 2k.
		\]
		For all sufficiently large $L$, we have $R+ 2k < L/2$, and hence the set
		\[
			\{ y \in L\T : \dist_{L\T}(y, x + x_L(\omega)) \leq R + 2k \}
		\]
		has length $2R + 4k$.
		Since the $I_m$ are disjoint and of length $2k$, we thus obtain uniformly in $(\omega,x) \in \widetilde{\mathfrak{G}}_{L}$,
		\begin{equation}\label{eq:bdI<}
			|I_\leq| \leq \frac{2R+4k}{2k} \lesssim_{k,\sigma} \log(L).
		\end{equation}
		Next, if $m \in I_>$, we can write $d_m(\omega,x) =R + r_m(\omega,x)$ with $r_m(\omega,x) > 0$. Then, by \eqref{eq:QH1Im} we get
		\begin{equation}\label{eq:QH1Im2}
			\smallnorm{\widetilde{\mathcal{Q}}_L(\omega,x)}_{H^1(I_m)}^2
			\lesssim_{k,\sigma}
			Le^{-2cd_m(\omega,x)}
			=
			e^{-2cr_m(\omega,x)}.
		\end{equation}
		Now, for $n \in \N$ let 
		\[
			S_n \coloneqq \{ m \in I_{>} : 2kn < r_m(\omega,x) \leq 2k(n+1)\}.
		\]
		If $m \in S_n$, we have
		\[
			I_m \subseteq \{  y \in L\T: R + 2kn < \dist_{L\T}(y, x + x_L(\omega)) \leq R + 2k(n+2) \}.
		\]
		This set has length at most $8k$, and since the intervals $I_m$ are disjoint and have length $2k$, we obtain
		\[
			|S_n| \leq 4.
		\]
		Hence, by \eqref{eq:QH1Im2},
		\begin{align}\label{eq:bdI>}
			\sum_{m \in I_>}
			\min\mleft(\smallnorm{\widetilde{\mathcal{Q}}_L(\omega,x)}_{H^1(I_m)}^2, 1\mright)
			&\lesssim_{k,\sigma}
			\sum_{m \in I_>}
			e^{-2cr_m(\omega,x)}
			\nonumber
			\\
			&\lesssim_{k,\sigma}
			\sum_{n=0}^{\infty}
			e^{-2c(2kn)}
			=
			\frac{1}{1 - e^{-4ck}},
		\end{align}
		uniformly in $(\omega,x) \in \widetilde{\mathfrak{G}}_{L}$.
		Combining \eqref{eq:bdI<} with \eqref{eq:bdI>}, we obtain
		\begin{align*}
			\sum_{m=1}^{\lfloor \frac{L}{2k}\rfloor} 
			\min\mleft(\smallnorm{\widetilde{\mathcal{Q}}_L(\omega,x)}_{H^1(I_m)}^2, 1\mright)
			&\leq
			\sum_{m \in I_\leq}
			1
			+
			\sum_{m \in I_>}
			\min\mleft(\smallnorm{\widetilde{\mathcal{Q}}_L(\omega,x)}_{H^1(I_m)}^2, 1\mright)
			\nonumber\\
			&\lesssim_{k,\sigma}
			\log(L),
		\end{align*}
		uniformly over $(\omega,x) \in \widetilde{\mathfrak{G}}_{L}$. Thus,
		\begin{align}\label{eq:bdtildeQ}
			\frac{4k}{L}
			\sum_{m=1}^{\lfloor \frac{L}{2k}\rfloor}  \widetilde{\mathbb{E}}\mleft[
			\min\mleft(\smallnorm{\widetilde{\mathcal{Q}}_L}_{H^1(I_m)}^2, 1\mright) \mathbbm{1}_{\widetilde{\mathfrak{G}}_{L}}\mright]
			&=
			\frac{4k}{L}
			\widetilde{\mathbb{E}}\mleft[
			\sum_{m=1}^{\lfloor \frac{L}{2k}\rfloor}  
			\min\mleft(\smallnorm{\widetilde{\mathcal{Q}}_L}_{H^1(I_m)}^2, 1\mright) \mathbbm{1}_{\widetilde{\mathfrak{G}}_{L}}\mright]
			\nonumber\\
			&\lesssim_{k,\sigma} \frac{\log(L)}{L}.
		\end{align}
		Combining \eqref{eq:EdectildeV}, \eqref{eq:EmeanU}, \eqref{eq:EWsmall}, \eqref{eq:UQR}, \eqref{eq:bdtildeR}, and \eqref{eq:bdtildeQ}, we obtain
		\begin{equation}\label{eq:limsupV}
			\limsup_{L \to \infty}
			\widetilde{\mathbb{E}}\mleft[ \min\mleft(\smallnorm{\widetilde{V}_L}_{C^{h}([-k,k])}^2, 1\mright) \mathbbm{1}_{\widetilde{\mathfrak{G}}_{L}}\mright]
			\leq
			C_1(k,\sigma) 
			(
			\tau
			+
			e(\zeta_0 + \tau)
			),
		\end{equation}
		for some $C_1(k, \sigma) > 0$. We now choose the parameters. Let $\overline{\eta}>0$. Since $e(a) \to 0$ as $a \to 0$, there is $\overline{a} = \overline{a}(k, \sigma, \overline{\eta})>0$ such that
		\[
			C_1(k, \sigma) e(a) \leq \frac{\overline{\eta}}{2} \qquad \text{for all } 0 < a \leq \overline{a}.
		\]
		Choose 
		\[
			\zeta_0 \coloneqq \frac{1}{2} \min(m(\sigma), \overline{a}), 
			\qquad 
			\tau \coloneqq
			\frac{1}{2}
			\min \mleft(\tau_0(\sigma), \overline{a}, \frac{\overline{\eta} \zeta_0}{C_0(\sigma)}, \frac{\overline{\eta}}{C_1(k,\sigma)}\mright).
		\]
		Finally, choose $0 < \eps < \eps_0(\sigma, \tau)$ sufficiently small and $M \geq M_0 = M_0(\sigma,\eps, \tau,\zeta_0)$, $N = N(M, \sigma, \eps, \tau)$ sufficiently large so that \Cref{cor:stabU} applies. For these choices, we set $\widetilde{\mathfrak{G}}_{L, \overline{\eta}}  \coloneqq \widetilde{\mathfrak{G}}_{L}$. Then, by \eqref{eq:probTildeG},
		\[
			\liminf_{L \to \infty} \widetilde{\mathbb{P}}(\widetilde{\mathfrak{G}}_{L, \overline{\eta}}) \geq 1 - C_0(\sigma)\frac{\tau}{\zeta_0} \geq 1- \overline{\eta}.
		\]
		Moreover, since $\zeta_0 + \tau \leq \overline{a}$, we have
		\[
			C_1(k,\sigma) e(\zeta_0 + \tau) \leq \frac{\overline{\eta}}{2},
		\]
		and by the choice of $\tau$, also $C_1(k,\sigma) \tau \leq \overline{\eta}/2$.
		Hence, by \eqref{eq:limsupV} we obtain
		\[
			\limsup_{L \to \infty} \widetilde{\mathbb{E}}\mleft[ 	\min\mleft(\smallnorm{\widetilde{V}_L}_{C^{h}([-k,k])}^2, 1\mright) \mathbbm{1}_{\widetilde{\mathfrak{G}}_{L, \overline{\eta}}}\mright]
			\leq \overline{\eta}.
		\]
		This concludes the proof of \Cref{prop:Vto0}.
	\end{proof}
	\begin{corollary}\label{cor:Vto0}
		For any $\eta_0>0$,
		\[
			\lim_{L \to \infty} \widetilde{\mathbb{P}} 	\mleft(\smallnorm{\widetilde{V}_L}_{C^{h}([-k,k])}  > \eta_0\mright) = 0.
		\]
		Equivalently, $\smallnorm{\widetilde{V}_L}_{C^{h}([-k,k])}  \to 0$ in probability.
	\end{corollary}
	\begin{proof}
		Fix $\eta_0>0$, $\overline{\eta}>0$, and let $\widetilde{\mathfrak{G}}_{L, \overline{\eta}}$ be as in \Cref{prop:Vto0}. Then, 
		\[
			\widetilde{\mathbb{P}}\mleft(\smallnorm{\widetilde{V}_L}_{C^{h}([-k,k])}  > \eta_0\mright) 
			\leq 
			\widetilde{\mathbb{P}}(\widetilde{\mathfrak{G}}_{L, \overline{\eta}}^{\mathsf{c}})
			+
		 	\widetilde{\mathbb{P}}\mleft(\mleft\{\smallnorm{\widetilde{V}_L}_{C^{h}([-k,k])}  > \eta_0 \mright\} \cap \widetilde{\mathfrak{G}}_{L, \overline{\eta}} \mright).
		\]
		Now, on $\mleft\{\smallnorm{\widetilde{V}_L}_{C^{h}([-k,k])}  > \eta_0 \mright\}$ we have
		\[
			\min\mleft(\smallnorm{\widetilde{V}_L}_{C^{h}([-k,k])}^2, 1\mright) \geq \min(\eta_0^2,1).
		\]
		Thus, 
		\[
			\widetilde{\mathbb{P}}\mleft(\mleft\{\smallnorm{\widetilde{V}_L}_{C^{h}([-k,k])}  > \eta_0 \mright\} \cap \widetilde{\mathfrak{G}}_{L, \overline{\eta}} \mright)
			\leq
			\frac{1}{\min(\eta_0^2,1)} \widetilde{\mathbb{E}}\mleft[ \min\mleft(\smallnorm{\widetilde{V}_L}_{C^{h}([-k,k])}^2, 1\mright) \mathbbm{1}_{\widetilde{\mathfrak{G}}_{L, \overline{\eta}} } \mright].
		\]
		Combining the previous estimates with \Cref{prop:Vto0} and taking $\limsup_{L \to \infty}$, we conclude
		\[
			\limsup_{L\to \infty} \widetilde{\mathbb{P}}\mleft(\smallnorm{\widetilde{V}_L}_{C^{h}([-k,k])}  > \eta_0\mright) \leq \overline{\eta} + \frac{\overline{\eta}}{\min(\eta_0^2,1)}
		\]
		Since $\overline{\eta}>0$ was arbitrary and $\eta_0> 0$ is fixed, this concludes the proof.
	\end{proof}
	\begin{proof}[Proof of \Cref{prop:charactLim}]
		We have to show that $\ell = 0$. Let $\eta_0 > 0$. Then, using that $F$ is Lipschitz continuous and bounded, we obtain
		\begin{equation}\label{eq:bdLipF}
			\big\lvert \widetilde{\mathbb{E}}[F(\widetilde{X}_L + \widetilde{V}_L) - F(\widetilde{X}_L)]\big\rvert
			\leq
			\Lip(F) \eta_0
			+
			2
			\norm{F}_\infty \widetilde{\mathbb{P}}\mleft(\smallnorm{\widetilde{V}_L}_{C^{h}([-k,k])}  > \eta_0\mright).
		\end{equation}
		Hence, by \eqref{eq:subseqlimsup2}, \eqref{eq:bdLipF}, and \Cref{cor:Vto0} we have
		\begin{align*}
			\ell 
			&\leq
			\limsup_{L \to \infty} \big\lvert \widetilde{\mathbb{E}}[F(\widetilde{X}_L + \widetilde{V}_L) - F(\widetilde{X}_L)]\big\rvert
			\\
			&\leq
			\Lip(F) \eta_0.
		\end{align*}
		Since $\eta_0>0$ was arbitrary, we obtain $\ell = 0$, which concludes the proof.
	\end{proof}
	\begin{proof}[Proof of \Cref{thm:conv} (ii)]
		For $k \in \N \setminus \{0\}$ and $L>2k$, define the restrictions onto $[-k,k]$
		\[
			r_k \colon C_{\loc}^{0,h}(\R) \to C^{0,h}([-k,k]), \qquad r_k(u) \coloneqq 
			u \big|_{[-k,k]},
		\]
		\[
			r_k^L \colon C^{0,h}(L\T) \to C^{0,h}([-k,k]), \qquad r_k^L(u) \coloneqq 
			u \big|_{[-k,k]},
		\]
		and the constant extension
		\[
			e_k \colon C^{0,h}([-k,k])  \to C_{\loc}^{0,h}(\R), \qquad e_k(f)(x) \coloneqq 
			\begin{cases}
				f(x) & \text{if}\ |x| \leq k, \\
				f(k) & \text{if}\ x>k, \\
				f(-k) & \text{if}\ x<-k.
			\end{cases}
		\]
		Finally, define the projections
		\[
			\pi_k \coloneqq e_k \circ r_k \colon C_{\loc}^{0,h}(\R) \to C_{\loc}^{0,h}(\R).
		\]
		Then, for any $u \in C_{\loc}^{0,h}(\R)$ and $j \leq k$ we have $\norm{u-\pi_k u}_{C^{h}([-j,j])} = 0$, and hence
		\[
			d(u, \pi_k u) 
			=
			\sum_{j=1}^{\infty} 2^{-j} \min\mleft(1, \norm{u-\pi_k u}_{C^{h}([-j,j])}\mright) 
			\leq
			\sum_{j=k+1}^{\infty} 2^{-j} 
			=
			2^{-k}.
		\]
		Hence, we have for any $F \colon C_{\loc}^{0,h}(\R) \to \R$ bounded and Lipschitz continuous,
		\begin{equation}\label{eq:bdFpi}
			|F(u) - F(\pi_k u) | \leq 2^{-k} \Lip(F) .
		\end{equation}
		Next, define
		\[
			\Phi_k \colon C^{0,h}([-k,k]) \to \R, \qquad \Phi_k(f) \coloneqq F(e_k f).
		\]
		Then, $\Phi_k$ is bounded and Lipschitz continuous since for $f,g \in C^{0,h}([-k,k])$
		\[
			| \Phi_k(f) - \Phi_k(g) | = | F(e_kf) - F(e_kg) | \leq \Lip(F)\, d(e_kf, e_kg),
		\]
		and for $j \in \N$ we have $\norm{e_kf - e_kg}_{C^{h}([-j,j])} \leq \norm{f - g}_{C^{h}([-k,k])}$, and hence
		\begin{equation*}
			d(e_kf, e_kg) 
			=
			\sum_{j=1}^{\infty} 2^{-j} \min\mleft(1, \norm{e_kf - e_kg}_{C^{h}([-j,j])}\mright) 
			\leq
			\norm{f - g}_{C^{h}([-k,k])},
		\end{equation*}
		so $\Lip(\Phi_k) \leq \Lip(F)$.
		Moreover, for any $u \in C_{\loc}^{0,h}(\R)$ we have
		\begin{equation}\label{eq:Fphi}
			(F\circ \pi_k)(u) = F(e_k(r_ku)) = \Phi_k(r_ku),
		\end{equation}
		and recalling \eqref{eq:defiota}, we have for $L > 2k$
		\[
			r_k \circ \iota_L = r_k^L.
		\]
		Hence, by \Cref{prop:charactLim}, we know that for any $k \in \N \setminus \{0\}$, $0 \leq h < 1/2$, and $\Phi \colon C^{0,h}([-k,k]) \to \R$ bounded and Lipschitz continuous, we have
		\begin{equation}\label{eq:convonk}
			\lim_{L \to \infty} \abs{ \int \Phi(r_k^Lu) \, \de\widetilde{\rho}_{L,\sigma,\alpha, \widetilde{\alpha}}(u) - \int \Phi(r_ku) \, \de \mu_{\mathrm{OU}}^{\widetilde{\alpha}}(u)} =0.
		\end{equation}
		Thus, by \eqref{eq:Fphi} and \eqref{eq:convonk},
		\begin{align}\label{eq:convonk2}
			\int (F\circ \pi_k) (u) \, \de\widetilde{\rho}_{L,\sigma,\alpha, \widetilde{\alpha}}^{\R}(u) 
			&=
			\int \Phi_k(r_ku) \, \de\widetilde{\rho}_{L,\sigma,\alpha, \widetilde{\alpha}}^{\R}(u) 
			\nonumber
			\\
			&=
			\int \Phi_k(r_k^Lu) \, \de\widetilde{\rho}_{L,\sigma,\alpha, \widetilde{\alpha}}(u) 
			\nonumber
			\\
			&\to
			\int \Phi_k(r_ku) \, \de \mu_{\mathrm{OU}}^{\widetilde{\alpha}}(u)
			=
			\int (F\circ \pi_k)(u) \, \de \mu_{\mathrm{OU}}^{\widetilde{\alpha}}(u),
		\end{align}
		as $L \to \infty$.
		All in all, we obtain for $L \geq 2k$
		\begin{align}
			&\abs{\int F(u) \, \de\widetilde{\rho}_{L,\sigma,\alpha, \widetilde{\alpha}}^{\R}(u)  - 
				\int F(u) \, \de \mu_{\mathrm{OU}}^{\widetilde{\alpha}}(u)
			}
			\nonumber
			\\
			&\qquad\leq
			\abs{\int (F- F \circ \pi_k)(u) \, \de\widetilde{\rho}_{L,\sigma,\alpha, \widetilde{\alpha}}^{\R}(u) }
			\label{eq:final1}
			\\
			&\qquad\phantom{=}+
			\abs{
				\int (F\circ \pi_k)  \, \de\widetilde{\rho}_{L,\sigma,\alpha, \widetilde{\alpha}}^{\R}
				-
				\int (F\circ \pi_k) \, \de \mu_{\mathrm{OU}}^{\widetilde{\alpha}}
			}
			\label{eq:final2}
			\\
			&\qquad\phantom{=}+
			\abs{\int (F \circ \pi_k - F)(u) \, \de \mu_{\mathrm{OU}}^{\widetilde{\alpha}}(u)}.
			\label{eq:final3}
		\end{align}
		By \eqref{eq:bdFpi}, we have
		\[
			\eqref{eq:final1} + \eqref{eq:final3} \leq 2^{-k+1} \Lip(F),
		\]
		and by \eqref{eq:convonk2} we have
		\[
			\eqref{eq:final2}
			\to 0,
		\]
		as $L \to \infty$. Hence,
		\[
			\limsup_{L \to \infty} 
			\abs{
			\int F(u) \, \de\widetilde{\rho}_{L,\sigma,\alpha, \widetilde{\alpha}}^{\R}(u)  - 
			\int F(u) \, \de \mu_{\mathrm{OU}}^{\widetilde{\alpha}}(u)
			}
			\leq 
			2^{-k+1} \Lip(F).
		\]
		Since this holds for all $k \in \N \setminus \{0\}$ and $F \colon C_{\loc}^{0,h}(\R) \to \R$ bounded and Lipschitz continuous, we obtain that $\widetilde{\rho}_{L,\sigma,\alpha, \widetilde{\alpha}}^{\R}$ converges weakly to $\mu_{\mathrm{OU}}^{\widetilde{\alpha}}$ in $C_{\loc}^{0,h}(\R)$. Since the embedding $C^{0,h}_{\loc}(\R) \hookrightarrow C^{h}_{\loc}(\R)$ is continuous, this implies that $\widetilde{\rho}_{L,\sigma,\alpha, \widetilde{\alpha}}^{\R}$ converges weakly to $\mu_{\mathrm{OU}}^{\widetilde{\alpha}}$ in $C_{\loc}^{h}(\R)$. Using \Cref{lem:tildeZtoZ}, we conclude that $\rho_{L, \sigma, \alpha}^{\R}$ converges weakly to $\mu_{\mathrm{OU}}^{\widetilde{\alpha}}$ in $C_{\loc}^{h}(\R)$ as $L \to \infty$. This concludes the proof of \Cref{thm:conv} (ii).
	\end{proof}
	\subsection{The subcritical case $\sigma < \sigma_0$}\label{subsec:subcritical}
	In this subsection we prove \Cref{thm:conv} (i), namely that when $\sigma < \sigma_0$, $\widetilde{\rho}_{L,\sigma,\alpha} \coloneqq \widetilde{\rho}_{L,\sigma,\alpha, \alpha}$ converges weakly to $\mu_{\mathrm{OU}}^{\alpha}$ as $L \to \infty$. We will set $\widetilde{\alpha} \coloneqq \alpha$, and let
	$\widetilde{Z}_{L,\sigma,\alpha} \coloneqq \widetilde{Z}_{L,\sigma,\alpha,\alpha}$, and
	\[
		f_{L, \sigma}(u) \coloneqq \frac{\sigma}{pL^{\frac{p}{2}-1}}\int_{L\T} |u|^p \, \de x \, \mathbbm{1}_{\{M(u) \leq KL\}}.
	\]
	We are going to follow the proof of the supercritical case given in \Cref{subsec:supercritical}. The main difference between the subcritical and supercritical regimes is that in the subcritical regime almost optimisers $V_L$ are small, which yields more directly an analogue of \Cref{cor:Vto0}. 
	\begin{proposition}\label{prop:adm_small}
		Let $\sigma < \sigma_0$, $\Law(X_L) = \mu_L^{\alpha}$, and
		\[
			\psi_L(t) \coloneqq \log \int e^{t f_{L, \sigma}(u)} \, \de \mu_L^{\alpha}(u),
		\]
		and let $V_L$ be a $\delta_L$-almost optimiser in the Bou\'e-Dupuis variational formula for $\psi_L(1) = \log \widetilde{Z}_{L, \sigma, \alpha}$, i.e.
		\begin{equation}\label{eq:almostOpt}
			\psi_L(1)
			\leq
			\E{f_{L,\sigma}(X_L + V_L(1)) - \frac{1}{2} \int_0^1 \smallnorm{\dot{V}_L(t)}^2_{H^1_\alpha} \, \de t} + \delta_L.
		\end{equation}
		Then, for $\theta \coloneqq \frac{\sigma_0 - \sigma}{2\sigma}$ and every $0 < \lambda \leq \theta$, we have
		\begin{equation}\label{eq:bdV_Ladm}
			\E{\int_0^1 \smallnorm{\dot{V}_L(t)}^2_{H^1_\alpha} \, \de t} 
			\leq 
			\frac{2}{\lambda} \psi_L(1+ \lambda) + 2\left(1 + \frac{1}{\lambda} \right) \delta_L.
		\end{equation}
		Furthermore, if $\delta_L = o(L)$, then
		\begin{equation}\label{eq:bdV_Ladm2}
			\E{\int_0^1 \smallnorm{\dot{V}_L(t)}^2_{H^1_\alpha} \, \de t} 
			=
			o_{\sigma}(L),
		\end{equation}
		as $L \to \infty$.
	\end{proposition}
	\begin{proof}
		By \Cref{lem:BD-applicability} we can apply \Cref{prop:QuantBD}. Thus, with $\nu_L \coloneqq \Law(X_L + V_{L}(1))$,
		\begin{equation}\label{eq:adm_small}
			\Ent(\nu_L \mid \widetilde{\rho}_{L,\sigma,\alpha} ) \leq \delta_L.
		\end{equation}
		Next, rearranging \eqref{eq:almostOpt}, we obtain
		\begin{equation}\label{eq:adm_small1}
			\frac{1}{2} \E{\int_0^1 \smallnorm{\dot{V}_L(t)}^2_{H^1_\alpha} \, \de t} 
			\leq
			\E{f_{L,\sigma}(X_L + V_L(1))} - \psi_L(1) + \delta_L.
		\end{equation}
		Now, applying \Cref{lem:Gibbs}, we obtain
		\begin{equation}\label{eq:adm_small2}
			\log \int e^{\lambda f_{L, \sigma}} \, \de \widetilde{\rho}_{L,\sigma,\alpha}
			\geq
			\int \lambda f_{L, \sigma} \, \de \nu_L - \Ent(\nu_L \mid \widetilde{\rho}_{L,\sigma,\alpha}).
		\end{equation}
		Combining \eqref{eq:adm_small} with \eqref{eq:adm_small2} yields
		\begin{equation}\label{eq:adm_small3}
			\E{f_{L,\sigma}(X_L + V_L(1))}
			=
			\frac{1}{\lambda} \int \lambda f_{L, \sigma} \, \de \nu_L
			\leq
			\frac{1}{\lambda}
			\left(
			\log \int e^{\lambda f_{L, \sigma}} \, \de \widetilde{\rho}_{L,\sigma,\alpha}
			+
			\delta_L
			\right).
		\end{equation}
		Next, we write
		\begin{equation*}
			\int e^{\lambda f_{L, \sigma}} \, \de \widetilde{\rho}_{L,\sigma,\alpha}
			=
			\frac{\int e^{(1+\lambda) f_{L, \sigma}} \, \de \mu_L^{\alpha}}{\int e^{f_{L, \sigma}} \, \de \mu_L^{\alpha}}
			=
			\exp(\psi_L(1+\lambda) - \psi_L(1)).
		\end{equation*}
		Thus, \eqref{eq:adm_small3} becomes
		\begin{equation}\label{eq:adm_small4}
			\E{f_{L,\sigma}(X_L + V_L(1))}
			\leq
			\frac{1}{\lambda}
			\left(
			\psi_L(1+\lambda) - \psi_L(1)
			+
			\delta_L
			\right).
		\end{equation}
		Now, combining \eqref{eq:adm_small1} with \eqref{eq:adm_small4}, we conclude
		\begin{align*}
			\frac{1}{2} \E{\int_0^1 \smallnorm{\dot{V}_L(t)}^2_{H^1_\alpha} \, \de t} 
			&\leq
			\frac{1}{\lambda}
			\left(
			\psi_L(1+\lambda) - \psi_L(1)
			+
			\delta_L
			\right) 
			+ 
			\delta_L
			\\
			&\leq
			\frac{1}{\lambda}
			\psi_L(1+\lambda)
			+ 
			\left( 1 + \frac{1}{\lambda}\right)
			\delta_L
		\end{align*}
		This proves \eqref{eq:bdV_Ladm}. To prove \eqref{eq:bdV_Ladm2}, we fix $\lambda = \frac{\theta}{2}$ and apply \Cref{cor:logZunif} to \eqref{eq:bdV_Ladm}.
	\end{proof}
	Now, let $V_L$ be an $e^{-L}$-almost optimiser in the Bou\'e-Dupuis variational formula for $\log \widetilde{Z}_{L, \sigma, \alpha}$. Then, by \Cref{prop:adm_small}, we have 
	\begin{equation}\label{eq:V_Lsmall}
		\E{\int_0^1 \smallnorm{\dot{V}_L(t)}^2_{H^1_\alpha} \, \de t} 
		=
		o_{\sigma}(L),
	\end{equation}
	as $L \to \infty$. As we will see below, the estimate \eqref{eq:V_Lsmall} together with the translation invariance argument from \Cref{subsec:supercritical} is enough to prove \Cref{thm:conv} (i). In particular, unlike in the supercritical regime, the analysis from \Cref{SEC:AlmostOptimiser} is not needed here.
	
	In the following, we are going to set up the translation invariance argument as in \Cref{subsec:supercritical}. Let $(\Omega, \mathcal{F}, \mathbb{P})$ be the underlying probability space and define as in \Cref{subsec:supercritical} a new probability space $(\widetilde{\Omega}, \widetilde{\mathcal{F}}, \widetilde{\mathbb{P}})$ with
	\[
		\widetilde{\Omega} \coloneqq \Omega \times L\T, \quad \widetilde{\mathcal{F}} \coloneqq \mathcal{F} \otimes \mathcal{B}(L\T), \quad \widetilde{\mathbb{P}} \coloneqq \mathbb{P} \otimes \frac{\de x}{L}, \quad \text{and} \quad \widetilde{\mathbb{E}} \coloneqq \mathbb{E}_{\widetilde{\mathbb{P}}},
	\]
	where $\de x$ denotes the Lebesgue measure on $L\T$.
	Furthermore, we define for $\omega \in \Omega$ and $x\in L \T$
	\[
		\widetilde{V}_L(\omega,x) \coloneqq \tau_x V_L(1,\omega).
	\]
	The following proposition is an analogue of \Cref{cor:Vto0}. Once this is established, the proof of the local convergence statement proceeds exactly as in the supercritical case.
	\begin{proposition}\label{prop:Vsmall}
		For any $k\in \N \setminus\{0\}$, $0 \leq h < 1/2$, and $\eta_0>0$,
		\[
			\lim_{L \to \infty} \widetilde{\mathbb{P}} 	\mleft(\smallnorm{\widetilde{V}_L}_{C^{h}([-k,k])}  > \eta_0\mright) = 0.
		\]
	\end{proposition}
	\begin{proof}
		By \Cref{lem:SobMor}, Fubini's theorem, Jensen's inequality, and \eqref{eq:V_Lsmall}, we have
		\begin{align*}
			\widetilde{\mathbb{E}}\mleft[\smallnorm{\widetilde{V}_L}_{C^{h}([-k,k])}^2 \mright]
			&\lesssim_{k}
			\widetilde{\mathbb{E}}\mleft[ \smallnorm{\widetilde{V}_L}_{H^1([-k,k])}^2 \mright]
			\\
			&=
			\mathbb{E}
			\mleft[ \int_{ L \T } \smallnorm{\tau_x V_L(1)}_{H^1([-k,k])}^2
			\, \frac{\de x}{L}
			\mright]
			\\
			&=
			\frac{1}{L} 
			\mathbb{E}
			\mleft[ \int_{ L \T } \int_{-k}^k |V_L(1)(y-x)|^2 + |\partial_y V_L(1)(y-x)|^2 \, \de y
			\, \de x
			\mright]
			\\
			&=
			\frac{2k}{L} 
			\mathbb{E}
			\mleft[  \smallnorm{V_L(1)}_{H^1(L\T)}^2
			\mright]
			\\
			&\lesssim
			\frac{2k}{L} 
			\E{\int_0^1 \smallnorm{\dot{V}_L(t)}^2_{H^1_\alpha} \, \de t} 
			\\
			&=
			o_{k,\sigma}(1),
		\end{align*}
		as $L \to \infty$. Applying Markov's inequality completes the proof.
	\end{proof}
	\begin{proof}[Proof of \Cref{thm:conv} (i)]
		\Cref{prop:Vsmall} gives the subcritical analogue of \Cref{cor:Vto0}. Hence, the proof of \Cref{prop:charactLim} carries over verbatim and yields an analogue of \Cref{prop:charactLim} in the subcritical regime. The remainder of the proof of \Cref{thm:conv} (i) is then identical to that of \Cref{thm:conv} (ii).
	\end{proof}
	\subsection{The subcritical case for $K \leq 1/\sqrt{\alpha}$}\label{subsec:subcriticalSmallK}
	In this and the following subsection, we let $2 < p < 6$, $\alpha > 0$, and $0 < K \leq 1/\sqrt{\alpha}$. We use the same notation as before for the partition functions and the Gibbs measures. We first note that already for $\sigma = 0$, we have
	\begin{equation}\label{eq:massSmallK}
		\lim_{L \to \infty} \frac{1}{L} \log Z_{L, 0, \alpha}
		=
		\lim_{L \to \infty} \frac{1}{L} \log \mu_L^\alpha(M(u) \leq KL)
		=
		R(K),
	\end{equation}
	where 
	\[
		R(K) = - \frac {(K\sqrt{\alpha} - 1)^2}{2K}
	\]
	is strictly negative if $K < 1/\sqrt{\alpha}$. This will follow from \eqref{eq:logZSmallK} for $\sigma = 0$.
	Thus, in order to determine whether it is energetically favourable for a soliton to form, we compare the contribution of a Gaussian background with mass $Lx$ and a soliton of mass $L(K - x)$ with $LR(K)$, and let
	\[
		\sigma_0 \coloneqq \inf \mleft\{ \sigma > 0 : \sup_{x \in (0, K]} \widetilde{\mathscr{F}}_{\sigma}(x) > R(K) \mright\}.
	\]
	Recall here the magic function $\mathscr{F}_{\sigma}$ from \Cref{mainres:SSR} and $\widetilde{\mathscr{F}}_{\sigma}$ from \eqref{eq:def-F}. Since $0 < x \leq K \leq 1/\sqrt{\alpha}$, we have
	\[
		\widetilde{\mathscr{F}}_{\sigma}(x) = \max\mleft\{\mathscr{F}_{\sigma}(x), R(x)\mright\}.
	\]
	Moreover, $R(x) < R(K) = \mathscr{F}_{\sigma}(K)$ for $0 < x < K$. Hence, $\mathscr{F}_{\sigma}$ and $\widetilde{\mathscr{F}}_{\sigma}$ have the same maximum and the same maximisers.
	
	In the following, we write $\restr{\mathscr{F}_{\sigma}(x)}{\alpha = \alpha'}$ for the magic function with $\alpha$ replaced by $\alpha'$, while keeping $K$, $p$ and $\sigma$ fixed. With $c_p = (p + 2)/(6 - p)$ as in \Cref{prop:Maximiser}, we then obtain
	\begin{align*}
		\mathscr{F}_{\sigma}(x) - R(K)
		&=
		A_0 \sigma^{\frac{4}{6 - p}} (K - x)^{c_p} + \frac{1}{2K} - \frac{1}{2x}
		\\
		&=
		\frac{K - x}{2Kx} \left( 2K A_0 \sigma^{\frac{4}{6 - p}} x(K - x)^{c_p - 1} - 1 \right).
	\end{align*}
	In particular, this difference is independent of $\alpha$ and is equal to $\restr{\mathscr{F}_{\sigma}(x)}{\alpha = K^{-2}}$. Since $\mathscr{F}_{\sigma}(K) = R(K)$, the maximum of $\mathscr{F}_{\sigma}$ exceeds $R(K)$ if and only if
	\begin{equation}\label{eq:sigma0_der_smallK}
		2K A_0 \sigma^{\frac{4}{6 - p}} x(K - x)^{c_p - 1} > 1
	\end{equation}
	for some $0 < x < K$. Now, for $0 < x < K$, we have
	\[
		\frac{\de}{\de x} \left( x(K - x)^{c_p - 1} \right)
		=
		(K - x)^{c_p - 2} (K - c_p x).
	\]
	Thus, the maximum of $x(K - x)^{c_p - 1}$ is attained uniquely at $x = K/c_p$. Since the left hand side of \eqref{eq:sigma0_der_smallK} is strictly increasing in $\sigma$, it follows that $\sigma_0$ is determined by
	\[
		2K A_0 \sigma_0^{\frac{4}{6 - p}} \left(\frac{K}{c_p}\right)^{c_p} (c_p - 1)^{c_p - 1} = 1.
	\]
	Solving for $\sigma_0$ gives
	\begin{equation}\label{eq:formSigma0SmallK}
		\sigma_0
		=
		\frac{1}{K^2} \left( \frac{c_p^{c_p}}{2 A_0 (c_p - 1)^{c_p - 1}} \right)^{\frac{6 - p}{4}}.
	\end{equation}
	Moreover, the above computation shows that for $0 \leq \sigma < \sigma_0$, both $\mathscr{F}_{\sigma}$ and $\widetilde{\mathscr{F}}_{\sigma}$ attain their maximum $R(K)$ exactly at $x = K$, while for $\sigma = \sigma_0$, they attain their maximum $R(K)$ precisely at $x = K$ and $x = K/c_p$.
	Furthermore, we note that \eqref{eq:formSigma0SmallK} agrees with \eqref{eq:form_sigma_0} in the limit $\alpha \downarrow K^{-2}$ with $K$ fixed, since then $\xi \to 1/c_p$. For $p = 4$, we have $A_0 = 1/96$ and $c_4 = 3$, see the proof of \Cref{lem:p=4}. Thus, we have $\sigma_0 = 18/K^2$ for $p  = 4$.
	
	Next, we note that for any $\sigma \geq 0$ and $\alpha' > K^{-2}$, we have $K > 1/\sqrt{\alpha'}$ and
	\begin{align}\label{eq:changeAlphaSmallK}
		\restr{\mathscr{F}_{\sigma}(x)}{\alpha = \alpha'}
		&=
		A_0 \sigma^{\frac{4}{6 - p}} (K - x)^{c_p} - \frac{\alpha'}{2}K + \sqrt{\alpha'} - \frac{1}{2x}
		\nonumber
		\\
		&=
		\mathscr{F}_{\sigma}(x) - R(K) - \frac{K}{2} \left( \sqrt{\alpha'} - \frac{1}{K} \right)^2.
	\end{align}
	Here, both $\mathscr{F}_{\sigma}(x)$ and $R(K)$ on the right hand side are evaluated at the original $\alpha$.
	\begin{proposition}\label{prop:subcriticalSmallK}
		Let $0 < K \leq 1/\sqrt{\alpha}$ and $\sigma_0$ be given by \eqref{eq:formSigma0SmallK}. Then, for $0 \leq \sigma \leq \sigma_0$,
		\begin{equation}\label{eq:logZSmallK}
			\lim_{L \to \infty} \frac{1}{L} \log Z_{L, \sigma, \alpha}
			=
			\sup_{x \in (0, K]} \widetilde{\mathscr{F}}_{\sigma}(x)
			=
			R(K).
		\end{equation}
		Moreover,
		\[
			\lim_{L \to \infty} \frac{1}{L} \Ent\mleft( \mu_L^\alpha \mid \widetilde{\rho}_{L,\sigma,\alpha}\mright) = 0.
		\]
		Finally, if $0 \leq \sigma < \sigma_0$, then, with $\widetilde{\alpha} \coloneqq K^{-2}$, we have
		\[
			\rho_{L, \sigma, \alpha}^{\R} \to \mu_{\mathrm{OU}}^{\widetilde{\alpha}}
		\]
		weakly in $C_{\loc}^{h}(\R)$ for every $0 \leq h < 1/2$ as $L \to \infty$.
	\end{proposition}
	\begin{proof}
		\textbf{Step 1.} Log-partition function asymptotics. Let $0 \leq \sigma \leq \sigma_0$. By \eqref{eq:changeAlphaSmallK}, we have for any $\alpha' > K^{-2}$
		\[
			\sup_{x \in (0, K]} \restr{\mathscr{F}_{\sigma}(x)}{\alpha = \alpha'}
			=
			- \frac{K}{2}\mleft(\sqrt{\alpha'} - \frac{1}{K}\mright)^2
			<
			0.
		\]
		Hence, by monotonicity and continuity of $\sup_{x \in (0, K]} \restr{\mathscr{F}_{\sigma}(x)}{\alpha = \alpha'}$ in $\sigma$ and by \eqref{eq:sigma_0tildeF}, we have $\sigma < \sigma_0(K, p, \alpha')$. Here, $\sigma_0(K,p,\alpha')$ denotes the value given by \eqref{eq:form_sigma_0} with $\alpha$ replaced by $\alpha'$. Thus, for $\sigma > 0$, applying \Cref{thm:logpartfct} with $\alpha$ replaced by $\alpha'$ gives
		\[
			\lim_{L \to \infty} \frac{1}{L} \log Z_{L, \sigma, \alpha'} = 0.
		\]
		For $\sigma=0$, the same limit follows from \Cref{lem:MassGauss,lem:LargeDeviationEstimate}, since $K > 1/\sqrt{\alpha'}$.
		
		Let $0 < \eps < K/2$ and set $\alpha' \coloneqq (K - \eps)^{-2}$. By \Cref{lem:ChangeOfMeasures} we have
		\begin{align*}
			c(\alpha, \alpha') e^{\frac{\alpha' - \alpha}{2}(K - 2\eps)L}
			\mu_L^{\alpha'}\mleft( (K - 2\eps)L \leq M(u) \leq KL \mright)
			& \leq Z_{L, 0, \alpha}
			\\
			&\leq Z_{L, \sigma, \alpha}
			\\
			&\leq c(\alpha, \alpha') e^{\frac{\alpha' - \alpha}{2}KL} Z_{L, \sigma, \alpha'}.
		\end{align*}
		Since $1/\sqrt{\alpha'} = K - \eps$, the probability on the left hand side converges to $1$ as $L \to \infty$ by \Cref{lem:MassGauss,lem:LargeDeviationEstimate}. Thus, using \Cref{lem:ChangeOfMeasures} once more,
		\begin{align*}
			\sqrt{\alpha} - \sqrt{\alpha'} + \frac{\alpha' - \alpha}{2}(K - 2\eps)
			&\leq \liminf_{L \to \infty} \frac{1}{L} \log Z_{L, \sigma, \alpha}
			\\
			&\leq \limsup_{L \to \infty} \frac{1}{L} \log Z_{L, \sigma, \alpha}
			\\
			&\leq \sqrt{\alpha} - \sqrt{\alpha'} + \frac{\alpha' - \alpha}{2}K.
		\end{align*}
		Letting $\eps \downarrow 0$, both the upper and lower bound converge to
		\[
			\sqrt{\alpha} - \frac{1}{K} + \frac{K^{-2} - \alpha}{2}K = R(K).
		\]
		This proves  \eqref{eq:logZSmallK}. Since
		\[
			1 \leq \widetilde{Z}_{L, \sigma, \alpha}
			= Z_{L, \sigma, \alpha} + \mu_L^\alpha(M(u) > KL)
			\leq Z_{L, \sigma, \alpha} + 1
		\]
		and $R(K) \leq 0$, we also obtain $\log \widetilde{Z}_{L, \sigma, \alpha} = o_\sigma(L)$, as $L \to \infty$. Thus,
		\begin{align*}
			0 &\leq \Ent\mleft( \mu_L^\alpha \mid \widetilde{\rho}_{L,\sigma,\alpha}\mright)
			\\
			&=
			\log \widetilde{Z}_{L, \sigma, \alpha} 
			- 
			\mathbb{E}_{\mu_L^\alpha} \mleft[ \frac{\sigma}{pL^{\frac{p}{2}-1}} \int_{L\T} |u(x)|^p \, \de x \, \mathbbm{1}_{\{ M(u) \leq KL \}} \mright]
			\\
			&\leq
			\log \widetilde{Z}_{L, \sigma, \alpha} 
			= o_\sigma(L),
		\end{align*}
		as $L \to \infty$. This proves the entropy bound.
		
		\textbf{Step 2.} Smallness of almost optimisers. From now on let $0 \leq \sigma < \sigma_0$. We set $\widetilde{\alpha} \coloneqq K^{-2}$ and let $X_L \coloneqq X_{L}^{\widetilde{\alpha}}(1) \sim \mu_L^{\widetilde{\alpha}}$ be as in \eqref{def:X_L(t)}. We are going to follow the argument from \Cref{subsec:subcritical}. However, since $K = 1/\sqrt{\widetilde{\alpha}}$, we cannot use the estimate in \eqref{eq:diffZtilde}. Instead, we define
		\[
			f_{L, \sigma}(u) \coloneqq
			\begin{cases}
				\displaystyle \frac{\sigma}{pL^{\frac{p}{2} - 1}} \int_{L\T} |u|^p \, \de x
				- \frac{\widetilde{\alpha} - \alpha}{2} (KL - M(u)),
				& \text{if } M(u) \leq KL, \\
				-L, & \text{if } M(u) > KL,
			\end{cases}
		\]
		and let
		\[
			\psi_L(t) \coloneqq \log \int e^{t f_{L, \sigma}(u)} \, \de\mu_L^{\widetilde{\alpha}}(u).
		\]
		By \Cref{lem:ChangeOfMeasures},
		\begin{align}\label{eq:psiSmallK}
			e^{\psi_L(1)}
			&=
			 \int \exp(\frac{\sigma}{pL^{\frac{p}{2} - 1}} \int_{L\T} |u|^p \, \de x - \frac{\widetilde{\alpha} - \alpha}{2} (KL - M(u)))
			 \mathbbm{1}_{\{ M(u) \leq KL \}} \, \de\mu_L^{\widetilde{\alpha}}(u)
			 \nonumber
			 \\
			 &\qquad+
			 e^{-L} \mu_L^{\widetilde{\alpha}}(M(u) > KL)
			\nonumber
			\\
			&=
			\frac{Z_{L, \sigma, \alpha}}{c(\alpha, \widetilde{\alpha}) e^{\frac{\widetilde{\alpha} - \alpha}{2} KL}}
			+
			e^{-L} \mu_L^{\widetilde{\alpha}}(M(u) > KL).
		\end{align}
		Since
		\[
			\log c(\alpha, \widetilde{\alpha}) + \frac{\widetilde{\alpha} - \alpha}{2} KL
			=
			L \mleft( \sqrt{\alpha} - \sqrt{\widetilde{\alpha}} + \frac{\widetilde{\alpha} - \alpha}{2} K \mright) + o(1)
			=
			L R(K) + o(1),
		\]
		it follows from \eqref{eq:logZSmallK} and \eqref{eq:psiSmallK} that $\psi_L(1) = o_\sigma(L)$. Next, choose $r = r(\sigma) > 1$ such that $r\sigma < \sigma_0$. Since $\widetilde{\alpha} \geq \alpha$, we have $r f_{L, \sigma} \leq f_{L, r\sigma}$. Thus, by Jensen's inequality applied to $x^r$ and the above argument with $\sigma$ replaced by $r\sigma$, we obtain
		\begin{equation}\label{eq:psiSmallKr}
			r \psi_L(1) \leq \psi_L(r)
			\leq \log \int e^{f_{L, r\sigma}(u)} \, \de\mu_L^{\widetilde{\alpha}}(u)
			= o_\sigma(L).
		\end{equation}
		Next, we note that by \Cref{lem:BD-applicability} we can apply \Cref{prop:BD,prop:QuantBD} to both $f_{L, \sigma}$ and $r f_{L, \sigma}$. Now, let $V_L \in \mathbb{H}^1_a$ be a $\delta_L$-almost optimiser for the Bou\'e-Dupuis variational formula for $\psi_L(1)$, i.e.
		\[
			\psi_L(1) \leq \E{ f_{L, \sigma}(X_L + V_L(1)) - \frac{1}{2} \int_0^1 \smallnorm{\dot{V}_L(t)}_{H^1_{\widetilde{\alpha}}}^2 \, \de t } + \delta_L.
		\]
		Inserting $V_L$ into the variational formula for $\psi_L(r)$, we obtain
		\begin{align*}
			\psi_L(r)
			&\geq
			\E{ r f_{L, \sigma}(X_L + V_L(1)) - \frac{1}{2} \int_0^1 \smallnorm{\dot{V}_L(t)}_{H^1_{\widetilde{\alpha}}}^2 \, \de t }
			\\
			&\geq
			r \psi_L(1) - r\delta_L
			+
			\frac{r - 1}{2} \E{\int_0^1 \smallnorm{\dot{V}_L(t)}_{H^1_{\widetilde{\alpha}}}^2 \, \de t}.
		\end{align*}
		Hence, by \eqref{eq:psiSmallKr}, for any choice of $\delta_L = o(L)$, we get
		\begin{equation}\label{eq:driftSmallK}
			\E{\int_0^1 \smallnorm{\dot{V}_L(t)}_{H^1_{\widetilde{\alpha}}}^2 \, \de t}
			\leq
			\frac{2}{r - 1} \mleft( \psi_L(r) - r\psi_L(1) + r\delta_L \mright)
			=
			o_{\sigma}(L),
		\end{equation}
		as $L \to \infty$.
		
		\textbf{Step 3.} Comparison with $\rho_{L, \sigma, \alpha}$. We now choose $\delta_L = e^{-L}$, so that the right hand side of \eqref{eq:driftSmallK} is $o_\sigma(L)$. Let $Y_L \coloneqq X_L + V_L(1)$, $\nu_L \coloneqq \Law_{\mathbb{P}}(Y_L)$, and let
		\[
			\de\rho_{f_{L, \sigma}}(u) \coloneqq \frac{1}{Z_{f_{L,\sigma}}} e^{f_{L, \sigma}(u)} \, \de\mu_L^{\widetilde{\alpha}}(u),
		\]
		with
		\[
			Z_{f_{L,\sigma}} \coloneqq \int e^{f_{L, \sigma}(u)} \, \de\mu_L^{\widetilde{\alpha}}(u) =  e^{\psi_L(1)}.
		\]
		By \Cref{prop:QuantBD} and Pinsker's inequality,
		\begin{equation}\label{eq:TV1}
			d_{\mathrm{TV}}(\nu_L, \rho_{f_{L, \sigma}})
			\leq
			\sqrt{\frac{1}{2}\Ent(\nu_L \mid \rho_{f_{L, \sigma}})}
			\leq
			\frac{1}{\sqrt{2}} e^{-L/2}.
		\end{equation}
		Let $A \coloneqq \{M(u) \leq KL\}$. For any measurable set $B$, we have by the definition of $f_{L, \sigma}$ and \Cref{lem:ChangeOfMeasures}
		\begin{align*}
			\rho_{f_{L, \sigma}}(A \cap B)
			&= e^{-\psi_L(1)} \int_{A \cap B} e^{f_{L, \sigma}(u)} \, \de\mu_L^{\widetilde{\alpha}}(u)
			\\
			&= \frac{e^{-\psi_L(1)} Z_{L, \sigma, \alpha}}{c(\alpha, \widetilde{\alpha}) e^{\frac{\widetilde{\alpha} - \alpha}{2} KL}}
			\rho_{L, \sigma, \alpha}(B)
			\\
			&\leq \rho_{L, \sigma, \alpha}(B),
		\end{align*}
		where we used \eqref{eq:psiSmallK} in the last step. Hence,
		\[
			\rho_{f_{L, \sigma}}(B) - \rho_{L, \sigma, \alpha}(B)
			=
			\rho_{f_{L, \sigma}}(A \cap B) - \rho_{L, \sigma, \alpha}(A \cap B)
			+
			\rho_{f_{L, \sigma}}(B \cap A^{\mathsf{c}})
			\leq \rho_{f_{L, \sigma}}(A^{\mathsf{c}}).
		\]
		Since equality holds for $B = A^{\mathsf{c}}$, we obtain
		\begin{equation}\label{eq:TV2}
			d_{\mathrm{TV}}(\rho_{f_{L, \sigma}}, \rho_{L, \sigma, \alpha})
			=
			\rho_{f_{L, \sigma}}(A^{\mathsf{c}})
			=
			e^{-L - \psi_L(1)} \mu_L^{\widetilde{\alpha}}(A^{\mathsf{c}})
			\leq e^{-L + o_\sigma(L)},
		\end{equation}
		where we used that $\psi_L(1) = o_\sigma(L)$.
		Combining \eqref{eq:TV1} and \eqref{eq:TV2}, we obtain
		\begin{equation}\label{eq:TVsmallK}
			d_L \coloneqq d_{\mathrm{TV}}(\nu_L, \rho_{L, \sigma, \alpha})
			\leq \frac{1}{\sqrt{2}} e^{-L/2} + e^{-L + o_\sigma(L)} \to 0,
		\end{equation}
		as $L \to \infty$.
		
		\textbf{Step 4.} Weak convergence. Since we have already compared $\nu_L$ with $\rho_{L, \sigma, \alpha}$ in \eqref{eq:TVsmallK}, the reduction in \Cref{lem:tildeZtoZ} is not needed here. We now repeat the translation invariance argument from \Cref{subsec:supercritical}. On the probability space $(\widetilde{\Omega}, \widetilde{\mathcal{F}}, \widetilde{\mathbb{P}})$ introduced there, let 
		\[
			\widetilde{X}_L(\omega, x) \coloneqq \tau_x X_L(\omega),
			\qquad
			\widetilde{V}_L(\omega, x) \coloneqq \tau_x V_L(1, \omega),
		\]
		and let $\widetilde{\nu}_L \coloneqq \Law_{\widetilde{\mathbb{P}}}(\widetilde{X}_L + \widetilde{V}_L)$. As in Step 1 and Step 2 of the proof of \Cref{lem:tildeV}, we have
		\[
			\widetilde{\nu}_L = \int_{L\T} (\tau_x)_{\#} \nu_L \, \frac{\de x}{L}
			\qquad \text{and} \qquad
			\Law_{\widetilde{\mathbb{P}}}(\widetilde{X}_L) = \mu_L^{\widetilde{\alpha}}.
		\]
		Since $\rho_{L, \sigma, \alpha}$ is invariant under spatial translations, we obtain for any measurable set $B$
		\begin{align*}
			\widetilde{\nu}_L(B) - \rho_{L, \sigma, \alpha}(B) 
			&=
			\int_{ L \T } \left( \nu_L(\tau_x^{-1} B) - \rho_{L, \sigma, \alpha}(\tau_x^{-1} B)\right) \frac{\de x}{L}
			\\
			&\leq
			\int_{ L \T } d_{\mathrm{TV}}(\nu_L, \rho_{L, \sigma, \alpha}) \,  \frac{\de x}{L}
			\\
			&=
			d_{\mathrm{TV}}(\nu_L, \rho_{L, \sigma, \alpha}),
		\end{align*}
		and thus, using additionally \eqref{eq:TVsmallK},
		\begin{equation}\label{eq:TV3}
			d_{\mathrm{TV}}(\widetilde{\nu}_L, \rho_{L, \sigma, \alpha})
			\leq d_{\mathrm{TV}}(\nu_L, \rho_{L, \sigma, \alpha}) \to 0,
		\end{equation}
		as $L \to \infty$. By \eqref{eq:driftSmallK}, we can repeat the proof of \Cref{prop:Vsmall} and obtain that for every $k \in \N \setminus \{0\}$ and $0 \leq h < 1/2$
		\[
			\smallnorm{\widetilde{V}_L}_{C^h([-k,k])} \to 0
		\]
		in probability with respect to $\widetilde{\mathbb{P}}$. Together with \eqref{eq:TV3} and \Cref{lem:muConv}, this allows us to repeat the argument leading to \eqref{eq:subseqlimsup2} and the proof of \Cref{prop:charactLim}, with $\widetilde{\rho}_{L,\sigma,\alpha,\widetilde{\alpha}}$ replaced by $\rho_{L,\sigma,\alpha}$. Finally, the argument in \eqref{eq:bdFpi}-\eqref{eq:final3}, together with the continuous embedding $C_{\loc}^{0,h}(\R) \hookrightarrow C_{\loc}^{h}(\R)$, concludes the proof.
	\end{proof}
	Before turning to the supercritical case, we prove the following coupling statement for arbitrary $K > 0$.
	\begin{proposition}
		Let $K > 0$ and $0 < \sigma < \sigma_0$, where $\sigma_0$ is given by \eqref{eq:form_sigma_0} if $K > 1/\sqrt{\alpha}$ and by \eqref{eq:formSigma0SmallK} otherwise. Set $\widetilde{\alpha} \coloneqq \max\{\alpha, K^{-2}\}$. Then there exist couplings $\Gamma_L$ of $\rho_{L, \sigma, \alpha}$ and $\mu_L^{\widetilde{\alpha}}$ such that, for every $\delta > 0$,
		\[
			\lim_{L \to \infty} \Gamma_L \mleft( \left\{ (u, X) : \smallnorm{u - X}_{H^1(L\T)}^2 > \delta L \right\} \mright) = 0.
		\]
	\end{proposition}
	\begin{proof}
		For $K > 1/\sqrt{\alpha}$, let $V_L$ be the $e^{-L}$-almost optimiser chosen immediately before \eqref{eq:V_Lsmall} in \Cref{subsec:subcritical}, while for $K \leq 1/\sqrt{\alpha}$, let $V_L$ be as in Step 3 of the proof of \Cref{prop:subcriticalSmallK}. In both cases, we let $X_L = X_L^{\widetilde{\alpha}}(1) \sim \mu_L^{\widetilde{\alpha}}$, $Y_L \coloneqq X_L + V_L(1)$ and $\nu_L \coloneqq \Law_{\mathbb{P}}(Y_L)$. By \eqref{eq:V_Lsmall} and \eqref{eq:driftSmallK}, respectively, we have
		\[
			\E{\int_0^1 \smallnorm{\dot{V}_L(t)}_{H^1_{\widetilde{\alpha}}}^2 \, \de t}
			= o_\sigma(L).
		\]
		Furthermore, we have
		\[
			d_L \coloneqq d_{\mathrm{TV}}(\nu_L, \rho_{L, \sigma, \alpha}) \to 0,
		\]
		as $L \to \infty$. For $K > 1/\sqrt{\alpha}$, this follows as in the proof of \eqref{eq:TVto0} with $\widetilde{\alpha} = \alpha$, while for $K \leq 1/\sqrt{\alpha}$, this is \eqref{eq:TVsmallK}.
		
		As in the proof of \eqref{eq:Coupling}, let $\mathcal{X}_L \coloneqq L^2(L\T)$ and $\Pi_L \coloneqq \Law_{\mathbb{P}}(Y_L, X_L)$. By Theorem 2.12 from \cite{Hollander}, there exists a maximal coupling $\kappa_L$ of $\rho_{L, \sigma, \alpha}$ and $\nu_L$ such that $\kappa_L(u \neq y) = d_L$. Furthermore, by the gluing lemma, see Lemma 5.3.2 and Remark 5.3.3 from \cite{Ambrosio}, there exists a probability measure $\Xi_L$ on $\mathcal{X}_L^3$, with coordinates denoted by $(u,y,X)$, such that
		\[
			(\pi_{1,2})_{\#} \Xi_L = \kappa_L \qquad \text{and} \qquad (\pi_{2,3})_{\#} \Xi_L = \Pi_L.
		\]
		Then, $\Gamma_L \coloneqq (\pi_{1,3})_{\#} \Xi_L$ is a coupling of $\rho_{L, \sigma, \alpha}$ and $\mu_L^{\widetilde{\alpha}}$. For $\delta > 0$, set
		\[
			B_{L,\delta} \coloneqq \left\{ (u,X) \in \mathcal{X}_L^2 : \smallnorm{u - X}_{H^1(L\T)}^2 > \delta L \right\}.
		\]
		Arguing as in the proof of \eqref{eq:Coupling} and using that $Y_L - X_L = V_L(1)$, we obtain
		\begin{align*}
			\Gamma_L(B_{L,\delta})
			&=
			\int \mathbbm{1}_{B_{L,\delta}}(u,X) \, \de \Xi_L(u,y,X)
			\\
			&\leq
			\Xi_L(u \neq y) + \int \mathbbm{1}_{B_{L,\delta}}(y,X) \, \de \Xi_L(u,y,X)
			\\
			&=
			\kappa_L(u \neq y) + \Pi_L(B_{L,\delta})
			\\
			&=
			d_L + \mathbb{P}\mleft( \smallnorm{V_L(1)}_{H^1(L\T)}^2 > \delta L \mright).
		\end{align*}
		By Markov's inequality and Jensen's inequality, we have
		\begin{align*}
			\mathbb{P}\mleft( \smallnorm{V_L(1)}_{H^1(L\T)}^2 > \delta L \mright)
			&\leq
			\frac{1}{\delta L} \E{\smallnorm{V_L(1)}_{H^1(L\T)}^2}
			\\
			&\lesssim
			\frac{1}{\delta L} \E{\int_0^1 \smallnorm{\dot{V}_L(t)}_{H^1_{\widetilde{\alpha}}}^2 \, \de t}
			\\
			&=
			o_{\sigma,\delta}(1),
		\end{align*}
		as $L \to \infty$. Since $d_L \to 0$ as $L \to \infty$ and since our construction of $\Gamma_L$ does not depend on $\delta$, this concludes the proof.
	\end{proof}
	\subsection{The supercritical case for $K \leq 1/\sqrt{\alpha}$}
	We now turn to the supercritical case. The main observation is that, when keeping $K$ and $\sigma$ fixed, we can replace $\alpha$ by a suitably chosen $\alpha' > K^{-2}$ in the analysis of almost optimisers without changing the mass of the soliton or the Gaussian reference measure and reuse most of the analysis from the supercritical case when $K > 1/\sqrt{\alpha}$.
	\begin{proposition}
		Let $0 < K \leq 1/\sqrt{\alpha}$ and $\sigma > \sigma_0$, where $\sigma_0$ is given by \eqref{eq:formSigma0SmallK}. Then, $\mathscr{F}_{\sigma}$ and $\widetilde{\mathscr{F}}_{\sigma}$ have the same unique maximiser $x_{\max}(\sigma)$. It is given by the unique solution in $(0, 2K/(1+c_p))$ of
		\[
		x^2(K - x)^{c_p - 1} = \frac{1}{2A_0 c_p} \sigma^{-\frac{4}{6 - p}}.
		\]
		Set $\widetilde{\alpha} \coloneqq (x_{\max}(\sigma))^{-2}$. Then,
		\begin{equation}\label{eq:logZSupercriticalSmallK}
			\lim_{L \to \infty} \frac{1}{L} \log Z_{L, \sigma, \alpha}
			=
			\widetilde{\mathscr{F}}_{\sigma}(x_{\max}(\sigma))
			=
			\mathscr{F}_{\sigma}(x_{\max}(\sigma)).
		\end{equation}
		Furthermore, there exists a sequence of solitons $Q_L$ satisfying
		\[
		\lim_{L \to \infty} \frac{1}{L} M(Q_L) = K - x_{\max}(\sigma),
		\]
		such that, for $X_L \sim \mu_L^{\widetilde{\alpha}}$,
		\begin{equation}\label{eq:EntSupercriticalSmallK}
			\lim_{L \to \infty} \frac{1}{L} \Ent\mleft( \Law(X_L + Q_L) \mid \widetilde{\rho}_{L, \sigma, \alpha, \widetilde{\alpha}} \mright) = 0.
		\end{equation}
		Moreover, there exist couplings $\Gamma_L$ of $\rho_{L,\sigma,\alpha}$ and $\mu_L^{\widetilde{\alpha}}$ such that, for every $\delta > 0$,
		\begin{equation*}
			\Gamma_L \mleft( \left\{ (u,X) : \inf_{x_0 \in L \T, \theta \in [0,2\pi)} \smallnorm{ u - X - e^{i\theta} Q_L(\cdot - x_0) }_{H^1(L\T)}^2 > \delta L \right\}  \mright) \to 0,
		\end{equation*}
		as $L \to \infty$. Here $Q_L$ denotes the restriction of the corresponding even soliton on $\R$ to $[-L/2,L/2]$, viewed as a function on $L\T$, and $Q_L(\cdot - x_0)$ denotes its translation on $L\T$.
		Finally,
		\[
			\rho_{L, \sigma, \alpha}^{\R} \to \mu_{\mathrm{OU}}^{\widetilde{\alpha}}
		\]
		weakly in $C_{\loc}^{h}(\R)$ for every $0 \leq h < 1/2$ as $L \to \infty$.
	\end{proposition}
	\begin{proof}
		\textbf{Step 1.} Choice of $\alpha'$. Since $\sup_{x \in (0, K]} \mathscr{F}_{\sigma}(x) > R(K)$, it follows from \eqref{eq:changeAlphaSmallK} that we can fix $\alpha' > K^{-2}$ sufficiently close to $K^{-2}$ such that
		\[
			\sup_{x \in (0, K]} \restr{\mathscr{F}_{\sigma}(x)}{\alpha = \alpha'} > 0.
		\]
		Since $\alpha' > K^{-2}$, we have $K > 1/\sqrt{\alpha'}$. Moreover, by continuity of $\sup_{x \in (0, K]} \restr{\mathscr{F}_{\sigma}(x)}{\alpha = \alpha'}$ in $\sigma$ and by \eqref{eq:sigma_0tildeF}, we have $\sigma > \sigma_0(K, p, \alpha')$. By \Cref{prop:Maximiser} (ii) and Step 1 of its proof, the functions $\mathscr{F}_{\sigma}$ and $\widetilde{\mathscr{F}}_{\sigma}$ with $\alpha$ replaced by $\alpha'$ have the same unique maximiser $x_{\max}(\sigma) \in (0, 2K/(1 + c_p))$. Moreover, by \Cref{prop:Maximiser} (iv), we have
		\[
			x_{\max}(\sigma) < \frac{1}{\sqrt{\alpha'}} < K.
		\]
		By \eqref{eq:changeAlphaSmallK}, the difference $\restr{\mathscr{F}_{\sigma}(x)}{\alpha = \alpha'} - \mathscr{F}_{\sigma}(x)$ is independent of $x$. Hence, $x_{\max}(\sigma)$ is also the unique maximiser of $\mathscr{F}_{\sigma}$ at the original $\alpha$. As observed at the beginning of \Cref{subsec:subcriticalSmallK}, the same holds for $\widetilde{\mathscr{F}}_{\sigma}$.
		We note that $\widetilde{\alpha} > \alpha' > K^{-2} \geq \alpha$ and suppress the dependence on the fixed parameter $\alpha'$ in the following.
		
		\textbf{Step 2.} Comparison of the two variational problems. Let $X_L = X_L^{\widetilde{\alpha}}(1)$ be as in \eqref{def:X_L(t)}, let $G$ and $I$ be as in \Cref{SEC:upper} and denote by $G'$ and $I'$ the corresponding functionals with $\alpha$ replaced by $\alpha'$. By \Cref{lem:BD-applicability} and \Cref{prop:BD} we have
		\begin{equation*}
			\log \widetilde{Z}_{L, \sigma, \alpha, \widetilde{\alpha}}
			= \sup_{V \in \mathbb{H}^1_a} \E{G(X_L, V)},
			\qquad \text{and} \qquad
			\log \widetilde{Z}_{L, \sigma, \alpha', \widetilde{\alpha}}
			= \sup_{V \in \mathbb{H}^1_a} \E{G'(X_L, V)}.
		\end{equation*}
		We claim that
		\begin{equation}\label{eq:compareZSmallK}
			\log \widetilde{Z}_{L, \sigma, \alpha, \widetilde{\alpha}}
			=
			\log \widetilde{Z}_{L, \sigma, \alpha', \widetilde{\alpha}}
			+ \frac{\alpha' - \alpha}{2} KL + o_\sigma(L),
		\end{equation}
		as $L \to \infty$. Indeed, for any $V \in \mathbb{H}^1_a$,
		\begin{equation}\label{eq:compareGSmallK}
			G(X_L, V) - G'(X_L, V)
			=
			\frac{\alpha' - \alpha}{2} M(X_L + V(1)) \mathbbm{1}_{\{M(X_L + V(1)) \leq KL\}}
			\leq \frac{\alpha' - \alpha}{2} KL.
		\end{equation}
		Taking expectations and the supremum over $V \in \mathbb{H}^1_a$ gives the upper bound in \eqref{eq:compareZSmallK}.

		For the lower bound we choose the deterministic drift
		\[
		V_L(t) \coloneqq t Q_L
		\]
		from \eqref{def:V}, where $Q_L$ is the even soliton constructed in \Cref{SEC:lower} with $\alpha$ replaced by $\alpha'$. From \eqref{eq:massQL}, we obtain
		\[
			\frac{1}{L} M(Q_L) \to K - x_{\max}(\sigma)
		\]
		and as shown immediately after \eqref{eq:massQL}, we have
		\begin{equation}\label{eq:lowerPrimeSmallK}
			\log \widetilde{Z}_{L, \sigma, \alpha', \widetilde{\alpha}}
			=
			\E{G'(X_L, V_L)} + o_\sigma(L),
		\end{equation}
		as $L \to \infty$.
		
		Let $F_L \coloneqq \{ M(X_L + Q_L) \leq KL \}$ as in \eqref{def:F_L}. Expanding the square and using \eqref{eq:lowerboundF} and \eqref{eq:L2X_L1}-\eqref{eq:crossXQ} with $\alpha$ replaced by $\alpha'$, we obtain
		\begin{align}\label{eq:massX+Q}
			\E{M(X_L + Q_L) \mathbbm{1}_{F_L}} \nonumber
			&=
			\E{M(X_L)} + M(Q_L) + o_\sigma(1) \nonumber
			\\
			&=
			KL + o_\sigma(L),
		\end{align}
		as $L \to \infty$, where we used \Cref{lem:MassGauss} in the last equality.
		Thus, by \eqref{eq:compareGSmallK}, \eqref{eq:lowerPrimeSmallK}, and \eqref{eq:massX+Q}, we get
		\begin{align*}
			\log \widetilde{Z}_{L, \sigma, \alpha, \widetilde{\alpha}}
			&\geq \E{G(X_L, V_L)}
			\\
			&= \E{G'(X_L, V_L)} + \frac{\alpha' - \alpha}{2} \E{M(X_L + Q_L) \mathbbm{1}_{F_L}}
			\\
			&= \log \widetilde{Z}_{L, \sigma, \alpha', \widetilde{\alpha}} + \frac{\alpha' - \alpha}{2} KL + o_\sigma(L),
		\end{align*}
		as $L \to \infty$. This proves \eqref{eq:compareZSmallK} and, at the same time, shows that
		\begin{equation}\label{eq:lowerSmallK}
			\log \widetilde{Z}_{L, \sigma, \alpha, \widetilde{\alpha}}
			=
			\E{G(X_L, V_L)} + o_\sigma(L).
		\end{equation}

		\textbf{Step 3.} Log-partition function asymptotics. Since $1/\sqrt{\widetilde{\alpha}} = x_{\max}(\sigma) < K$, we have by \Cref{lem:MassGauss,lem:LargeDeviationEstimate} that
		\[
			\mu_L^{\widetilde{\alpha}}(M(u) > KL) \leq e^{-cL}
		\]
		for sufficiently large $L$. Furthermore, since $\widetilde{\alpha} > \alpha' > \alpha$, we have
		\[
			\widetilde{Z}_{L, \sigma, \alpha, \widetilde{\alpha}} \geq 1
			\qquad \text{and} \qquad
			\widetilde{Z}_{L, \sigma, \alpha', \widetilde{\alpha}} \geq 1.
		\]
		Thus, following the proof of \eqref{eq:logChange}, we obtain
		\begin{align*}
			\log Z_{L, \sigma, \alpha}
			&=
			\log c(\alpha, \widetilde{\alpha}) + \log \widetilde{Z}_{L, \sigma, \alpha, \widetilde{\alpha}} + o(1),
			\shortintertext{and}
			\log Z_{L, \sigma, \alpha'}
			&=
			\log c(\alpha', \widetilde{\alpha}) + \log \widetilde{Z}_{L, \sigma, \alpha', \widetilde{\alpha}} + o(1),
		\end{align*}
			as $L \to \infty$. Subtracting the second identity from the first, we obtain
		\begin{align*}
			\log Z_{L, \sigma, \alpha} - \log Z_{L, \sigma, \alpha'}
			&=
			\log( \frac{c(\alpha, \widetilde{\alpha})}{c(\alpha', \widetilde{\alpha})})
			+
			\log \widetilde{Z}_{L, \sigma, \alpha, \widetilde{\alpha}} - \log \widetilde{Z}_{L, \sigma, \alpha', \widetilde{\alpha}} + o(1)
			\\
			&=
			\log( \frac{c(\alpha, \widetilde{\alpha})}{c(\alpha', \widetilde{\alpha})})
			+ \frac{\alpha' - \alpha}{2} KL + o_\sigma(L)
			\\
			&=
			L \left( \sqrt{\alpha} - \sqrt{\alpha'} + \frac{\alpha' - \alpha}{2} K \right) + o_\sigma(L),
		\end{align*}
		as $L \to \infty$, where we used \eqref{eq:compareZSmallK} in the second equality and \Cref{lem:ChangeOfMeasures} in the last equality. Dividing by $L$ and applying \Cref{thm:logpartfct} with $\alpha$ replaced by $\alpha'$, we obtain
		\begin{align*}
			\lim_{L \to \infty} \frac{1}{L} \log Z_{L, \sigma, \alpha}
			&=
			\restr{\mathscr{F}_{\sigma}(x_{\max}(\sigma))}{\alpha = \alpha'}
			+ \sqrt{\alpha} - \sqrt{\alpha'} + \frac{\alpha' - \alpha}{2} K
			\\
			&=
			\mathscr{F}_{\sigma}(x_{\max}(\sigma)),
		\end{align*}
		where the last equality follows from \eqref{eq:changeAlphaSmallK}. This proves \eqref{eq:logZSupercriticalSmallK}.
		
		\textbf{Step 4.} Proof of \eqref{eq:EntSupercriticalSmallK}. By \eqref{eq:lowerSmallK}, $V_L(t) = t Q_L$ is an $o_\sigma(L)$-almost optimiser for the variational problem associated with $\log \widetilde{Z}_{L, \sigma, \alpha, \widetilde{\alpha}}$. Hence, by \Cref{lem:BD-applicability} and \Cref{prop:QuantBD},
		\[
			\Ent\mleft( \Law(X_L + Q_L) \mid \widetilde{\rho}_{L, \sigma, \alpha, \widetilde{\alpha}} \mright) = o_\sigma(L),
		\]
		as $L \to \infty$.
		
		\textbf{Step 5.} Proof of \eqref{eq:SolRes2SmallK}. From now on, let $V_L \in \mathbb{H}^1_a$ be an $e^{-L}$-almost optimiser for the original variational problem, i.e.~as in \eqref{almostopt},
		\[
			\log \widetilde{Z}_{L, \sigma, \alpha, \widetilde{\alpha}} - e^{-L}
			\leq \E{G(X_L, V_L)}
			\leq \log \widetilde{Z}_{L, \sigma, \alpha, \widetilde{\alpha}}.
		\]
		We first show that $V_L$ is an $o_\sigma(L)$-almost optimiser for the variational problem with $\alpha$ replaced by $\alpha'$. Indeed, by \eqref{eq:compareGSmallK} and \eqref{eq:compareZSmallK}, we have
		\begin{align*}
			0 \leq \delta_L
			&\coloneqq
			\log \widetilde{Z}_{L, \sigma, \alpha', \widetilde{\alpha}} - \E{G'(X_L, V_L)}
			\\
			&\leq
			\log \widetilde{Z}_{L, \sigma, \alpha', \widetilde{\alpha}} - \log \widetilde{Z}_{L, \sigma, \alpha, \widetilde{\alpha}} + \frac{\alpha' - \alpha}{2} KL + e^{-L}
			\\
			&=
			o_\sigma(L),
		\end{align*}
		as $L \to \infty$.
		
		Next, we claim that the conclusions of \Cref{prop:Wsmall,prop:energyU} and \Cref{cor:stabU} hold with $\alpha$ replaced by $\alpha'$ and with $V_L$ chosen as above. Indeed, we repeat the arguments of \Cref{SEC:upper,SEC:AlmostOptimiser} with $G'$ and $I'$ in place of $G$ and $I$.
		In \Cref{SEC:upper}, we replace $e^{-L}$ by $\delta_L$ in \eqref{boundbyE1E2} and \eqref{logZbd1}. In the proof of \eqref{boundELM>}, we thus obtain
		\[
			\frac{4\delta_L}{ML} = \frac{o_\sigma(1)}{M}
		\]
		in place of $\frac{4e^{-L}}{ML}$. Hence, \eqref{boundELM>} still holds. Furthermore, \Cref{PROP:UPPER} holds with an additional $o_\sigma(L)$-term on the right hand side, so that \eqref{eq:upper_bound_intermediate} holds as stated. We can thus apply \Cref{prop:upper2} as before.
		Similarly, in the proofs of \Cref{prop:Wsmall,prop:energyU}, the additional error is absorbed into the $o(L)$-terms and the remainder of the proofs is unchanged.
		
		We thus obtain \eqref{eq:frakG}-\eqref{eq:meanUsmall} with $\alpha$ replaced by $\alpha'$. Arguing as in the proof of \eqref{eq:VcloseSoliton}, in particular applying \Cref{lem:compareSolitons} with $\alpha$ replaced by $\alpha'$, we obtain for every $\delta > 0$
		\[
			\lim_{L \to \infty} \mathbb{P}
			\mleft(
			\inf_{x_0 \in L\T, \theta \in [0, 2\pi)} \mediumnorm{V_L(1) - e^{i\theta}\tau_{x_0}Q_L}_{H^1(L\T)}^2
			> \delta L
			\mright)
			=0.
		\]
		We now return to the original $\alpha$. Let $Y_L \coloneqq X_L + V_L(1)$ and $\nu_L \coloneqq \Law_{\mathbb{P}}(Y_L)$. Since $V_L$ is an $e^{-L}$-almost optimiser for the original variational problem and $K > 1/\sqrt{\widetilde{\alpha}}$, we obtain as in the proof of \eqref{eq:TVto0}
		\[
			d_{\mathrm{TV}}(\nu_L, \rho_{L, \sigma, \alpha}) \to 0,
		\]
		as $L \to \infty$. The maximal coupling and the gluing argument following \eqref{eq:TVto0} now give \eqref{eq:SolRes2SmallK}.
		
		\textbf{Step 6.} Weak convergence. We use the notation from \Cref{subsec:supercritical} with $V_L$ chosen as in Step 5. Since $V_L$ is an $e^{-L}$-almost optimiser for the original variational problem, the proof of \Cref{lem:tildeV} carries over verbatim. Hence, \eqref{eq:LawtildeX} and \eqref{eq:subseqlimsup2} hold for the original $\alpha$.
		Furthermore, by Step 5, \eqref{eq:frakG}-\eqref{eq:close_u_tildeQ} hold with $\alpha$ replaced by $\alpha'$. Hence, the proofs of \Cref{prop:Vto0} and \Cref{cor:Vto0} carry over verbatim. Together with \eqref{eq:subseqlimsup2}, this allows us to repeat the proof of \Cref{prop:charactLim}.
		
		Finally, since $\widetilde{\alpha} > \alpha$ and $K > 1/\sqrt{\widetilde{\alpha}}$, the proof of \Cref{lem:tildeZtoZ} carries over to our setting and the remainder of the proof of \Cref{thm:conv} (ii) is unchanged.
	\end{proof}

	\newpage

	\section{Auxiliary results}
	\label{SEC:appendix}
	
	\subsection{The effective mass parameter $\widetilde{\alpha}$}
	\label{SUBSEC:computing-widetilde{alpha}}
	
	We study the maximiser of the function \eqref{eq:def-F} arising in the upper bound in \Cref{SUBSEC:Fubini-LDP}, which can be written as
	\begin{equation*}
		\widetilde{\mathscr{F}}(x) = H(K-x) + R(x).
	\end{equation*}
	Here,
	\begin{equation}\label{def:H}
		H(x) 
		\coloneqq 
		\frac{1}{L} A_{\frac{1}{2}, \alpha} (Lx, L, p, \sigma)_+
	\end{equation}
	is independent of $L>0$ and 
	\[
		R(x) \coloneqq 
		\begin{cases}
			\sqrt{\alpha} - \frac{1}{2x} - \frac{\alpha}{2}x
			= - \frac{(x \sqrt{\alpha} - 1)^2}{2x}, & \text{if}\ 0 < x \leq \frac{1}{\sqrt{\alpha}}, \\
			0 & \text{if}\ x > \frac{1}{\sqrt{\alpha}}.
		\end{cases}
	\]
	\begin{lemma}\label{lem:H}
		We have for $2 < p < 6$ that
		\begin{equation}\label{eq:H}
			H(x) 
			=
			\left(
			A_0 \sigma^{\frac{4}{6-p}}x_+^{\frac{p+2}{6-p}}
			-
			\frac{\alpha}{2}x_+
			\right)_+.
		\end{equation}
		Furthermore,
		\begin{equation}\label{eq:A_0}
			A_0
			=
			A_0^{\gamma = \frac{1}{2}}
			=
			\frac{6-p}{4} \left( \frac{p-2}{2} \right)^{\frac{p-2}{6-p}}
			\left(\frac{C_{\mathrm{GNS}}(p)}{p}\right)^{\frac{4}{6-p}},
		\end{equation}
		where
		\begin{equation}\label{eq:CGNS}
			C_{\mathrm{GNS}}(p) 
			= \frac{2^{\frac{p+2}{2}}(p-2)^{\frac{p-2}{4}}}{(p+2)^{\frac{p+2}{4}}} \left( \frac{\Gamma\mleft(\frac{p}{p-2} + \frac{1}{2} \mright)}{\sqrt{\pi} \Gamma \mleft( \frac{p}{p-2} \mright)}\right)^{\frac{p-2}{2}}
		\end{equation}
		is the optimal constant for the Gagliardo-Nirenberg-Sobolev inequality on $\R$
		\[
			\norm{u}_{L^p(\R)}^p \leq C_{\mathrm{GNS}}(p) \norm{u}_{L^2(\R)}^{\frac{p+2}{2}} \norm{\partial_x u}_{L^2(\R)}^{\frac{p-2}{2}}.
		\]
	\end{lemma}
	\begin{proof}
		By \eqref{Arescale} we have for $x > 0$
		\begin{align} 
			A_{\frac{1}{2} , \alpha} (Lx,L, p, \sigma) 
			&= 
			Lx \Bigg\{ \mleft(\frac{(Lx)^{\frac{p}{2}-1} \sigma}{L^{\frac{p}{2}-1}}\mright)^{\frac{4}{6 - p}} A_0 - \frac{\alpha}{2} \Bigg\}
			\nonumber
			\\
			&=
			L
			\Bigg\{ \sigma^{\frac{4}{6-p}}x^{\frac{p+2}{6-p}} A_0 - \frac{\alpha}{2}x \Bigg\}
			\label{eq:A}
		\end{align}
		where
		\begin{equation*}
			A_0 = \sup_{v \in H^1(\R), \, \norm{v}_{L^2(\R)}^2 = 1} \left\{ \frac{1}{p} \int_{\R} |v|^p \, \de x  - \frac{1}{2} \int_{\R} | \partial_x v|^2 \, \de x \right\}.
		\end{equation*}
		This proves \eqref{eq:H}. Now, by the Gagliardo-Nirenberg-Sobolev inequality on $\R$ we get
		\begin{align*}
			A_0
			&\leq
			\sup_{v \in H^1(\R), \, \norm{v}_{L^2(\R)}^2 = 1}
			\left\{
			\frac{C_{\mathrm{GNS}}(p)}{p} \norm{\partial_x v}_{L^2(\R)}^{\frac{p-2}{2}}
			-\frac{1}{2} 
			\norm{\partial_x v}_{L^2(\R)}^{2}
			\right\}
			\\
			&\leq
			\sup_{y \geq 0}
			\left\{
			\frac{C_{\mathrm{GNS}}(p)}{p} y^{\frac{p-2}{2}}
			-\frac{1}{2} y^{2}
			\right\}
			\\
			&=
			\frac{6-p}{4} \left( \frac{p-2}{2} \right)^{\frac{p-2}{6-p}}
			\left(\frac{C_{\mathrm{GNS}}(p)}{p}\right)^{\frac{4}{6-p}}
		\end{align*}
		From Theorem A.1 in \cite{Frank}, we obtain \eqref{eq:CGNS} and the fact that equality holds in the Gagliardo-Nirenberg-Sobolev inequality if and only if $u(x) = cQ(b(x-a))$ for some $a \in \R$, $b > 0$, and $c \in \mathbb{C}$, where
		\[
			Q(x) = (\cosh(x))^{- \frac{2}{p-2}}.
		\]
		For $\lambda > 0$ let 
		\[
			Q_\lambda (x) = \frac{\sqrt{\lambda}}{\norm{Q}_{L^2(\R)}}Q(\lambda x).
		\]
		Then
		\begin{align*}
				\norm{Q_\lambda}_{L^2(\R)} &= 1,
				\\
				\norm{\partial_xQ_\lambda}_{L^2(\R)} &= \lambda \frac{\norm{\partial_xQ}_{L^2(\R)}}{\norm{Q}_{L^2(\R)}},
				\shortintertext{and}
				\norm{Q_\lambda}_{L^p(\R)}^p &= C_{\mathrm{GNS}}(p) \norm{\partial_x Q_\lambda}_{L^2(\R)}^{\frac{p-2}{2}}.
		\end{align*}
		Hence, 
		\begin{align*}
			A_0 
			&\geq
			\sup_{\lambda > 0}
			\left\{
			\frac{1}{p}\norm{Q_\lambda}_{L^p(\R)}^p
			-\frac{1}{2} \norm{\partial_xQ_\lambda}_{L^2(\R)}^2
			\right\}
			\\
			&=
			\sup_{\lambda > 0}
			\left\{
			\frac{C_{\mathrm{GNS}}(p) }{p} \left(\lambda\frac{\norm{\partial_xQ}_{L^2(\R)}}{\norm{Q}_{L^2(\R)}}\right)^{\frac{p-2}{2}}
			-
			\frac{1}{2}  \left(\lambda\frac{\norm{\partial_xQ}_{L^2(\R)}}{\norm{Q}_{L^2(\R)}}
			\right)^2
			\right\}\\
			&=
			\sup_{y \geq 0}
			\left\{
			\frac{C_{\mathrm{GNS}}(p)}{p} y^{\frac{p-2}{2}}
			-\frac{1}{2} y^{2}
			\right\}
		\end{align*}
		which was the upper bound.
		This completes the proof.
	\end{proof}
	\begin{remark}\label{rem:Q_p}
		The proof of \Cref{lem:H} shows the following well-known fact, see e.g.~Proposition 1.5 in \cite{Raphael} or Lemma 2.4 in \cite{TW}. There exists a unique positive, even and exponentially decaying maximiser $Q_p \in H^1(\R)$ of
		\begin{equation*}
			A_0 = \sup_{v \in H^1(\R), \, \norm{v}_{L^2(\R)}^2 = 1} \left\{ \frac{1}{p} \int_{\R} |v|^p \, \de x  - \frac{1}{2} \int_{\R} | \partial_x v|^2 \, \de x \right\}.
		\end{equation*}
		Moreover, any maximiser is of the form $e^{i\theta_0}Q_p(\cdot - x_0)$ for some $\theta_0 \in [0,2\pi)$ and $x_0 \in \R$.
	\end{remark}
	\subsubsection{General case $2 < p < 6$}
	We want to analyse the maximiser of $\widetilde{\mathscr{F}}$ and find the critical value $\sigma_0$ when the maximiser jumps from $\frac{1}{\sqrt{\alpha}}$ to a smaller value $x_{\max} < \frac{1}{\sqrt{\alpha}}$. We then obtain the effective mass parameter $\widetilde{\alpha} \coloneqq \frac{1}{x_{\max}^2} > \alpha$. The general strategy to obtain $\sigma_0$ is the following. For $x\geq 0$ let
	\begin{equation}\label{def:G}
		G(x) 
		\coloneqq
		A_0 \sigma^{\frac{4}{6-p}}x^{\frac{p+2}{6-p}}
		-
		\frac{\alpha}{2}x
	\end{equation}
	 so that $H (x) = G(x)_+$, and recall the definition of $\sigma_0$ from \eqref{eq:defsigma_0}.
	 For $\sigma < \sigma_0$, $\widetilde{\mathscr{F}}$ hence has the maximum 0 at any $x \geq \frac{1}{\sqrt{\alpha}}$, and we show that for $\sigma > \sigma_0$, the positive maximum of $\widetilde{\mathscr{F}}$ is uniquely attained. In \eqref{eq:sigma_0tildeF} we derive an equivalent formulation of $\sigma_0$ replacing $\widetilde{\mathscr{F}}$ with $\mathscr{F}_{\sigma}(x) = G(K-x)  - \frac{(x \sqrt{\alpha} - 1)^2}{2x}$.
	\begin{proposition}\label{prop:Maximiser}
		Let $2 < p < 6$, $K>1/ \sqrt{\alpha}$, let $\sigma_0$ be given by \eqref{eq:defsigma_0} and $A_0$ be given by \eqref{eq:A_0}, let $c_p \coloneqq \frac{p+2}{6-p}>1$ and
		\[
			\xi \coloneqq \frac{2}{1 + c_p + \sqrt{(1 + c_p)^2 + 4 c_p K \sqrt{\alpha}(K \sqrt{\alpha}-2)}}.
		\]
		Then the following hold.
        \begin{enumerate}[\normalfont(i)]
        \item We have
            \begin{equation}\label{eq:form_sigma_0}
    			\sigma_0
    			=
    			\left(
    			\frac{1}{2 A_0 c_p}
    			\right)^{\frac{6-p}{4}} \frac{1}{K^2 \xi^{\frac{6-p}{2}}(1 - \xi)^{\frac{p-2}{2}}}.
            \end{equation} 
        \item The maximisers of $\widetilde{\mathscr{F}}$ are given by
        \[
			\argmax_{x \in (0,K]} \widetilde{\mathscr{F}}(x)
			=
			\begin{cases}
				[\frac{1}{\sqrt{\alpha}}, K] & \text{if}\ \sigma < \sigma_0, \\
				[\frac{1}{\sqrt{\alpha}}, K] \cup \{x_{\max}(\sigma_0) \} & \text{if}\ \sigma = \sigma_0, \\
				\left\{x_{\max}(\sigma) \right\} & \text{if}\ \sigma > \sigma_0,
			\end{cases}
		\]
		where, for $\sigma \geq \sigma_0$, $x_{\max}(\sigma) = x_{\max}(K, p, \sigma)$ is the unique solution in $(0, 2K/(1 + c_p))$ of
		\[
			 x^2(K- x)^{\frac{2(p -2)}{6-p}} = \frac{1}{2A_0 c_p}\sigma^{-\frac{4}{6-p}}.
		\]
        \item Moreover, 
        \[
            x_{\max}(\sigma_0) = K \xi.
        \]
        \item For all $\sigma \geq \sigma_0$,
        \[
            x_{\max}(\sigma) < \frac{1}{\sqrt{\alpha}}.
        \]
        \item The map $\sigma \mapsto x_{\max}(\sigma)$ is strictly decreasing on $[\sigma_0, \infty)$, and
		\[
			x_{\max}(\sigma) 
			=
			a_p \sigma^{-\frac{2}{6-p}}
			+
			b_p  \sigma^{-\frac{4}{6-p}}
			+
			\mathcal{O}(\sigma^{-\frac{6}{6-p}})
		\]
		as $\sigma \to \infty$, where
		\[
			a_p = \left( \frac{1}{2A_0 c_p} \right)^{\frac{1}{2}} K^{-\frac{p-2}{6-p}}
			\qquad \text{and} \qquad
			b_p = \frac{c_p-1}{4A_0c_p} K^{-\frac{p+2}{6-p}}.
		\]
        \item In the same limit, as $\sigma \to \infty$,
        \[
			\frac{1}{(x_{\max}(\sigma))^2}
			=
			 \widetilde{a}_p \sigma^{\frac{4}{6-p}} - \widetilde{b}_p \sigma^{\frac{2}{6-p}} - \frac{c_p-1}{2K^2}  + \mathcal{O}(\sigma^{-\frac{2}{6-p}}),
		\]
		where
		\[
			\widetilde{a}_p = 2 A_0 c_p K^{\frac{2(p-2)}{6-p}}
			\qquad \text{and} \qquad
			\widetilde{b}_p =  (c_p-1) \sqrt{2A_0 c_p} K^{\frac{2(p-4)}{6-p}}.
		\]
        \item For fixed $\sigma > 0$ and $x_{\max}(K) = x_{\max}(K, p, \sigma)$ we have
		\[
			x_{\max}(K) 
			=
			a_p' K^{- \frac{p-2}{6-p}} + b_p' K^{-\frac{p+2}{6-p}} + \mathcal{O}(K^{- \frac{p+6}{6-p}}),
		\]
		as $K \to \infty$, where
		\[
			a_p' = \left( \frac{1}{2A_0 c_p} \right)^{\frac{1}{2}} \sigma^{- \frac{2}{6-p}}
			\qquad \text{and} \qquad
			b_p' = \frac{c_p-1}{4A_0c_p} \sigma^{-\frac{4}{6-p}}.
		\]
        \item In the same limit, as $K \to \infty$,
        \[
			\frac{1}{(x_{\max}(K))^2}
			=
			\widetilde{a}_p' K^{\frac{2(p-2)}{6-p}} - \widetilde{b}_p' K^{\frac{2(p-4)}{6-p}}  - \frac{c_p-1}{2}K^{-2}  + \mathcal{O}(K^{\frac{2(p-8)}{6-p}}),
		\]
        where
		\[
			\widetilde{a}_p' = 2 A_0 c_p \sigma^{\frac{4}{6-p}}
			\qquad \text{and} \qquad
			\widetilde{b}_p' =  (c_p-1) \sqrt{2A_0 c_p} \sigma^{\frac{2}{6-p}}.
		\]
        \end{enumerate}
	\end{proposition}
	\begin{proof}
		\textbf{Step 1:} Introduce $\mathscr{F}_{\sigma}$. Let $\mathscr{F}_{\sigma}$ be defined as
		\[
			\mathscr{F}_{\sigma}(x) \coloneqq G(K-x)  - \frac{(x \sqrt{\alpha} - 1)^2}{2x}.
		\]
		Then, 
		\[
			\mathscr{F}_{\sigma} (x) \leq \widetilde{\mathscr{F}}(x) \quad \text{for all } x \in (0,K].
		\]
		Let us assume for now that any positive global maximum of $\widetilde{\mathscr{F}}$ is attained in $(0,1/\sqrt{\alpha}]$. Let $y \in (0,1/\sqrt{\alpha}]$ be any such maximum point. Then, $H(K-y) > 0$ and hence $H(K-y) = G(K-y)$. Thus $\widetilde{\mathscr{F}}(y) = \mathscr{F}_{\sigma} (y)$, and consequently
		\begin{equation}\label{eq:sigma_0tildeF}
			\sigma_0 = \inf \left\{ \sigma > 0 : \sup_{x \in (0,K]} \mathscr{F}_{\sigma}(x) > 0 \right\}.
		\end{equation}
		If we can additionally show that $\sup_{x \in (0,K]} \mathscr{F}_{\sigma}(x) < 0$ for $\sigma < \sigma_0$, as will be shown below, then
		\[
    		\argmax_{x \in (0,K]} \widetilde{\mathscr{F}}(x)
    		=
    		\begin{cases}
    			[1/\sqrt{\alpha}, K] & \text{if}\ \sigma < \sigma_0, \\
    			[1/\sqrt{\alpha}, K] \cup \argmax_{x \in (0,K]} \mathscr{F}_{\sigma}(x) & \text{if}\ \sigma = \sigma_0, \\
    			\argmax_{x \in (0,K]} \mathscr{F}_{\sigma}(x) & \text{if}\ \sigma > \sigma_0.
    		\end{cases}
		\]
		To show that any positive global maximum of $\widetilde{\mathscr{F}}$ is attained in $(0,1/\sqrt{\alpha}]$, we first note that for $x > 0$,
		\[
			G(x) \geq 0 \qquad \text{if and only if} \qquad x \geq x_0 \coloneqq  \left( \frac{\alpha}{2 A_0 \sigma^{\frac{4}{6-p}}} \right)^{\frac{6-p}{2(p-2)}}.
		\]
		Furthermore, since $2< p <6$, we have for $x \geq x_0$
		\begin{align}
			G'(x)
			&=
			\frac{p+2}{6-p}A_0 \sigma^{\frac{4}{6-p}}x^{\frac{2(p-2)}{6-p}}
			-
			\frac{\alpha}{2} \nonumber
			\\
			&\geq
			\frac{p+2}{6-p}A_0 \sigma^{\frac{4}{6-p}}x_0^{\frac{2(p-2)}{6-p}}
			-
			\frac{\alpha}{2} \nonumber
			\\
			&=
			\frac{p+2}{6-p}
			\frac{\alpha}{2}
			-
			\frac{\alpha}{2} \label{eq:LipG}
			\\
			&>0. \nonumber
		\end{align}
		Hence, $H(K-\cdot)$ is strictly decreasing on $(0, K-x_0)$ and constantly zero on $(K-x_0,K)$. Assume for sake of contradiction that $\widetilde{\mathscr{F}}$ has a positive global maximum at some $y > \frac{1}{\sqrt{\alpha}}$. Then, $R(y) = R(\frac{1}{\sqrt{\alpha}}) = 0$ and $K - y> x_0$. Since $H(K-\cdot)$ is strictly decreasing on $(0, K-x_0)$, we get
		\begin{equation*}
			\widetilde{\mathscr{F}}(y) 
			= 
			H(K-y)
			<
			H\mleft(K-\frac{1}{\sqrt{\alpha}}\mright)
			=
			\widetilde{\mathscr{F}}\mleft(\frac{1}{\sqrt{\alpha}}\mright),
		\end{equation*}
		a contradiction. This completes Step 1.
		
		\textbf{Step 2:} Find all possible non-negative maximisers of $\mathscr{F}_{\sigma}$. Since $\mathscr{F}_{\sigma}(x) \to - \infty$ as $x \to 0$ and
		\[
			\mathscr{F}_{\sigma}(K) 
			=
			- \frac{(K \sqrt{\alpha} - 1)^2}{2K} 
			<
			0,
		\]
		any non-negative maximum is attained in the interior $(0,K)$. Hence, at any such maximising point the first derivative of $\mathscr{F}_{\sigma}$ has to vanish. We calculate
		\[
		 \mathscr{F}_{\sigma}'(x)
		 =
		 -A_0 \sigma^{\frac{4}{6-p}} c_p (K - x)^{c_p -1}
		 +
		 \frac{1}{2x^2}.
		\]
		Letting 
		\[
			m(\sigma) \coloneqq  \frac{1}{2A_0 c_p}\sigma^{-\frac{4}{6-p}}
			\qquad
			\text{and}
			\qquad
			h(x) 
			\coloneqq 
			x^2(K-x)^{c_p -1},
		\]
		we can write
		\[
			\mathscr{F}_{\sigma}'(x)
			=
			\frac{1}{2x^2} \left( 1 - \frac{h(x)}{m(\sigma)} \right).
		\]
		Thus, critical points solve
		\begin{equation}\label{eq:FOC}
			h(x)
			=
			m(\sigma).
		\end{equation}
		Furthermore, we calculate
		\[
			h'(x)
			= 
			(K-x)^{c_p-2}x 
			\left( 2K - (1 + c_p)x \right),
		\]
		so $h$ is strictly increasing on $(0, x^*)$ and strictly decreasing on $(x^*,K)$ for $x^* = 2K/(1 + c_p)$ with strict maximum
		\[
			h_{\max} \coloneqq
			h(x^*)
			=
			\frac{4K^{c_p+1}(c_p-1)^{c_p-1}}{(1 + c_p)^{c_p + 1}}.
		\]
		Next, let
		\[
			\sigma_{\mathrm{crit}}
			\coloneqq
			\left(
			\frac{1}{2A_0c_ph_{\max}}
			\right)^{\frac{6-p}{4}}.
		\]
		Then, if $\sigma < \sigma_{\mathrm{crit}}$, we have $m(\sigma) > h_{\max} \geq h(x)$ for all $x \in (0,K)$, and therefore $\mathscr{F}_{\sigma}'(x) > 0$ for all $x \in (0,K)$.
		When $\sigma = \sigma_{\mathrm{crit}}$, we have $m(\sigma) = h_{\max}$, and \eqref{eq:FOC} has the unique solution $x = x^*$. Moreover, $\mathscr{F}_{\sigma}'(x) \geq 0$ for all $x \in (0,K)$. Hence, when $\sigma \leq \sigma_{\mathrm{crit}}$, we have
		\[
			\sup_{x \in (0,K]} \mathscr{F}_{\sigma}(x) = \mathscr{F}_{\sigma}(K) < 0.
		\]
		For $\sigma > \sigma_{\mathrm{crit}}$,  we have $m(\sigma) < h_{\max}$. Therefore, there are exactly two solutions of \eqref{eq:FOC}
		\[
			x_{-}(\sigma) \in (0,x^*) \qquad \text{and} \qquad x_+(\sigma) \in (x^*, K).
		\]
		Since
		\[
			\mathscr{F}_{\sigma}'(x)
			=
			\frac{1}{2x^2} \left( 1 - \frac{h(x)}{m(\sigma)} \right),
		\]
		the sign of $\mathscr{F}_{\sigma}'$ is $+,-,+$ on
		\[
			(0, x_{-}(\sigma)), \qquad (x_{-}(\sigma), x_{+}(\sigma)), \qquad ( x_{+}(\sigma), K).
		\]
		Thus, at $x_{-}(\sigma)$ there is a local maximum of $\mathscr{F}_{\sigma}$ and at $x_{+}(\sigma)$ a local minimum. Consequently, any non-negative global maximum of $\mathscr{F}_{\sigma}$, if it exists, is attained at $x_-(\sigma)$.
		
		\textbf{Step 3:} Compute the threshold $\sigma_0$. For $\sigma > \sigma_{\mathrm{crit}}$ let
		\[
			\Psi(\sigma) \coloneqq \mathscr{F}_{\sigma}(x_{-}(\sigma)).
		\]
		By Step 2 we have
		\begin{equation}\label{eq:equivFPsi}
			\sup_{x \in (0,K]} \mathscr{F}_{\sigma}(x) > 0 \qquad \iff \qquad \Psi(\sigma)>0.
		\end{equation}
		Since $x_{-}(\sigma)$ is a critical point of $\mathscr{F}_{\sigma}$, we have
		\begin{equation}\label{eq:Psi'}
			\Psi'(\sigma) = (\partial_\sigma \mathscr{F}_{\sigma})(x_{-}(\sigma)) = \frac{4}{6-p} A_0 \sigma^{\frac{4}{6-p} - 1}\left( K - x_{-}(\sigma)\right)^{c_p} > 0.
		\end{equation}
		Moreover, as $\sigma \downarrow \sigma_{\mathrm{crit}}$ we have $x_-(\sigma) \to x_*$, and Step 2 gives $\mathscr{F}_{\sigma_{\mathrm{crit}}}(x^*) < 0$. Thus $\Psi(\sigma) < 0$ for $\sigma > \sigma_{\mathrm{crit}}$ sufficiently close to $\sigma_{\mathrm{crit}}$. On the other hand, we have $K - x_{-}(\sigma) \geq K - x^{*} > 0$ and hence by \eqref{eq:Psi'}
		\[
			\Psi'(\sigma) \geq C \sigma^{\frac{4}{6-p} - 1}.
		\]
		Since $\frac{4}{6-p} - 1 >0$, it follows that $\Psi(\sigma) \to \infty$ as $\sigma \to \infty$. Therefore, $\Psi$ has a unique zero, which by \eqref{eq:sigma_0tildeF} and \eqref{eq:equivFPsi} is $\sigma_0$. Thus, at $\sigma = \sigma_0$ and $x = x_{-}(\sigma_0)$, not only \eqref{eq:FOC} holds but also
		\[
			0 = \mathscr{F}_{\sigma}(x) = A_0 \sigma^{\frac{4}{6-p}}(K-x)^{\frac{p+2}{6-p}}
			-\frac{\alpha}{2}(K-x)
			-
			\frac{(x \sqrt{\alpha} - 1)^2}{2x}.
		\]
		Hence, inserting \eqref{eq:FOC} into $\mathscr{F}_{\sigma}(x) = 0$, we deduce that for $x = x_{-}(\sigma_0)$,
		\[
			c_p(\alpha K - 2 \sqrt{\alpha})x^2 + (1+c_p) x - K = 0.
		\]
		Writing $\xi \coloneqq x /K$ and $r \coloneqq K \sqrt{\alpha}$, we obtain
		\[
			P(\xi) \coloneqq c_pr(r-2)\xi^2 + (1+c_p)\xi - 1 = 0
		\]
		with unique solution in $(0,1)$ given by
		\[
			\xi = \frac{2}{(1+c_p) + \sqrt{(1+ c_p)^2 + 4 c_p r(r-2)}},
		\]
		and $x_-(\sigma_0) = x = K \xi$. 
		Furthermore, we have
		\[
			P(0) = -1 \qquad \text{and} \qquad P\mleft(  \frac{1}{r} \mright) = \frac{(c_p - 1) (r-1) }{ r } > 0.
		\]
		Consequently, since $\xi$ is the first positive zero of $P$, we have $\xi < \frac{1}{r}$, and thus
		\[
			x_{-}(\sigma_0) = K \xi < \frac{K}{r} = \frac{1}{\sqrt{\alpha}}.
		\]
		Now, we can solve for $\sigma_0$ by inserting $x = K \xi$ into $\eqref{eq:FOC}$ and obtain
		\[
			\sigma_0
			=
			\left( \frac{1}{2A_0 c_p} \right)^{\frac{6-p}{4}} \frac{1}{(K\xi)^{\frac{6-p}{2}}(K-K\xi)^{\frac{p-2}{2}}}
			=
			\left(
			\frac{1}{2 A_0 c_p}
			\right)^{\frac{6-p}{4}} \frac{1}{K^2 \xi^{\frac{6-p}{2}}(1 - \xi)^{\frac{p-2}{2}}}.
		\]
		Finally, we define for $\sigma \geq \sigma_0$
		\[
		 	x_{\max}(\sigma) \coloneqq x_{-}(\sigma).
		\]

		\textbf{Step 4:} Asymptotic behaviour of $x_{\max}(\sigma)$ as $\sigma \to \infty$. First, we recall that $x_{\max}(\sigma) \in (0, 2K/(1 + c_p))$ solves \eqref{eq:FOC}. Hence, when $\sigma \to \infty$, necessarily $x_{\max}(\sigma) \to 0$. Furthermore, differentiating \eqref{eq:FOC} and using \eqref{eq:FOC}, we obtain
		\[
			\frac{\de x_{\max}(\sigma)}{\de \sigma} 
			=
			- 
			\frac{4 x_{\max}(\sigma) (K- x_{\max}(\sigma))}{(6-p)\sigma(2K - (1+ c_p)x_{\max}(\sigma))} < 0,
		\]
		and hence $x_{\max}$ is strictly decreasing in $\sigma$. Together with $x_{\max}(\sigma_0) < 1/\sqrt{\alpha}$, this proves $x_{\max}(\sigma) < 1/\sqrt{\alpha}$ for all $\sigma \geq \sigma_0$. Next, we want to invoke the implicit function theorem. Introduce the small parameter
		\[
			s \coloneqq \sigma^{-\frac{2}{6-p}}
		\]
		and write
		\[
			u(s) \coloneqq \frac{x_{\max}(\sigma)}{s}
		\]
		where we can recover $\sigma = s^{-\frac{6-p}{2}}$. Then \eqref{eq:FOC} becomes
		\[
			u(s)^2(K-su(s))^{c_p -1}
			=
			\frac{1}{2A_0 c_p}.
		\]
		Define
		\[
			\Phi(s,u) \coloneqq u^2(K-su)^{c_p -1}
			-
			\frac{1}{2A_0 c_p}.
		\]
		At $s = 0$,
		\[
			\Phi(0,u) 
			=
			K^{c_p -1}u^2 - \frac{1}{2A_0 c_p},
		\]
		and hence
		\[
		\Phi(0,u_0) 
		=
		0, \qquad \text{for } u_0 \coloneqq \left( \frac{1}{2A_0 c_p} \right)^{\frac{1}{2}} K^{-\frac{c_p -1}{2}}.
		\]
		Note that $\Phi(s,u)$ is smooth in a neighbourhood of $(0,u_0)$. We compute
		\[
			\partial_s \Phi(0,u_0)
			=
			-(c_p-1) u_0^3 K^{c_p-2}
			\qquad 
			\text{and}
			\qquad
			\partial_u \Phi(0,u_0) 
			=
			2 u_0 K^{c_p -1}
			\neq 0.
		\]
		Thus, by the implicit function theorem, there exists a unique smooth function $u(s)$ near $s = 0$ such that
		\[
			u(0) = u_0 \qquad \text{and} \qquad \Phi(s, u(s))  = 0,
		\]
		and furthermore,
		\[
			u'(0) 
			=
			- \frac{\partial_s \Phi(0,u_0)}{\partial_u \Phi(0,u_0) }
			=
			\frac{c_p - 1}{2K} u_0^2.
		\]
		Therefore, 
		\[
			x(s) \coloneqq x_{\max}(\sigma)  = s u(s)
		\]
		is smooth in a neighbourhood of $0$ and
		\begin{align*}
			x(s) 
			&=
			u_0 s + u'(0)s^2 + \mathcal{O}(s^3)
			\\
			&=
			\left( \frac{1}{2A_0 c_p} \right)^{\frac{1}{2}} K^{-\frac{c_p -1}{2}} s + \frac{c_p - 1}{2K} u_0^2 s^2 + \mathcal{O}(s^3),
		\end{align*}
		as $s \to 0$.
		Substituting $s = \sigma^{-\frac{2}{6-p}}$ we obtain
		\[
			x_{\max}(\sigma)
			=
			\left( \frac{1}{2A_0 c_p} \right)^{\frac{1}{2}} K^{-\frac{c_p -1}{2}} \sigma^{-\frac{2}{6-p}} + \frac{c_p - 1}{4A_0 c_p} K^{-c_p } \sigma^{-\frac{4}{6-p}} + \mathcal{O}(\sigma^{-\frac{6}{6-p}}),
		\]
		as $\sigma \to \infty$.
		
		\textbf{Step 5:} Asymptotic behaviour of $1/(x_{\max}(\sigma))^2$ as $\sigma \to \infty$. We want to use the asymptotic behaviour of $x_{\max}(\sigma)$ from Step 4 and \eqref{eq:FOC}. By \eqref{eq:FOC}, we have
		\begin{equation}\label{eq:FOC2}
			\frac{1}{(x_{\max}(\sigma))^2}
			=
			2A_0 c_p\sigma^{\frac{4}{6-p}} (K-x_{\max}(\sigma))^{c_p -1}
		\end{equation}
		and by Step 4 we have
		\begin{equation}\label{eq:Step4}
			x_{\max}(\sigma) 
			=
			a_p s
			+
			b_p s^2
			+
			\mathcal{O}(s^3)
		\end{equation}
		for $\sigma = s^{-\frac{6-p}{2}}$ as $s \to 0$, where
		\[
			a_p = \left( \frac{1}{2A_0 c_p} \right)^{\frac{1}{2}} K^{-\frac{p-2}{6-p}}
			\qquad \text{and} \qquad
			b_p = \frac{c_p-1}{4A_0c_p}K^{-\frac{p+2}{6-p}}.
		\]
		We have by a Taylor expansion
		\[
			(K-x)^{c_p -1}
			=
			K^{c_p - 1} \left(1 - \frac{c_p-1}{K}x + \frac{(c_p - 1)(c_p -2)}{2K^2}x^2 + \mathcal{O}(x^3) \right),
		\]
		as $x \to 0$. Inserting this expansion and \eqref{eq:Step4} into \eqref{eq:FOC2}, we obtain
		\begin{align*}
			\frac{1}{(x_{\max}(\sigma))^2}
			&=
			2A_0 c_p s^{-2} K^{c_p - 1} 
			\left(
			1 
			- 
			\frac{c_p-1}{K}(a_p s + b_p  s^2) 
			+ 
			\frac{(c_p - 1)(c_p -2)}{2K^2}a_p^2s^2
			+ 
			\mathcal{O}(s^3) 
			\right)
			\\
			&=
			2A_0 c_p  K^{c_p - 1} s^{-2}
			-
			2 (c_p-1)A_0 c_p K^{c_p - 2} a_p s ^{-1}
			\\
			&\phantom{=,}
			+
			2A_0 c_p K^{c_p - 1} 
			\left(
			- 
			\frac{c_p-1}{K}b_p 
			+
			\frac{(c_p - 1)(c_p -2)}{2K^2}a_p^2
			\right)
			+
			\mathcal{O}(s)
			\\
			&=
			\widetilde{a}_p s^{-2}
			-
			\widetilde{b}_p s^{-1}
			- 
			\frac{c_p-1}{2K^2} 
			+
			\mathcal{O}(s),
		\end{align*}
		as $s \to 0$, where
		\[
			\widetilde{a}_p = 2 A_0 c_p K^{\frac{2(p-2)}{6-p}}
			\qquad \text{and} \qquad
			\widetilde{b}_p =  (c_p-1)\sqrt{2A_0 c_p} K^{\frac{2(p-4)}{6-p}}.
		\]
		Inserting $s = \sigma^{- \frac{2}{6-p}}$ gives the desired asymptotics for $1/(x_{\max}(\sigma))^2$ as $\sigma \to \infty$.
		
		\textbf{Step 6:} The asymptotics as $K \to \infty$, with $\sigma>0$ fixed, follow by the same argument.
	\end{proof}
	\subsubsection{Special case $p = 4$}
	In the case that $p = 4$, we can compute $x_{\max}(\sigma)$ explicitly.
	\begin{lemma}\label{lem:p=4}
		Let $p = 4$, $K > 1/\sqrt{\alpha}$, and let $\sigma_0$ be given by \eqref{eq:defsigma_0}. Then
		\[
			\sigma_0
			=
			\frac{12}{K^2}
			\left(
			1 
			+
			\frac{(1 + 3 (K \sqrt{\alpha} - 1)^2)^{\frac{3}{2}} - 1 }{9 (K \sqrt{\alpha} - 1)^2} 
			\right).
		\]
		Furthermore, we have
		\[
			\argmax_{x \in (0,K]} \widetilde{\mathscr{F}}(x)
			=
			\begin{cases}
				[1/\sqrt{\alpha}, K] & \text{if}\ \sigma < \sigma_0, \\
				[1/\sqrt{\alpha}, K] \cup \{x_{\max}(\sigma_0) \} & \text{if}\ \sigma = \sigma_0, \\
				\left\{x_{\max}(\sigma) \right\} & \text{if}\ \sigma > \sigma_0,
			\end{cases}
		\]
		where for $\sigma \geq \sigma_0$
		\[
			x_{\max}(\sigma) = \frac{K - \sqrt{K^2 - \frac{16}{\sigma}}}{2}.
		\]
	\end{lemma}
	\begin{proof}
		We compute for $p=4$
		\[
			A_0 = \frac{1}{96}, \qquad c_4 = 3, \qquad \xi = \frac{2}{4 + \sqrt{16 + 12 K \sqrt{\alpha}(K \sqrt{\alpha}-2)}},
		\]
		and hence 
		\begin{equation*}
			\sigma_0
			=
			 \frac{4}{K^2 \xi (1 - \xi)}
			 =
			 \frac{12}{K^2}
			 \left(
			 1 
			 +
			 \frac{(1 + 3 (K \sqrt{\alpha} - 1)^2)^{\frac{3}{2}} - 1 }{9 (K \sqrt{\alpha} - 1)^2} 
			 \right).
		\end{equation*}
		To compute $x_{\max}(\sigma) \in (0, x^*)$ with $x^* = K/2$, we recall that $x_{\max}(\sigma)$ solves \eqref{eq:FOC}. With $T \coloneqq x_{\max}(\sigma)(K-x_{\max}(\sigma))$, this equation reads
		\begin{align*}
			T^2 = \frac{16}{\sigma^2} 
			\qquad 
			&\Longrightarrow 
			\qquad 
			T = \frac{4}{\sigma}.
		\shortintertext{Solving for $x_{\max}(\sigma) \in (0, K/2)$ gives}
			(x_{\max}(\sigma))^2 - Kx_{\max}(\sigma) + T = 0 
			\qquad 
			&\Longrightarrow 
			\qquad 
			x_{\max}(\sigma) = \frac{K - \sqrt{K^2 - \frac{16}{\sigma}}}{2}.
		\end{align*}
		This completes the proof.
	\end{proof}
	%
	\subsection{Real-line optimisers}
	\begin{proposition}\label{prop:GroundStateApprox}
		Let $2 < p < 6$ and $N > 0$. If $N > x_0(\sigma)$, then there exists a unique positive, even and exponentially decaying maximiser $Q_L \in H^1(\R)$ of the variational problem defining
		\begin{equation*}
			B_{\frac{1}{2}, \alpha, \R}\big(NL,L,p,\sigma\big)
			=
			A_{\frac{1}{2}, \alpha}\big(NL,L,p,\sigma\big).
		\end{equation*}
		Furthermore,
		\begin{equation}\label{def:Q_L}
			Q_L(x) = (\sigma N^2)^{\frac{1}{6-p}} L^{\frac{1}{2}} Q_p\mleft( (\sigma N^{\frac{p}{2}-1})^{\frac{2}{6-p}} x\mright),
		\end{equation}
		where $Q_p \in H^1(\R)$ is the unique positive, even and exponentially decaying maximiser of $A_0$.
		If $N\leq x_0(\sigma)$, then 
		\[
			B_{\frac{1}{2}, \alpha, \R}\big(NL,L,p,\sigma\big) = 0.
		\]
		In this case we set $Q_L\coloneqq0$. Moreover, for $I \subset (0,\infty)$ compact and $1 \leq q < \infty$ there exist positive constants $c=c(I,p,q,\sigma)$, $c' = c'(I,p,\sigma)$, $C=C(I,p,q,\sigma)$, and $C' =C(I,p,\sigma)$ such that uniformly for $N \in I$ and $L \geq 1$
		\begin{align}\label{eq:DiffL^qNormQ}
			\norm{Q_L}_{L^q(\R)}^q - \norm{Q_L}_{L^q(L\T)}^q 
			&\leq 
			C \exp(-c L),
			\shortintertext{and}\label{eq:DiffH^1NormQ}
			\norm{\partial_x Q_L}_{L^2(\R)}^2 - \norm{\partial_x Q_L}_{L^2(L\T)}^2
			&\leq 
			C' \exp(- c' L).
		\end{align}
	\end{proposition}
	\begin{proof}
		By \eqref{AA0}, we have that
		\[
			B_{\frac{1}{2}, \alpha, \R}\big(NL,L,p,\sigma\big)
			=
			A_{\frac{1}{2}, \alpha}\big(NL,L,p,\sigma\big)_+.
		\]
		If $N \leq x_0(\sigma)$, then
		\[
			B_{\frac{1}{2}, \alpha, \R}\big(NL,L,p,\sigma\big)= 0,
		\]
		and, for $Q_L \coloneqq 0$, \eqref{eq:DiffL^qNormQ} and \eqref{eq:DiffH^1NormQ} are trivially true. So let us assume that $N>x_0(\sigma)$ and hence
		\[
			B_{\frac{1}{2}, \alpha, \R}\big(NL,L,p,\sigma\big)
			=
			A_{\frac{1}{2}, \alpha }\big(NL,L,p,\sigma\big) > 0.
		\]
		Under the constraint $\norm{u}_{L^2(\R)}^2 = NL$, the term $- \frac{\alpha}{2} \norm{u}_{L^2(\R)}^2$ is constant, so the maximising problem is equivalent to maximising
		\[
			\frac{\sigma}{p L^{\frac{p}{2}-1}} \int_{\R} |u|^p \, \de x  - \frac{1}{2} \int_{\R} | \partial_x u|^2 \, \de x, 
		\]
		under the constraint $u \in H^1(\R)$ and $\norm{u}_{L^2(\R)}^2 = NL$. By the scaling used in \Cref{lem:A_gamma}, setting
		\[
			b \coloneqq (\sigma N^{\frac{p}{2}-1})^{\frac{2}{6-p}}, \qquad u(x) \coloneqq (NLb)^{\frac{1}{2}} v(bx),
		\]
		this identifies this problem with the maximising problem for $v$ defining $A_0$. By \Cref{rem:Q_p}, the unique positive, even and exponentially decaying maximiser of $A_0$ is given by $v= Q_p$. Therefore,
		\begin{equation*}
			Q_L(x) = (\sigma N^2)^{\frac{1}{6-p}} L^{\frac{1}{2}} Q_p\mleft( (\sigma N^{\frac{p}{2}-1})^{\frac{2}{6-p}} x\mright).
		\end{equation*}
		Now the claimed bounds, uniformly for $N$ in compact subsets of $(0, \infty)$, follow from the explicit formula and exponential decay of $Q_p$ and $\partial_x Q_p$.
	\end{proof}
	\begin{corollary}\label{cor:Q}
		Let $2<p<6$, $0< \gamma \leq \frac{1}{2}$ and $N >x_0(\sigma)$. Then, there exists a unique positive, even and exponentially decaying maximiser $Q_{\gamma,L} \in H^1(\R)$ of 
		\[
			A_{\gamma, \alpha }\big(NL,L,p,\sigma\big). 
		\]
		Moreover,
		\begin{equation}\label{eq:Q_gamma,L}
			Q_{\gamma,L}(x) = (2\gamma)^{-\frac{1}{6-p}}Q_L((2\gamma)^{-\frac{2}{6-p}}x),
		\end{equation}
	where $Q_L$ is given by \eqref{def:Q_L}.
	\end{corollary}
	\begin{proof}
		We first note that since $0 < \gamma \leq \frac{1}{2}$ and $N > x_0(\sigma)$, we have that 
		\[
			A_{\gamma, \alpha }\big(NL,L,p,\sigma\big) \geq A_{\frac{1}{2}, \alpha }\big(NL,L,p,\sigma\big) > 0.
		\]
		Now, let $u(x) \coloneqq (2\gamma)^{-\frac{1}{6-p}} v((2\gamma)^{-\frac{2}{6-p}}x)$. Then $u$ maximises $A_{\gamma, \alpha}(NL,L,p,\sigma)$ if and only if $v$ maximises $A_{1/2, \alpha}(NL,L,p,\sigma)$. By \Cref{prop:GroundStateApprox}, the latter problem has a unique positive, even and exponentially decaying maximiser $Q_L$. Therefore, the unique positive, even and exponentially decaying maximiser of $A_{\gamma, \alpha}(NL,L,p,\sigma)$ is
		\[
			Q_{\gamma,L}(x) = (2\gamma)^{-\frac{1}{6-p}}Q_L((2\gamma)^{-\frac{2}{6-p}}x).
		\]
		This concludes the proof.
	\end{proof}
	\subsection{Bou\'e-Dupuis variational formula}
	\label{SUBSEC:BD}
	In this paper, we use the following version of the Bou\'e-Dupuis variational formula, see also \cite{BD}, \cite{Ust}, and \cite{Z}.
	\begin{proposition}[Bou\'e-Dupuis variational formula]\label{prop:BD}
		Let $(W,H,\mu)$ be an abstract Wiener space, and let $(X(t))_{t \in [0,1]}$ be a cylindrical Brownian motion on $H$ with $X \in C([0,1],W)$. Let $F \colon W \to \R$ be a measurable function bounded from below. Suppose that
		\[
			\sup_{V \in \mathbb{H}^1} \E{F(X(1) + V(1)) - \frac{1}{2} \int_0^1  \smallnorm{\dot{V}(t)}^2_H \, \de t} < \infty,
		\]
		where $\mathbb{H}^1$ denotes the space of $H$-valued stochastic processes $V$ such that $V(0) = 0$ and
		\[
			\E{\int_0^1 \smallnorm{\dot{V}(t)}^2_H \, \de t} < \infty.
		\]
		Then,
		\begin{align*}
			\log \E{e^{F(X(1))}} 
			&=
			\sup_{V \in \mathbb{H}^1_a} \E{F(X(1) + V(1)) - \frac{1}{2} \int_0^1  \smallnorm{\dot{V}(t)}^2_H \, \de t}
			\\
			&\leq 
			\sup_{V \in \mathbb{H}^1} \E{F(X(1) + V(1)) - \frac{1}{2} \int_0^1  \smallnorm{\dot{V}(t)}^2_H \, \de t},
		\end{align*}
		where $\mathbb{H}^1_a$ denotes the space of processes in $\mathbb{H}^1$ which are progressively measurable with respect to the natural filtration generated by $(X(t))_{t \in [0,1]}$.
	\end{proposition}
	\begin{proof}
		See Proposition~A.2 in \cite{TW}.
	\end{proof}
	We have the following quantitative version of the Bou\'e-Dupuis variational formula.
	\begin{proposition}[Quantitative version of the Bou\'e-Dupuis variational formula]\label{prop:QuantBD}
		Let $(W,H,\mu)$ be an abstract Wiener space, and let $(X(t))_{t \in [0,1]}$ be a cylindrical Brownian motion on $H$ with $X \in C([0,1],W)$. Let $F \colon W \to \R$ be a measurable function bounded from below and suppose that
		\[
			\sup_{V \in \mathbb{H}^1} \E{F(X(1) + V(1)) - \frac{1}{2} \int_0^1  \smallnorm{\dot{V}(t)}^2_H \, \de t} < \infty.
		\]
		Let $\mu = \Law(X(1))$ and let
		\[
			\de \rho_F(u) \coloneqq \frac{\exp(F(u))}{Z_F} \, \de \mu(u), \qquad \text{where } Z_F \coloneqq \int \exp(F(u)) \, \de \mu(u) \in (0,\infty).
		\]
		Let $\delta > 0$ and let $V_\delta \in \mathbb{H}^1_a$ be a $\delta$-optimiser for the variational formula associated with $\log Z_F$, i.e.\
		\begin{align*}
			\log Z_F
			&=
			\sup_{V \in \mathbb{H}^1_a} \E{F(X(1) + V(1)) - \frac{1}{2} \int_0^1 \smallnorm{\dot{V}(t)}^2_H \, \de t}				
			\\
			&\leq
			\E{F(X(1) + V_\delta(1)) - \frac{1}{2} \int_0^1 \smallnorm{\dot{V}_\delta(t)}^2_H \, \de t} + \delta.
		\end{align*}
		Then, for $\nu \coloneqq \Law(X(1) + V_{\delta}(1))$, we have
		\[
			\Ent(\nu \mid \rho_F) \leq \delta,
		\]
		where for two probability measures $\PP$ and $\Q$
		\[
			\Ent(\PP \mid \Q) 
			\coloneqq 
			\begin{cases}
				\mathbb{E}_{\Q}\mleft[ \frac{\de \PP}{\de \Q} \log(\frac{\de \PP}{\de \Q}) \mright]
				=
				\mathbb{E}_{\PP}\mleft[ \log(\frac{\de \PP}{\de \Q}) \mright], & \text{if}\ \PP \ll \Q, \\
				+ \infty & \text{else},
			\end{cases}
		\]
		denotes the relative entropy of $\PP$ with respect to $\Q$.
	\end{proposition}
	The proof of \Cref{prop:QuantBD} uses the Donsker-Varadhan variational formula for the relative entropy.
	\begin{lemma}[Donsker-Varadhan variational formula] \label{lem:DonskerVaradhan}
		Let $\mathcal{X}$ be a Polish space. Let $C_b(\mathcal{X})$ denote the space of bounded continuous functions from $\mathcal{X}$ to $\R$ and let $\Psi_b(\mathcal{X})$ denote the space of bounded Borel-measurable functions from $\mathcal{X}$ to $\R$. Then, for any two probability measures $\PP$ and $\Q$ on $\mathcal{X}$ 
		\[
			\Ent(\PP \mid \Q) 
			=
			\sup_{g \in C_b(\mathcal{X})}
			\left\{
				\int_{\mathcal{X}} g \, \de \PP - \log \int_{\mathcal{X}} e^g \, \de \Q
			\right\}
			=
			\sup_{g \in \Psi_b(\mathcal{X})}
			\left\{
			\int_{\mathcal{X}} g \, \de \PP - \log \int_{\mathcal{X}} e^g \, \de \Q
			\right\}.
		\]
	\end{lemma}
	\begin{proof}
		See Lemma~1.4.3 in \cite{DupuisEllis}.
	\end{proof}
	\begin{proof}[Proof of \Cref{prop:QuantBD}]
		Let $\varphi \colon W \to \R$ be measurable and bounded, let $F \colon W \to \R$ be measurable and bounded from below, and let $V_\delta \in \mathbb{H}^1_a$ be a $\delta$-optimiser for the variational formula associated with $\log Z_F$, i.e.\
		\begin{equation}\label{eq:Vdelta}
			\log Z_F \leq \E{F(X(1) + V_\delta(1)) - \frac{1}{2} \int_0^1 \smallnorm{\dot{V}_\delta(t)}^2_H \, \de t} + \delta.
		\end{equation}
		Let $\nu \coloneqq \Law(X(1) + V_{\delta}(1))$. Then, by the Bou\'e-Dupuis variational formula, \Cref{prop:BD}, we have
		\begin{align*}
			\log \int e^{\varphi(u)} \de \mu (u)
			&\geq
			\E{\varphi(X(1) + V_{\delta}(1)) - \frac{1}{2} \int_0^1  \smallnorm{\dot{V}_{\delta}(t)}^2_H \, \de t}
			\\
			&= \int \varphi(u) \, \de \nu - \frac{1}{2}\, \E{ \int_0^1  \smallnorm{\dot{V}_{\delta}(t)}^2_H \, \de t}.
		\end{align*}
		Rearranging, we get
		\[
			\int \varphi(u) \, \de \nu(u)
			-
			\log \int e^{\varphi(u)} \de \mu (u)
			\leq
			\frac{1}{2}\, \E{ \int_0^1  \smallnorm{\dot{V}_{\delta}(t)}^2_H \, \de t}.
		\]
		Since $\varphi \colon W \to\R$ was an arbitrary bounded and measurable function, we obtain by the Donsker-Varadhan variational formula, \Cref{lem:DonskerVaradhan}, that
		\begin{equation}\label{eq:EntBdF_M}
			\Ent(\nu \mid \mu) \leq \frac{1}{2}\, \E{ \int_0^1  \smallnorm{\dot{V}_{\delta}(t)}^2_H \, \de t}.
		\end{equation}
		Next, we rewrite \eqref{eq:Vdelta} as
		\begin{equation}\label{eq:Vdelta2}
			\log Z_F - \int F(u) \, \de \nu(u) \leq \delta - \frac{1}{2}\, \E{ \int_0^1  \smallnorm{\dot{V}_{\delta}(t)}^2_H \, \de t}.
		\end{equation}
		Combining \eqref{eq:EntBdF_M} and \eqref{eq:Vdelta2}, we then conclude
		\begin{align*}
			\Ent(\nu \mid \rho_F)
			&=
			\mathbb{E}_{\nu} \mleft[ \log(\frac{\de \nu}{\de \rho_F}) \mright]
			\\
			&=
			\mathbb{E}_{\nu} \mleft[ \log(\frac{\de \nu}{\de \mu}) + \log Z_F - F \mright]
			\\
			&= 
			\Ent(\nu \mid \mu) + \log Z_F - \int F(u) \, \de \nu(u) 
			\\
			&\leq
			\frac{1}{2}\, \E{ \int_0^1  \smallnorm{\dot{V}_{\delta}(t)}^2_H \, \de t}
			+
			\delta - \frac{1}{2}\, \E{ \int_0^1  \smallnorm{\dot{V}_{\delta}(t)}^2_H \, \de t}
			\\
			&=\delta. \qedhere
		\end{align*}
		\end{proof}
		\begin{remark}
			We record the following calculation, which compares the law of $X_L + Q_L$ with an arbitrary Gaussian reference measure. Fix $\alpha, \beta > 0$. Then, by \Cref{lem:ChangeOfMeasures} and \Cref{lem:MassGauss}, we have 
			\begin{align*}
				\Ent( \mu_L^{\alpha} \mid \mu_L^{\beta} )
				&=
				\mathbb{E}_{ \mu_L^{\alpha}}\mleft[ \log(\frac{ \de \mu_L^{\alpha}}{ \de  \mu_L^{\beta} }) \mright]
				\\
				&=
				\log c(\alpha, \beta) + \frac{\beta - \alpha}{2}\, \mathbb{E}_{\mu_L^{\alpha}} \norm{u}_{L^2(L\T)}^2
				\\
				&=
				2
				\log( \frac{\sinh(\frac{L\sqrt{\alpha}}{2})}{\sinh(\frac{L\sqrt{\beta}}{2})}
				)
				+
				\frac{L (\beta - \alpha)}{2 \sqrt{\alpha}} \coth(\frac{L \sqrt{\alpha}}{2}).
			\end{align*}
			In particular, using the identity
			\[
				\log \sinh(x) = x - \log 2 + \log (1 - e^{-2x}),
			\]
			we obtain
			\[
				\lim_{L \to \infty} \frac{1}{L} \Ent( \mu_L^{\alpha} \mid \mu_L^{\beta} )
				=
				\sqrt{\alpha} - \sqrt{\beta} + \frac{\beta - \alpha}{2 \sqrt{\alpha}}
				=
				\frac{(\sqrt{\beta} - \sqrt{\alpha})^2}{2 \sqrt{\alpha}}.
			\]
			Next, let $\widetilde{\alpha}>0$, let $X_L \sim \mu_L^{\widetilde{\alpha}}$, and let $Q_L = \sqrt{L}Q \in H^1(L\T)$ for some deterministic non-zero even function $Q \in H^1(\R)$, independent of $L$. Let $\nu \coloneqq \Law(X_L + Q_L)$. By the Cameron-Martin formula,
			\[
				\log \frac{\de \nu}{\de \mu_{L}^{\widetilde{\alpha}}}(u) = \innerprod{Q_L}{u}_{H^1_{\widetilde{\alpha}}(L\T)} - \frac{1}{2} \norm{Q_L}_{H^1_{\widetilde{\alpha}}(L\T)}^2.
			\]
			Since $\mu_{L}^{\widetilde{\alpha}}$ is a centred Gaussian measure, we thus obtain
			\begin{align*}
				\Ent\mleft( \nu \mid \mu_L^{\widetilde{\alpha}}  \mright) 
				=
				\mathbb{E}_{\nu}\mleft[ \log \frac{\de \nu}{\de \mu_{L}^{\widetilde{\alpha}}} \mright]
				&=
				\mathbb{E}_{\nu}\mleft[ \innerprod{Q_L}{u}_{H^1_{\widetilde{\alpha}}(L\T)}\mright] - \frac{1}{2} \norm{Q_L}_{H^1_{\widetilde{\alpha}}(L\T)}^2
				\\
				&=
				\mathbb{E}_{\mu_L^{\widetilde{\alpha}}}\mleft[ \innerprod{Q_L}{u + Q_L}_{H^1_{\widetilde{\alpha}}(L\T)}\mright] - \frac{1}{2} \norm{Q_L}_{H^1_{\widetilde{\alpha}}(L\T)}^2
				\\
				&=
				\frac{1}{2} \norm{Q_L}_{H^1_{\widetilde{\alpha}}(L\T)}^2.
			\end{align*}
			Now for any $\beta>0$, we have
			\[
				\log \frac{\de \nu}{\de \mu_{L}^\beta}(u)
				=
				\log \frac{\de \nu}{\de \mu_L^{\widetilde{\alpha}}} (u) + \log c(\widetilde{\alpha},\beta) + \frac{\beta - \widetilde{\alpha}}{2} M(u),
			\]
			by \Cref{lem:ChangeOfMeasures}, and hence
			\begin{align*}
				\Ent\mleft( \nu \mid \mu_L^{\beta} \mright)
				&=
				\mathbb{E}_{\nu}\mleft[ \log \frac{\de \nu}{\de \mu_{L}^{\beta}} \mright]
				\\
				&=
				\mathbb{E}_{\nu}\mleft[ \log \frac{\de \nu}{\de \mu_L^{\widetilde{\alpha}}} \mright]
				+ \log c(\widetilde{\alpha},\beta)
				+
				\mathbb{E}_{\nu}\mleft[ \frac{\beta - \widetilde{\alpha}}{2} M(u) \mright]
				\\
				&=
				\frac{1}{2} \norm{Q_L}_{H^1_{\widetilde{\alpha}}(L\T)}^2
				+ \log c(\widetilde{\alpha},\beta)
				+
				\frac{\beta-\widetilde{\alpha}}{2} M(Q_L) + \mathbb{E}_{\mu_L^{\widetilde{\alpha}}}\mleft[ \frac{\beta - \widetilde{\alpha}}{2} M(u) \mright]
				\\
				&=
				\frac{1}{2} \norm{Q_L}_{H^1_{\beta}(L\T)}^2 + \Ent\mleft( \mu_L^{\widetilde{\alpha}} \mid \mu_L^{\beta} \mright).
			\end{align*}
			By the above Gaussian entropy calculation, we thus obtain
			\begin{align*}
				\lim_{L \to \infty} \frac{1}{L} \Ent\mleft( \Law(X_L + Q_L) \mid \mu_L^{\beta} \mright)
				&=
				\frac{1}{2} \norm{Q}_{H^1_{\beta}(\R)}^2 + \lim_{L \to \infty} \frac{1}{L} \Ent \mleft( \mu_L^{\widetilde{\alpha}} \mid \mu_L^{\beta} \mright)
				\\
				&=
				\frac{1}{2} \norm{Q}_{H^1_{\beta}(\R)}^2 + \frac{(\sqrt{\beta} - \sqrt{\widetilde{\alpha}})^2}{2 \sqrt{\widetilde{\alpha}}} >0.
			\end{align*}
			Thus there is no choice of $\beta>0$ for which
			\[
				\lim_{L \to \infty} \frac{1}{L}	\Ent\mleft( \Law(X_L + Q_L) \mid \mu_L^{\beta} \mright) = 0.
			\]
		\end{remark}
		\begin{lemma}[Gibbs variational principle]\label{lem:Gibbs}
			Let $\mathcal{X}$ be a Polish space and $\mathbb{P}$ be a probability measure on $\mathcal{X}$. Furthermore, let $\mathcal{P}(\mathcal{X})$ denote the set of probability measures on $\mathcal{X}$ and let $f \colon \mathcal{X} \to \R$ be measurable and bounded from below. Then,
			\[
				\log \int_{\mathcal{X}} e^{f} \, \de \mathbb{P} = \sup_{\substack{\mathbb{Q} \in \mathcal{P}(\mathcal{X}),\\ \Ent(\mathbb{Q} \mid \mathbb{P}) < \infty}} \left[ \int_{\mathcal{X}}  f  \, \de \mathbb{Q} - \Ent(\mathbb{Q} \mid \mathbb{P})\right].
			\]
		\end{lemma}
		\begin{proof}
			See Proposition 2.3 in \cite{BudDup}.
		\end{proof}
	\begin{lemma}[Applicability of the Bou\'e-Dupuis formula]\label{lem:BD-applicability}
		Let $2 < p <6$, $L \geq 1$, $C_1, C_2 \geq 0$, $K > 0$, $a > 0$, $0 \leq h < 1/2$, let $(X_L(t))_{t \in [0,1]} = (X_L^a(t))_{t \in [0,1]}$ be the cylindrical Brownian motion given by \eqref{def:X_L(t)}, and let $B \colon C^{0,h}(L\T) \to \R$ be bounded and measurable. Then, for all $0 \leq c < a/2$,
		\[
			\sup_{V \in \mathbb{H}^1} \E{F(X_L(1) + V(1)) - \frac{1}{2} \int_0^1  \smallnorm{\dot{V}(t)}^2_{H^1_{a}(L\T)} \, \de t} < \infty,
		\]
		where
		\[
			F(u) \coloneqq 
			B(u) 
			+ 
			\left( C_1 \int_{L \T} \normalabs{u(x)}^p \, \de x 
			+
			C_2  \int_{L \T} \normalabs{u(x)}^2 \, \de x 
			\right) \mathbbm{1}_{\{M(u) \leq KL\}}
			+
			c \int_{L \T} \normalabs{u(x)}^2 \, \de x.
		\]
		Thus the hypotheses for $F$ in \Cref{prop:BD} and \Cref{prop:QuantBD} are satisfied.
	\end{lemma}
	\begin{proof}
		Let $V \in \mathbb{H}^1$. We will write $X$ for $X_L(1)$. Then, since $V(0)=0$, we obtain by Jensen's inequality
		\[
			\E{F(X + V(1)) - \frac{1}{2} \int_0^1  \smallnorm{\dot{V}(t)}^2_{H^1_{a}} \, \de t}
			\leq
			\E{F(X + V(1)) - \frac{1}{2} \smallnorm{V(1)}^2_{H^1_{a}}}.
		\]
		Hence,
		\begin{equation}\label{eq:pwbound}
			\sup_{V \in \mathbb{H}^1} \E{F(X + V(1)) - \frac{1}{2} \int_0^1  \smallnorm{\dot{V}(t)}^2_{H^1_{a}} \, \de t}
			\leq
			\E{ \sup_{W \in H^1_{a}} \left\{ F(X + W) - \frac{1}{2} \smallnorm{W}^2_{H^1_{a}} \right\} }.
		\end{equation}
		By \Cref{lem:elementary_ineq}, for any $0 < \eta < 1$, we have
		\begin{align*}
			F(X+W) 
			&\leq 
			\norm{B}_{L^\infty}
			+
			C \norm{W}_{L^p}^p \, \mathbbm{1}_{\{M(X+W) \leq KL\}}
			+
			C \norm{X}_{L^p}^p
			+
			CKL
			+
			c(1+\eta)\norm{W}_{L^2}^2
			\\
			&\quad+
			C_{\eta}\norm{X}_{L^2}^2
			.
		\end{align*}
		Furthermore, on $\{M(X+W) \leq KL\}$ we have
		\[
			\norm{W}_{L^2} \leq \norm{X+W}_{L^2} + \norm{X}_{L^2} \leq (KL)^{\frac{1}{2}} + \norm{X}_{L^2} \eqqcolon R(X).
		\]
		Thus, by \eqref{GNS},
		\[
			\norm{W}_{L^p}^p \, \mathbbm{1}_{\{M(X+W) \leq KL\}}
			\leq CR(X)^{\frac{p+2}{2}} \norm{\partial_xW}_{L^2}^{\frac{p-2}{2}} + C R(X)^p,
		\]
		and hence, choosing $\eta>0$ sufficiently small so that $c(1+ \eta) < a/2$,
		\begin{align*}
			F(X+W) - \frac{1}{2} \smallnorm{W}^2_{H^1_{a}}
			&\leq
			CR(X)^{\frac{p+2}{2}} \norm{\partial_xW}_{L^2}^{\frac{p-2}{2}} 
			- \frac{1}{2} \norm{\partial_xW}^2_{L^2}
			\\
			&\quad+ C \mleft(1 + R(X)^p + \norm{X}_{L^p}^p + \norm{X}_{L^2}^2\mright).
		\end{align*}
		To bound this term, let
		\[
			y \coloneqq \norm{\partial_xW}_{L^2} \qquad \text{and} \qquad A \coloneqq CR(X)^{\frac{p+2}{2}}.
		\]
		Then,
		\[
			\sup_{y \geq 0} \left\{ A y^{\frac{p-2}{2}} - \frac{1}{2} y^2 \right\} \leq C_p A^{\frac{4}{6-p}},
		\]
		and thus
		\begin{align}\label{eq:expbd}
			&\E{ \sup_{W \in H^1_{a}} \left\{ F(X + W) - \frac{1}{2} \smallnorm{W}^2_{H^1_{a}} \right\} }
			\nonumber
			\\
			&\qquad\leq
			C_p
			\E{ 1 + R(X)^{\frac{2(p+2)}{6-p}} + R(X)^p + \norm{X}_{L^p}^p + \norm{X}_{L^2}^2 + KL }
			\nonumber\\
			&\qquad< \infty,
		\end{align}
		where we used that by \Cref{lem:SobMor} and \Cref{lem:boundHs}, all moments of $\norm{X}_{L^p}$ are finite. Combining \eqref{eq:pwbound} and \eqref{eq:expbd} completes the proof.
	\end{proof}
	\subsection{Gaussian free field}
	%
	%
	\begin{lemma}\label{lem:MassGauss}
		Let $X_L$ be distributed according to $\mu_L^{\alpha}$. Then, for every $x \in [-L/2, L/2]$ we have
		\[
			\mathbb{E}\, \abs{X_L(x)}^2
			=
			\frac{\coth(\frac{L \sqrt{\alpha}}{2})}{\sqrt{\alpha}}
			= 
			\frac{1}{\sqrt{\alpha}}
			+ O(e^{-\sqrt{\alpha}L}),
		\]
		as $L\to \infty$.
	\end{lemma}
	\begin{proof}
		Using the identity
		\[
			\sum_{n \in \Z} \frac{1}{a^2 + n^2} = \frac{\pi}{a} \coth(\pi a)
		\]
		we obtain
		\begin{equation*}
			\mathbb{E}\, \abs{X_L(x)}^2 
			=
			\frac{1}{L} \, \mathbb{E}\, \sum_{n \in \Z} \frac{|g_n|^2}{\alpha + \lambda_n^2}
			=
			\frac{L}{2 \pi^2} \sum_{n \in \Z} \frac{1}{\frac{L^2 \alpha}{4 \pi^2} + n^2}
			=
			\frac{\coth(\frac{L \sqrt{\alpha}}{2})}{\sqrt{\alpha}}.
		\end{equation*}
		For the asymptotics, we write
		\[
			\frac{\coth(\frac{L \sqrt{\alpha}}{2})}{\sqrt{\alpha}}
			-
			\frac{1}{\sqrt{\alpha}}
			=
			\frac{2}{\sqrt{\alpha}}\frac{e^{-L\sqrt{\alpha}}}{1 - e^{-L\sqrt{\alpha}}}
			=
			O\mleft(\frac{e^{-L\sqrt{\alpha}}}{\sqrt{\alpha}}\mright),
		\]
		as $L\to \infty$.		
	\end{proof}
	%
	%
	%
	\begin{lemma}\label{lem:ChangeOfMeasures}
		Let $\alpha, \beta > 0$. Then, we have
		\[
			\de \mu_L^{\alpha} (u) = c(\alpha, \beta) \exp(\frac{\beta - \alpha}{2} \norm{u}_{L^2(L\T)}^2 ) \de \mu_L^{\beta}(u),
		\]
		where
		\begin{align*}
			c(\alpha, \beta) &= 
			\mathbb{E}_{\mu_L^{\beta}}\mleft[\exp(\frac{\beta - \alpha}{2} \norm{u}_{L^2(L\T)}^2 )\mright]^{-1}
			\\
			&=
			\mathbb{E}_{\mu_L^{\alpha}}\mleft[\exp(\frac{\alpha - \beta}{2} \norm{u}_{L^2(L\T)}^2 )\mright]
			=
			\left(
				\frac{\sinh(\frac{L\sqrt{\alpha}}{2})}{\sinh(\frac{L\sqrt{\beta}}{2})}
			\right)^2.
		\end{align*}
		Furthermore,
		\[
			c(\alpha, \beta)
			=
			\exp(L \left\{ \sqrt{\alpha} - \sqrt{\beta} \right\} + O\mleft(e^{-L \min(\sqrt{\alpha}, \sqrt{\beta})}\mright)),
		\]
		as $L \to \infty$.
	\end{lemma}
	\begin{proof}
		It suffices to check that the characteristic functions coincide, i.e.~that
		\begin{equation}\label{eq:CharacteristicFunction}
			\mathbb{E}_{\mu_L^{\alpha}}[\exp(i \langle u , v \rangle_{L^2(L\T)})]
			=
			c(\alpha,\beta)\,
			\mathbb{E}_{\mu_L^{\beta}}\mleft[\exp(\frac{\beta - \alpha}{2} \norm{u}_{L^2(L\T)}^2 + i \langle u ,v \rangle_{L^2(L\T)})\mright],
		\end{equation}
		for any $v \in C^{\infty} (L\T)$. We will use heavily that for $Z \sim \mathcal{N}(0,1)$ and $\Re \mu < \frac{1}{2}$ and $\lambda \in \mathbb{C}$
		\[
		\mathbb{E}\mleft[\exp(\mu Z^2 + i \lambda Z)\mright] = \frac{\exp(- \frac{\lambda^2}{2(1-2\mu)} ) }{\sqrt{1 - 2 \mu}}.
		\]
		Let us first compute
		\[
			\mathbb{E}_{\mu_L^{\alpha}}[\exp(i \langle u , v \rangle_{L^2(L\T)})].
		\]
		We have
		\begin{align*}
			\langle u , v \rangle_{L^2(L\T)}
			&=
			\Re \int_{ L\T } u(x) \overline{v(x)} \, \de x
			\\
			&=
			\sum_{n \in \Z} \frac{\Re(g_n\overline{\hat{v}(n)})}{\sqrt{\alpha + \lambda_n^2}}. 
		\end{align*}
		Since $\Re g_n , \Im g_n \sim \mathcal{N}(0,1)$ are i.i.d., we have that
		\[
			\frac{\Re(g_n\overline{\hat{v}(n)})}{\sqrt{\alpha + \lambda_n^2}} \sim \mathcal{N}\mleft(0, \frac{|\hat{v}(n)|^2}{\alpha + \lambda_n^2} \mright),
		\]
		and thus
		\begin{align*}
			\mathbb{E}_{\mu_L^{\alpha}}[\exp(i \langle u , v \rangle_{L^2(L\T)})]
			&=
			\prod_{n\in\Z} \mathbb{E}_{\mu_L^{\alpha}}
			\mleft[
			\exp(
			i
			\frac{\Re(g_n\overline{\hat{v}(n)})}{\sqrt{\alpha + \lambda_n^2}} 
			)
			\mright]
			\\
			&=
			\prod_{n\in\Z} 
			\exp(
			-
			\frac{ |\hat{v}(n)|^2}{2 (\alpha + \lambda_n^2)}
			).
		\end{align*}
		Next, we write $g_n = \xi_n + i \eta_n$ and $\hat{v}(n) = a_n + i b_n$ with $\xi_n, \eta_n \sim \mathcal{N}(0,1)$ i.i.d. Then $\Re(g_n\overline{\hat{v}(n)}) = a_n \xi_n + b_n \eta_n$ and $a_n^2 + b_n^2 = |\hat{v}(n)|^2$. Thus,
		\begin{align*}
			&\mathbb{E}_{\mu_L^{\beta}}\mleft[\exp(\frac{\beta - \alpha}{2} \norm{u}_{L^2(L\T)}^2 + i \langle u ,v \rangle_{L^2(L\T)})\mright]
			\\&=
			\mathbb{E}_{\mu_L^{\beta}}\mleft[\exp(\frac{\beta - \alpha}{2} \sum_{n \in \Z} \frac{|g_n|^2}{\beta + \lambda_n^2} + i \sum_{n \in \Z} \frac{\Re(g_n\overline{\hat{v}(n)})}{\sqrt{\beta + \lambda_n^2}})\mright]
			\\&=
			\prod_{n\in\Z}	\mathbb{E}_{\mu_L^{\beta}}\mleft[\exp(\frac{\beta - \alpha}{2(\beta + \lambda_n^2)} \xi_n^2 + i  \frac{a_n \xi_n}{\sqrt{\beta + \lambda_n^2}})\mright]
			\mathbb{E}_{\mu_L^{\beta}} \mleft[\exp(\frac{\beta - \alpha}{2(\beta + \lambda_n^2)} \eta_n^2 + i  \frac{b_n \eta_n}{\sqrt{\beta + \lambda_n^2}})\mright]
			\\
			&=
			\prod_{n\in\Z}
			\frac{1}{1 - \frac{\beta-\alpha}{\beta + \lambda_n^2}} \exp(- \frac{a_n^2+b_n^2}{2(\alpha + \lambda_n^2)} ) 
			\\
			&=
			\prod_{n\in\Z}
			\frac{1}{1 - \frac{\beta-\alpha}{\beta + \lambda_n^2}}\exp(- \frac{|\hat{v}(n)|^2}{2(\alpha + \lambda_n^2)} ) .
		\end{align*}
		Finally, let $Z \sim \mathcal{N}(0,1)$. Then, we have
		\begin{align*}
			\mathbb{E}_{\mu_L^{\beta}}\mleft[\exp(\frac{\beta - \alpha}{2} \norm{u}_{L^2(L\T)}^2 )\mright]
			&=
			\mathbb{E}_{\mu_L^{\beta}}\mleft[\exp(\frac{\beta - \alpha}{2} \sum_{n \in \Z} \frac{|g_n|^2}{\beta + \lambda_n^2})\mright]
			\\
			&=
			\prod_{n\in\Z}\mathbb{E}_{\mu_L^{\beta}}\mleft[\exp(\frac{\beta - \alpha}{2} \frac{Z^2}{\beta + \lambda_n^2})\mright]^2
			\\
			&=
			\prod_{n\in\Z} \frac{1}{1 - \frac{\beta-\alpha}{\beta + \lambda_n^2} },
		\end{align*}
		and in the same way
		\[
			\mathbb{E}_{\mu_L^{\alpha}}\mleft[\exp(\frac{\alpha - \beta}{2} \norm{u}_{L^2(L\T)}^2 )\mright]
			=
			\prod_{n\in\Z} \frac{1}{1 - \frac{\alpha-\beta}{\alpha + \lambda_n^2} }.
		\]
		Next, we note that
		\[
			\frac{1}{1 - \frac{\beta-\alpha}{\beta + \lambda_n^2} } 
			=
			\frac{\beta + \lambda_n^2}{\alpha + \lambda_n^2}
			=
			\left( \frac{\alpha + \lambda_n^2}{\beta + \lambda_n^2} \right)^{-1}
			=
			\left( \frac{1}{1 - \frac{\alpha-\beta}{\alpha + \lambda_n^2} } \right)^{-1},
		\]
		and compute, using the Euler product 
		\[
			\prod_{n = 1}^{\infty} \left( 1 + \frac{x^2}{n^2} \right) = \frac{\sinh(\pi x)}{\pi x},
		\]
		that
		\[
			\prod_{n \in \Z} \frac{\alpha + \lambda_n^2}{\beta + \lambda_n^2}
			=
			\left(
			\frac{\sinh(\frac{L\sqrt{\alpha}}{2})}{\sinh(\frac{L\sqrt{\beta}}{2})}
			\right)^2. 
		\]
		To conclude the proof, we let $A = \frac{L \sqrt{\alpha}}{2}$ and $B = \frac{L \sqrt{\beta}}{2}$ and write
		\[
			\left( \frac{\sinh(A)}{\sinh(B)} \right)^2 
			=
			\left( \frac{e^A(1 - e^{-2A})}{e^B(1 - e^{-2B})} \right)^2
			=
			e^{2(A-B)}\left( \frac{1 - e^{-2A}}{1 - e^{-2B}} \right)^2
		\]
		and use that
		\[
			\frac{1}{1-e^{-2B}} = 1 + e^{-2B} + O(e^{-4B}),
		\]
		as $L \to \infty$. Then,
		\[
			\frac{1-e^{-2A}}{1-e^{-2B}} = 1 + e^{-2B} - e^{-2A} +O(e^{-4\min(A,B)}),
		\]
		as $L \to \infty$ and hence
		\[
			\left(\frac{1-e^{-2A}}{1-e^{-2B}}\right)^2 = 1 + 2(e^{-2B} - e^{-2A}) +O(e^{-4\min(A,B)}),
		\]
		as $L \to \infty$. Combining, we obtain
		\[
			\left(
			\frac{\sinh(\frac{L\sqrt{\alpha}}{2})}{\sinh(\frac{L\sqrt{\beta}}{2})}
			\right)^2
			=
			e^{L \left\{\sqrt{\alpha} - \sqrt{\beta} \right\}} \left\{ 1 + 2 \left( e^{- L \sqrt{\beta}} - e^{-L \sqrt{\alpha}} \right) + O \mleft(e^{-2 L  \min(\sqrt{\alpha}, \sqrt{\beta} ) } \mright) \right\},
		\]
		as $L \to \infty$. We conclude the proof by using that
		\[
			\abs{e^{- L \sqrt{\beta}} - e^{-L \sqrt{\alpha}}} \leq e^{-L \min(\sqrt{\alpha}, \sqrt{\beta})},
		\]
		and the expansion
		\[
			\log(1+x) = x + O(x^2),
		\]
		as $x \to 0$. 
	\end{proof}
	\begin{lemma}\label{lem:boundHs}
		Let $s < \frac{1}{2}$ and let $0 < p < \infty$. Then
		\[
			\E{\norm{X_L}_{H^s(L\T)}^p} \lesssim_{s,p,\alpha} L^{\frac{p}{2}}.
		\]
	\end{lemma}
	\begin{proof}
		See Corollary~B.3 in \cite{TW}.
	\end{proof}
	\begin{lemma}\label{lem:LargeDeviationEstimate}
		Let $p \geq 2$, let $M>0$, and let $X_L$ be distributed according to $\mu_L^{\alpha}$. Then, there exist constants $c_1=c_1(\alpha,p)>0$ and $c_2 = c_2(\alpha,p)>0$ such that for any $L \geq 1$
		\begin{equation}\label{eq:lde}
			\mathbb{P}\mleft(\mleft\{\abs{ \smallnorm{X_L}_{L^p(L \T)}^p - \mathbb{E}  \smallnorm{X_L}_{L^p(L \T)}^p } > ML \mright\}\mright) \leq c_1 \exp(-c_2 \min(M^2, M^{2/p}) L^{2/p} ).
		\end{equation}
	\end{lemma}
	\begin{proof}
		Let
		\[
			Z_L \coloneqq  \smallnorm{X_L}_{L^p(L \T)} -\mathbb{E}\smallnorm{X_L}_{L^p(L \T)}.
		\]
		By \Cref{lem:SobMor}, there exists $\kappa = \kappa(p,\alpha)>0$ such that, uniformly in $L \geq 1$,
		\[
			\norm{f}_{L^p(L\T)} \leq \kappa \norm{f}_{H^1_\alpha(L\T)},
		\]
		for all $f \in H^1(L\T)$. We first show that for any $\lambda \in \R$,
		\begin{equation}\label{eq:unifsubg3}
			\log \mathbb{E} e^{\lambda Z_L } \leq \frac{\kappa^2 \lambda^2}{2}.
		\end{equation}
		Fix $\lambda \in \R$ and, for $R>0$, set
		\[
			F_{L, R}(u) \coloneqq \lambda \left( \norm{u}_{L^p(L\T)} \wedge R \right).
		\]
		Then, $F_{L,R}$ is bounded and measurable, and hence by the Bou\'e-Dupuis variational formula, \Cref{prop:BD}, we have
		\begin{equation}\label{eq:bdFLM}
			\log \E{e^{F_{L,R}(X_L)}} = \sup_{V \in \mathbb{H}^1_a} \E{F_{L,R}(X_L + V(1)) - \frac{1}{2} \int_0^1 \smallnorm{\dot{V}(t)}^2_{H^1_\alpha(L\T)} \, \de t}.
		\end{equation}
		By the reverse triangle inequality and the same Sobolev embedding, we obtain
		\[
			\abs{F_{L,R}(u + V(1)) - F_{L,R}(u)} \leq |\lambda| \norm{V(1)}_{L^p(L\T)} \leq \kappa |\lambda| \norm{V(1)}_{H^1_\alpha(L\T)}.
		\]
		Furthermore, since $V(0) = 0$, we have by Jensen's inequality
		\[
			- \frac{1}{2} \int_0^1 \smallnorm{\dot{V}(t)}^2_{H^1_\alpha(L\T)} \, \de t \leq - \frac{1}{2} \norm{V(1)}_{H^1_\alpha(L\T)}^2.
		\]
		Hence, we get the pathwise estimate
		\begin{align*}
			F_{L,R}(u+V(1)) - \frac{1}{2} \int_0^1 \smallnorm{\dot{V}(t)}^2_{H^1_\alpha} \, \de t
			&\leq
			F_{L,R}(u) + \kappa |\lambda| \norm{V(1)}_{H^1_\alpha} -  \frac{1}{2} \norm{V(1)}_{H^1_\alpha}^2\\
			&\leq
			F_{L,R}(u) + \sup_{x \geq 0} \left\{ \kappa |\lambda| x-  \frac{1}{2} x^2 \right\}
			\\
			&=
			F_{L,R}(u) + \frac{\kappa^2 \lambda^2}{2}.
		\end{align*}
		Combining this estimate with \eqref{eq:bdFLM}, we obtain
		\[
			\log \E{e^{\lambda \left( \norm{X_L}_{L^p(L\T)} \wedge R \right)}} 
			\leq\lambda \E{ \norm{X_L}_{L^p(L\T)} \wedge R} + \frac{\kappa^2 \lambda^2}{2}.
		\]
		Now, letting $R \to \infty$, using monotone convergence when $\lambda \geq 0$ and dominated convergence when $\lambda < 0$, and then subtracting $\lambda \mathbb{E} \norm{X_L}_{L^p(L\T)}$ from both sides, we obtain \eqref{eq:unifsubg3}. Using \eqref{eq:unifsubg3} and Chernoff's bound, we obtain for $r \geq 0$
		\begin{equation}\label{eq:unifsubg2}
			\mathbb{P}\mleft( \abs{Z_L} > r \mright)
			=
			\mathbb{P}\mleft( Z_L > r \mright)
			+
			\mathbb{P}\mleft( -Z_L > r \mright)
			\leq
			2 \inf_{\lambda >0} e^{\frac{\kappa^2\lambda^2}{2} - \lambda r}
			=
			2 e^{-\frac{r^2}{2\kappa^2}}.
		\end{equation}
		Let
		\[
			a_L 
			\coloneqq
			\E{ \norm{X_L}_{L^p(L\T)}^p}^{1/p}.
		\]
		By the layer-cake representation and \eqref{eq:unifsubg2}, we obtain
		\[
			\mathbb{E} \abs{Z_L}^p
			=
			p
			\int_0^\infty
			r^{p-1}
			\mathbb{P}(|Z_L| > r) \, \de r
			\leq
			2p
			\int_0^{\infty} r^{p-1}  e^{-\frac{r^2}{2\kappa^2}} \, \de r
			\lesssim_{\alpha,p} 1.
		\]
		Hence, by Jensen's inequality and the triangle inequality in $L^p$, we obtain
		\[
			0 \leq a_L - \mathbb{E} \norm{X_L}_{L^p(L\T)}
			\leq
			\E{\abs{Z_L}^p}^{1/p}
			\lesssim_{\alpha,p} 1.
		\]
		Consequently, it follows from \eqref{eq:unifsubg2} that there exist $C = C(\alpha,p)$ and $c=c(\alpha,p)$ such that
		\begin{equation}\label{eq:unifsubg4}
			\PP( | \norm{X_L}_{L^p(L\T)} - a_L| \geq t ) \leq C e^{-ct^2},
		\end{equation}
		for all $t \geq 0$. Moreover, by \Cref{lem:MassGauss}
		\begin{equation}\label{eq:bdaL}
			a_L^p
			=
			L \mathbb{E} |X_L(0)|^p
			\lesssim_p
			L
			\mleft(
			\mathbb{E} |X_L(0)|^2
			\mright)^{p/2}
			\lesssim_{\alpha,p}
			L.
		\end{equation}
		For every $x,y \geq 0$, we have
		\[
			|x^p-y^p| \lesssim_p y^{p-1}|x-y| + |x-y|^p.
		\]
		Define
		\[
			t_L
			\coloneqq L^{-1/p}
			\big| \norm{X_L}_{L^p(L\T)} - a_L \big|.
		\]
		Using the preceding inequality and \eqref{eq:bdaL}, we obtain
		\[
			\big| \norm{X_L}_{L^p(L\T)}^p - a_L^p \big|
			\lesssim_p a_L^{p-1}  L^{1/p} t_L + L t_L^p
			\lesssim_{\alpha,p} 
			L (t_L + t_L^p).
		\]
		Therefore, on the event
		\[
			\left\{
			\big| \norm{X_L}_{L^p(L\T)}^p - a_L^p \big|
			> 
			ML
			\right\},
		\]
		we have $M \lesssim_{\alpha,p} t_L + t_L^p$. Since $t_L + t_L^p \leq 2 t_L$ if $t_L \leq 1$, and $t_L + t_L^p \leq 2 t_L^p$ if $t_L \geq 1$, we obtain
		\begin{equation}\label{eq:lowbdtL}
			t_L \gtrsim_{\alpha,p} \min(M, M^{1/p}).
		\end{equation}
		Finally, \eqref{eq:lowbdtL} and \eqref{eq:unifsubg4} applied with $t = c_0 L^{1/p} \min(M, M^{1/p})$ for a sufficiently small $c_0 = c_0(\alpha,p)>0$, yield
		\begin{align*}
			\mathbb{P}\mleft(\mleft\{\abs{ \smallnorm{X_L}_{L^p(L \T)}^p - \mathbb{E}  \smallnorm{X_L}_{L^p(L \T)}^p } > ML \mright\}\mright) \leq c_1 \exp(-c_2 \min(M^2, M^{2/p}) L^{2/p} ).
		\end{align*}
		This concludes the proof.
	\end{proof}
	\begin{lemma}\label{lem:muConv}
		For every $\alpha>0$ and $0 \leq h < 1/2$ we have\footnote{Here we view $\mu_{\mathrm{OU}}^{\alpha}$ as a probability measure on $C^{0,h}_{\loc}(\R)$. Under the inclusion into $C(\R)$, this is the Ornstein-Uhlenbeck measure defined in \Cref{SEC:2}.}
		\[
			(\iota_L)_{\#} \mu_L^{\alpha} \to \mu_{\mathrm{OU}}^{\alpha} \qquad \text{weakly in } C_{\loc}^{0,h}(\R),
		\]
		as $L \to \infty$. Here $\iota_L $ denotes the periodic extension map from \eqref{eq:restriota}.
	\end{lemma}
	\begin{proof}
		By Proposition B.5 in \cite{TW}, the convergence holds weakly in $C_{\loc}(\R)$. To upgrade the convergence to the topology of $C_{\loc}^{0,h}(\R)$, it suffices to prove tightness in $C_{\loc}^{0,h}(\R)$. Fix $k \in \mathbb{N}$. Choose $q > 2/(1/2-h)$ so that
		\[
			h + \frac{1}{q} < \frac{1}{2} - \frac{1}{q},
		\]
		and then let $s>0$ so that
		\[
			h + \frac{1}{q} < s < \frac{1}{2} - \frac{1}{q}.
		\]
		Set $h' \coloneqq s - 1/q$. Then
		\[
			h< h' < \frac{1}{2}.
		\]
		Following the proof of Proposition B.5 in \cite{TW} with these parameters, we obtain
		\[
			\sup_{L \geq 1} \mathbb{E} \norm{\iota_L X_L}_{C^{h'}([-k,k])}^q < \infty.
		\]
		Since $C^{h'}([-k,k])\subset \subset C^{0,h}([-k,k])$ is compactly embedded, Markov's inequality implies tightness of $(r_k \circ \iota_L)_{\#} \mu_L^{\alpha}$  in $C^{0,h}([-k,k])$, where $r_k$ denotes the restriction map onto $[-k,k]$. Since $k \in \N$ was arbitrary, we obtain tightness of $(\iota_L)_{\#} \mu_L^{\alpha}$ in $C_{\loc}^{0,h}(\R)$. By Prokhorov's theorem, every subsequence has a further subsequence converging weakly in $C_{\loc}^{0,h}(\R)$. Let $\nu$ be such a subsequential limit in $C_{\loc}^{0,h}(\R)$. Since the inclusion $C_{\loc}^{0,h}(\R) \hookrightarrow C_{\loc}(\R)$ is continuous, the pushforward of $\nu$ to $C_{\loc}(\R)$ is the $C_{\loc}(\R)$ limit from Proposition B.5 in \cite{TW}, namely $\mu_{\mathrm{OU}}^{\alpha}$. Since $\mu_{\mathrm{OU}}^{\alpha}$ is supported on $C_{\loc}^{0,h}(\R)$, we obtain $\nu = \mu_{\mathrm{OU}}^{\alpha}$ as measures on $C_{\loc}^{0,h}(\R)$. Hence, the full sequence converges to $\mu_{\mathrm{OU}}^{\alpha}$ weakly in $C_{\loc}^{0,h}(\R)$.
	\end{proof}

\end{document}